\documentclass[11pt,a4paper,reqno]{amsart}
\usepackage[T1]{fontenc}
\usepackage{lmodern,microtype}
\usepackage{amsmath,amssymb,mathtools,bm,mathrsfs,esint}
\usepackage{enumitem,booktabs,tabularx,array,needspace}
\usepackage{indentfirst}
\usepackage[a4paper,textwidth=163mm,textheight=247mm,centering,headsep=13pt]{geometry}
\usepackage[hidelinks,bookmarksopen=true,bookmarksopenlevel=1,bookmarksdepth=1]{hyperref}
\date{}
\allowdisplaybreaks[2]
\numberwithin{equation}{section}

\newtheorem{theorem}{Theorem}[section]
\newtheorem{corollary}[theorem]{Corollary}
\newtheorem{lemma}[theorem]{Lemma}
\newtheorem{proposition}[theorem]{Proposition}
\theoremstyle{remark}
\newtheorem{remark}{Remark}[section]
\theoremstyle{definition}
\newtheorem{definition}[theorem]{Definition}

\def\p{\partial}
\def\R{\mathbb{R}}
\def\ub{\bar{u}}
\def\X{\mathcal{X}}

\newcommand{\dx}{\,dx}
\newcommand{\dt}{\,dt}
\newcommand{\J}{\mathcal J}
\newcommand{\D}{\mathcal D}
\newcommand{\M}{\mathcal M}

\newcommand{\vb}{\bar v}

\newcommand{\loc}{\mathrm{loc}}
\newcommand{\E}{\mathcal E}

\newcommand{\supp}{\operatorname{supp}}

\newcommand{\dd}{\,d}

\newcommand{\stephead}[1]{\par\smallskip\noindent{\itshape #1}\enspace\ignorespaces}

\makeatletter
\renewcommand{\subsection}{\@startsection{subsection}{2}{\z@}%
  {.85\linespacing\@plus.25\linespacing}{.32\linespacing}%
  {\normalfont\bfseries}}
\makeatother

\newcommand{\proofstep}[1]{\par\smallskip\noindent\textit{#1}\enspace\ignorespaces}
\begin{document}

\author{Yu~Mei}
\address[Yu Mei]{School of Mathematics and Statistics, Northwestern Polytechnical University, Xi'an 710129, China}
\email{\href{mailto:yu.mei@nwpu.edu.cn}{yu.mei@nwpu.edu.cn}}

\author{Peng~Yuan$^{*}$}
\thanks{*Corresponding author.}
\address[Peng Yuan]{Institute of Applied Physics and Computational Mathematics, Beijing 100088, China\\
Graduate School of China Academy of Engineering Physics, Beijing 100193, China}
\email{\href{mailto:pengyuanq@foxmail.com}{pengyuanq@foxmail.com}}
\title[Orbital stability and the vanishing viscosity limit for shocks]{Orbital stability and the vanishing viscosity limit\\
for barotropic Navier--Stokes shocks\\
of arbitrary strength}
\hypersetup{pdftitle={Orbital stability and the vanishing viscosity limit for barotropic Navier\textendash{}Stokes shocks of arbitrary strength},pdfauthor={Yu Mei and Peng Yuan}}

\begin{abstract}
We prove orbital stability of viscous shocks of arbitrary strength for the one-dimensional barotropic Navier--Stokes equations and establish stability of the corresponding Euler shocks in the vanishing viscosity limit. We consider the pressure $p(v)=v^{-\gamma}$ and viscosity $\nu b v^{-\alpha}$, where $\gamma>1$, $b>0$ and $0<\alpha\le\gamma$. The initial effective relative entropy may be arbitrarily large.

We first prove a variational contraction principle. We minimize a weighted relative entropy over the positions of the pressure levels of the shock, with a penalty for changing their spacing. The minimum satisfies an exact dissipation identity and decreases strictly whenever it is positive. We then compare a minimizing profile with a single translate and obtain bounds on the relative entropy and the shock displacement that are uniform in $\nu$. At each fixed viscosity, global solutions converge to a moving translate on the whole line.

For prepared initial data, we pass both bounds to the limit along a subsequence as $\nu\to0$. We identify the limiting pressure and quantify the possible excess specific volume in the initial trace. If the initial effective relative entropy tends to zero, the entire sequence converges to the prescribed Euler shock.
\end{abstract}

{\setbox0=\hbox{$\displaystyle\int_{\R}f(x)\,dx$}}
\maketitle
\pdfbookmark[1]{Contents}{contents}
\begingroup\small
\addtocontents{toc}{\protect\setlength{\protect\baselineskip}{13pt}}
\tableofcontents
\endgroup
\clearpage

\section{Introduction}\label{sec:intro}

We consider the one-dimensional barotropic Navier--Stokes equations in Lagrangian coordinates
\begin{equation}\label{eq:intro-system}
 v_t-u_x=0,\qquad
 u_t+p(v)_x=\nu\left(\frac{\mu(v)}{v}u_x\right)_x,\qquad
 p(v)=v^{-\gamma},\quad\gamma>1 ,
\end{equation}
where $v>0$ is the specific volume and $u$ the velocity. The viscosity is given by $\nu\mu(v)$, where $\nu>0$ and
$\mu(v)=bv^{-\alpha}$, $b>0$, $0<\alpha\le\gamma$.
Let $(v^{S,\nu},u^{S,\nu})(x-\sigma t)$ be a viscous shock connecting two constant states $(v_\pm,u_\pm)$. We ask whether the shock is orbitally stable with a bound independent of $\nu$, and whether this bound passes to the corresponding Euler shock as $\nu\downarrow0$. We allow both the shock strength and the initial effective relative entropy to be arbitrarily large.

We first describe the two viscous estimates for $\nu=1$ and $b=\alpha=\gamma$, omitting the superscript $\nu$.
Put $h=u+\partial_x p(v)$, $U=(v,h)$ and $U^S=(v^S,h^S)$, where $h^S=u^S+\partial_x p(v^S)$. For a reference state $W=(w,k)$ set
\[
  \eta(U\mid W)=\frac12|h-k|^2+Q(v)-Q(w)+p(w)(v-w),\qquad Q'=-p .
\]
An exact translate can have arbitrarily large relative entropy with respect to the wave centered at the origin. We therefore introduce
\[
  \mathcal O_1(t)=\inf_{y\in\R}
       \int_\R\eta\big(U(t,x)\mid U^S(x-y)\big)\,dx .
\]
Two questions arise. Can we find a nonincreasing functional equivalent to $\mathcal O_1$? Can we follow the shock by one differentiable curve without minimizing over translations at every time?

\smallskip\noindent\textit{Variational contraction.}
We allow the pressure levels of the wave to move separately. We weight the relative entropy by the reciprocal of the comparison pressure and add a cost for changing the spacing between levels. Denote the minimum by $\J_*(t)$. Theorem~\ref{I:thm:contract} gives
\begin{equation}\label{eq:intro-J}
 \J_*(t)+\int_r^t\D_*(\tau)\,d\tau=\J_*(r),\qquad
 c_S\mathcal O_1(t)\le\J_*(t)\le C_S\mathcal O_1(t),\qquad 0\le r\le t\le T ,
\end{equation}
where $\D_*\ge0$. If the minimum has the same value at two distinct times, the solution is a single traveling wave between those times.

\smallskip\noindent\textit{Orbital stability.}
To return to the original wave, we estimate the error of replacing a minimizing profile by a translate. Theorem~\ref{I:thm:orb} and Corollary~\ref{I:cor:orbit} give a shift $X_0\in C^1([0,T])$ such that
\begin{equation}\label{eq:intro-orbit}
 \sup_{0\le t\le T}\int_\R \eta\big(U(t,x)\mid U^S(x-\sigma t-X_0(t))\big)\,dx
 \le C_S\mathcal O_1(0).
\end{equation}
Here $X_0(0)$ minimizes the initial relative entropy. The constant $C_S$ depends only on the pressure law and the end states. A prescribed initial position is also allowed, with the entropy relative to that position on the right. Theorem~\ref{I:cor:global} gives the large time behavior for global solutions.

\smallskip\noindent\textit{Vanishing viscosity limit.}
For the full range $0<\alpha\le\gamma$ in \eqref{eq:intro-system}, the relative entropy and the shock displacement admit bounds independent of $\nu$. For prepared data, Theorem~\ref{II:th:main} passes both estimates to the limit along a subsequence, with the same shock position in both bounds. If the initial effective relative entropy tends to zero, the entire sequence converges to the prescribed entropy shock.

\subsection{Previous results on shock stability}
In the study of viscous shocks there are two different smallness assumptions, one on the strength of the shock and the other on the perturbation. For weak shocks, Matsumura and Nishihara \cite{MN1985} and Goodman \cite{Goodman.1986} developed the energy method in integrated variables. See also Kawashima and Matsumura \cite{MatsumuraCMP} for systems arising in gas dynamics. In this approach the primitive of the perturbation is required to decay at both ends. A translation of the shock accounts for the component of the excess mass in the direction of the jump. For systems, diffusion waves can be used to carry the remaining mass in the outgoing characteristic fields, as in Szepessy and Xin \cite{SX1993}.

For shocks of large amplitude, the choice of dependent variables plays an important role. Vasseur and Yao \cite{VY2016} introduced the effective velocity in the stability analysis of the isentropic equations with a power-law viscosity. They treated shocks of arbitrary strength under small perturbations of zero integral. He and Huang \cite{HH2020} considered more general pressures and viscosity coefficients under a corresponding zero-mass condition. The change of velocity transfers the diffusion to the equation for the specific volume. For the viscosity $\mu(v)=\gamma v^{-\gamma}$ at $\nu=1$ we have $\mu(v)/v=-p'(v)$, and the transformed equations take the particularly simple form
\[
 v_t-h_x=-p(v)_{xx},\qquad h_t+p(v)_x=0 .
\]
This form will also be used in the construction of the comparison wave.

A different difficulty occurs when the perturbation does not decay at infinity. For small periodic perturbations satisfying a compatibility condition, Huang and Yuan \cite{HuangYuanCMP} constructed an ansatz which carries the oscillations at both ends of a large-amplitude shock. In viscoelasticity, a change of convexity of the stress introduces a further difficulty in the energy estimate. We refer to Kawashima and Matsumura \cite{InitialModel} and Matsumura and Mei \cite{Gaijin} for the use of weights and transformations, and to the authors \cite{MeiYuan} for large-amplitude shocks under periodic perturbations. We explain below how their partition of the shock enters the present analysis.

For the perturbations considered here, the relative entropy is finite but the integral of the perturbation over a half-line need not exist. We use the relative entropy method of Dafermos \cite{Da} and DiPerna \cite{Di}. In the presence of a shock, the choice of its position is essential. For scalar equations we refer to Leger \cite{Le}, and for systems to Leger and Vasseur \cite{LV} and Kang and Vasseur \cite{KVcriteria}. In the viscous case the relative entropy flux is distributed over the transition layer. For results on scalar viscous shocks and on the interaction of elementary waves, see \cite{vasseur2,KVtwo,vasseurwang}.

Kang and Vasseur \cite{vasseurjmes,vasseurinvent} proved weighted contraction up to a shift for small-amplitude viscous shocks under large perturbations. A difficulty in extending this argument to large shocks can be seen as follows. Denote by $E_a(t,b)$ the relative entropy with weight $a$ and shift $b$. For smooth functions,
\[
 \frac{d}{dt}E_a(t,b(t))
 =\partial_t E_a(t,b(t))+\dot b(t)\,\partial_b E_a(t,b(t)).
\]
Where $\partial_b E_a=0$, the choice of the speed has no effect on the sign of this derivative. In the small-amplitude case a nonlinear Poincar\'e inequality permits one to absorb the error terms by the dissipation. Blochas and Cheng \cite{BC} showed that contraction can fail for a sufficiently strong shock when the shape of the weight as a function of the normalized pressure is fixed in advance.

For orbital stability it suffices to bound the relative entropy by a constant multiple of its initial value. We shall prove an exact contraction property for a minimum over a larger class of comparison profiles and then estimate the distance from a minimizing profile to the family of translates. The constant in \eqref{eq:intro-orbit} enters in this last comparison and in the choice of a continuous position.

\subsection{From a partition of the shock to a variational problem}

In their study of viscoelasticity, the authors \cite[Sec.~3.1.2]{MeiYuan} divided the range of a large shock into small intervals on which the weight and the transformation of the unknowns could be chosen together. Near a change of convexity they extended the two constructions across the common endpoint and added the resulting estimates. We adopt their idea of working on short intervals of states. In the present problem we must account for the boundary terms produced by the pressure diffusion at each point of division.

For the barotropic equations we divide a single profile according to the values of its pressure $P=p(v^S)$. Consider a $1$-shock and write $\sigma=-s<0$, so that $P'=F(P)>0$. Fix levels $p_-<r_1<\cdots<r_N<p_+$ and denote their positions by $\xi_i=P^{-1}(r_i)$. A weight constructed separately on the intervening intervals can be made continuous. Its derivative, however, enters the diffusion term. For a continuous piecewise $C^2$ weight $a$ and a smooth compactly supported pressure difference $w$, integration on the separate intervals gives
\[
 -\int_\R a'ww_x\,dx
 =\frac12\sum_I\int_I a''w^2\,dx
   +\frac12\sum_i\big(a'(\xi_i+)-a'(\xi_i-)\big)w(\xi_i)^2 ,
\]
where $I$ runs over the intervals of smoothness. Monotonicity of $a$ on each interval does not determine the sign of the last sum.

We keep the pressure levels fixed and allow their positions $x_i$ in the comparison wave to vary. If
\[
 z_i=\frac{x_{i+1}-x_i}{\xi_{i+1}-\xi_i},\qquad
 R(x)=P\left(\xi_i+\frac{x-x_i}{z_i}\right)
 \quad(x_i\le x\le x_{i+1}),
\]
then $R_x=F(R)/z_i$. Moving an interior node $x_i$ changes the two adjacent lengths by opposite amounts. The variation of a sum of costs for the lengths therefore produces a difference of two neighboring terms at each junction. This observation leads us to vary the comparison profile itself.

To see how the weight is determined, write the effective profile as a function of pressure,
\[
 S(r)=(r^{-1/\gamma},h_c-r/s)^\top,\qquad h_c=u_-+p_-/s .
\]
In the expansion of $\eta(U\mid S(r))$ the terms linear in $v$ and $h-h_c$ have a common factor $r$. Dividing by $r$ eliminates these terms upon differentiation with respect to the reference pressure. Matching the resulting equation with the pressure diffusion determines the spacing cost in Section~\ref{I:sec:spacing}. On a single interval it is
\[
 \frac{r_{i+1}-r_i}{2s}\big(z_i-1-\log z_i\big).
\]
For a translation every $z_i$ equals one and the cost vanishes. The continuous functional is given in \eqref{I:eq:3.3}.

For a rigid translate the first variation gives one scalar equation, the vanishing of the derivative with respect to the shift. By varying the positions of all the levels we obtain an equation at almost every point of the profile. It is precisely this equation that we need when completing the square in the pressure gradient. The remaining terms form a velocity square and a convex Taylor remainder. Their sum gives the dissipation in \eqref{eq:intro-J}.

To obtain \eqref{eq:intro-orbit}, we match a minimizing profile to the original wave at the middle pressure. The cost of changing the spacing bounds the error on each side of this point. This comparison gives a translate at each fixed time. To follow the wave continuously, we use the identity $\partial_t(v-\partial_xh)=\partial_xh$ and determine the position by a local average of $v-\partial_xh$. Thus the proof requires no continuous selection of minimizing profiles.

\subsection{Asymptotic stability}
The finiteness of the total dissipation first gives convergence on bounded intervals moving with the shock. It does not by itself control a perturbation of decreasing amplitude spread over intervals of increasing length. We average the effective equations in space on each side of the wave and estimate the error of averaging by the dissipation. For the two resulting systems we construct entropy pairs which agree with the relative mechanical entropy pair near the origin. As the neighborhood shrinks, the entropy tends to zero at each fixed state while its Hessian stays uniformly bounded. This allows us to pass to the limit in the estimates on both half-lines and to prove $\J_*(t)\to0$.

For the shift $X$ of Theorem~\ref{I:cor:global}, normalized by $X(0)=0$, the center used for convergence is $z(t)=\sigma t+X(t)-q_0$, where $q_0$ is a constant determined by the initial normalization. We obtain $\dot X\in L^2(0,\infty)$ and $X(t)=o(\sqrt t)$. Convergence of $X(t)$ to a constant is not required.

\subsection{Uniform estimates and the vanishing viscosity limit}
We next ask which parts of the construction are preserved by the change of viscosity in \eqref{eq:intro-system}. Set
\[
 \vartheta=\alpha/\gamma,\qquad \delta=b\nu/\alpha,\qquad
 h^\nu=u^\nu+\delta\partial_x\big(p(v^\nu)^\vartheta\big).
\]
The curve $S(r)$ in the effective variables remains the same. The distance between two consecutive pressure levels changes, and the coefficient of $z_i-1-\log z_i$ becomes
$\delta(r_{i+1}^\vartheta-r_i^\vartheta)/((1+\vartheta)s)$.
Its first variation supplies the term produced by differentiating the pressure power in the diffusion. Proposition~\ref{II:th:vis} gives the orbital stability estimate uniformly in $\nu$. The contraction identity \eqref{II:contract:all} holds for every fixed $\nu>0$. Proposition~\ref{II:p:fixeddecay} gives convergence as $t\to\infty$ for global solutions at fixed viscosity. The passage to the inviscid limit uses the uniform stability estimate on finite intervals.

Kang and Vasseur \cite{vasseurinvent} proved stability of small entropy shocks in a class of vanishing viscosity limits for $\alpha\le\gamma\le\alpha+1$, allowing large initial relative entropy. For the Riemann problem with two shocks we refer to their work \cite{KVtwo}. Chen, Kang and Vasseur \cite{CKV2024} studied inviscid limits for solutions of small total variation and their stability in a larger class of viscosity limits. Our reference solution consists of a single shock, whose jump need not be small. Theorem~\ref{II:th:main} treats the range $0<\alpha\le\gamma$. If $\gamma>\alpha+1$, the relative internal energy, which grows linearly at infinity, does not bound the local integral of $v^{\gamma-\alpha}$. We truncate the pressure power in the estimate of the mass flux. This allows us to use the same total position $X_\infty$ in the limiting entropy estimate and in
\[
 |v_--v_+|\,|X_\infty(t)-X_\infty(r)-\sigma(t-r)|
 \le C_S\sqrt{(t-r)\mathcal E_0},\qquad 0\le r<t .
\]
Here $\mathcal E_0$ is the relative entropy of the physical data with respect to the step. The estimate applies on intervals with arbitrary starting time.

Two further issues concern the limit itself. Convergence of the initial effective relative entropy and almost everywhere convergence of the physical data leave room for excess specific volume in the initial trace. We determine its cost and exhibit a smooth preparation attaining the bound. To identify the limiting pressure, we start the physical energy estimate at a positive time chosen by averaging. This permits the use of compensated compactness in Eulerian coordinates \cite{CP,HP}. Returning to mass coordinates introduces an additional factor of the density. A truncation of the entropy fluxes determines the spatial derivative of the limiting pressure, and a whole-line estimate fixes the remaining spatial constant. If the limiting specific volume is $v_a\,dx+dv_s$, the limiting pressure is $p(v_a)\,dx\,dt$. The singular part $dv_s$ of the specific volume remains in the mass balance.

When the initial effective relative entropy tends to zero, the entire family converges to the prescribed entropy shock. This uniqueness assertion concerns the viscosity limit. Appendices~\ref{II:app:euler} and~\ref{II:app:mechanical} study separately what can be deduced for solutions of the Euler equations from entropy inequalities.

\smallskip
\noindent\textit{Organization of the paper.}
Section~\ref{I:profiles} gives the profile equations. We state the main results in Sections~\ref{I:main} and~\ref{II:main}.
In Sections~\ref{I:minimum} and~\ref{I:dissipation} we construct minimizing references and prove \eqref{eq:intro-J}. Section~\ref{I:orbitsec} recovers a translate and selects the shift. Section~\ref{I:beyond} treats the large time limit. Section~\ref{I:final} completes the proofs of Theorems~\ref{I:thm:contract}--\ref{I:cor:global}. Sections~\ref{II:profiles}--\ref{II:s:path} give the estimates for general power-law viscosities. In Sections~\ref{II:s:limit}--\ref{II:ident} we pass to the limit, determine the initial traces and identify the pressure. Section~\ref{II:final} completes the proof of Theorem~\ref{II:th:main}. Appendices~\ref{II:app:exist} and~\ref{II:app:decay} deal with global existence and relaxation at fixed viscosity.

\section{The viscous shock in pressure coordinates}\label{I:profiles}
\subsection{End states and traveling waves}

We begin with $\nu=1$, $b=\alpha=\gamma$ in \eqref{eq:intro-system}.
The relation $\mu(v)/v=-p'(v)$ leads to a particularly simple equation for the pressure of the wave. In this case the system reads

\begin{equation}\label{I:NS}
 \begin{cases}
 \p_t v-\p_xu=0,\\
 \p_tu+\p_xp(v)=\p_x\left(\dfrac{\mu(v)}{v}\p_xu\right),
 \end{cases}
 \qquad x\in\R,\quad t>0,
\end{equation}

where $p(v)=v^{-\gamma}$ and $\mu(v)=\gamma v^{-\gamma}$.

Let $(v^S,u^S)(\xi)$, $\xi=x-\sigma t$, connect $(v_\pm,u_\pm)$ at $\pm\infty$. The end states and the speed $\sigma$ satisfy the Rankine--Hugoniot conditions
\begin{equation}\label{I:RH}
 \begin{cases}
 -\sigma(v_+-v_-)-(u_+-u_-)=0,\\
 -\sigma(u_+-u_-)+p(v_+)-p(v_-)=0
 \end{cases}
\end{equation}
The eigenvalues of the Jacobian of the inviscid flux $(-u,p(v))^\top$ are
\begin{equation}\label{I:char:speeds}
 \lambda(v)=\sqrt{-p'(v)},\qquad
 \lambda_1(v)=-\lambda(v),\qquad \lambda_2(v)=\lambda(v).
\end{equation}
We use $d(v)=-p'(v)=\lambda(v)^2$ for the square of the sound speed.

Consider $v_->v_+>0$ and $\sigma<0$. Put $p_\pm=p(v_\pm)$, $s=-\sigma>0$.
Substituting the first jump condition $u_+-u_-=-\sigma(v_+-v_-)$ into the second gives
\[
 s^2=\sigma^2=\frac{p_+-p_-}{v_--v_+}
    =\frac1{v_--v_+}\int_{v_+}^{v_-}\lambda_1(z)^2\,dz .
\]
The integrand $\gamma z^{-\gamma-1}$ is strictly decreasing, so its average lies strictly between its endpoint values,
\[
 0<\lambda_1(v_-)^2<s^2<\lambda_1(v_+)^2.
\]
Consequently
\begin{equation}\label{I:char:lax}
 \lambda_1(v_+)<\sigma<\lambda_1(v_-),\qquad
 \sigma<\min\{\lambda_2(v_-),\lambda_2(v_+)\}.
\end{equation}
This is the first-family Lax condition. In traveling coordinates the first speed is positive on the left
and negative on the right, so both sets of first characteristics enter the shock.
The first jump condition also yields $u_+-u_-=s(v_+-v_-)<0$.

We thus take $\sigma=\sigma_\varepsilon=-\sqrt{(p_+-p_-)/(v_--v_+)}$ and use $\varepsilon=|p_+-p_-|=p_+-p_->0$
as shock strength. With fixed left state, $\varepsilon$ determines the right pressure and specific volume, the velocity jump and $\sigma$.
No smallness of $\varepsilon$ is needed. Reflection and velocity reversal give the second family, as explained after Theorem~\ref{I:cor:global}.

We denote by a prime the derivative with respect to the argument of a function.

The viscous shock $(v^S,u^S)(\xi)$, $\xi=x-\sigma t$, satisfies
\begin{equation}\label{I:profile}
 \begin{cases}
 -\sigma(v^S)'-(u^S)'=0,\\
 -\sigma(u^S)'+p(v^S)'=\left(\dfrac{\mu(v^S)}{v^S}(u^S)'\right)',\\
 (v^S,u^S)(\pm\infty)=(v_\pm,u_\pm).
 \end{cases}
\end{equation}

These equations follow from \eqref{I:NS} with $\p_t=-\sigma\,d/d\xi$ and $\p_x=d/d\xi$.
Here $p(v^S)'$ in the second equation denotes the composite derivative $p'(v^S)(v^S)'$.
Our viscosity law also gives
\[
 \mu(v)/v=\gamma v^{-\gamma-1}=d(v).
\]
For general viscosity laws $\mu(v)/v$ may differ from the squared characteristic speed. We first compute the viscous stress here.
The second equation implies that $d(v^S)(u^S)'+\sigma u^S-p(v^S)$ is constant.
Given the end states, $(u^S)'$ thus has finite limits at both ends since $d(v_\pm)>0$.
If either limit satisfies $L\ne0$, then on that tail $(u^S)'$ has the sign of $L$ and magnitude at least $|L|/2$.
Integration contradicts convergence of $u^S$ to a finite value. Thus both limits vanish. The first equation then gives $(v^S)'(\pm\infty)=0$.
Integration over $(-\infty,\xi)$ of \eqref{I:profile} yields
\begin{equation}\label{I:physicalint}
 \begin{aligned}
 u^S-u_-&=-\sigma(v^S-v_-),\\
 d(v^S)(u^S)'&=-\sigma(u^S-u_-)+p(v^S)-p_-\\
              &=\sigma^2(v^S-v_-)+p(v^S)-p_- .
 \end{aligned}
\end{equation}
Letting $\xi\to+\infty$ recovers \eqref{I:RH}. We also obtain the sign of the interior viscous stress.
Indeed for $v_+<v^S<v_-$ the last expression in the second line equals $p(v^S)$ minus the value of the chord of the pressure graph at $v^S$, hence is strictly negative.

\subsection{Effective velocity and evolution in both frames}\label{I:intro:effective}
In \eqref{I:NS} the overall viscosity factor is $1$. Adding the pressure gradient to physical velocity defines effective velocity $h$,
with profile $h^S$. Form the column vectors
\[
 h=u+\p_x p(v),\qquad h^S=u^S+p(v^S)',\qquad
 U=\binom{v}{h},\qquad U^S=\binom{v^S}{h^S},\qquad U_\pm=\binom{v_\pm}{u_\pm}.
\]
Here $p(v^S)'=d[p(v^S(\xi))]/d\xi$. As this tends to zero at both ends, $h^S(\pm\infty)=u_\pm$,
so physical and effective variables have the same end states.
By the mass equation in \eqref{I:NS}, namely $v_t=u_x$, and $\mu(v)/v=-p'(v)$,
\[
 \p_t\p_xp(v)=\p_x(p'(v)u_x)=-\p_x\left(\frac{\mu(v)}v u_x\right),
\]
and hence
\[
 \p_t h=u_t+\p_x(p'(v)v_t)
        =-\p_xp(v)+\p_x(d(v)u_x)-\p_x(d(v)u_x)=-\p_xp(v).
\]
Using $u=h-\p_xp(v)$ in mass conservation gives $v_t=h_x-\p_{xx}p(v)$.
Observe that $-\p_{xx}p(v)=\p_x(d(v)v_x)$, so diffusion now enters the volume equation. The effective system reads
\begin{equation}\label{I:ev}
 \begin{cases}
 \p_tv-\p_xh=-\p_{xx}p(v),\\
 \p_th+\p_xp(v)=0 .
 \end{cases}
\end{equation}
Conversely, for a smooth positive-volume solution $(v,h)$, set $u=h-\p_xp(v)$. The first equation gives $v_t=u_x$,
\[
 u_t+\p_xp(v)=h_t+\p_xp(v)-\p_x(p'(v)v_t)=\p_x(d(v)u_x),
\]
proving equivalence for regular solutions. At lower regularity we use the effective system of Definition~\ref{I:class} directly,
without another spatial differentiation of $u_x$.

The subscript $0$ denotes data at $t=0$. For regular physical data $(v_0,u_0)$ set $h_0=u_0+\p_xp(v_0)$.
To distinguish coordinates write temporarily $\widehat f(t,\xi)=f(t,\xi+\sigma t)$. Then
\[
 \widehat f_\xi=\widehat{f_x},\qquad
 \widehat f_t=\widehat{f_t}+\sigma\widehat{f_x},\qquad
 \widehat h=\widehat u+\p_\xi p(\widehat v).
\]
We drop hats whenever the arguments are $(t,\xi)$.
Differentiation at fixed $\xi$ amounts to applying $\p_t+\sigma\p_x$ in original coordinates, so \eqref{I:ev} yields
\begin{equation}\label{I:wave}
 \begin{cases}
 \p_tv-\sigma\p_\xi v-\p_\xi h=-\p_{\xi\xi}p(v),\\
 \p_th-\sigma\p_\xi h+\p_\xi p(v)=0,\\
 (v,h)|_{t=0}=(v_0,h_0).
 \end{cases}
\end{equation}

\subsection{Traveling equations and first integrals in effective variables}\label{I:intro:ode}
For given speed $\sigma$ the profile at fixed $\xi=x-\sigma t$ is independent of $t$.
Thus setting in \eqref{I:wave} the derivatives $\p_t v=\p_t h=0$ gives the connecting boundary value problem
\begin{equation}\label{I:effectivewave}
 \begin{aligned}
 -\sigma(v^S)'-(h^S)'&=-\big(p(v^S)\big)'',\\
 -\sigma(h^S)'+\big(p(v^S)\big)'&=0,\\
 (v^S,h^S)(-\infty)&=(v_-,u_-),\\
 (v^S,h^S)(+\infty)&=(v_+,u_+).
 \end{aligned}
\end{equation}
Here $h^S(\pm\infty)=u_\pm$ follows from $(v^S)'(\pm\infty)=0$.
Conversely \eqref{I:effectivewave} alone determines the limiting pressure derivatives.
Write $P(\xi)=p(v^S(\xi))$. By the first equation $P'-\sigma v^S-h^S$ is constant,
so $P'$ has limits at both ends. Since $P(\pm\infty)=p_\pm$ is finite, both vanish.
The left state therefore determines the integration constants uniquely,
\[
 P'-\sigma v^S-h^S=-\sigma v_--u_-,\qquad
 -\sigma h^S+P=-\sigma u_-+p_- ,
\]
or equivalently
\begin{equation}\label{I:effectiveint}
 \begin{aligned}
 P'&=\sigma(v^S-v_-)+(h^S-u_-),\\
 h^S-u_-&=(P-p_-)/\sigma .
 \end{aligned}
\end{equation}
Taking the right limit gives \eqref{I:RH} again. To integrate from the right, simply replace the three left values by their right counterparts.
The first integrals also give $h^S-P'=u_--\sigma(v^S-v_-)$, exactly the physical velocity in \eqref{I:physicalint}.

For a $1$-shock set $s=-\sigma$. By the second equation of \eqref{I:RH},
\[
 h_c:=u_-+\frac{p_-}{s}=u_++\frac{p_+}{s}.
\]
Use lowercase $r$ for a number in the pressure interval $[p_-,p_+]$. Invertibility of pressure on the positive half-line gives
for $P(\xi)=r$ the relation $v^S(\xi)=V(r):=p^{-1}(r)=r^{-1/\gamma}$.
Also, by \eqref{I:physicalint} and \eqref{I:effectiveint},
\[
 u^S(\xi)=u_-+s(V(r)-v_-),\qquad
 h^S(\xi)=h_c-r/s.
\]
Thus one scalar labels both states. We shall mainly use the effective state curve
\begin{equation}\label{I:intro:curve}
 S(r)=\binom{V(r)}{h_c-r/s},\qquad S(p_\pm)=U_\pm .
\end{equation}
In the first equation of \eqref{I:effectiveint} replace $v^S$ by $V(P)$,
and in the second replace $h^S-u_-$ by $-(P-p_-)/s$ to obtain
\[
 \frac{dP}{d\xi}
 =-s(V(P)-v_-)-\frac{P-p_-}{s}
 =h^S-u^S .
\]
To invoke local ODE uniqueness before establishing the range of the profile, extend the formula for $V,S$ to all $r>0$.
Define
\begin{equation}\label{I:intro:F}
 F(r):=\left(h_c-\frac r s\right)-\big[u_-+s(V(r)-v_-)\big]
       =s(v_--V(r))-\frac{r-p_-}{s}.
\end{equation}
Then \eqref{I:effectiveint} reduces to a scalar ODE and an algebraic relation,
\begin{equation}\label{I:intro:scalar}
 P'=F(P),\qquad P(\pm\infty)=p_\pm,\qquad U^S(\xi)=S(P(\xi)).
\end{equation}
Here $P$ is a function of space, $r$ a value it assumes, and $F(r)$ the spatial derivative at this level.
For general solutions we write $\pi(t,x)=p(v(t,x))$. Even if $\pi(t,x)=r$, in general one cannot assert $h(t,x)=h_c-r/s$.
In comparisons with $S(R(x))$ we impose this identity only on the reference.

\subsection{Normalized profile and endpoint estimates}\label{I:intro:prof}
\Needspace{5\baselineskip}
\begin{lemma}[Existence, uniqueness and decay of viscous profiles]\label{I:lem:profile}
Assume $v_->v_+>0$ and let the end states and speed $\sigma<0$ satisfy \eqref{I:RH}.
Write $r_m=(p_-+p_+)/2$. Under the normalization $p(v^S(0))=r_m$,
the boundary problems \eqref{I:profile} and \eqref{I:effectivewave} each admit a unique smooth profile of positive specific volume.
They are related by $h^S=u^S+P'$. Without normalization all solutions are translates.
For every $\xi\in\R$,
\[
 P'(\xi)>0,\qquad (v^S)'(\xi)<0,\qquad (u^S)'(\xi)<0,\qquad (h^S)'(\xi)<0.
\]
Write $\kappa_i=F'(p_i)$ for $i=-,+$. Then $\kappa_->0>\kappa_+$.
Let $I_-=(-\infty,0]$, $I_+=[0,\infty)$. For $i\in\{-,+\}$ and integer $j\ge1$,
there are constants depending only on the equation, end states and $j$, denoted by $C_{S,j}$, such that for $\xi\in I_i$,
\[
 |U^S(\xi)-U_i|+|u^S(\xi)-u_i|+
 |\p_\xi^j(U^S,u^S,P)(\xi)|\le C_{S,j}\exp(\kappa_i\xi).
\]
\end{lemma}

\begin{proof}
By \eqref{I:RH}, $s^2(v_--v_+)=p_+-p_-$, so that $F(p_\pm)=0$. Differentiating \eqref{I:intro:F}, we have
\[
 F'(r)=\frac{s}{d(V(r))}-\frac1s,\qquad
 F''(r)=-s\,\frac{\gamma+1}{\gamma^2}r^{-2-1/\gamma}<0 .
\]
Hence $F>0$ on $(p_-,p_+)$. Moreover, \eqref{I:char:lax} implies
$\kappa_-=F'(p_-)>0>F'(p_+)=\kappa_+$. A nonconstant solution of $P'=F(P)$ connecting the two end states cannot attain either of them at a finite point, by local uniqueness for the scalar equation. Thus we can divide by $F(P)$ and integrate from the point at which $P=r_m$. With this point chosen as the origin we obtain
\[
 H_S(P(\xi))=\xi,\qquad
 H_S(r):=\int_{r_m}^r\frac{dz}{F(z)},\quad p_-<r<p_+ .
\]
In fact, for $i=-,+$, Taylor's formula shows that
$1/F(r)-1/(\kappa_i(r-p_i))$ extends continuously to $p_i$. Consequently
\[
 H_S(r)=\kappa_i^{-1}\log|r-p_i|+O(1)\qquad(r\to p_i).
\]
The two limits are $-\infty$ at $p_-$ and $+\infty$ at $p_+$. Since $H_S'>0$, its inverse defines $P$ on $\R$. Differentiating the inverse relation gives $P'=F(P)$, and the same logarithmic expansion gives $|P(\xi)-p_i|\le C_S e^{\kappa_i\xi}$ on $I_i$.

Set $v^S=V(P)$, $u^S=u_-+s(v^S-v_-)$ and $h^S=h_c-P/s$. These functions satisfy both first integrals, and $P'=h^S-u^S$. Conversely either system of traveling wave equations gives these relations, proving uniqueness up to translation. In particular,
\begin{equation}\label{I:intro:derivs}
 (v^S)'=-\frac{P'}{d(v^S)},\qquad (u^S)'=-\frac{sP'}{d(v^S)},
 \qquad (h^S)'=-\frac{P'}s .
\end{equation}
Finally $P'=F(P)=O(|P-p_i|)$ near $p_i$. Each successive derivative of $P$ is the product of $F(P)$ and a smooth function of $P$, by induction. The derivative estimates for the other components follow by composition.
\end{proof}

\section{Variational contraction and orbital stability}\label{I:main}

\subsection{Relative entropy and solution class}
We use $x$ for the mass coordinate and $\xi=x-\sigma t$ for the traveling coordinate. The notation $U=(v,h)$ will be used in either frame, with the argument indicating which is meant.

Set $Q(v)=v^{1-\gamma}/(\gamma-1)$.
Write $\eta(U)=h^2/2+Q(v)$.
Here $Q$ is internal energy per unit mass and the velocity component of $\eta$ is effective velocity.
Given actual volume $v>0$ and reference volume $w>0$, write $f(v|w)$ for the first-order Taylor remainder of a differentiable function $f$ at $w$,
\[
 f(v|w)=f(v)-f(w)-f'(w)(v-w).
\]
In particular $Q'=-p$ and relative pressure is $p(v|w)=p(v)-p(w)-p'(w)(v-w)$.
Relative internal energy satisfies
\[
 Q(v|w)=Q(v)-Q(w)+p(w)(v-w),\qquad Q''(w)=-p'(w)>0.
\]
Strict convexity implies $Q(v|w)\ge0$ with equality precisely for $v=w$. Likewise $p''>0$ gives $p(v|w)\ge0$.
Take reference state $\bar U=(\bar v,\bar h)^\top$ with $\bar v>0$, where superscript $\top$ denotes transpose.
By $\nabla\eta(\bar U)=(-p(\bar v),\bar h)^\top$ and the Euclidean scalar product, relative entropy is
\[
 \eta(U|\bar U)=\eta(U)-\eta(\bar U)-\nabla\eta(\bar U)\cdot(U-\bar U)
 =\frac12|h-\bar h|^2+Q(v|\bar v).
\]
For physical states admitting the required weak derivatives we also write
\[
 \begin{aligned}
 E((v_1,u_1)\mid(v_2,u_2))
 &=\frac12\big|u_1+\p_xp(v_1)-u_2-\p_xp(v_2)\big|^2+Q(v_1\mid v_2)\\
 &=\eta\big((v_1,h_1)\mid(v_2,h_2)\big),\qquad h_i=u_i+\p_xp(v_i).
 \end{aligned}
\]
This definition retains the pressure gradient. Subscripted $E_a$ below denotes a weighted spatial integral of relative entropy.
In $(t,x)$ abbreviate pressure and diffusion coefficients by $\pi=p(v),\ d(v)=-p'(v)$. System \eqref{I:ev} reads
\begin{equation}
 v_t=u_x,\qquad h_t=-\pi_x,\qquad u=h-\pi_x .\label{I:eq:2.1}
\end{equation}

\smallskip\noindent\textit{Notation.}
Unless otherwise indicated the spatial domain is $\R$. We write
$\|f\|=\|f\|_{L^2}$, $\|f\|_k=\|f\|_{H^k}$ for integers $k\ge1$ and specify all other finite Lebesgue exponents by $L^q$.
Mixed spaces $L_t^qH_x^k$ and $C_tL_x^2$ refer to the time interval under consideration. We use the absolutely continuous representative of a function in $W^{1,1}(0,T)$, and denote its time derivative by a dot.
The pairing of $H^{-1}$ and $H^1$ is written $\langle\cdot,\cdot\rangle$.
For $\nu=1$ and $b=\alpha=\gamma$, the constants $c_S,C_S>0$ depend only on $\gamma$ and the end states. Their values may vary from line to line.

\begin{definition}\label{I:class}
On $[0,T]$ consider distributional solutions of \eqref{I:wave} denoted by $U=(v,h)^\top$.
Thus on $(0,T)\times\R$ both equations hold against arbitrary smooth compactly supported tests, transferring derivatives by integration by parts.
We require
\begin{gather*}
 v>0,\quad v,v^{-1}\in L^\infty((0,T)\times\R),\\
 U-U^S\in C([0,T];L^2)^2,\qquad
 \p_\xi(p(v)-p(v^S))\in L^2((0,T)\times\R).
\end{gather*}
Here $v^{-1}=1/v$. Positive lower and upper volume bounds may depend on the solution and $T$.
For distributional solutions we prescribe effective data $(v_0,h_0)$ directly. Use the continuous time representative of $U-U^S$ to define $U$ at each time,
with initial condition $U(0,\cdot)=(v_0,h_0)^\top$ almost everywhere.
Far fields are imposed through integrability relative to the given profile. Essential volume bounds extend to every time since convergence in $L^2$ gives a subsequence converging almost everywhere. In $(t,x)$ these conditions amount to
boundedness of $v,v^{-1}$, $v>0$, $U-U^S(x)\in C([0,T];L^2)^2$ and $\pi_x\in L^2((0,T)\times\R)$.
\end{definition}

\subsection{Fixed weights and the variational minimum}\label{I:sec:weights}

Write $P(\xi)=p(v^S(\xi))$. To distinguish two weights we first specify the spatial weights allowed in the final stability estimate.
Let
\[
 \displaystyle
 \mathcal W=\{a\in L^\infty(\R;\R)\mid
                   \mathop{\rm ess\,inf}_{\xi\in\R}a(\xi)>0\}.
\]
Equivalently $a$ is positive and measurable with $a,a^{-1}\in L^\infty(\R)$.
For each $a\in\mathcal W$ set
\[
 m_S=m(a)=\|a^{-1}\|_\infty^{-1},\qquad
 M_S=M(a)=\|a\|_\infty .
\]

The particular weight associated with the $1$-shock is obtained by normalizing the reciprocal pressure at the left end state. Put
$y(\xi)=(P(\xi)-p_-)/(p_+-p_-)\in(0,1)$.
A fixed weight corresponding to the variational construction is
\begin{equation}
 \displaystyle a_S(\xi)=\frac{p_-}{P(\xi)}
  =\left(\frac{v^S(\xi)}{v_-}\right)^\gamma
  =\left(1+\frac{\varepsilon}{p_-}y(\xi)\right)^{-1}.
 \label{I:eq:weight}
\end{equation}
Its left limit is $1$. By the profile equation, $P'>0$ and all positive-order derivatives decay exponentially at both ends.
In particular
\[
 \begin{gathered}
 a_S'=-\frac{p_-P'}{P^2}<0,\qquad
 a_S(-\infty)=1,\quad a_S(+\infty)=\frac{p_-}{p_+},\\
 m(a_S)=\frac{p_-}{p_+},\qquad M(a_S)=1,\qquad
 \|a_S'\|_{L^1}=1-\frac{p_-}{p_+}.
 \end{gathered}
\]
Thus $a_S,a_S^{-1}\in W^{k,\infty}(\R)$ for every integer $k\ge0$,
and positive-order derivatives also belong to every $L^q$, $1\le q\le\infty$. The weight has nonzero end values, so finite variation here means
$\int|a_S'|<\infty$. For both families the common formula is $a_S=\min(p_-,p_+)/P$, with monotonicity reversed upon reflection.

For $b\in\R$ we define the weighted relative entropy in the traveling coordinates by
\[
 E_a(t,b)=\int_\R a(\xi)\eta\big(U(t,\xi+b)\big|U^S(\xi)\big)\,d\xi .
\]
Put $x=\xi+\sigma t+b$, so $dx=d\xi$. In Lagrangian coordinates the same integral reads
\[
 E_a(t,b)=\int_\R a(x-\sigma t-b)
       \eta\big(U(t,x)\big|U^S(x-\sigma t-b)\big)\,dx .
\]
Thus $b>0$ translates both profile and weight to the right by $b$. When $b=X(t)$,
the profile center in original coordinates is $\sigma t+X(t)$, where reference pressure equals $(p_-+p_+)/2$.

In $E_1$ the subscript $1$ denotes the constant weight $a\equiv1$. Write $E_0$ for unweighted entropy at initial time with zero shift,
\[
 E_0:=E_1(0,0)=\int_\R\left(\frac12|h_0-h^S|^2+Q(v_0|v^S)\right)\,dx .
\]

Pointwise weight bounds and entropy nonnegativity give upon integration
\[
 m_SE_1(t,b)\le E_a(t,b)\le M_SE_1(t,b).
\]

We next introduce the functional used in the proof. Let $S$ and $F$ be defined by \eqref{I:intro:curve} and \eqref{I:intro:F}.
Let $\mathcal A$ consist of nondecreasing $R\in AC_{\rm loc}(\R)$ with limits $p_\pm$ at the two ends of the line.
For $q,f>0$ put
$L(q,f)=q\log(q/f)-q+f$, with conventions $L(0,f)=f$ for $f\ge0$ and $L(q,0)=+\infty$ for $q>0$.

In original coordinates define
\[
 \J(t,R)=
 \int_\R\frac{\eta(U(t,x)|S(R(x)))}{R(x)}\,dx+
 \frac1{2s}\int_\R L(R_x,F(R))\,dx,\qquad
 \J_*(t)=\inf_{R\in\mathcal A}\J(t,R).
\]
The weight $1/R(x)$ in the first term varies with the trial reference. In Theorem~\ref{I:thm:orb} the weight $a$ is prescribed.
The star denotes the infimum over all current references. Any $R$ attaining it is a minimizing reference.

Let $\D_*(t)=-\J_*'(t)$ denote dissipation of the minimum, defined on the common full-measure set in the proof of Lemma~\ref{I:envelope} and extended by zero elsewhere.

\Needspace{36\baselineskip}
\subsection{Contraction and stability on a finite time interval}

Throughout this subsection assume $\gamma>1$, \eqref{I:RH}, $v_->v_+>0$ and $\sigma<0$. Let $0<T<\infty$ and let $U$ be any solution in Definition~\ref{I:class}. No smallness is imposed on the shock strength $\varepsilon=p_+-p_-$ or on the initial effective relative entropy $E_0$. The constants $c_S,C_S>0$ below depend only on $\gamma$ and the end states. In particular, they are independent of $T$, $E_0$ and the upper and lower bounds on the specific volume of the solution.

\Needspace{11\baselineskip}
\begin{theorem}[Variational contraction]\label{I:thm:contract}
The infimum defining $\J_*(t)$ is attained for every $t\in[0,T]$. The minimum is absolutely continuous, $\D_*\ge0$ almost everywhere, and
\begin{equation}\label{I:eq:2.3}
 \displaystyle
 \J_*(t_2)+\int_{t_1}^{t_2}\D_*(t)\,dt=\J_*(t_1)
 \qquad (0\le t_1\le t_2\le T).
\end{equation}
It is equivalent to the relative entropy minimized over translations,
\begin{equation}\label{I:eq:orbit-equivalence}
 c_S\inf_{b\in\R}E_1(t,b)\le\J_*(t)
 \le p_-^{-1}\inf_{b\in\R}E_1(t,b),\qquad 0\le t\le T .
\end{equation}
On a common set of full measure in $(0,T)$, every minimizing reference gives the same dissipation by \eqref{I:eq:4.2}. On this set $\D_*(t)=0$ if and only if $U(t)$ is a translate of $U^S$.

For any $0\le t_1<t_2\le T$, equality $\J_*(t_2)=\J_*(t_1)$ holds if and only if there is a constant $b$ such that
\[
 U(t,x)=U^S(x-\sigma t-b)
 \quad\text{for all }t\in[t_1,t_2]\text{ and almost every }x\in\R .
\]
In particular, $\J_*(t_2)<\J_*(t_1)$ whenever $\J_*(t_1)>0$.
\end{theorem}

The comparison with the orbit in \eqref{I:eq:orbit-equivalence} is made separately at each time. The conservation law for $v-\partial_x h$ allows us to select a single differentiable position.

\Needspace{11\baselineskip}
\begin{theorem}[Orbital stability]\label{I:thm:orb}
Under the hypotheses of Theorem~\ref{I:thm:contract}, there is a shift $X\in C^1([0,T])$, $X(0)=0$, such that simultaneously for all $a\in\mathcal W$,
\begin{equation}\label{I:eq:2.2}
 \displaystyle
 \sup_{0\le t\le T} E_a(t,X(t))
 \le K_S E_a(0,0),\qquad K_S=C_S\,\frac{M_S}{m_S}.
\end{equation}
The same shift satisfies
\begin{equation}\label{I:ph:main}
 \sup_{0\le t\le T}|\dot X(t)|\le\frac{|\sigma|}{2}\sqrt{\frac{E_0}{1+E_0}},
\end{equation}
\begin{equation}\label{I:ph:inc}
 |X(t)-X(r)|\le C_S\sqrt{E_0(t-r)}
 \quad(0\le r<t\le T).
\end{equation}
\end{theorem}

For instance, taking $a=1$ and then $a=a_S$ as in \eqref{I:eq:weight} gives
\[
 \sup_{0\le t\le T} E_1(t,X(t))\le C_SE_0,\qquad
 \sup_{0\le t\le T} E_{a_S}(t,X(t))
 \le C_S\frac{p_+}{p_-}E_{a_S}(0,0).
\]
The coefficient one in \eqref{I:eq:2.3} comes from minimization over deformations. The factor $K_S$ in \eqref{I:eq:2.2} accounts for the comparison with the family of translates and the choice of weight. Neither the weight nor the terminal time enters the definition of the shift.

\Needspace{20\baselineskip}
\subsection{Global solutions and asymptotic stability}

\Needspace{6\baselineskip}
\begin{theorem}[Global stability and large time behavior]\label{I:cor:global}
Assume the same pressure law and shock conditions as in Theorem~\ref{I:thm:contract}.

\smallskip\noindent\textup{(i)} Let $U$ be given on $[0,\infty)$ and for every finite $T>0$
suppose its restriction $U|_{[0,T]}$ satisfies Definition~\ref{I:class}. Then there exists \emph{one and the same}
\[
 X\in C^1([0,\infty)),\qquad X(0)=0,\qquad \sup_{t\ge0}|\dot X(t)|\le\frac{|\sigma|}{2}\sqrt{\frac{E_0}{1+E_0}},
\]
satisfying $|X(t)-X(r)|\le C_S\sqrt{(t-r)E_0}$ for all $0\le r<t<\infty$. For every $a\in\mathcal W$,
\begin{equation}
 \displaystyle
 \sup_{t\ge0}\int_{\R}a(x-\sigma t-X(t))
   \eta\big(U(t,x)\,\big|\,U^S(x-\sigma t-X(t))\big)\,dx
 \le C_S\frac{M_S}{m_S}E_a(0,0).
 \label{I:eq:global}
\end{equation}
Here $U$ is in original coordinates. The minimum satisfies
\begin{equation}
 \J_\infty:=\lim_{t\to\infty}\J_*(t)=0,\qquad \int_0^\infty\D_*(t)\,dt=\J_*(0)\le E_0/p_- .
 \label{I:eq:global-d}
\end{equation}

For the choice of shift in the proof one also has
\[
  \dot X\in L^2(0,\infty),\qquad \dot X(t)\longrightarrow0,
  \qquad X(t)=o(\sqrt t)\qquad (t\to\infty).
\]
There is a constant $q_0$ such that, with $z(t)=\sigma t+X(t)-q_0$, we have
\[
 \lim_{t\to\infty}\int_{\R}
       \eta\big(U(t,x)\mid U^S(x-z(t))\big)\,dx=0.
\]
For $t>0$ the physical velocity $u=h-\partial_x p(v)$ has an $L^2$-continuous perturbation of $u^S$, and
\begin{equation}\label{I:physical-limit}
 \|v(t)-v^S(\cdot-z(t))\|_{H^1}+
 \|u(t)-u^S(\cdot-z(t))\|+
 \|h(t)-h^S(\cdot-z(t))\|\longrightarrow0
 \quad(t\to\infty).
\end{equation}

\smallskip\noindent\textup{(ii)} Let $m\ge3$ be an integer and suppose the physical initial data satisfy
\[
 \inf_{x\in\R}v_0(x)>0,\qquad
 (v_0-v^S,u_0-u^S)\in H^m(\R)^2 .
\]
Then \eqref{I:NS} has a unique global regular solution. More precisely, for every $T<\infty$, in original coordinates with fixed profile background,
\[
 \begin{gathered}
 (v-v^S,u-u^S)\in C([0,T];H^m(\R))^2,\qquad
 u-u^S\in L^2(0,T;H^{m+1}(\R)),\\
 0<c_T\le v(t,x)\le C_T,\qquad (t,x)\in[0,T]\times\R .
 \end{gathered}
\]
Uniqueness holds in this regularity class. Defining effective velocity by $h=u+\partial_xp(v)$,
we obtain for $U=(v,h)$ all conclusions of \textup{(i)} with
\[
 E_0=\int_{\R}\left\{
 \frac12\left|u_0-u^S+\partial_x[p(v_0)-p(v^S)]\right|^2
 +Q(v_0|v^S)\right\}\,dx .
\]
\end{theorem}

Regularity norms and both positive volume bounds in \textup{(ii)} may depend on $T$. The amplification factor in \eqref{I:eq:global} is independent of $T$. No uniform decay rate for the whole-line entropy is asserted.

\smallskip\noindent\textit{Outline of the proofs.}
For Theorem~\ref{I:thm:contract}, Lemmas~\ref{I:minR} and~\ref{I:envelope} give the equation of a minimizing reference and justify differentiation of the minimum. Proposition~\ref{I:dissI} yields the dissipation identity. For Theorem~\ref{I:thm:orb} we first recover a translate in Lemma~\ref{I:recover} and then follow its position by the averaging argument in Lemma~\ref{I:l:selection}. Finally, Propositions~\ref{I:p:asymp} and~\ref{I:p:escape} give convergence first on bounded moving intervals and then on the whole line. The pressure gradient estimate in Section~\ref{I:physical-decay} recovers the physical velocity and completes the large time argument.

For a $2$-shock reflect both solution and profile, setting
$\widehat v(t,x)=v(t,-x)$, $\widehat u(t,x)=-u(t,-x)$.
By definition of effective velocity, $\widehat h(t,x)=-h(t,-x)$ while $\widehat\sigma=-\sigma$.
Choose $\widehat a(\xi)=a(-\xi)$ and $\widehat X=-X$ correspondingly. Weight bounds and squared velocity differences are unchanged.
All variational quantities are computed in the reflected $1$-shock frame. This gives both families the same conclusions.

\Needspace{23\baselineskip}
\subsection{Choice of the initial translation}
The normalization $X(0)=0$ is convenient when the initial position of the shock is given. If only the orbit of the shock is prescribed, put
\[
  \mathcal O_a(t)=\inf_{b\in\R}E_a(t,b),\qquad a\in\mathcal W .
\]
This quantity measures the perturbation independently of the choice of spatial origin.

\Needspace{7\baselineskip}
\begin{corollary}[Orbital stability from an arbitrary initial time]\label{I:cor:orbit}
Under the assumptions of Theorem~\ref{I:thm:orb}, fix $0\le r<T$. There is a minimizing translation $b_r$ for $E_1(r,\cdot)$. For any such $b_r$ there exists $X_r\in C^1([r,T])$, $X_r(r)=b_r$, such that, simultaneously for all $a\in\mathcal W$,
\begin{equation}\label{I:orbit:min}
  \displaystyle
  \sup_{r\le t\le T} E_a(t,X_r(t))
        \le C_S\,\frac{M(a)}{m(a)}\,\mathcal O_a(r).
\end{equation}
For $r\le\tau<t\le T$ we have
\[
 |X_r(t)-X_r(\tau)|\le C_S\sqrt{(t-\tau)\mathcal O_1(r)},\qquad
 \sup_{r\le t\le T}|\dot X_r(t)|
 \le\frac{|\sigma|}{2}\sqrt{\frac{\mathcal O_1(r)}{1+\mathcal O_1(r)}} .
\]
Moreover,
\begin{equation}\label{I:orbit:loss}
 c_S\mathcal O_1(t)+\int_r^t\D_*(\tau)\,d\tau
 \le p_-^{-1}\mathcal O_1(r),\qquad r\le t\le T .
\end{equation}
For a global solution as in Theorem~\ref{I:cor:global}\textup{(i)}, the same conclusions hold on $[r,\infty)$ with one curve for each fixed $r$.
\end{corollary}

\begin{proof}
Work in the traveling coordinate $\xi=x-\sigma t$. The map $b\mapsto E_1(r,b)$ is continuous. Indeed, the translates of each profile component depend continuously on $b$ in the sense of $L^2$ differences, since the profile derivative is in $L^2$. For the internal energy use
\[
 Q(v\mid w_2)-Q(v\mid w_1)
 =Q(w_1\mid w_2)+(p(w_2)-p(w_1))(v-w_1),
\]
with $w_j=v^S(\cdot-b_j)$. The first term has integral at most $C_S\|w_2-w_1\|^2$ and the second tends to zero in $L^1$ by the Cauchy--Schwarz inequality as $b_2\to b_1$.

Since $h^S(\pm\infty)=u_\pm$ and $u_-\ne u_+$, there exists $L>0$ such that
\[
 \|h^S(\cdot-b)-h^S\|^2\ge
 \frac14|u_--u_+|^2(|b|-2L)_+ .
\]
For $b>2L$ integrate on $[L,b-L]$, where the two profiles are within $|u_--u_+|/4$ of their opposite end states. Negative $b$ follows by translation. Since $h(r)-h^S\in L^2$, the kinetic term in $E_1(r,b)$ tends to infinity as $|b|\to\infty$. This proves attainment.

In the same coordinates set $\widetilde U(\tau,\xi)=U(r+\tau,\xi+b_r)$. Translation preserves the equations and the conditions of Definition~\ref{I:class}, since the differences of the two background profiles and of their pressure derivatives belong to $L^2$. In particular, writing $\widetilde E_a$ for the entropy of $\widetilde U$, we have
\[
 \widetilde E_a(\tau,b)=E_a(r+\tau,b_r+b),\qquad
 \widetilde E_1(0,0)=\mathcal O_1(r).
\]
Apply Theorem~\ref{I:thm:orb} to $\widetilde U$ and write $X_r(t)=b_r+\widetilde X(t-r)$. The displacement and speed estimates follow at once. For the weighted estimate, use
\[
 E_a(t,X_r(t))\le M(a) E_1(t,X_r(t))
 \le C_SM(a)\mathcal O_1(r)
 \le C_S\frac{M(a)}{m(a)}\mathcal O_a(r).
\]
This choice uses only $E_1(r,\cdot)$ and requires no uniqueness of $b_r$. The two comparisons in \eqref{I:eq:orbit-equivalence} at $t$ and $r$, together with \eqref{I:eq:2.3}, give \eqref{I:orbit:loss}. The half-line assertion follows by applying Theorem~\ref{I:cor:global}\textup{(i)} to the translated solution.
\end{proof}

In particular, if $\mathcal O_1(r)=0$, then $X_r(t)=b_r$ and the solution in the original coordinates is $U^S(x-\sigma t-b_r)$ for all subsequent times. In general $X_r(t)$ need not minimize the entropy at later times. The exact dissipation identity concerns $\J_*$.

\subsection{Change of frame, initial trace and uniqueness}
To check the change of frame let $(\tau_y f)(x)=f(x-y)$ denote translation to the right for $y>0$.
For every $y,z\in\R$ the fundamental theorem of calculus and integral triangle inequality yield
\[
 \tau_y U^S-\tau_z U^S=-\int_z^y\tau_r (U^S)'\,dr,\qquad
 \|\tau_y U^S-\tau_z U^S\|\le |y-z|\|(U^S)'\| ,
\]
using square integrability of profile derivatives. Returning from traveling coordinates, apply to the perturbation
$U-U^S$ the operator $\tau_{\sigma t}$ and add the profile difference $\tau_{\sigma t}U^S-U^S$ to obtain the difference from the fixed background.
Time continuity of the first term follows from
$\|\tau_y f-\tau_z g\|\le\|f-g\|+\|\tau_{y-z}g-g\|$
and strong continuity of translations on $L^2$. The preceding estimate handles the second. The inverse translation works similarly.
The pressure gradient conditions are equivalent since the translated profile pressure derivative has space-time squared integral $T\|p(v^S)'\|^2$.

The initial data in the original coordinates enter the weak formulation as follows.
For any $\varphi\in C_c^\infty([0,T)\times\R)$,
\begin{align*}
 \int_0^T\!\!\int_\R(v\varphi_t-u\varphi_x)\dx\,dt+\int_\R v_0\varphi(0)\dx&=0,\\
 \int_0^T\!\!\int_\R(h\varphi_t+\pi\varphi_x)\dx\,dt+\int_\R h_0\varphi(0)\dx&=0.
\end{align*}
Indeed test in the interior with $\theta(t/\ell)\varphi$, where $\theta$ is zero on $[0,1]$, one on $[2,\infty)$,
smooth and nondecreasing. The additional time derivative term in the first equation is
\[
 \int_1^2 \theta'(r)\int_\R v(\ell r,x)\varphi(\ell r,x)\dx\,dr .
\]
Local $L^2$ continuity in time gives convergence to the initial pairing. Local integrability handles the other terms. Use the same cutoff in the second equation.
Here $u=h-\pi_x$ is locally square integrable in space-time. The initial terms involve only $v_0,h_0$
and make sense even without a prescribed trace of $\pi_x(0)$ in $L^2$.
The same computation gives both endpoint pairings on any interval $[t_1,t_2]\subset[0,T]$,
as needed for the total position estimate in Section~\ref{I:orbitsec}.

\smallskip
\noindent\textit{Uniqueness for given effective data.}
For two solutions in Definition~\ref{I:class} with the same initial data, set
$w=v_1-v_2$, $j=h_1-h_2$, $q=p(v_1)-p(v_2)$ in the original coordinates.
By \eqref{I:eq:2.1}, $j_t=-q_x$ and $w_t=(j+j_t)_x$. Put
\[
 J(t)=\int_0^t j(r)\,dr,\qquad B=j+J .
\]
Then $B_x=w$ by the initial conditions. Since $q\in L^2_tH^1_x$, we have
$B,J\in H^1_tL^2_x$ and $B\in C_tH^1_x$. Hence
\[
 \frac12\frac d{dt}\big(\|B\|^2+\|J\|^2\big)
 =\int_\R wq\dx+\|B\|^2-\|J\|^2\le\|B\|^2 .
\]
Here we used $B_t=-q_x+j$, $j=B-J$ and the monotonicity of $p$.
Both norms vanish initially, so Gronwall's inequality gives $w=j=0$.
This argument uses the viscous term in the effective system.

\subsection{Comparison of relative quantities}
Reference volume stays in $[v_+,v_-]$ whereas actual volume may approach zero or infinity.
The following comparisons are needed both for tail entropy integrals and for recovering translates. This distinction keeps the constants in Theorem~\ref{I:thm:orb} valid for large perturbations.

\Needspace{5\baselineskip}
\begin{lemma}[Two growth regimes for relative internal energy]\label{I:basic}
Write $I_S=[v_+/2,2v_-]$. For $w\in[v_+,v_-]$ we have
\[
 \begin{array}{ll}
 c_S|v-w|^2\le Q(v|w)\le C_S|v-w|^2, &v\in I_S,\\
 c_S(1+v+Q(v))\le Q(v|w)\le C_S(1+v+Q(v)),&v>0,\ v\notin I_S .
 \end{array}
\]
In particular for arbitrary $w,z\in[v_+,v_-]$,
\begin{equation}
 Q(v|z)\le C_S\big(Q(v|w)+|z-w|^2\big).
 \label{I:basic:Q}
\end{equation}
\end{lemma}
\begin{proof}
On $I_S$ write the integral Taylor remainder
\[
 Q(v|w)=(v-w)^2\int_0^1(1-\theta)d(w+\theta(v-w))\,d\theta .
\]
By continuity and strict positivity of $d$ the integral lies between $\min_{I_S}d/2$ and $\max_{I_S}d/2$.
Replacing $Q$ and $d$ by $p$ and $p''$ gives comparability of $p(v|w)$ and $|v-w|^2$ in the same way.
Outside the interval distinguish $v\downarrow0$ from $v\to\infty$. Write
\[
 Q(v|w)=Q(v)+p(w)v-C(w),\qquad C(w)=Q(w)+wp(w).
\]
On the reference interval $C(w)$ is uniformly bounded and $0<p_-\le p(w)\le p_+$.
Divide by $Q(v)$ or $v$ and use $\gamma>1$ to obtain
\[
 \lim_{v\downarrow0}\sup_w\left|\frac{Q(v|w)}{Q(v)}-1\right|=0,
 \qquad
 \lim_{v\to\infty}\sup_w\left|\frac{Q(v|w)}v-p(w)\right|=0 .
\]
Since $1+v+Q(v)$ is asymptotic to $Q(v)$ and $v$ at these ends, only a compact set outside the interior of $I_S$ remains for $v$.
There $v$ and $w$ are separated by at least $\min(v_+/2,v_-)$, so the continuous function $Q(v|w)/(1+v+Q(v))$ has positive minimum and finite maximum.
Specifically, in $I_S$ if $0<d_*\le d\le d^*$ then
\[
 Q(v|z)\le d^*\big(|v-w|^2+|w-z|^2\big)
 \le \frac{2d^*}{d_*}Q(v|w)+d^*|w-z|^2 .
\]
Outside the interval both comparisons use $1+v+Q(v)$ independent of the reference. Thus one may replace $w$ directly by $z$.
\end{proof}

Write $A=\int_I Q(v|w)\dx$ with $w=w(x)\in[v_+,v_-]$ and arbitrary finite interval $I$.
We often use the integrated consequences of these two growth regimes,
\[
 \int_I |v-w|\dx\le C_S\big(|I|^{1/2}A^{1/2}+A\big),\qquad
 |\{x\in I:v(x)\notin I_S\}|\le C_S A .
\]
For the first inequality apply on $\{v\in I_S\}$ Cauchy's inequality to $Q^{1/2}$,
and on its complement use $|v-w|\le v+v_-\le C_SQ(v|w)$. The second uses only the positive lower bound on $Q(v|w)$ there.
If $A$ integrates over the whole line we may exhaust it by intervals in the second inequality. Away from the reference volume the resulting cost is linear in entropy.

One cannot uniformly replace relative pressure by relative internal energy for all positive volumes.
For example as $v\downarrow0$, $p(v|w)/Q(v|w)$ has order $1/v$.
Section~\ref{I:dissipation} therefore retains higher pressure powers until they combine with squared velocity to yield a nonnegative term.

\section{The vanishing viscosity limit and stability of entropy shocks}\label{II:main}

We now state the result for general power-law viscosities. The comparison wave converges to a step, and the limiting specific volume may have a singular part. We give first the conventions needed to state the theorem, in particular the value of the reference pressure at an atom on the interface.

\subsection{The viscous system and the entropy shock}
Adding a superscript $\nu$ to the physical variables, we write \eqref{eq:intro-system} as

\begin{equation}\label{II:ns}
 \begin{cases}
 v_t^\nu-u_x^\nu=0,\\
 u_t^\nu+p(v^\nu)_x=\nu\displaystyle\left(\frac{\mu(v^\nu)}{v^\nu}u_x^\nu\right)_x,
 \end{cases}
 \qquad \nu>0,
\end{equation}
where
\begin{equation}\label{II:range}
 p(v)=v^{-\gamma},\qquad \mu(v)=bv^{-\alpha},\qquad
 \gamma>1,\quad b>0,\quad 0<\alpha\le\gamma.
\end{equation}
As $\nu\to0$ the corresponding inviscid system reads
\begin{equation}\label{II:eu}
 v_t-u_x=0,\qquad u_t+p(v)_x=0.
\end{equation}

The end states are related by \eqref{I:RH}, or equivalently
\begin{equation}\label{II:rh}
 -\sigma(v_+-v_-)=u_+-u_-,\qquad
 \sigma(u_+-u_-)=p(v_+)-p(v_-).
\end{equation}

For a $1$-shock take $v_->v_+>0$, $\sigma=-s<0$, and $p_\pm=p(v_\pm)$. The characteristic speeds and Lax inequalities are given in \eqref{I:char:speeds} and \eqref{I:char:lax}. Define the piecewise constant functions associated with these states by
\begin{equation}
 (\vb,\ub)(x)=
 \begin{cases}
 (v_-,u_-),&x\le0,\\
 (v_+,u_+),&x>0.
 \end{cases}
\end{equation}
Then $(\vb,\ub)(x-\sigma t)$ is an entropy shock of \eqref{II:eu}.
The transformation $(v,u)(t,x)\mapsto(v,-u)(t,-x)$ yields all results for a $2$-shock.
Reflection interchanges the states and reverses the shock speed. For both families we assign the interfacial specific volume the value $\max(v_-,v_+)$,
the left value for a $1$-shock and the right value for a $2$-shock. This convention matters when limiting specific volume concentrates at the interface.

For smooth Euler solutions, $Q'(v)=-p(v)$ and the two conservation laws give
\[
 \partial_t\big(Q(v)+u^2/2\big)+\partial_x(p(v)u)=0,\qquad
 Q(v)=v^{1-\gamma}/(\gamma-1).
\]
Write also $\{f\}=(f_++f_-)/2$. For the above discontinuity,
the left side of the entropy inequality is the Dirac measure along $x=\sigma t$ multiplied by
\[
 \begin{aligned}
 [pu]-\sigma[Q+u^2/2]
 &=\{u\}([p]-\sigma[u])+\{p\}[u]-\sigma[Q]\\
 &=-\sigma\left(\{p\}[v]-\int_{v_-}^{v_+}p(z)\,dz\right).
 \end{aligned}
\]
For a $1$-shock, $\sigma<0$ and $v_->v_+$. Strict convexity places $p$ strictly below its chord in the interior,
so the bracket is negative. Both signs reverse for a $2$-shock and entropy production remains strictly negative.
Thus the reference shock satisfies the entropy inequality distributionally.

\subsection{Effective velocity, entropy balances and traveling coordinates}
Fix $\nu>0$ and write
\[
 \delta=\frac{b\nu}{\alpha},\qquad \vartheta=\frac{\alpha}{\gamma},\qquad
 \beta=\gamma-\alpha,\qquad \pi^\nu=p(v^\nu).
\]

The mass equation gives
\[
  \partial_t\partial_x\Phi_\nu(v^\nu)=\nu\partial_x\!\left(\frac{\mu(v^\nu)}{v^\nu}u_x^\nu\right),
 \qquad \Phi_\nu(v)=-\delta v^{-\alpha}.
\]
It follows that the effective velocity
\begin{equation}\label{II:hv}
 h^\nu=u^\nu-\p_x\Phi_\nu(v^\nu)
      =u^\nu+\delta\p_x[(\pi^\nu)^\vartheta].
\end{equation}
transforms \eqref{II:ns} into
\begin{equation}\label{II:eq:effIIintro}
 \begin{cases}
 \p_t v^\nu-\p_x h^\nu=-\delta\p_{xx}[(\pi^\nu)^\vartheta],\\
 \p_t h^\nu+\p_x\pi^\nu=0.
 \end{cases}
\end{equation}
The diffusion coefficient in the first equation follows from
$-\delta\p_x[(\pi^\nu)^\vartheta]=b\nu(v^\nu)^{-\alpha-1}\p_xv^\nu$
so diffusion is forward in $v^\nu$. Conversely, from \eqref{II:eq:effIIintro} reconstruct $u^\nu$.
Then $\p_tv^\nu=\p_xu^\nu$, whence
$\p_tu^\nu=-\p_x\pi^\nu+\p_x(\Phi_\nu'(v^\nu)\p_xu^\nu)$.
These identities hold distributionally for the $\X_T$ solutions below. Section~\ref{II:sub:twII} justifies the chain rule.

To compare the two entropy balances, multiply the equations by $-\pi^\nu$ and the corresponding velocity, respectively.
Suppressing $\nu$, for smooth solutions we obtain
\begin{align*}
 \p_t\left(Q(v)+\frac{u^2}2\right)
   +\p_x\left(\pi u-\nu\frac{\mu(v)}v uu_x\right)
   &=-\nu\frac{\mu(v)}v |u_x|^2,\\
 \p_t\left(Q(v)+\frac{h^2}2\right)
   +\p_x\left(\pi h-\delta\pi(\pi^\vartheta)_x\right)
   &=-\delta\vartheta\pi^{\vartheta-1}|\pi_x|^2.
\end{align*}
The second flux is precisely $\pi u$ since $h-\delta(\pi^\vartheta)_x=u$.
This yields the pressure gradient dissipation needed below while retaining the physical velocity in the flux.
With distinct end states the unrenormalized entropy generally fails to be integrable on the line. We subtract a reference state and retain the far-field fluxes before integrating globally.

Let $\varepsilon=|p_+-p_-|>0$ denote shock strength. Subscript $S$ refers to the fixed shock.
The positive constants $C_S,c_S$ may vary from line to line. They depend on the states $(v_\pm,u_\pm)$, the parameters $\gamma,\alpha,b$ and the fixed averaging kernel $\rho$. We choose the constant $M$ in Lemma~\ref{II:l:center} once in terms of these data. None of these constants depends on $\nu$, time or the size of the perturbation.
In regularity arguments constants may also depend on the individual solution, $\nu$ and the time interval.
We write $O_S(A)$ for a quantity of absolute value at most $C_S A$ ($A\ge0$) and $o(1)$ for a quantity tending to zero in the indicated limit.

\subsection{Initial data and the solution class}
We keep the relative entropy of Section~\ref{I:main}, using the physical velocity in the limit and the effective velocity for the viscous wave. We set $Q(0)=+\infty$.

At fixed viscosity we use this entropy in effective variables. Let
$(v^{S,\nu},u^{S,\nu})(x-\sigma t)$ denote the normalized viscous shock joining the given states,
with $h^{S,\nu}$ determined by \eqref{II:hv}. Here $S$ labels a profile. Its normalization and effective velocity are given by
\[
 P^\nu(0)=\frac{p_-+p_+}{2},\qquad
 h^{S,\nu}(\xi)=u^{S,\nu}(\xi)+\delta\frac{d}{d\xi}\big[(P^\nu(\xi))^\vartheta\big],
 \qquad P^\nu=p(v^{S,\nu}).
\]
Section~\ref{II:tw:construction} proves existence and uniqueness of the normalized profile. Section~\ref{II:sub:twII} quantifies its decay at both ends. In particular effective and physical velocities have the same end values.
Subscript $0$ denotes initial data and $h_0^\nu$ is obtained from \eqref{II:hv} by substitution in $(v_0^\nu,u_0^\nu)$.
Use $U$ for the column of specific volume and effective velocity, namely
\[
 U^\nu=\binom{v^\nu}{h^\nu},\qquad U^{S,\nu}=\binom{v^{S,\nu}}{h^{S,\nu}}.
\]

We do not differentiate a step in this way. For smooth viscous references define
\begin{equation}\label{II:vis-energy}
 E^\nu(t,y)=\int_\R\eta\big(U^\nu(t,x)\big|U^{S,\nu}(x-y)\big)\dx,\qquad E_0^\nu=E^\nu(0,0).
\end{equation}
Thus the two terms in $E_0^\nu$ mean
\[
 E_0^\nu=\frac12\|h_0^\nu-h^{S,\nu}\|^2+
           \int_\R Q(v_0^\nu(x)|v^{S,\nu}(x))\,dx .
\]
In contrast, $\E_0$ below uses the given physical data $(v_0,u_0)$ and discontinuous step $(\vb,\ub)$.

For a component of the viscous wave write $j_y^S(x)=j^{S,\nu}(x-y)$. Here and in Sections~\ref{II:profiles}--\ref{II:final}, $X_\nu$ and $X_\infty$ denote \emph{total positions}. Thus the quantity corresponding to the relative shift $X$ of Theorem~\ref{I:thm:orb} is $X_\nu(t)-\sigma t$. The position for the general viscosity law will be selected by averaging the specific volume itself.

\par\smallskip\noindent\textit{Regularity of viscous solutions.}\enspace
Fix smooth monotone connections $(\underline v,\underline u)$ equal to the respective end states on $\pm x\ge1$,
with $\inf\underline v>0$. As in \cite{vasseurinvent} write
\[
 \X_T=\left\{(v,u)\ \middle|\
 \begin{aligned}
 &v>0,\quad v^{-1}\in L^\infty((0,T)\times\R),\\
 &(v-\underline v,u-\underline u)\in L^\infty(0,T;H^1(\R))^2,\\
 &u-\underline u\in L^2(0,T;H^2(\R))
 \end{aligned}\right\}.
\]
Underlines denote fixed smooth backgrounds and overbars discontinuous steps. Two such backgrounds differ by smooth compactly supported functions,
so the class is independent of the connections. We interpret \eqref{II:ns} distributionally by transferring derivatives to compactly supported smooth tests. For each solution $v$ stays in a compact positive interval by one-dimensional embedding and the reciprocal bound.
From $v_t=u_x\in L^2_tH^1_x$ we may take $v-\underline v\in C_tH^1_x$.
Moreover, since $v_x\in L^\infty_tL^2_x$, $u_x\in L^2_tL^\infty_x$,
expanding the second equation of \eqref{II:ns} gives $u_t\in L^2_tL^2_x$.
By $L^2_tH^2_x$ and the time derivative bounds, $u-\underline u\in C_tH^1_x$.
These continuous representatives prescribe the initial data. Thus $h-\underline u\in C_tL^2_x$, $E^\nu(t,y)$ make sense for every $y$.
These norms may diverge as $\nu\downarrow0$.

\par\smallskip\noindent\textit{Relative internal energy under concentration.}\enspace
Write $\M$ for finite and $\M_{\loc}$ for locally finite Radon measures.
If for every continuous compactly supported test $\varphi$ we have $\int\varphi\,d\mu_n\to\int\varphi\,d\mu$,
we write $\mu_n\rightharpoonup\mu$ in $\M_{\loc}$ and speak of local weak-star convergence of measures.
A locally integrable function represents the measure with that Lebesgue density.
Given the Lebesgue decomposition $dv(t)=v_a(t,x)\,dx+dv_s(t)$ of a nonnegative measure, define
\begin{equation}\label{II:mq}
 dQ(v|\vb(\cdot-y))=Q(v_a|\vb(\cdot-y))\,dx+p(\vb(\cdot-y))\,dv_s.
\end{equation}
Here $v_a$ is the absolutely continuous density and $dv_s$ is supported on a Lebesgue null set.
The symbol $dQ$ denotes a nonnegative measure evaluated on Borel sets by adding the two integrals on the right.
For instance, an atom at the interface $x=y$ of mass $m>0$ contributes $m\min(p_-,p_+)$.
This convention follows from the growth of $Q$. For each $w>0$,
\[
 \lim_{z\to\infty} Q(z|w)/z=p(w).
\]
At the interface concentration may approach from either side. Lower semicontinuity requires a singular coefficient at most $\min(p_-,p_+)$.
The choice \eqref{II:mq} attains this value, consistently with the closure convention of \cite{vasseurinvent}.
On each open half-line we use its own coefficient. For a volume density the interface value does not affect the integral.

\subsection{Main theorem on the vanishing viscosity limit}

The estimate for the limiting shock uses the physical relative entropy. At positive viscosity the corresponding hypothesis is imposed on the effective relative entropy. We distinguish the existence of a smooth preparation, stability for every family satisfying the two convergence conditions below, and convergence of the entire family when the initial effective relative entropy tends to zero.

\Needspace{6\baselineskip}
\begin{theorem}[Vanishing viscosity limit for a shock of arbitrary strength]\label{II:th:main}

Assume \eqref{II:range}, \eqref{II:rh}. Consider a Lax shock of family $1$ or $2$ of arbitrary nonzero strength.

The assertions below are for $\nu\downarrow0$. Fix data $(v_0,u_0)$ with $v_0>0$ almost everywhere and
\[
  \E_0=\int_\R\big(\frac12|u_0-\ub|^2+Q(v_0\mid\vb)\big)\,dx<\infty .
\]

\begin{enumerate}[label=\textup{(\roman*)},leftmargin=2em]

\item \textup{\textbf{Preparation of the data.}} There exist smooth initial data with positive specific volume such that
\begin{equation}\label{II:prepared}
(v_0^\nu,u_0^\nu)\to(v_0,u_0)\quad\text{a.e.},\qquad
 E_0^\nu\longrightarrow\E_0.
\end{equation}

One may choose a family generating global regular solutions and satisfying, in addition to \eqref{II:prepared},
\[
 v_0^\nu\to v_0\quad\text{in } L^1_{\loc},\qquad
 \|u_0^\nu-u_0\|+\|h_0^\nu-u_0^\nu\|\to0 .
\]
We call these additional convergences the stronger preparation.
\item \textup{\textbf{Stability in the vanishing viscosity limit.}}
Fix $0<T<\infty$. For any sequence of $\X_T$ solutions satisfying \eqref{II:prepared}, there are a subsequence and a Lipschitz position $X_\infty$, $X_\infty(0)=0$, such that

\begin{equation}\label{II:conv}
 v^\nu\rightharpoonup v_\infty,\qquad u^\nu\rightharpoonup u_\infty
\quad\text{in }\M_{\loc}((0,T)\times\R).
\end{equation}

Here $dv_\infty=dv_\infty(t)\,dt$ is nonnegative, $u_\infty$ is locally square integrable and $\partial_t v_\infty=\partial_x u_\infty$.
For their time representatives specified below and every $t\in[0,T]$, we have

\begin{equation}\label{II:limitbound}
 \displaystyle
 \int_\R\frac{|u_\infty(t,x)-\ub(x-X_\infty(t))|^2}{2}\dx
 +\int_\R dQ\big(v_\infty(t)|\vb(\cdot-X_\infty(t))\big)
 \le C_S\E_0.
\end{equation}

For $0\le r<t\le T$ the same position satisfies
\begin{equation}\label{II:pathbound}
 |v_--v_+|\,|X_\infty(t)-X_\infty(r)-\sigma(t-r)|
 \le C_S\sqrt{(t-r)\E_0},\quad
 \|\dot X_\infty\|_\infty\le C_S .
\end{equation}
\par\smallskip\noindent\textup{\textit{Convergence of the positions.}}\enspace
Fix the averaging kernel $\rho$ and the constant $M$ of Lemma~\ref{II:l:center} independently of $\nu$. For $\ell_\nu=M(E_0^\nu+\delta)$ let $Y_\nu(t)$ be the unique root of \eqref{II:center} and set $X_\nu(t)=Y_\nu(t)-Y_\nu(0)$. Along this subsequence the positions so selected satisfy
\[
 X_\nu\to X_\infty\ \text{uniformly on }[0,T],\qquad
 X_\infty\in C^{1,\kappa_\gamma}([0,T]),\qquad
 \kappa_\gamma=\frac{3(\gamma-1)}{3\gamma-1}.
\]
If $\E_0>0$, the positions selected by this averaging rule converge strongly to $X_\infty$ in $H^1(0,T)$ along the same subsequence. Strong $H^1$ convergence is asserted only for these positions. The H\"older seminorm of the limiting speed may depend on $T$ and $\E_0$.
The constants in \eqref{II:limitbound}--\eqref{II:pathbound} are independent of $T$ and of the perturbation size. For solutions defined on every finite interval one can take the same subsequence and position on the entire half-line.

One may choose a representative of $u_\infty$ such that for every bounded open interval $I$ it is continuous on $[0,T]$ for the weak topology of $L^2(I)$.
Along the same subsequence,
\begin{equation}\label{II:weak:timeh}
 \sup_{0\le t\le T}\left|\int_I(h^\nu(t)-u_\infty(t))\phi\dx\right|\to0
 \quad (\phi\in L^2(I)),\qquad
u^\nu\rightharpoonup u_\infty\ \text{in }L^2((0,T)\times I).
\end{equation}
In particular, $u_\infty(0)$ is determined by the weak limit of $h_0^\nu$. The stronger preparation in \textup{(i)} implies $\|h_0^\nu-u_0\|\to0$ and hence $u_\infty(0)=u_0$.

\par\smallskip\noindent\textup{\textit{Identification of the pressure.}}\enspace
Write $dv_\infty(t)=f(t,x)\dx+dv_{\infty,s}(t)$ for the Lebesgue decomposition. Along the same subsequence, for each bounded interval $I$,
\[
 \begin{aligned}
 p(v^\nu)&\to p(f) &&\text{in }L^1((0,T)\times I),\\
 u^\nu&\to u_\infty &&\text{in }L^2((0,T)\times I),\\
 v^\nu&\to f &&\text{in measure on }(0,T)\times I.
 \end{aligned}
\]
In particular $\partial_tu_\infty+\partial_x p(f)=0$. If $dv_{\infty,s}(t)=0$ for almost every $t$, convergence of the specific volume also holds in $L^1((0,T)\times I)$.

\par\smallskip\noindent\textup{\textit{Initial traces.}}\enspace
Along this subsequence $dv_\infty(t)$ has a locally weak-star continuous measure representative on $[0,T]$ satisfying mass conservation
$\p_t v_\infty=\p_xu_\infty$. Its initial trace is $v_0\,dx+d\omega$ with $d\omega$ a finite nonnegative measure,

\[
 \min(p_-,p_+)\,\omega(\R)\ \le\ \int_\R p(\vb)\,d\omega
 \ \le\ \frac12\|u_0-\ub\|^2-\frac12\|u_\infty(0)-\ub\|^2 .
\]

Here we use the interface value in \eqref{II:mq}. This representative satisfies $d\omega=0$ if and only if along the same subsequence
$v_0^\nu\to v_0$ in $L^1_{\loc}$. In particular, the stronger preparation in \textup{(i)} gives the prescribed initial specific volume. If $\{u_0^\nu\}$ is uniformly integrable on each bounded interval, both prescribed traces are attained. More generally, under local uniform $L^1$ bounds on $u_0^\nu$, both traces are attained precisely when $u_0^\nu\to u_0$ in distributions along the selected subsequence.

\item \textup{\textbf{Uniqueness of the shock in the viscosity limit.}}
On $[0,T]$ consider any sequence of $\X_T$ solutions with $E_0^\nu\to0$, independently of \eqref{II:prepared}. Then the entire sequence converges to the given shock. Write $(\vb_t,\ub_t)=(\vb,\ub)(\cdot-\sigma t)$ and put
\[
 A_\nu=C_S(E_0^\nu+\delta+\sqrt{T E_0^\nu}).
\]
For every bounded interval $I$ we have

\[
 \begin{aligned}
 \sup_{0\le t\le T}\|v^\nu(t)-\vb_t\|_{L^1(I)}
   &\le C_S(\sqrt{|I|A_\nu}+A_\nu),\\
 \sup_{0\le t\le T}\|h^\nu(t)-\ub_t\|^2&\le 2A_\nu.
 \end{aligned}
\]

For $0<\delta\le1$ and $E_0^\nu\le1$ we further have

\begin{equation}\label{II:eq:physall}
 \int_0^T\!\!\int_\R\big(|u^\nu-h^\nu|^2+|u^\nu-\ub_t|^2\big)\dx\dt
 \le C_{S,T} A_\nu .
\end{equation}

\begin{equation}\label{II:eq:pressall}
 \int_0^T\!\!\int_\R p(v^\nu|\vb_t)\dx\dt\le C_{S,T}A_\nu .
\end{equation}
In particular for each bounded interval $I$,
\begin{equation}\label{II:eq:pressloc}
 \int_0^T\!\!\int_I|p(v^\nu)-p(\vb_t)|\dx\dt
 \le C_{S,T}(\sqrt{|I|A_\nu}+A_\nu).
\end{equation}
Here $C_{S,T}$ may depend on the fixed finite time $T$. No viscosity-uniform initial physical kinetic energy bound is required.
\end{enumerate}
\end{theorem}

In \textup{(iii)} these estimates give convergence of the specific volume in $L^\infty_tL^1_{\loc,x}$, of the effective velocity error in $L^\infty_tL^2_x$, of the physical velocity error in $L^2_{t,x}$ and of the pressure in $L^1_{\loc}$ in space integrated over the full interval $[0,T]$. No assertion of uniqueness for a general Euler Cauchy problem is involved.

\Needspace{5\baselineskip}
\begin{corollary}[Mean speed uniformly in the starting time]\label{II:cor:speed}
In the global setting of Theorem~\ref{II:th:main}\textup{(ii)}, for every $D>0$,
\[
 \sup_{r\ge0}\left|\frac{X_\infty(r+D)-X_\infty(r)}D-\sigma\right|
 \le \frac{C_S}{|v_--v_+|}\sqrt{\frac{\E_0}D}.
\]
In particular $X_\infty(t)/t\to\sigma$ as $t\to\infty$.
\end{corollary}
\begin{proof}
Set $t=r+D$ in \eqref{II:pathbound} and divide by $D|v_--v_+|$. The bound is independent of $r$. Taking $r=0$ gives the last assertion.
\end{proof}

\smallskip\noindent\textit{Outline of the proof of Theorem~\ref{II:th:main}.}
In Sections~\ref{II:profiles}--\ref{II:s:path} we extend the contraction argument to power-law viscosities and prove Proposition~\ref{II:th:vis}. Passing from the smooth profile to a step costs an additional term of order $\delta$ in the entropy estimate. Section~\ref{II:s:limit} constructs the data in \textup{(i)} and proves compactness of the positions. The short-time pressure estimate in Lemma~\ref{II:lem:impII} controls the effective velocity pairings up to the initial time. In Section~\ref{sec:interface} we pass to the limit at the moving interface, keeping the singular part of the volume. Section~\ref{II:ident} identifies the pressure by combining compactness in Eulerian coordinates with truncated momentum in mass coordinates. Finally Section~\ref{II:final} proves \textup{(ii)} and deduces the estimates in \textup{(iii)} directly for the original sequence.

\begin{remark}[Comparison with Kang--Vasseur]\label{II:rem:KV}
Kang--Vasseur \cite[Theorem 1.1]{vasseurinvent} already allow arbitrarily large finite initial relative entropy.
We use the solution class $\X_T$ and allow $0<\alpha\le\gamma$.
In particular when $\gamma>\alpha+1$, finite relative internal energy does not control the local integral of $v^{\gamma-\alpha}$.
For the shift we truncate a pressure power before integrating by parts. For compactness we first obtain a local square bound on physical velocity and then truncate large volumes.
The truncations differ both in variable and order, see \eqref{II:eq:clipped} and \eqref{II:eq:splitlarge}.
In this framework Theorem~\ref{II:th:main} extends stability and uniqueness from small shocks to shocks of arbitrary fixed strength,
allowing constants depending on the states. For the shock position \cite{vasseurinvent} provides a $BV(0,T)$ curve and the displacement bound
(see their (1.15))
\[
 |v_--v_+|\,|X_\infty(t)-\sigma t|
 \le C\left(\E_0+(1+t)\sqrt{\E_0}\right).
\]
Here the curve can be taken Lipschitz and \eqref{II:pathbound} gives
$|v_--v_+|\,|X_\infty(t)-\sigma t|\le C_S\sqrt{t\E_0}$.
For fixed states this bound vanishes as $t\downarrow0$ and grows for $t\to\infty$ at most as $\sqrt t$.
We make no comparison of constants. In particular $C_S$ need not stay bounded as shock strength vanishes.
At fixed viscosity \cite[Theorem 1.2]{vasseurinvent} gives contraction modulo translation and dissipation estimates for small shocks with a specific weight.
We obtain contraction for the variational functional of Section~\ref{II:s:pre} and retain a state-dependent multiplicative constant for a single translate.

Preparation is closely related to \cite{vasseurinvent}. For data of finite relative entropy their Section~5.1 employs truncation, smoothing and diagonal selection
to construct smooth positive-volume data with almost everywhere convergence of physical variables and convergence of the initial effective relative entropy against the viscous profile to
$\E_0$, see their (1.12). Their construction also gives $v_0^\nu\to v_0$ in $L^1_{\loc}(\R)$.

The conventions differ slightly in viscosity normalization. In their (1.12) the coefficient in the effective velocity correction is $\nu$,
whereas in \eqref{II:hv} we retain $b\nu/\alpha$. Writing $\nu b v^{-\alpha}$ as
$(b\nu/\alpha)\alpha v^{-\alpha}$, i.e., using $b\nu/\alpha$ as viscosity parameter, gives the same form of preparation.
Even with the original parameter $\nu$ the family in (i) satisfies both forms, see Section~\ref{II:smooth}.
Stability in (ii) uses only the convergence in \eqref{II:prepared}. Local $L^1$ convergence of specific volume identifies its initial trace.
Renaming $(\nu,b)$ simultaneously as $(b\nu/\alpha,\alpha)$ preserves the equation and effective velocity.
Changing the coefficient only in effective velocity with the original parameter fixed requires a separate check for general data sequences, see Section~\ref{II:sec:trace-example}.
\end{remark}

The distinction between the two preparations in Theorem~\ref{II:th:main} is essential. Part~\textup{(i)} provides one sequence recovering both prescribed traces. For the arbitrary families of part~\textup{(ii)}, we retain the singular part and prove the sharp bound on the excess volume in Section~\ref{II:sec:trace-example}. Theorem~\ref{II:close} identifies the pressure without any additional preparation. Part~\textup{(iii)} needs only the convergence $E_0^\nu\to0$, independently of pointwise convergence of the initial data.

\section{Minimization over the positions of pressure levels}\label{I:minimum}

From here through Section~\ref{I:final} we return to the $1$-shock with $\nu=1$ and $b=\alpha=\gamma$. In Sections~\ref{I:minimum}--\ref{I:orbitsec} let $U$ satisfy Definition~\ref{I:class}. We write $\pi=p(v)$ for the pressure of the solution, $P$ for that of the viscous shock and $R$ for the comparison pressure. Recall that $s=-\sigma>0$ and
\begin{equation}
 V'(r)=-1/d(V(r)),\qquad F'(r)=s/d(V(r))-1/s .
 \label{I:eq:3.1}
\end{equation}
\subsection{Choice of the weight and the cost of changing the spacing}\label{I:sec:spacing}

We return to the partition introduced in Section~\ref{sec:intro}. Fix
$p_-<r_1<\cdots<r_N<p_+$ with integer $N\ge2$. Their profile positions are $\xi_i=H_S(r_i)$.
Here $i=1,\ldots,N$ indexes nodes and $i=1,\ldots,N-1$ indexes intervening segments.
Prescribe ordered new positions $x_1<\cdots<x_N$. On $x_i\le x\le x_{i+1}$ set
\[
 R(x)=P\!\left(\xi_i+\frac{x-x_i}{z_i}\right),\qquad
 z_i=\frac{x_{i+1}-x_i}{\xi_{i+1}-\xi_i}>0 .
\]
Here $z_i$ is the ratio of new to old length on segment $i$. On the left tail $x\le x_1$ use $P(x-x_1+\xi_1)$ and on the right $x\ge x_N$ use $P(x-x_N+\xi_N)$.
Thus $R(x_i)=r_i$. Actual pressure at $x_i$ need not equal $r_i$.
When all $z_i=1$ the new reference is a translate of the original profile. When some $z_i\ne1$,
on this segment $R_x=F(R)/z_i$. The function $S(R)$ serves only for comparison and need not solve the traveling equations.

To motivate reciprocal pressure weighting, let $k=h-h_c$ denote effective velocity relative to $h_c$ and $e=Q(v)+k^2/2$ the corresponding entropy density.

Expanding along the state curve gives
\[
 \eta(U|S(r))=
 e+r\left(v+\frac{k}{s}\right)
   +\frac{r^2}{2s^2}-Q(V(r))-rV(r).
\]
Multiply by a weight depending only on $r$, denoted by $a_0(r)$. To cancel both linear volume and velocity terms upon reference variation,
it suffices that $(ra_0(r))'=0$. This determines the weight up to multiplication by a constant as $a_0(r)=1/r$.
The weight varies with the reference. In Theorem~\ref{I:thm:orb} the function $a(\xi)$ is prescribed.
At fixed time $t$ let $W(x,r)=\eta(U(t,x)|S(r))/r$, where subscript $r$ means pressure differentiation at fixed $t,x$.
Denote the value of $e$ at reference state $S(r)$ by $e_S(r)$. Then
\[
 W_r(x,r)=\frac{e_S(r)-e(t,x)}{r^2},\qquad
 e_S(r)=Q(V(r))+\frac{r^2}{2s^2}.
\]
To see the cancellation note that $Q'(V(r))=-r$, hence
\[
 \frac d{dr}\left(-\frac{Q(V(r))}{r}-V(r)\right)
 =\frac{Q(V(r))}{r^2}-\frac{Q'(V(r))V'(r)}r-V'(r)
 =\frac{Q(V(r))}{r^2}.
\]
In $W_r$ actual volume enters only through $Q(v)$, which allows large volumes.

We record weight regularity at nodes. For any nondecreasing locally absolutely continuous $R$ with prescribed end values write
\[
 a_R(x)=a_0(R(x))=\frac1{R(x)},\qquad
 \frac1{p_+}\le a_R(x)\le\frac1{p_-}.
\]
The chain rule gives $a_R\in L^\infty(\R)\cap W^{1,1}_{\rm loc}(\R)$,
\[
 (a_R)_x=-\frac{R_x}{R^2},\qquad
 \|(a_R)_x\|_{L^1}=\frac1{p_-}-\frac1{p_+},
\]
and this weight depends on the entire reference. Only for $R=P(\cdot-y)$ is $p_-a_R$ the corresponding translate of the standard weight $a_S$ in Section~\ref{I:main}.
In the piecewise stretching construction the weight is continuous at each node. Write $z_0=z_N=1$ for the tail length ratios.
Subtracting the left derivative from the right gives
\[
 [(a_R)_x]_i
 =-\frac{F(r_i)}{r_i^2}\left(\frac1{z_i}-\frac1{z_{i-1}}\right).
\]
Thus continuous gluing still produces boundary terms at the second integration by parts.
We accordingly vary the positions of the levels before forming the dissipation estimate.

We first explain the construction for smooth strictly increasing $R$, postponing rigorous minimization and time differentiation.
Freeze $R$ in original coordinates. By \eqref{I:eq:2.1}, differentiating $\int W(x,R(x))\dx$ in time and integrating by parts
combines quadratic and mixed terms involving $\pi_x$ into
\[
 -\frac{\pi_x^2}{R}+\frac{R_x}{R^2}\pi\pi_x
 =-\frac1R\left(\pi_x-\frac{\pi R_x}R\right)^2
   +\frac{\pi^2 R_{xx}}{2R^2}
   -\p_x\!\left(\frac{\pi^2 R_x}{2R^2}\right).
\]
The velocity term $-R_x\pi k/R^2$ and end flux remain, see \eqref{I:eq:4.1}.
To determine the velocity dependence required in $R_{xx}$, at points where $R_x>0$ write the total velocity quadratic as
\[
 -A_0(\pi k)^2-\frac{R_x}{R^2}\pi k,\qquad A_0>0 .
\]
Viewed as a function of $z=\pi k$ it has vertex $z=-R_x/(2A_0R^2)$.
We require the completed square to vanish at the reference state $\pi=R$, $k=-R/s$, hence place the vertex at $-R^2/s$.
Thus $A_0=sR_x/(2R^4)$. The curvature term above multiplies $\pi^2/(2R^2)$ by $R_{xx}$,
so $R_{xx}$ should contain $-sR_x k^2/R^2$. Allowing the state to enter this term only through energy $e=Q(v)+k^2/2$
requires $-2sR_x e/R^2$. Then the velocity square completion is
\[
 -\frac{sR_x\pi^2 k^2}{2R^4}-\frac{R_x\pi k}{R^2}
 =-\frac{sR_x}{2R^4}\left(\pi k+\frac{R^2}{s}\right)^2
       +\frac{R_x}{2s}.
\]
The remainder $R_x/(2s)$ is independent of reference velocity and has fixed integral $(p_+-p_-)/(2s)$.

To generate the required curvature term $-2sR_x e/R^2$, add to entropy density $W(x,R)$ the term $H(R_x,F(R))$.
Locally assume $p_-<R<p_+$ and $R_x>0$. Write $q=R_x$ for the actual reference slope
and $f=F(R)$ for the wave slope at the same pressure. On $(0,\infty)$ choose a twice continuously differentiable function with ${\mathfrak g}''>0$, denoted by ${\mathfrak g}$, and consider its convex remainder
\[
 H(q,f)={\mathfrak g}(q)-{\mathfrak g}(f)-{\mathfrak g}'(f)(q-f),\qquad q,f>0.
\]
Here the term proportional to $q$, namely $-{\mathfrak g}'(F(R))R_x$, is a total derivative with endpoints fixed.
Indeed direct substitution on a finite interval $[a,b]$ gives
\[
 \int_a^b {\mathfrak g}'(F(R))R_x\dx=\int_{R(a)}^{R(b)}{\mathfrak g}'(F(r))\,dr .
\]
Dropping this term leaves the spacing integrand ${\mathfrak g}(R_x)+F(R){\mathfrak g}'(F(R))-{\mathfrak g}(F(R))$.
Take a smooth real test supported compactly in $(a,b)$, denoted by $\varphi\in C_c^\infty(a,b)$.
Let $\min_{\operatorname{supp}\varphi}R_x=m>0$. For $|\tau|\|\varphi_x\|_\infty<m$,
$R+\tau\varphi$ remains strictly increasing on the support and unchanged elsewhere, preserving its endpoints and range.
Write $D_{\mathfrak g}(z)=z{\mathfrak g}'(z)-{\mathfrak g}(z)$, so $D_{\mathfrak g}'(z)=z{\mathfrak g}''(z)$. Differentiate
\[
 \int_a^b\big\{W(x,R+\tau\varphi)+{\mathfrak g}(R_x+\tau\varphi_x)
                       +D_{\mathfrak g}(F(R+\tau\varphi))\big\}\dx
\]
at $\tau=0$. For a smooth minimizing reference both one-sided derivatives vanish, giving
\[
 0=\int_a^b\!\left[{\mathfrak g}'(R_x)\varphi_x+
 \big(W_r(x,R)+F(R){\mathfrak g}''(F(R))F'(R)\big)\varphi\right]\dx .
\]
Since $\varphi(a)=\varphi(b)=0$, integration by parts in the first term gives $-\int_a^b {\mathfrak g}''(R_x)R_{xx}\varphi\dx$.
By arbitrariness of the test,
\[
 {\mathfrak g}''(R_x)R_{xx}= W_r(x,R)+F(R){\mathfrak g}''(F(R))F'(R).
\]
Here $W_r$ supplies a coefficient of $e$ equal to $-1/R^2$, which upon division by ${\mathfrak g}''(R_x)$ should equal $-2sR_x/R^2$.
Matching for every positive slope $q$ yields
\[
 -\frac1{R^2{\mathfrak g}''(q)}=-\frac{2sq}{R^2},\qquad
 {\mathfrak g}'(q)=\frac{\log q}{2s}+c_1,\qquad
 {\mathfrak g}(q)=\frac{q\log q-q}{2s}+c_1q+c_2 .
\]
The first identity gives ${\mathfrak g}^{\prime\prime}(q)=1/(2sq)$. Integrate twice on $(0,\infty)$. In $H$ the affine part contributes $c_1(q-f)-c_1(q-f)=0$.
The remaining terms yield $H(q,f)=L(q,f)/(2s)$, where
\[
 L(q,f)=q\log(q/f)-q+f.
\]
Substituting ${\mathfrak g}''(q)=1/(2sq)$ into the first variation gives
\[
 \frac{R_{xx}}{R_x}=F'(R)+2sW_r(x,R).
\]
Thus the residual profile term is precisely $F'(R)$, needed for pressure square completion in Section~\ref{I:dissipation}.
Uniqueness here concerns only the stated convex remainder ansatz and coefficient matching. This gives a candidate functional.
We still need existence in a class allowing plateaus and justification of division by $R_x$ for every minimizer.

For now assume $R\in C^1(\R)$, $R_x>0$ and $R(\pm\infty)=p_\pm$, and denote the inverse by $x=x(r)$.
For $p_-<r_1<r_2<p_+$ the reference and original spacings are respectively
$x(r_2)-x(r_1)$ and $H_S(r_2)-H_S(r_1)$. Fix $r_1=r$ and let $r_2\downarrow r$.
The spacing ratio tends to $x'(r)/H_S'(r)=F(r)x'(r)$ by $P'=F(P)>0$ and inverse differentiation.
On any compact interior pressure interval set $q=R_x(x(r))=1/x'(r)$. Then
\[
 x'(r)L(q,F(r))=-\log(F(r)x'(r))-1+F(r)x'(r).
\]
The right side is nonnegative by $\log z\le z-1$ applied at $z=F(r)x'(r)>0$.
Change variables $dx=x'(r)\,dr$ on this interval and then approach $p_-,p_+$ at both ends.
Monotone convergence gives
\begin{equation}
 \int_\R L(R_x,F(R))\dx
 =\int_{p_-}^{p_+}\Psi(F(r)x'(r))\,dr,\qquad
 \Psi(z)=z-1-\log z .
 \label{I:eq:3.2}
\end{equation}
When slopes can vanish we use the left definition with $L(0,f)=f$ and $L(q,0)=+\infty$ for $q>0$.
In particular set $L(0,0)=0$. For $f>0$ write $L(q,f)=f[(q/f)\log(q/f)-q/f+1]$ with $0\log0=0$.
Thus throughout the closed quadrant $L$ is nonnegative, vanishing exactly at $q=f$.
If $R$ on an interval of length $\ell$ equals a constant interior level $r$, the left side still charges $\ell F(r)$.
Ordinary inverse derivatives can miss this cost. We therefore retain the spatial expression during minimization.
For piecewise stretches the right side equals $\sum_i(r_{i+1}-r_i)\Psi(z_i)$.
Since $\Psi(z)\to+\infty$ as $z\downarrow0$ or $z\to+\infty$, adjacent nodes on a fixed partition can neither collapse at finite cost nor separate indefinitely at bounded cost.

\subsection{Minimization at fixed time}
We now fix $t$ and minimize over the class $\mathcal A$ of Section~\ref{I:sec:weights}. Each $R\in\mathcal A$ satisfies $\int_\R R_x\,dx=p_+-p_-$. Recall that
\begin{equation}
 {\displaystyle
 \J(t,R)=\int_\R\left[\frac{\eta(U(t,x)|S(R))}{R}
                  +\frac{L(R_x,F(R))}{2s}\right]\dx,\qquad
 \J_*(t)=\inf_{R\in\mathcal A}\J(t,R).}\label{I:eq:3.3}
\end{equation}
Both integrands are nonnegative and we allow the value $+\infty$.
All segments use the same actual solution $U$. First take $R(x)=P(x-\sigma t-b)$ with arbitrary $b\in\R$.
Then $S(R)=U^S(x-\sigma t-b)$, $R_x=F(R)$ and the spacing cost vanishes.
Using $1/R\le1/p_-$ gives $\J(t,R)\le E_1(t,b)/p_-$. Taking the infimum over $b$ yields
\begin{equation}
 0\le\J_*(t)\le p_-^{-1}\inf_b E_1(t,b),\qquad \J_*(0)\le E_0/p_- .\label{I:eq:3.4}
\end{equation}

For a translate $P_y=P(\cdot-y)$ the functional satisfies $p_-\J(t,P_y)=E_{a_S}(t,y-\sigma t)$. Minimization over $y$ would give a single integral relation. We shall use the freedom to vary every interior pressure level to obtain a differential equation.
\Needspace{5\baselineskip}
\begin{lemma}[Minimizers and their variational equation]\label{I:minR}
For every $t$ the minimum of \eqref{I:eq:3.3} is attained. Every minimizer $R$ satisfies $p_-<R<p_+$,
with $R_x$ locally absolutely continuous and everywhere positive. Write
\[
 k=h-h_c,\qquad e=Q(v)+k^2/2,\qquad e_S(r)=Q(V(r))+r^2/(2s^2).
\]
Then almost everywhere
\begin{equation}
 {\displaystyle
 \frac{R_{xx}}{R_x}=F'(R)+\frac{2s}{R^2}\{e_S(R)-e\}.}\label{I:eq:3.5}
\end{equation}

\end{lemma}
\begin{proof}

The full reference class is necessary. Restricting $R$ beforehand to smooth functions with positive slope
does not prevent plateaus in uniform limits of strictly increasing sequences.
Writing endpoint coordinates directly as $R^{-1}(r)$ and differentiating would presume invertibility.
The order constraint dictates the proof. First extract a limit by bounded cost and exclude escape of the whole transition to infinity through the effective velocity term.
Between arbitrary finite points with distinct values, compare the present slope to an everywhere positive one.
This comparison is one-sided along an admissible segment. Only after identifying the slopes can we use ordinary two-sided compactly supported variations.
\par\smallskip\noindent\textit{Compactness and end states.}\enspace
Fix $t$. By \eqref{I:eq:3.4} choose a minimizing sequence $R_j\in\mathcal A$ with $\J(t,R_j)\to\J_*(t)$ and $\sup_j\J(t,R_j)<\infty$.
Set $M=\max_{[p_-,p_+]}F>0$ and let $R_{j,x}$ denote the derivative of $R_j$.
Since $L(q,f)\ge q\log(q/M)-q$ for $0\le f\le M$, for $K>\exp(1)M$ we have
\[
 \sup_j\int_{\{R_{j,x}>K\}}R_{j,x}\dx
 \le\frac{2s\sup_j\J(t,R_j)}{\log(K/M)-1}.
\]
Write the right side as $\omega(K)$, tending to zero as $K\to\infty$. For any Lebesgue measurable set $A$ denote its length by $|A|$.
Splitting according as $R_{j,x}$ exceeds $K$ gives
\[
 \int_A R_{j,x}\dx\le K|A|+\omega(K).
\]
Choosing first $K$ and then $|A|$ gives local uniform integrability of derivatives. Taking $A=[x,y]$ gives a common modulus of continuity.
Also $p_-\le R_j\le p_+$, $\|R_{j,x}\|_{L^1}=p_+-p_-$.
By Arzel`a--Ascoli and Dunford--Pettis weak compactness, take a diagonal subsequence on expanding intervals, still indexed by $j$, with
$R_j\to R$ locally uniformly and $R_{j,x}\rightharpoonup q$ weakly in local $L^1$ on compact intervals.
Testing with interval indicators gives for every pair $x<y$
\[
 R(y)-R(x)=\lim_j\int_x^y R_{j,x}(z)\,dz=\int_x^y q(z)\,dz .
\]
The limit is nondecreasing and locally absolutely continuous. Apply Fatou to entropy. For the spacing term use
\begin{equation}
 L(q,f)=\sup_{\theta\in\R}\{\theta q-(e^\theta-1)f\}.\label{I:eq:3.6}
\end{equation}
For $q,f>0$ the bracket is strictly concave and maximized at $\theta=\log(q/f)$.
If $q=0<f$, take $\theta\to-\infty$ to obtain supremum $f$. If $q>0=f$, take $\theta\to+\infty$.
When both vanish the bracket vanishes identically.
On any bounded interval $I$ fix bounded measurable $\theta(x)$.
Since $F(R_j)\to F(R)$ uniformly and $\theta$ can test weak convergence in $L^1$, we have
\[
 \liminf_j\int_I L(R_{j,x},F(R_j))\dx
 \ge \int_I \big\{\theta R_x-(\exp(\theta)-1)F(R)\big\}\dx .
\]
Enumerate the rationals beginning with zero. Among the first $m$ numbers choose pointwise the first maximizing the braces to obtain such a bounded measurable function.
The corresponding nonnegative integrands increase with $m$ to $L(R_x,F(R))$, so monotone convergence applies even for infinite limit.
In detail, on each $I=[-N,N]$ pointwise convergence of $R_j\to R$ allows Fatou for the entropy term.
Adding the lower bounds for entropy and spacing and using $\liminf a_j+\liminf b_j\le\liminf(a_j+b_j)$
gives
\[
 \int_{-N}^N\left(W(x,R)+\frac{L(R_x,F(R))}{2s}\right)\dx
 \le\liminf_j\J(t,R_j).
\]
The right side is finite and independent of $N$. Letting $N\to\infty$ proves lower semicontinuity on the line and finiteness of both terms.
Since no node was fixed we must verify both end states. Finiteness of the velocity term and $h-h^S\in L^2$
give
\[
 \|R-P\|\le s\|h-h_c+R/s\|+s\|h-h^S\|<\infty .
\]
By monotonicity $R$ has both limits. If either differs from that of $P$, then $|R-P|$ is bounded below away from zero on that tail, a contradiction.
Hence $R\in\mathcal A$ and thus
\[
 \J_*(t)\le\J(t,R)\le\liminf_j\J(t,R_j)=\J_*(t).
\]
This shows how the velocity term controls transition location and prevents loss of end states.

More quantitatively let $H_j=\{x:R_j(x)=r_m\}$. Choose $L_S>0$ so that
$P(-L_S)\le r_m-\varepsilon/4$, $P(L_S)\ge r_m+\varepsilon/4$.
By the velocity term,
\[
 \|R_j-P\|\le s\sqrt{2p_+\,\J(t,R_j)}+s\|h-h^S\| .
\]
If $y_j\in H_j$ and $y_j>L_S$, then on $[L_S,y_j]$ we have $P-R_j\ge\varepsilon/4$,
with a similar left estimate. Hence all points of $H_j$ lie in
$[-L_S-16\varepsilon^{-2}\|R_j-P\|^2,L_S+16\varepsilon^{-2}\|R_j-P\|^2]$.
For any $B>0$ we also have
\[
 \int_{|x|>B} R_{j,x}\dx
 = R_j(-B)-p_-+p_+-R_j(B).
\]
Along this subsequence first let $j\to\infty$, then use the limiting end values to let $B\to\infty$.
No derivative mass escapes to infinity. Together with local uniform integrability this gives weak $L^1$ convergence on the line.

\par\smallskip\noindent\textit{Variations allowing possible plateaus.}\enspace
Recall the identity
\begin{equation}
 \frac{\eta(U|S(r))}{r}
 =\frac{e}{r}+v+\frac{k}{s}+\frac{r}{2s^2}
           -\frac{Q(V(r))}{r}-V(r),\qquad
 \p_r\frac{\eta(U|S(r))}{r}=\frac{e_S(r)-e}{r^2}.\label{I:eq:3.7}
\end{equation}

Differentiating $R_x\log R_x$ directly encounters infinite one-sided slope at $R_x=0$.
On $[a,b]$ first separate another term potentially singular at the endpoints. Expanding yields
\[
 L(R_x,F(R))=R_x\log R_x+F(R)-R_x(1+\log F(R)).
\]
For fixed $R(a),R(b)$ the last integral depends only on these two values. We check this even when $R$ attains an end state.
The sole substitution difficulty is unboundedness of $\log F$ at the endpoints. First truncate.
Since $F$ has simple zeros,
near $p_i$ we have $|\log F(r)|\le C_S+|\log|r-p_i||$, $i=-,+$.
For $0<\ell<1$, $\int_0^\ell|\log z|\,dz=\ell(1-\log\ell)$, so
$\int_{p_-}^{p_+}|\log F(r)|\,dr<\infty$.
More explicitly write $\ell_N=\max\{\log F,-N\}$, setting endpoint values to $-N$.
On $[a,b]$ apply the chain rule to primitives of the continuous functions $\ell_N$ and $|\ell_N|$ to get
\[
 \int_a^b R_x\ell_N(R)\dx=\int_{R(a)}^{R(b)}\ell_N(z)\,dz,\qquad
 \int_a^b R_x|\ell_N(R)|\dx\le\int_{p_-}^{p_+}|\log F(z)|\,dz.
\]
The negative part converges monotonically and the positive part is bounded. At $F(R)=0$ monotonicity and range imply $R_x=0$ almost everywhere,
and we assign zero to the product. This proves the substitution and absolute integrability.
Also $q\log q\ge-\exp(-1)$ with convention $0\log0=0$.
Since the original cost is finite this substitution also gives $R_x\log R_x\in L^1(a,b)$.
Every nondecreasing absolutely continuous competitor sharing endpoints with $R$ gives the same constant, even at infinite slope cost, with no subtraction of infinities.
Replace the reference only inside $[a,b]$. Continuity at both junctions keeps the result in $\mathcal A$.
The finite common tail costs cancel. Multiply the remaining integral by $2s$ and discard terms determined by endpoint values.
Thus $R$ minimizes the following at fixed endpoints,
\begin{equation}
 \int_a^b\{R_x\log R_x+\mathcal V(x,R)\}\dx,\qquad
 \mathcal V(x,r)=F(r)+2s\,\eta(U(t,x)|S(r))/r .\label{I:eq:3.8}
\end{equation}
Splitting only on finite intervals avoids separate convergence issues at infinity.

Take a finite interval $[l,b]$ with $m=R(b)-R(l)>0$.
Throughout, $\mathcal V_r$ denotes partial differentiation in the pressure parameter.
Every admissible competitor is $Z(x)=R(l)+\int_l^x q(y)\,dy$ with $q\ge0$ and $\int_l^b q=m$.
Conversely these two conditions imply $R(l)\le Z\le R(b)$, making every such $Z$ admissible.

To choose a comparison slope linearize the potential at the current $R$. Set
\[
 \omega(x)=\mathcal V_r(x,R(x))=F'(R)+2sW_r(x,R),\qquad
 \Omega(x)=\int_l^x\omega(y)\,dy.
\]
By \eqref{I:eq:3.7}, $|\omega|\le C_S(1+e)$ is integrable on the interval, hence $\Omega$ is absolutely continuous and bounded.
The part of the linear term depending on $Z$ is
\[
 \int_l^b\omega Z\dx=\Omega(b)R(b)-\int_l^b\Omega q\dx .
\]
Thus the linearized problem minimizes only $\int_l^b(q\log q-\Omega q)\dx$.
Among admissible slopes choose
\[
 \rho(x)=c\exp\Omega(x),\qquad
 c=\frac{m}{\int_l^b\exp\Omega(y)\,dy}>0,\qquad
 \widetilde R(x)=R(l)+\int_l^x\rho(y)\,dy .
\]
Here $\rho$ has a finite upper and strictly positive lower bound since $\Omega$ is bounded.
Since $\log\rho-\Omega=\log c$ is constant and $\int_l^b(q-\rho)\dx=0$, we have
\[
 \int_l^b(q\log q-\Omega q)\dx-\int_l^b(\rho\log\rho-\Omega\rho)\dx
 =\int_l^b L(q,\rho)\dx\ge0 .
\]
This uniquely minimizes the linearized problem in the slope. To prove $R_x=\rho$ for the original problem,
keep $R$ outside the interval and compare inside with $(1-\tau)R+\tau\widetilde R$, $0<\tau<1$.
Its slope is a convex combination of admissible slopes, hence nonnegative with integral $m$.
Then $(\log\rho)_x=\mathcal V_r(x,R(x))$. For this fixed $\Omega$, the condition $\int_l^b\rho\,dx=R(b)-R(l)$ uniquely determines $c$. This is a uniqueness statement for the linearized problem only.
Both $\rho$ and $R_x$ have finite logarithmic cost, so the convexity estimate below also gives finite competitor cost.
Subtract the minimum on both sides of the minimality inequality for \eqref{I:eq:3.8}, divide by $\tau$ and bound the quotient above by convexity of $q\log q$.
Specifically, writing $G_0(q)=q\log q$ gives
\[
 \frac{G_0((1-\tau)R_x+\tau\rho)-G_0(R_x)}{\tau}
 \le G_0(\rho)-G_0(R_x).
\]
Write $R_\tau=(1-\tau)R+\tau\widetilde R$. By minimality and the preceding estimate,
\[
 0\le\int_l^b\left\{G_0(\rho)-G_0(R_x)+
      \frac{\mathcal V(x,R_\tau)-\mathcal V(x,R)}{\tau}\right\}\dx.
\]
Only the last term needs a limit. This avoids differentiating at $R_x=0$ the function $G_0$. Letting $\tau\downarrow0$ and using dominated convergence gives
\begin{align*}
 0&\le\int_l^b
 \{\mathcal V_r(x,R)(\widetilde R-R)+\rho\log\rho-R_x\log R_x\}\dx\\
 &=\int_l^b\{-(\log\rho)(\rho-R_x)+\rho\log\rho-R_x\log R_x\}\dx\\
 &=-\int_l^b L(R_x,\rho)\dx\le0 .
\end{align*}
Here $C_S(1+e)|\widetilde R-R|$ dominates the potential difference quotient. The second line uses absolute continuity of $\log\rho$ and the endpoint condition $\widetilde R=R$.
The third adds $R_x-\rho$ with zero integral since both integrals equal $R(b)-R(l)$.
Thus the nonnegative function $L(R_x,\rho)$ integrates to zero. The equality case gives $R_x=\rho$ almost everywhere.
Every compact interval lies inside a larger interval with distinct endpoint values since the far-field limits differ.
Local representatives coincide everywhere inside overlaps by continuity and almost everywhere agreement.
Thus the local functions $\rho$ patch into an everywhere positive locally absolutely continuous function.
Specifically on each interval, by $R(x)-R(l)=\int_l^x\rho(y)\,dy$ and continuity of $\rho$,
$R$ is differentiable at every interior point with classical derivative $\rho$. The strictly positive lower bound for $\rho$ on this interval
permits the absolutely continuous chain rule for $\log R_x$, giving almost everywhere
\[
 \frac{R_{xx}}{R_x}=(\log\rho)_x
  =F'(R)+2s\,W_r(x,R)
  =F'(R)+\frac{2s}{R^2}(e_S(R)-e).
\]
This proves \eqref{I:eq:3.5}. Strict increase and the given limits prevent $R$ from attaining endpoint values at finite points.
The positive lower slope bound may depend on the interval and solution.
Global integrations by parts use only upper slope and total variation bounds, never a uniform positive lower bound at infinity. \end{proof}

The preceding argument uses strict convexity in the slope for a linearized problem. We do not require uniqueness for the original minimization problem.

\par\smallskip\noindent\textit{Global bounds.}\enspace
Equation \eqref{I:eq:3.5} also gives estimates uniform in time and over all minimizers,
\begin{equation}
 \|R_x\|_\infty+\|R_x\|+\|R_{xx}\|_{L^1}\le C_S,\qquad
 R_x(\pm\infty)=0 .\label{I:eq:3.9}
\end{equation}
Let
\[
 K_S^0=\max_{p_-\le z\le p_+}\left(|F'(z)|+2s\,e_S(z)/z^2\right).
\]
Since the actual energy satisfies $e\ge0$, formula \eqref{I:eq:3.5} gives $(\log R_x)_x\le K_S^0$.
Integrate this one-sided differential inequality from $z\in[x-1,x]$ to $x$ and exponentiate to obtain
$R_x(x)\le\exp(K_S^0)R_x(z)$. Integrating in $z$ leaves the left side unchanged, hence
\[
 R_x(x)\le e^{K_S^0}\int_{x-1}^x R_x(z)\,dz
 \le e^{K_S^0}(p_+-p_-),\qquad
 \|R_x\|^2\le (p_+-p_-)\|R_x\|_\infty .
\]
No upper bound on actual energy enters, so the same constant works for large perturbations.
Write $z_+=\max\{z,0\}$ and $z_-=\max\{-z,0\}$ for positive and negative parts of real numbers.
The same one-sided estimate gives $(R_{xx})_+\le C_SR_x$. On $[-n,n]$,
\[
 \int_{-n}^n|R_{xx}|\dx
 =2\int_{-n}^n(R_{xx})_+\dx+R_x(-n)-R_x(n)\le C_S .
\]
Let $n\to\infty$ to obtain $R_{xx}\in L^1$. Hence $R_x$ has limits at both ends, necessarily zero by integrability.
Section~\ref{I:dissipation} uses this limit for boundary terms in integration by parts.

The variational equation also clarifies the difference between varying a single position and varying the pressure levels independently.
Multiplying \eqref{I:eq:3.5} by $R_x$ yields
\[
 \p_x\big(R_x-F(R)\big)=2sR_x W_r(x,R).
\]
The right side is globally integrable. Indeed $e\le C_T(1+|h-h^S|^2)$, while $R_x$ is integrable and bounded.
By \eqref{I:eq:3.9} and $F(p_\pm)=0$, every $a<b$ satisfies
\[
 2s\int_a^b R_x W_r(x,R)\dx
   =[R_x-F(R)]_a^b,\qquad
 \int_\R R_x W_r(x,R)\dx=0 .
\]
The latter retains only the scalar condition for common translation.
For instance on the restricted family $P_y=P(\cdot-y)$ the spacing cost vanishes and differentiation in $y$ gives
\[
 \frac{d}{dy}\J(t,P_y)=-\int_\R P_y'W_r(x,P_y)\dx .
\]
Differentiation follows from exponential decay of $P'$ and the preceding control of $W_r$.
Even at a stationary point in $y$ we know only that this integral vanishes.
Minimizing over all $R$ gives identities involving endpoint slopes on every finite interval.

\section{Variational contraction and the equality case}\label{I:dissipation}

We first differentiate $\J(t,R)$ with $R$ fixed in the original coordinates. We then use the minimizing property at time $t$ to compute $\J_*'(t)$. In particular we need no differentiable selection of the minimizer.

Section~\ref{I:minimum} used only positive volume bounds and $U-U^S\in L^2$ at each time.
Here we begin using $\pi_x\in L^2_tL^2_x$, hence
\[
 v-v^S\in L^2_tH^1_x,\qquad
 v_t=\p_x(u-u^S)+(u^S)'\in L^2_tH^{-1}_x,\qquad
 h_t=-\pi_x\in L^2_tL^2_x .
\]
These derivatives are in original coordinates. The first term follows from $v_x=-\pi_x/d(v)$,
the second from $u-u^S=h-h^S-(\pi-P)_x$. Thus the velocity contribution can be differentiated in $L^2$,
while the volume term requires a dual chain rule. Time difference quotients then require Lebesgue points of just two solution-dependent functions
to cover all minimizers simultaneously. Second spatial derivatives for square completion come from $R$. We never require $h_x$ to exist in $L^2$.

\subsection{The time derivative for a fixed reference}\label{I:fixedchain}
Here $C_T$ denotes constants allowed to depend on the solution and $T$, used only for integrability and passage to limits.
Fix at $t_0\in[0,T]$ any minimizer $R$. Throughout this subsection use this $R$ at every time. In particular spacing cost is constant.
Since $R-P\in L^2$ and $V$ is Lipschitz on the closed pressure interval,
\[
 \|U^S-S(R)\|\le C_S\|P-R\|.
\]
Thus $U(t)-S(R)$ belongs to $C_tL^2$. On the convex hull of the compact positive solution and reference volume ranges, $Q''$ is bounded,
so $\J(t,R)$ is finite for every $t$. The separate integral $\int Q(v)\dx$ generally diverges, preventing time differences of separated global integrals.
Write $\Delta p=p_+-p_-=\varepsilon$. We show $\J(\cdot,R)$ is absolutely continuous with
\begin{equation}
 \frac d{dt}\J(t,R)=
 -\int\frac{\pi_x^2}{R}\dx
 +\int\frac{R_x}{R^2}(\pi\pi_x-\pi k)\dx-\frac{\Delta p}{s}
 \quad\text{a.e.}
 \label{I:eq:4.1}
\end{equation}

\par\smallskip\noindent\textit{Local flux form.}\enspace
First identify the flux for smooth solutions, still using $W(x,r)$ for the time-dependent weighted relative entropy density.
The reference is stationary in original coordinates, so at fixed $R$ only $v,h$ undergo time differentiation.
By $v_t=(k-\pi_x)_x$ and $h_t=-\pi_x$,
\begin{align*}
 \p_t W(x,R)
 &=\left(1-\frac{\pi}{R}\right)\p_x(k-\pi_x)
     -\left(\frac{k}{R}+\frac1s\right)\pi_x\\
 &=\p_x\left[\left(1-\frac{\pi}{R}\right)(k-\pi_x)-\frac{\pi}{s}\right]
    +\left(\frac{\pi_x}{R}-\frac{\pi R_x}{R^2}\right)(k-\pi_x)
    -\frac{k}{R}\pi_x .
\end{align*}
Eliminating $k\pi_x/R$ in the last two terms gives
\begin{align*}
 \p_t W(x,R)+\p_x\mathcal F_R
   &=-\frac{\pi_x^2}{R}+\frac{R_x}{R^2}(\pi\pi_x-\pi k),\\
 \mathcal F_R
   &=\left(\frac{\pi}{R}-1\right)(u-h_c)+\frac{\pi}{s}.
\end{align*}
Spacing density depends only on $R$, so adding to $W$ on the left the term $L(R_x,F(R))/(2s)$ preserves this flux.
Under classical far-field limits for the solution and derivatives, $\mathcal F_R(\pm\infty)=p_\pm/s$.
Thus the constant in \eqref{I:eq:4.1} comes from the flux difference between the two ends.
Definition~\ref{I:class} does not give pointwise limits for $u$, so we derive the global identity by duality below.

\par\smallskip\noindent\textit{Chain rule in time.}\enspace
Definition~\ref{I:class} implies
\begin{align*}
 &v-v^S\in C_t L^2\cap L^2_t H^1,\qquad v_t\in L^2_t H^{-1},\\
 &h-h^S\in C_t L^2,\qquad h_t\in L^2_t L^2,\qquad
 u-h^S=h-h^S-\pi_x\in L^2_tL^2 .
\end{align*}
Here $H^{-1}$ denotes the dual of $H^1(\R)$, with pairing $\langle\cdot,\cdot\rangle_{H^{-1},H^1}$.
In the first line $v_x=-\pi_x/d(v)$ follows by the local Sobolev chain rule for $v=V(\pi)$ and the solution bounds give $v_x\in L^2_tL^2_x$.
Mass conservation yields $v_t=\p_x(u-h^S)+(h^S)'$. For $\varphi\in H^1(\R)$,
\[
 \langle v_t,\varphi\rangle_{H^{-1},H^1}
 =-\int (u-h^S)\varphi_x\dx+\int (h^S)'\varphi\dx .
\]
The right side is controlled by $(\|u-h^S\|+\|(h^S)'\|)\|\varphi\|_{H^1}$, so $v_t\in L^2_t H^{-1}$.
Next differentiate $\eta(U|S(R))/R$ with respect to $v,h$ and denote the two factors by $a_1,a_2$.
By $Q'(v)=-\pi$, $Q'(V(R))=-R$ we obtain
\[
 a_1=1-\pi/R,\qquad a_2=k/R+1/s.
\]
From
\[
 a_1=\frac{R-P}{R}-\frac{\pi-P}{R},\qquad
 a_2=\frac{h-h^S}{R}+\frac{R-P}{sR},\qquad
 \p_x a_1=-\frac{\pi_x}{R}+\frac{\pi R_x}{R^2},
\]
we have $a_1\in L^2_tH^1$, $a_2\in C_tL^2$. On any $0\le t_1<t_2\le T$ we claim
\[
 \J(t_2,R)-\J(t_1,R)
 =\int_{t_1}^{t_2}
 \left\{\langle v_t,a_1\rangle_{H^{-1},H^1}
       +\int a_2 h_t\dx\right\}dt .
\]

The two pairings use different spaces. For almost every $t$,
\[
 \begin{aligned}
 \|a_1\|&\le p_-^{-1}\big(\|R-P\|+\|\pi-P\|\big),\\
 \|\p_xa_1\|&\le p_-^{-1}\|\pi_x\|+
             p_-^{-2}\|\pi\|_\infty\|R_x\|,\\
 \|a_2\|&\le p_-^{-1}\big(\|h-h^S\|+s^{-1}\|R-P\|\big).
 \end{aligned}
\]
so the right side is absolutely integrable in time. The spatial derivative of $a_1$ uses only first derivatives of pressure and reference.
For $a_2$ only its spatial square norm is needed. Thus we work directly under Definition~\ref{I:class}
without approximating the given distributional solution by regular solutions.

The velocity part is direct. Put $H_R=h_c-R/s$. Then $h-H_R\in W^{1,2}(0,T;L^2)$,
also after multiplication by the fixed $R^{-1/2}$. The Hilbert space chain rule for $\|(h-H_R)/\sqrt R\|^2/2$ gives $\int a_2 h_t\dx$.
The volume term needs a chain rule in the dual of $H^{-1},H^1$. Take an interior time interval $[a,b]\subset(0,T)$,
where $a,b$ denotes endpoints only. Take $\rho\in C_c^\infty(-1,1)$, $\rho\ge0$, $\int\rho=1$.
For $0<\epsilon<\min(a,T-b)$ convolve with $\rho_\epsilon(r)=\epsilon^{-1}\rho(r/\epsilon)$ in time only,
\[
 v^\epsilon(t,x)=v^S(x)+\int_{-\epsilon}^{\epsilon}\rho_\epsilon(r)
          \big(v(t-r,x)-v^S(x)\big)\,dr,\qquad a\le t\le b,
\]
where $\epsilon$ denotes the vanishing convolution scale and $\varepsilon$ the fixed shock strength. A nonnegative kernel of unit integral preserves the volume bounds.
Write $\mathcal Q_R(z)=\int Q(z|V(R))/R\dx$. For values in the same compact positive interval differing from $V(R)$ by functions in $L^2$, say $z_1,z_2$, Taylor's formula gives
\[
 \left|\mathcal Q_R(z_2)-\mathcal Q_R(z_1)
 -\int\left(1-\frac{p(z_1)}{R}\right)(z_2-z_1)\dx\right|
 \le C_T\|z_2-z_1\|^2 .
\]
Indeed the pointwise remainder is $Q(z_2|z_1)/R$, with constant the maximum of $Q''$ on this interval times $1/(2p_-)$.
Write $\Delta t$ for a time increment. Take $z_1=v^\epsilon(t)$, $z_2=v^\epsilon(t+\Delta t)$.
At fixed $\epsilon$ the function $v^\epsilon-v^S$ is smooth with values in $L^2$, so the right side is bounded by a constant depending on $\epsilon$ times $|\Delta t|^2$.
Divide by ${\Delta t}$, let ${\Delta t}\to0$ and integrate in time to get
\[
 \mathcal Q_R(v^\epsilon(b))-\mathcal Q_R(v^\epsilon(a))
 =\int_a^b\left\langle v_t^\epsilon,1-\frac{p(v^\epsilon)}R\right\rangle dt .
\]
The pairing may first be interpreted as an integral in $L^2$, then passed to the limit in the dual of $H^{-1},H^1$.
On $[a,b]$, uniform continuity of $v-v^S$ with values in $L^2$ gives $v^\epsilon-v\to0$ in $C_tL^2$.
For the other two convolution limits take for $f=v-v^S$ the space $B=H^1$ and for $f=v_t$ the space $B=H^{-1}$.
In either case $f\in L^2(0,T;B)$. Extend $f$ by zero on the time line for translation estimates. By the integral triangle inequality,
\[
 \|\rho_\epsilon*f-f\|_{L^2(a,b;B)}
 \le \sup_{|r|\le\epsilon}\|f(\cdot-r)-f\|_{L^2(\R;B)}\longrightarrow0 .
\]
Translation continuity holds first for compactly supported continuous functions valued in $B$ and then by density in $L^2(\R;B)$.
On $[a,b]$ convolution takes values only from $(0,T)$, so distributional time differentiation commutes with convolution there.
Thus $v^\epsilon-v\to0$ in $L^2_tH^1$ and $v_t^\epsilon\to v_t$ in $L^2_tH^{-1}$,
with time interval $[a,b]$.
Since $v^\epsilon$ stays in the same compact positive interval, $p',p''$ is bounded on its range.
For spatial derivatives use
\[
 \p_x\big(p(v^\epsilon)-p(v)\big)
 =p'(v^\epsilon)(v^\epsilon_x-v_x)+[p'(v^\epsilon)-p'(v)]v_x .
\]
The first term tends directly to zero, the second by dominated convergence along an almost everywhere convergent subsequence, both in space-time $L^2$.
Together with $R_x\in L^\infty$ this yields $1-p(v^\epsilon)/R\to a_1$ in $L^2_tH^1$.

Specifically, the additional denominator term satisfies
\[
 \left\|\frac{R_x}{R^2}(p(v^\epsilon)-p(v))\right\|_{L^2_tL^2_x}
 \le C_S\|p(v^\epsilon)-p(v)\|_{L^2_tL^2_x}
 \le C_T\|v^\epsilon-v\|_{L^2_tL^2_x}
\]
(all norms restricted to $[a,b]$). For the term involving $v_x$ above,
every null sequence of scales admits a subsequence with $v^\epsilon\to v$ almost everywhere,
and the product squared is dominated by $4\sup|p'|^2\,|v_x|^2$. Thus norm convergence holds for all scales.
Time derivative regularization likewise uses only interior intervals. For instance at fixed $\varphi\in H^1$
distributional differentiation gives
\[
 \langle v_t^\epsilon(t),\varphi\rangle
 =\int_{-\epsilon}^{\epsilon}\rho_\epsilon(r)
                \langle v_t(t-r),\varphi\rangle\,dr .
\]
Thus convolution approximation in $L^2_tH^{-1}$ avoids possible jumps from endpoint extension.
The integrals on the left of the regularized identity converge since on the given volume range
\[
 |Q(z_1|w)-Q(z_2|w)|
 \le C_T |z_1-z_2|\big(|z_1-w|+|z_2-w|\big),\qquad w=V(R).
\]
Here $v-V(R)\in C_t L^2$. The time integral of the difference of right-hand pairings is controlled by
\begin{align*}
 &\|v_t^\epsilon-v_t\|_{L^2_tH^{-1}}\|1-p(v^\epsilon)/R\|_{L^2_tH^1}\\
 &\hspace{3em}+\|v_t\|_{L^2_tH^{-1}}\|(p(v^\epsilon)-p(v))/R\|_{L^2_tH^1}
\end{align*}
which tends to zero on $[a,b]$. Having removed convolution, use continuity on the left and integrability on the entire $(0,T)$ on the right
to let $a\downarrow0$ or $b\uparrow T$. This proves the asserted chain rule and absolute continuity at fixed reference.

\par\smallskip\noindent\textit{Flux at both ends.}\enspace
Substitute $v_t=u_x$ and $h_t=-\pi_x$. Neither $u$ nor $\pi_x$ may separately be assumed absolutely integrable on the line.
Temporarily denote the relative pressure ratio deviation by $b=\pi/R-1=-a_1$. For almost every time $b\in H^1$ with a continuous representative vanishing at both ends.
We use the one-dimensional fact that for the continuous representative of $f\in H^1(\R)$,
\[
 |f(x)|^2\le 2\|f\|_{L^2(x,\infty)}\|f'\|_{L^2(x,\infty)} .
\]
Choose $x_n\to+\infty$ with $f(x_n)\to0$, possible since $f\in L^2$. Integrate $(f^2)'$ from $x$ to $x_n$ and pass to the limit. The left tail is treated in the same way. Applying this bound to $b$ and $\pi-P$ gives $b(\pm\infty)=0$ and $\pi(\pm\infty)=p_\pm$.
Thus
\[
 \langle u_x,a_1\rangle
 =\int (u-h^S)b_x\dx-\int (h^S)'b\dx
 =\lim_{N\to\infty}\int_{-N}^N (u-h_c)b_x\dx .
\]
For the last equality write $u-h_c$ as $(u-h^S)+(h^S-h_c)$.
The first term times $b_x$ belongs to $L^1$. For the second,
\[
 \int_{-N}^N(h^S-h_c)b_x\dx
 =[(h^S-h_c)b]_{-N}^N-\int_{-N}^N(h^S)'b\dx ,
\]
where $[f]_{-N}^N=f(N)-f(-N)$. The boundary contribution vanishes since $h^S-h_c$ is bounded and $b$ vanishes at both ends. Only the smooth background was integrated by parts.
Combining both terms on a finite interval gives
\begin{align*}
 (u-h_c)b_x-a_2\pi_x
 &= (k-\pi_x)\left(\frac{\pi_x}{R}-\frac{\pi R_x}{R^2}\right)
        -\left(\frac{k}{R}+\frac1s\right)\pi_x\\
 &= -\frac{\pi_x^2}{R}
       +\frac{R_x}{R^2}(\pi\pi_x-\pi k)-\frac{\pi_x}{s}.
\end{align*}
The first three products are integrable on the line. For the term involving $k$ use $k=h-h^S-P/s$ and $R_x\in L^1\cap L^2$.
The last integral equals $-(\pi(N)-\pi(-N))/s$ and by $\pi-P\in H^1$ tends to $-\Delta p/s$.
First combine terms at each such time before taking the spatial limit, then integrate in time.
To verify integrability use the essential bound on $\pi$ and \eqref{I:eq:3.9} to get
\begin{align*}
 \int |R_x\pi\pi_x|\dx&\le C_T\|R_x\|\|\pi_x\|,\\
 \int |R_x\pi k|\dx&\le C_T\big(\|R_x\|\|h-h^S\|+\|R_x\|_{L^1}\big).
\end{align*}
Thus after the spatial limit the right side belongs to $L^1(0,T)$. The chain rule gives the integral form of \eqref{I:eq:4.1} for every pair of time endpoints.
In particular the sign of the integrated first pressure derivative must be retained for $-\Delta p/s$ to enter the cancellation below.

In particular, no boundary trace of the velocity at infinity is required. The estimates hold for any fixed minimizing reference, including those chosen at the endpoints of the time interval.
Thus for a fixed minimizer and arbitrary time endpoints,
\[
 \J(t_2,R)-\J(t_1,R)=\int_{t_1}^{t_2}B(r,R)\,dr,
\]
where $B$ is the right side of \eqref{I:eq:4.1}, rewritten below for time difference quotients.

\subsection{Time derivative of the minimum}
\Needspace{5\baselineskip}
\begin{lemma}[Absolute continuity and pointwise differentiation of the minimum]\label{I:envelope}
$\J_*$ is absolutely continuous on compact time intervals. For almost every $t$ and every current minimizer $R$,
$\J_*'(t)$ equals the right side of \eqref{I:eq:4.1}.

\end{lemma}
\begin{proof}
In \eqref{I:eq:4.1} we have $\pi\pi_x-\pi k=-\pi(u-h_c)$.
Along the exact wave $\pi(u-h_c)$ tends at the ends to the respective values $-p_\pm^2/s$.
To separate integrable differences from fixed far fields, take $g_0(x)=-p_-^2/s$ for $x<0$ and $g_0(x)=-p_+^2/s$ for $x\ge0$.
Write $g$ for the function after subtracting this step and $B(t,R)$ for the right side at fixed $R$ in \eqref{I:eq:4.1}.
\[
 g(t,x)=\pi(u-h_c)-g_0,\qquad
 B(t,R)=-\int\frac{\pi_x^2}{R}\dx
 -\int\frac{R_x}{R^2}(g+g_0)\dx-\frac{\Delta p}{s}.
\]
We have $\pi_x^2\in L^1_t L^1_x$ and $g\in L^2_t L^2_x$.
Indeed for the latter write
\[
 g=\pi(h-h^S-\pi_x)-(\pi-P)P/s-P^2/s-g_0.
\]
The first term uses boundedness of $\pi$, the second uses $\pi-P\in C_tL^2$ and the last two together are controlled by exponential profile tails.
By \eqref{I:eq:3.9} every frozen minimizer satisfies
\[
 \|1/R\|_\infty\le 1/p_-,\qquad
 \|R_x/R^2\|_{L^1}+\|R_x/R^2\|\le C_S.
\]
Pairing the $g$ term in $L^2$ and using the uniform bound on the $g_0$ term gives
\[
 |B(t,R)|\le C_T\left(1+\|\pi_x(t)\|^2+\|g(t)\|\right)=:b_T(t)\in L^1(0,T).
\]
For $t_1<t_2$ compare first with a frozen minimizer at $t_1$ and then at $t_2$.
Writing the respective minimizers as $R_1,R_2$ gives
\begin{align*}
 \int_{t_1}^{t_2}B(t,R_2)\,dt
 &=\J(t_2,R_2)-\J(t_1,R_2)\\
 &\le\J_*(t_2)-\J_*(t_1)\\
 &\le\J(t_2,R_1)-\J(t_1,R_1)
 =\int_{t_1}^{t_2} B(t,R_1)\,dt .
\end{align*}
In particular
\[
 -\int_{t_1}^{t_2}b_T\le\J_*(t_2)-\J_*(t_1)\le\int_{t_1}^{t_2}b_T .
\]
Summing over finitely many disjoint time intervals bounds the sum of absolute increments by the integral of $b_T$ over their union.
This vanishes with total length. Thus $\J_*$ itself is absolutely continuous including the value prescribed by minimization at $0,T$.

Choose for $\J_*$ a differentiability time $t$ also a Lebesgue point of $\pi_x^2$ and $g$ as functions valued respectively in $L^1_x$ and $L^2_x$,
with $\pi-P\in H^1$. The required Lebesgue point property is
\[
 \lim_{\ell\downarrow0}\frac1{2\ell}\int_{t-\ell}^{t+\ell}
 \big(\|\pi_x^2(r)-\pi_x^2(t)\|_{L^1}+\|g(r)-g(t)\|\big)\,dr=0.
\]
To verify this almost everywhere write either function as $f$ with target space $H$.
By separability of $L^1_x,L^2_x$ take in $H$ a countable dense set $\{z_j\}$.
For all real functions $\|f(\cdot)-z_j\|_H$ take a common Lebesgue point $t$.
The triangle inequality bounds the local average upper limit of $\|f(r)-f(t)\|_H$ by $2\|f(t)-z_j\|_H$.
Let $z_j$ approach $f(t)$ along a subsequence. These requirements specify a full-measure set independent of $R$.
Precisely, by \eqref{I:eq:3.9} and $R\ge p_-$,
\[
 |B(r,R)-B(t,R)|\le C_T\big(
  \|\pi_x^2(r)-\pi_x^2(t)\|_{L^1}+\|g(r)-g(t)\|\big).
\]
The right side averages to zero on either side of $t$, simultaneously for all frozen references.
If $\mathcal R_T$ denotes all references minimizing at some time in $[0,T]$, more explicitly
\[
 \sup_{Z\in\mathcal R_T}
 \left|\int_t^{t+\ell} \big(B(r,Z)-B(t,Z)\big)\,dr\right|=o(|\ell|).
\]
The supremum is outside time integration. Using a common scalar integrable bound first for each $Z$ avoids measurability of uncountable suprema.
This also shows that if the minimizer frozen at $t+\ell$ is $Z_\ell$,
\[
 \J_*(t+\ell)-\J_*(t)
 \ge\J(t+\ell,Z_\ell)-\J(t,Z_\ell)=\ell B(t,Z_\ell)+o(|\ell|).
\]
We need no unique limit of $Z_\ell$. Instead freeze a single minimizer at $t$ and use positive and negative difference quotients.
This matters since uncountably many full-measure sets for individual $R$ need not have full-measure intersection.
By the integral form of \eqref{I:eq:4.1}, for every current minimizer $R$,
freezing $R$ makes $\J(\cdot,R)$ differentiable at $t$ with derivative $B(t,R)$.
Indeed for ${\Delta t}\ne0$ and $t+{\Delta t}\in[0,T]$ the error
\[
 \left|\frac{\J(t+{\Delta t},R)-\J(t,R)}{{\Delta t}}-B(t,R)\right|
 \le\frac{1}{|{\Delta t}|}\int_{\min(t,t+{\Delta t})}^{\max(t,t+{\Delta t})}
 |B(r,R)-B(t,R)|\,dr
\]
vanishes uniformly as ${\Delta t}\to0$. Also $\J(t,R)=\J_*(t)$, $\J(t+{\Delta t},R)\ge\J_*(t+{\Delta t})$.
Write $D_\tau f(t)=(f(t+\tau)-f(t))/\tau$ for difference quotients. The opposite denominator signs give respectively by minimality
\[
 D_\tau\J_*(t)\le D_\tau\J(\cdot,R)(t)\quad(\tau>0),\qquad
 D_\tau\J_*(t)\ge D_\tau\J(\cdot,R)(t)\quad(\tau<0).
\]
Let $\tau$ approach zero from both sides. Both left sides tend to $\J_*'(t)$ and both right sides to $B(t,R)$.
This proves equality. As the choice of $t$ involved no particular minimizer, for two minimizers $R_1,R_2$
we also obtain $B(t,R_1)=B(t,R_2)$ without choosing time-dependent representatives for $R$. \end{proof}

Henceforth fix the common full-measure set from Lemma~\ref{I:envelope}, denoted by $\mathcal T\subset(0,T)$.
We may also require at each $t\in\mathcal T$ the spatial functions determined by the prescribed continuous time representatives,
with $\pi_x(t)$ the spatial weak derivative of $\pi(t)$. All pointwise derivative identities involving minimizers below are stated on $\mathcal T$.
\subsection{Exact dissipation}
Fix $t\in\mathcal T$ and a current minimizer $R$. By Lemma~\ref{I:envelope}
we need only rewrite the frozen derivative in \eqref{I:eq:4.1}. First we explain the power in the convex function below.
Completing the pressure gradient square leaves $\pi^2R_{xx}$. By \eqref{I:eq:3.5} the internal energy contribution contains
$\pi^2Q(v)$. Since $v=\pi^{-1/\gamma}$,
\[
 \pi^2Q(v)=\frac{\pi^{2+(\gamma-1)/\gamma}}{\gamma-1}
          =\frac{(\pi^2)^{1+(\gamma-1)/(2\gamma)}}{\gamma-1},
\]
viewing $\pi^2$ as a scalar variable $y$ suggests defining
\[
 B_\gamma(y)=\frac{y^{1+(\gamma-1)/(2\gamma)}}{\gamma-1},\qquad y>0 .
\]
This is strictly convex with $B_\gamma(\pi^2)=\pi^2Q(v)$. The relative quantity
$B_\gamma(y|z)=B_\gamma(y)-B_\gamma(z)-B_\gamma'(z)(y-z)$ follows the convention of Section~\ref{I:main}.
Write $\D(t,R)$ for dissipation computed with the current minimizer. Its terms measure spatial variation of the pressure ratio and deviation of the state.

\Needspace{5\baselineskip}
\begin{proposition}[Exact dissipation identity]\label{I:dissI}
At each time in the common full-measure set of Lemma~\ref{I:envelope}, every minimizing reference $R$ satisfies
\begin{align}
 \J_*'(t)&=-\D(t,R),\notag\\
 \D(t,R)&=\int\frac1R\left(\pi_x-\frac{R_x}{R}\pi\right)^2\dx\notag\\
 &+\int\frac{s R_x}{R^4}
 \left\{\frac12\left(\pi k+\frac{R^2}{s}\right)^2+
 B_\gamma(\pi^2|R^2)\right\}\dx\ge0 .\label{I:eq:4.2}
\end{align}

\end{proposition}
\begin{proof}
By $\pi_x-R_x\pi/R=R(\pi/R)_x$ the first squared integral is exactly $\int R|(\pi/R)_x|^2\dx$.
Start with the two pressure derivative terms in \eqref{I:eq:4.1}. Complete the square and integrate the remainder by parts to find
\begin{equation}
 \int\left(-\frac{\pi_x^2}R+\frac{R_x\pi\pi_x}{R^2}\right)\dx
 =-\int\frac1R\left(\pi_x-\frac{R_x}R\pi\right)^2\dx
 +\int\frac{R_{xx}\pi^2}{2R^2}\dx .\label{I:eq:4.3}
\end{equation}
To justify this integration first use the product rule on $[-N,N]$,
\[
 \p_x\left(\frac{R_x\pi^2}{2R^2}\right)
 =\frac{R_{xx}\pi^2}{2R^2}
   +\frac{R_x\pi\pi_x}{R^2}-\frac{R_x^2\pi^2}{R^3}.
\]
Both sides are integrable globally. Indeed at the chosen time $\pi-P\in H^1$, hence $\pi$ is bounded,
$\pi_x\in L^2$ and $\pi$ is locally absolutely continuous. By \eqref{I:eq:3.9}, $R_{xx}\in L^1$, $R_x\in L^2$.
As $N\to\infty$ the integral of the left side over $[-N,N]$ tends to zero because
$R_x(\pm\infty)=0$ and $\pi/R$ is bounded. Moving the last two right-hand terms to the left
and adding the extracted negative square gives \eqref{I:eq:4.3}.

Write $\theta=(\gamma-1)/(2\gamma)>0$. We have
\[
 B_\gamma''(y)=\frac{\theta(1+\theta)}{\gamma-1}y^{\theta-1}>0,\qquad
 Q(V(R))=\frac{R^{2\theta}}{\gamma-1},\qquad d(V(R))=\gamma R^{1+1/\gamma}.
\]
In particular $\theta R^{2\theta}/(\gamma-1)=R^2/(2d(V(R)))$, so
\[
 B_\gamma'(R^2)=Q(V(R))+\frac{R^2}{2d(V(R))}
 =e_S(R)+\frac{R^2}{2s}F'(R),
\]
where the second step substitutes \eqref{I:eq:3.1} and the term in $e_S$ equal to $R^2/(2s^2)$ cancels the constant in $F'$.
Substitute \eqref{I:eq:3.5} into the last term of \eqref{I:eq:4.3}. Almost everywhere
\[
 \frac{R_{xx}\pi^2}{2R^2}
 =\frac{sR_x}{R^4}\pi^2
 \left\{\frac{R^2}{2s}F'(R)+e_S(R)-Q(v)-\frac{k^2}2\right\}.
\]
Combine with $-R_x\pi k/R^2$, use $B_\gamma(\pi^2)=\pi^2Q(v)$ and factor out $sR_x/R^4$ to leave
\[
 B_\gamma'(R^2)\pi^2-B_\gamma(\pi^2)
 -\frac12\pi^2 k^2-\pi kR^2/s .
\]

We may now check backwards the power of $B_\gamma$ in the algebra. To make $-\pi^2 Q(v)$ precisely the negative of a
univariate convex function, setting $y=\pi^2$ requires
$B_\gamma(y)=yQ(y^{-1/(2\gamma)})$.
Adding an affine function preserves the relative remainder, so $B_\gamma(y|R^2)$ is unchanged.
The tangent point is determined by combining $F'$ and $Q(V(R))$. This explains simultaneous vanishing of the velocity square and pressure remainder.

To identify endpoint contributions after completing squares use respectively
\begin{align*}
 -\frac12\pi^2 k^2-\pi kR^2/s
 &=-\frac12(\pi k+R^2/s)^2+R^4/(2s^2),\\
 B_\gamma'(R^2)\pi^2-B_\gamma(\pi^2)
 &=-B_\gamma(\pi^2|R^2)+R^2B_\gamma'(R^2)-B_\gamma(R^2).
\end{align*}
Restoring coefficients gives almost everywhere
\begin{align*}
 \frac{R_{xx}\pi^2}{2R^2}-\frac{R_x\pi k}{R^2}
 ={}&-\frac{s R_x}{R^4}
 \left\{\frac12(\pi k+R^2/s)^2+B_\gamma(\pi^2|R^2)\right\}\\
 &+R_x\left(\frac1s+\frac12 F'(R)\right).
\end{align*}
With $R$ fixed, the square depends on the product $\pi k$, whereas the relative remainder for $B_\gamma$ depends on $\pi$ alone.
With only the velocity square, $\pi k=-R^2/s$ still allows an entire family of equality states.
Strict convexity of the second remainder also forces $\pi=R$, the additional information needed to identify zero dissipation.
For the last line note first
\[
 R^2B_\gamma'(R^2)-B_\gamma(R^2)=\frac{R^4}{2d(V(R))}.
\]
Combining this with $R^4/(2s^2)$ from the velocity square and restoring coefficients gives
\[
 \frac{sR_x}{R^4}\left(\frac{R^4}{2d(V(R))}+\frac{R^4}{2s^2}\right)
 =R_x\left(\frac1{2s}+\frac{s}{2d(V(R))}\right)
 =\p_x\left(\frac R s+\frac12 F(R)\right).
\]
All terms are integrable at the chosen time. For instance $\pi$ and $Q(v)$ are bounded and
\[
 \int R_x k^2\dx\le2\|R_x\|_\infty\|h-h^S\|^2
       +\frac{2p_+^2}{s^2}\int R_x\dx<\infty .
\]
Thus we can integrate on the line. Substitution back into \eqref{I:eq:4.1} gives equivalently
\[
 \J_*'(t)+\D(t,R)
 =-\frac{\Delta p}{s}
 +\left[\frac{R}{s}+\frac12 F(R)\right]_{-\infty}^{+\infty}
 =\frac{F(p_+)-F(p_-)}2=0 .
\]
The first step uses both pressure fluxes and the last uses $F(p_\pm)=0$ from the end-state relations.
By $R_x>0$ and convexity of $B_\gamma$ both dissipation terms are nonnegative. \end{proof}

\subsection{Dissipation rate and equality cases}\label{I:rigidity}
At times satisfying \eqref{I:eq:4.2}, if $\D=0$ then since $R_x>0$ every nonnegative term of the second integral must vanish almost everywhere.
Strict convexity implies $\pi^2=R^2$, positivity gives $\pi=R$ and then $\pi k=-R^2/s$ yields $k=-R/s$.
Substituting $e=e_S(R)$ into \eqref{I:eq:3.5} gives $(R_x-F(R))_x=0$.
Indeed $R_x-F(R)$ is locally absolutely continuous with zero derivative almost everywhere, hence constant on the line.
Let $x\to-\infty$. By \eqref{I:eq:3.9} and $F(p_-)=0$ this constant vanishes.
Thus $R_x=F(R)$. Strict increase and the limits give a unique $y$ with $R(y)=r_m$.
The function $H_S$ satisfies $H_S'=1/F$, whence $(H_S(R))_x=1$ and $H_S(R(y))=0$,
namely $H_S(R(x))=x-y$. Using $P=H_S^{-1}$ gives $R=P(\cdot-y)$ and thus $U=U^S(\cdot-y)$.
Conversely if $U$ is a translate at some time, taking its pressure as reference gives $\J_*=0$.
Since $\J_*\ge0$, within the full-measure set we then have $\J_*'=0$.

Choose the representative
\[
 \D_*(t)=
 \begin{cases}
 -\J_*'(t),&t\in\mathcal T,\\
 0,&t\in[0,T]\setminus\mathcal T.
 \end{cases}
\]
The complementary assignment only defines the integration representative. Equivalence of vanishing dissipation and translation is asserted on $\mathcal T$.
This nonnegative measurable function equals on the full-measure set the quantity $\D(t,R)$ given by any current minimizer.
Since $\J_*$ is absolutely continuous,
\[
 \J_*(t_2)+\int_{t_1}^{t_2}\D_*(t)\,dt=\J_*(t_1)
 \qquad(0\le t_1\le t_2\le T).
\]
This proves the time identity in \eqref{I:eq:2.3}. Only the derivative of the scalar $\J_*$ enters integration, allowing independent minimizer choices at different times.

By absolute continuity and nonnegative dissipation, if at time $t_0$ we have $\J_*(t_0)=0$,
then $\J_*$ vanishes throughout $[t_0,T]$. At every individual time
zero minimum is also equivalent to being a translate, whether or not the time belongs to $\mathcal T$.
Indeed take a minimizer then. Both nonnegative integrals vanish. The first gives $U=S(R)$,
the second gives $R_x=F(R)$ almost everywhere. Since $R$ is locally absolutely continuous and $F$ smooth,
the corresponding integral ODE holds. Taking $R(y)=r_m$, initial value uniqueness gives $R=P(\cdot-y)$.
The converse follows by choosing the translate itself.

Suppose $t_1<t_2$ and the minimum is constant on $[t_1,t_2]$. Then $\D_*=0$ almost everywhere.
By the equality case, for almost every time $\pi=s(h_c-h)$, hence distributionally on the open time strip $\pi_x=\sigma h_x$.
By $h_t=-\pi_x$, for every $\varphi\in C_c^\infty(\R)$,
\[
 \frac d{dt}\int h(t,x)\varphi(x-\sigma t)\dx=0
\]
in distributions and this integral is continuous. Choose an equality time $t_0$ in this interval and write
$h(t_0,x)=h^S(x-y_0)$. By arbitrariness of tests,
\[
 h(t,x)=h^S(x-y_0-\sigma(t-t_0))
\]
for every $t$. As $\pi-P$ and $h-h^S$ are time continuous in $L^2$, also $\pi=s(h_c-h)$ extends to every time.
Using $v=V(\pi)$ again gives the same traveling wave throughout.

\section{From the minimum to orbital stability}\label{I:orbitsec}

In order to estimate the distance from $U$ to the shock wave, we first compare the minimizing pressure with a translate of $P$. The difficulty is that $F'$ changes sign. As in the transformed energy method of \cite{MeiYuan}, we use a separate change of variable on each part of the state interval. The same point of the wave must be used for both comparisons.

\subsection{Comparison with a translate}
\Needspace{5\baselineskip}
\begin{lemma}\label{I:recover}
Let $R$ be a minimizer at time $t$ and let $y$ be the unique point such that $R(y)=r_m$. Put $P_y=P(\cdot-y)$. Then
\begin{equation}
  \int_\R |R-P_y|^2\,dx\le C_S\int_\R L(R_x,F(R))\,dx .
  \label{I:eq:5.1}
\end{equation}
\end{lemma}
\begin{proof}
By \eqref{I:eq:3.9} there is a constant $M$ depending only on the wave such that $0<R_x,F(R)\le M$. Since $(q\log q)''=1/q$, Taylor's formula gives
\[
  \|b_R\|^2\le 2M\int_\R L(R_x,F(R))\,dx,\qquad b_R=R_x-F(R).
\]
We prove that $\|R-P_y\|\le C_S\|b_R\|$. On the interval joining $p_i$ to $r_m$, $i=-,+$, set
\[
 \Phi_i(r)=e^{\kappa_i H_S(r)}
 =\frac{|r-p_i|}{|r_m-p_i|}
 \exp\left\{\int_{r_m}^r
 \left(\frac{\kappa_i}{F(z)}-\frac1{z-p_i}\right)\,dz\right\}.
\]
The integrand extends continuously to $p_i$ by the proof of Lemma~\ref{I:lem:profile}. Thus $\Phi_i$ extends to the end point with a nonzero derivative. Since $\Phi_i' F=\kappa_i\Phi_i$ in the interior, we have $0<c_S\le|\Phi_i'|\le C_S$ on the closed interval.

On $x\le y$ take $i=-$, and on $x\ge y$ take $i=+$. By monotonicity both $R$ and $P_y$ belong to the same pressure interval. Hence $w_i=\Phi_i(R)-\Phi_i(P_y)$ satisfies
\[
 w_i'-\kappa_i w_i=\Phi_i'(R)b_R,\qquad w_i(y)=0 .
\]
Multiply by $w_i$ and integrate on $[a,y]$ for $i=-$ and $[y,b]$ for $i=+$. Since $\kappa_->0>\kappa_+$, after taking the appropriate sign the outer boundary terms on the left are $w_-(a)^2/2$ and $w_+(b)^2/2$, respectively. On either interval $I$ we obtain
\[
 |\kappa_i|\|w_i\|_{L^2(I)}^2
 \le C_S\|b_R\|_{L^2(I)}\|w_i\|_{L^2(I)} .
\]
Taking $a\to-\infty$ and $b\to+\infty$, and using the lower bound on $|\Phi_i'|$, we obtain the desired estimate.
\end{proof}

The matching point is chosen at each time. To obtain a differentiable shift we shall determine the position by an integral of the solution.
\subsection{Construction of the shift}\label{I:sec:phase}

\Needspace{5\baselineskip}
\begin{lemma}[From the minimum to one continuous orbit]\label{I:l:selection}
For a solution in Definition~\ref{I:class}, \eqref{I:eq:5.3} holds at every time.
There is one $C^1$ function $Y$ determined by \eqref{I:ph:phase} with
$Y(0)=0$ such that, for $X(t)=Y(t)-\sigma t$,
\[
 E_1(t,X(t))\le C_2 E_0,\qquad
 |\dot X(t)|\le \frac{|\sigma|}{2}\sqrt{\frac{E_0}{1+E_0}} .
\]
The constant $C_2$ and the rule for choosing the averaging width depend only on the wave and the equation. For a solution on the half-line this rule determines the same $Y$ on every finite interval.
\end{lemma}
\begin{proof}

For every $r,z\in[p_-,p_+]$ and every $v>0,\ h\in\R$,
\begin{equation}
 \eta(U|S(z))\le C_S\{\eta(U|S(r))+|r-z|^2\}.\label{I:eq:5.2}
\end{equation}
Indeed $V$ has bounded derivative on the closed pressure interval, denoted by $L_V=\max_{[p_-,p_+]}|V'|$. By \eqref{I:basic:Q} and the sum of squares inequality,
\begin{align*}
 Q(v|V(z))&\le C_S\big(Q(v|V(r))+L_V^2|r-z|^2\big),\\
 \frac12|h-h_c+z/s|^2
 &\le |h-h_c+r/s|^2+s^{-2}|z-r|^2.
\end{align*}
Adding gives \eqref{I:eq:5.2} uniformly for all $v>0$, $h\in\R$.

In \eqref{I:eq:5.2} set $r=R(x)$, $z=P_y(x)$, where $R$ is any minimizer and $y$ is given by Lemma~\ref{I:recover}.
This position in original coordinates corresponds to shift $b=y-\sigma t$ in traveling coordinates.
Since $S(P_y)=U^S(\cdot-y)$ and $R\le p_+$, applying \eqref{I:eq:5.1} gives
\begin{align*}
 E_1(t,y-\sigma t)
 &\le C_S\int\eta(U|S(R))\dx+C_S\int |R-P_y|^2\dx\\
 &\le C_S p_+\int\frac{\eta(U|S(R))}{R}\dx+
        C_S\int L(R_x,F(R))\dx\\
 &\le C_S\J(t,R).
\end{align*}

Take any minimizer and combine \eqref{I:eq:3.4} and \eqref{I:eq:4.2} to get
\begin{equation}
 {\displaystyle
 C_S^{-1}\inf_b E_1(t,b)\le \J_*(t)\le p_-^{-1}\inf_b E_1(t,b),
 \qquad \J_*(t)\le\J_*(0)\le E_0/p_- .}\label{I:eq:5.3}
\end{equation}

It remains to pass from the right-hand inequality to a continuously differentiable choice of position.

In $\inf_b$ the variable $b$ ranges over $\R$. In particular $\inf_b E_1(t,b)\le C_1 E_0$,
where $C_1\ge1$ can be taken from \eqref{I:eq:5.3} as the larger of the constant $C_S/p_-$ in the first inequality and $1$.

First distinguish instantaneous matching from continuity in time. By \eqref{I:eq:5.3} choose at each time an original position $y$ such that

\begin{equation}\label{I:ph:match}
 E_1(t,y-\sigma t)\le 2C_1 E_0 .
\end{equation}
At $t=0$ take $y=0$. If $E_0=0$ then $\J_*$ vanishes identically, so by the equality interval argument of Section~\ref{I:dissipation}
$U$ must be the traveling wave with initial position zero. Take $Y(t)=\sigma t$ in this case. Henceforth assume $E=E_0>0$.

By the comparison preceding \eqref{I:eq:5.3} and $\J_*(t)\le E_0/p_-$, we can increase $C_1$ so that every minimizing midpoint satisfies \eqref{I:ph:match}. We use $y$ only for comparison at this time. The position itself will be determined by the equations.

\par\smallskip\noindent\textit{Eliminating second spatial derivatives of pressure.}\enspace
Differentiating a local volume average directly introduces physical velocity $u=h-\pi_x$.
Energy controls squared differences in $h$ but gives only time-integrated control of $\pi_x$.
For direct speed control differentiate $h_t=-\pi_x$ once in space in original coordinates and subtract from
$v_t=h_x-\pi_{xx}$. Thus
\begin{equation}\label{I:ph:law}
 M=v-\p_x h,\qquad \p_t M=\p_x h .
\end{equation}
Here $M$ need only be a distribution, paired against smooth compactly supported $\varphi$ by
$\int(v\varphi+h\varphi')\dx$. The combination is used here only for the unit viscosity law.
Along the wave set $M^S=v^S-(h^S)'$. Substituting \eqref{I:ph:law} and using $\sigma=-s$ gives
\[
 -\sigma (M^S)'=(h^S)'=-P'/s,\qquad
 (M^S)'=-P'/s^2<0,\qquad h^S+\sigma M^S=u_-+\sigma v_- .
\]
Thus the transformation eliminates higher derivatives while preserving strict profile monotonicity.
Since $M^S(\pm\infty)=v_\pm$ its total variation is $d_S=v_--v_+>0$, i.e. $\int_\R |(M^S)'|\dx=d_S$.

\par\smallskip\noindent\textit{Accuracy of local averages.}\enspace
Fix a nonnegative function $\chi\in C_c^\infty(-2,2)$, $\chi\le1$, equal to one on $[-1,1]$.
Set $\chi_L(x)=\chi(x/L)$, where $L\ge1$. Define
\begin{align}
 \mathcal M(t,z)&=\int_\R\{\chi_L(x-z)v(t,x)+\chi_L'(x-z)h(t,x)\}\dx,\notag\\
 G_L(q)&=\int_\R\chi_L(x-q)M^S(x)\dx .
 \label{I:ph:obs}
\end{align}
Primes denote ordinary derivatives. If $U=U^S(\cdot-y)$ then integration by parts gives $\mathcal M(t,z)=G_L(z-y)$.
In general fix $t$ and subject to \eqref{I:ph:match} choose $y$. Write $v_y^S=v^S(\cdot-y)$, $h_y^S=h^S(\cdot-y)$.
By Lemma~\ref{I:basic}, for every interval of length $4L$ denoted by $I$,
\begin{equation}\label{I:ph:local}
 \int_I |v-v_y^S|\dx\le C_S(\sqrt{LE}+E),\qquad
 \int_I|h-h_y^S|\dx\le C_S\sqrt{LE}.
\end{equation}
The first bound uses square control and Cauchy's inequality on the compact volume range $I_S$,
then linear control elsewhere. The second uses only the square in relative entropy. Since
$\|\chi_L^{(j)}\|_\infty=L^{-j}\|\chi^{(j)}\|_\infty$, taking $I=[z-2L,z+2L]$ gives
\begin{align}
 |\mathcal M(t,z)-G_L(z-y)|&\le C_S B_L,\notag\\
 |\p_z\mathcal M(t,z)-G_L'(z-y)|&\le C_S B_L/L,\qquad B_L=\sqrt{LE}+E .
 \label{I:ph:two}
\end{align}
These bounds are uniform in $z$ since \eqref{I:ph:match} controls the global integral.
For time differentiation \eqref{I:ph:law} yields $\p_t\mathcal M=-\int\chi_L'(x-z)h\dx$.
Both the distributional right side and the primitive on the left are continuous, giving equality at every time.
Indeed by time continuity of $v-v^S,h-h^S$ in $L^2$ and continuity of test translations in $L^2$,
the function $\mathcal M$ and both indicated partial derivatives are jointly continuous with one-sided derivatives at time endpoints.
Since $h_y^S+\sigma M^S(\cdot-y)$ is constant,
\begin{align*}
 (\p_t+\sigma\p_z)\mathcal M(t,z)
 &=-\int\chi_L'(x-z)\{h-h_y^S+\sigma(v-v_y^S)\}\dx\\
 &\quad-\sigma\int\chi_L''(x-z)(h-h_y^S)\dx .
\end{align*}
In particular
\begin{equation}\label{I:ph:material}
 |(\p_t+\sigma\p_z)\mathcal M(t,z)|\le C_S B_L/L .
\end{equation}
We differentiate throughout at fixed $z$ before subtracting the wave contribution at that instant. No differentiation of $y$ occurs.

\par\smallskip\noindent\textit{Position and speed of the level set.}\enspace
$G_L'(q)=\int\chi_L(x-q)(M^S)'(x)\dx<0$. Choose a profile-dependent $L_0\ge1$
such that $\int_{-L_0/2}^{L_0/2}|(M^S)'|\dx\ge d_S/2$. When $L\ge L_0$ and $|q|\le L/2$,
$|x|\le L/2$ implies $|x-q|\le L$, thus $-G_L'(q)\ge d_S/2$.
Henceforth fix
\[
 L=K(1+E),\qquad K\ge L_0 .
\]
Take for $\chi$ a universal cutoff with derivative bounds absorbed into numerical constants. Let $C_0$ dominate the constants of \eqref{I:ph:two} and \eqref{I:ph:material}.
Since $B_L/L\le(K^{-1/2}+K^{-1})\sqrt{E/(1+E)}$,
one can choose $K$ depending only on the equation and end states such that
\[
 C_0(K^{-1/2}+K^{-1})\le \min\{d_S/16,\,|\sigma|d_S/8\}.
\]
At each $t$ consider the equation in the real variable $z$
\begin{equation}\label{I:ph:phase}
 \mathcal M(t,z)=\mathcal M(0,0).
\end{equation}
When $z\le y-L/2$, $G_L(z-y)-G_L(0)\ge d_SL/4$. At $t$ and $0$ respectively apply
\eqref{I:ph:two} to get $\mathcal M(t,z)-\mathcal M(0,0)\ge d_SL/4-2C_0 B_L>0$.
For $z\ge y+L/2$ we similarly get a strictly negative sign. Between the two points we have
$-\p_z\mathcal M\ge d_S/2-C_0 B_L/L\ge d_S/4$.
Thus equation \eqref{I:ph:phase} has exactly one root $Y(t)$ on the line and $Y(0)=0$.
This definition uses only the initial average and current state, independently of position choices in \eqref{I:ph:match}.
By the implicit function theorem the local $C^1$ roots patch uniquely into one curve. At endpoints strict opposite signs around the root first give one-sided continuity.
One-sided time difference quotients in the equation yield the same derivative formula. Writing $X(t)=Y(t)-\sigma t$, we get
\[
 \dot X(t)=-\frac{(\p_t+\sigma\p_z)\mathcal M(t,Y(t))}{\p_z\mathcal M(t,Y(t))},
 \qquad
 |\dot X(t)|\le \frac{4C_0 B_L}{d_S L}
 \le\frac{|\sigma|}{2}\sqrt{\frac{E}{1+E}}.
\]
Uniqueness concerns the root for fixed $\chi,L$ in \eqref{I:ph:phase}. The orbit estimate need not uniquely determine a position.

\par\smallskip\noindent\textit{From position error to relative entropy.}\enspace
By \eqref{I:ph:two} and \eqref{I:ph:phase} we have $|G_L(Y-y)-G_L(0)|\le2C_0 B_L$.
Since $|Y-y|\le L/2$, applying the mean value theorem to $G_L$ gives
\[
 |Y-y|\le 4C_0B_L/d_S\le C_S(\sqrt E+E).
\]
The error has square-root order for small perturbations and linear order for large ones. These regimes need different translation estimates. Using only square integrability of derivatives would for $E>1$ yield $E^2$,
losing uniformity in perturbation size.
Let $P_z=P(\cdot-z)$. The integral triangle inequality and monotonicity of $P$ give respectively
\[
 \|P_Y-P_y\|^2\le |Y-y|^2\|P'\|^2,\qquad
 \|P_Y-P_y\|^2\le\varepsilon\|P_Y-P_y\|_{L^1}=\varepsilon^2 |Y-y|.
\]
In the last step write the translation difference as the integral of $P'$ in position and use $\int P'=\varepsilon$.
For $E\le1$ take the first bound and for $E>1$ the second. In either case $\|P_Y-P_y\|^2\le C_SE$.
Hence by \eqref{I:eq:5.2} and \eqref{I:ph:match} there exists $C_2$ depending only on end states and the equation such that
\[
 E_1(t,X(t))\le C_S\left(E_1(t,y-\sigma t)+\|P_Y-P_y\|^2\right)\le C_2 E_0 .
\]
In recovering entropy from position error we never took spatial translation differences of $h$.
Indeed $\|h(\cdot-y)-h(\cdot-Y)\|$ has no uniform linear modulus under Definition~\ref{I:class}.
Formula \eqref{I:eq:5.2} transfers the entire difference to smooth $S(P)$,
avoiding an extra condition on $h_x\in L^2$ outside the given solution class.

On the half-line the choice of $K$ and the right side of \eqref{I:ph:phase} remain unchanged. No interval-dependent root selection is needed.

\end{proof}
Finally, the map $(t,b)\mapsto U(t,\cdot+\sigma t+b)-U^S$ is continuous in $L^2$ by the continuity of translations and $(U^S)'\in L^2$. The Taylor estimate in Section~\ref{I:fixedchain} implies $L^1$ continuity of the relative entropy density on the fixed volume range of the solution. Multiplication by $a\in L^\infty$ shows that $E_a(t,b)$ is continuous. In particular the supremum along $X$ is a pointwise supremum.

\subsection{Estimate of the displacement}
\Needspace{5\baselineskip}
\begin{corollary}[Shift increments]\label{I:cor:increment}

The shift selected by Lemma~\ref{I:l:selection} satisfies

\[
  |X(t)-X(r)|\le C_S\sqrt{E_0(t-r)},\qquad 0\le r<t\le T .
\]

The estimate also holds on the half-line under the hypotheses of Theorem~\ref{I:cor:global}\textup{(i)}.
\end{corollary}
\begin{proof}
Let $E=E_0$, $\tau=t-r$. If $E=0$ then $X=0$. Assume $E>0$ below.
For $0<\tau\le 1+E$ use the fixed averaging width $K(1+E)$ and the resulting \eqref{I:ph:main} to get
\[
 |X(t)-X(r)|\le \frac12|\sigma|\tau\sqrt{E/(1+E)}
 \le \frac12|\sigma|\sqrt{\tau E}.
\]

For $\tau>1+E$ keep the original curve and change only the testing width. Set $L=K_1\tau$, $K_1\ge\max(1,L_0)$.
Denote the average in \eqref{I:ph:obs} with this width by $\mathcal M_L$.
At each $q$ compare with $y=Y(q)$. Since the orbital bound is now $C_2E$, in \eqref{I:ph:two} and
\eqref{I:ph:material} we may use a constant depending only on the end states, equation and $C_2$, denoted by $C_3$, in place of $C_0$.
Integrate along $z(q)=Y(r)+\sigma(q-r)$ to get
\[
 |\mathcal M_L(t,z(t))-\mathcal M_L(r,Y(r))|
 \le C_3\tau B_L/L,\qquad B_L=\sqrt{LE}+E .
\]
Subtract the actual profile average at each endpoint. Since $z(t)-Y(t)=X(r)-X(t)$,
\[
 |G_L(X(r)-X(t))-G_L(0)|\le C_3(2+\tau/L)B_L\le 3C_3B_L .
\]
Choose $K_1$ large enough that $3C_3(K_1^{-1/2}+K_1^{-1})<d_S/4$.
By $E<\tau$ the right side is strictly less than $d_SL/4$. If $|X(r)-X(t)|\ge L/2$,
use monotone decrease of $G_L$ on the line and on $[-L/2,L/2]$ the bound $-G_L'\ge d_S/2$,
giving at least $d_SL/4$ on the left, a contradiction. Thus the same derivative bound on this interval yields
\[
 |X(t)-X(r)|\le (6C_3/d_S)B_L
 \le (6C_3/d_S)(\sqrt{K_1}+1)\sqrt{\tau E}.
\]
Taking the larger constant for the two time ranges gives $C_S$.
\end{proof}

In particular, for a solution on the half-line,
\[
 \sup_{r\ge0}\left|\frac{Y(r+\tau)-Y(r)}{\tau}-\sigma\right|
 \le C_S\sqrt{E_0/\tau}.
\]
We next study the instantaneous velocity and the relative entropy for large time.

\section{Asymptotic stability on the whole line}\label{I:beyond}
We first estimate the pressure gradient by means of \eqref{I:eq:4.2}.
Set $\theta=(\gamma-1)/(2\gamma)>0$. On $p_-\le R\le p_+$,
$B_\gamma(R^2)$ and $B_\gamma'(R^2)$ are bounded, so
\[
 B_\gamma(z|R^2)\ge z^{1+\theta}/(\gamma-1)-C_S(1+z).
\]
For sufficiently large $z$ the right side is at least $z$. For bounded remaining $z>0$ use nonnegativity of the relative quantity.
Thus $z\le C_S(1+B_\gamma(z|R^2))$. Applying this to $z=\pi^2$
and then \eqref{I:eq:3.9} gives $R_x^2\le C_SR_x$. For the current minimizer
\[
 \begin{aligned}
 \|\pi_x(t)\|^2&\le 2\int\left(\pi_x-\pi R_x/R\right)^2\dx
          +2\int \pi^2 R_x^2/R^2\dx\\
 &\le C_S\D_*(t)+C_S\int R_x(1+B_\gamma(\pi^2|R^2))\dx
 \le C_S(1+\D_*(t)).
 \end{aligned}
\]
This estimate holds on the common full-measure set. Using $\int R_x=p_+-p_-$ and \eqref{I:eq:2.3} gives
$\int_0^t\|\pi_x(r)\|^2\,dr\le C_S(t+E_0)$.
\subsection{Convergence on bounded moving intervals}\label{I:s:relax}
The bound on the total dissipation has two consequences on the half-line. First, the solution approaches a translate on each fixed observation interval centered at the wave. Second, the drift has square integrable derivative. These conclusions require a distinction between the location defined by a prescribed average and the location of the limiting profile in that frame.

\Needspace{5\baselineskip}
\begin{proposition}[Relaxation in a moving window]\label{I:p:asymp}
Suppose the solution belongs to Definition~\ref{I:class} on every finite interval.
Use the position $Y=\sigma t+X$ of Lemma~\ref{I:l:selection}, with $L$ and $\chi$ as in \eqref{I:ph:phase}.
Define the constant $q_0$ and the center $z(t)$ by
\[
 G_L(q_0)=\mathcal M(0,0),\qquad z(t)=Y(t)-q_0.
\]
There is a unique such $q_0$, with $|q_0|\le L/2$. For each $A>0$, set
\[
 H(t,x)=\eta(U(t,x)|U^S(x-z(t))),\qquad
 H_A(t)=\int_{|x-z(t)|\le A} H(t,x)\dx .
\]
Then
\begin{gather*}
 \int_0^\infty \left(H_A(t)+|\dot X(t)|^2\right)\,dt<\infty,
 \qquad H_A(t)\longrightarrow0,\qquad \dot X(t)\longrightarrow0,\\
 X(t)=o(\sqrt t)\qquad(t\to\infty).
\end{gather*}
The following three conditions are equivalent.
\begin{enumerate}[label=\textup{(\roman*)}]
 \item $\J_\infty=0$.
 \item $\int_{\R} H(t,x)\dx\to0$.
 \item $\displaystyle\lim_{A\to\infty}\liminf_{t\to\infty}
       \int_{|x-z(t)|>A} H(t,x)\dx=0$.
\end{enumerate}
In particular, tight relative entropy along a sequence tending to infinity suffices for $\J_\infty=0$. Constants in the proof of local relaxation may depend on $A$ and $E_0$.
\end{proposition}

\begin{proof}
The choice of $L$, \eqref{I:ph:two} at $t=0$, $y=0$, and $-G_L'\ge d_S/2$ on $[-L/2,L/2]$ imply existence of $q_0$ in this interval. Strict monotonicity gives uniqueness. For $E_0=0$ take the same kernel with $L=K$ and $q_0=0$. The exact wave then gives the assertions by \eqref{I:eq:5.3} and the phase equation. Henceforth take $E_0>0$.
Below $C$ may depend on $E_0$, the wave and the cutoff. We work in the original coordinates.

\par\smallskip\noindent\textit{Small dissipation controls the local state.}\enspace
At a time in the common full-measure set of Proposition~\ref{I:dissI}, let $R$ be any minimizer, $R(y)=r_m$, and $D=\D_*(t)$. By \eqref{I:eq:4.2},
\[
 \|(\pi/R)_x\|^2\le D/p_-,\qquad
 \int R_x\left\{ B_\gamma(\pi^2|R^2)+|\pi k+R^2/s|^2\right\}\dx\le C_SD .
\]
We use the continuous representative of $\pi/R$ at such times, which exists by local $H^1$ regularity. We first show that for $D$ sufficiently small one has
\[
 \frac12\le \pi/R\le 2\quad\text{on }\R .
\]
Indeed on $\{|\pi/R-1|\ge 1/4\}$ the quantity $Q(v|V(R))$ has a uniform positive lower bound, by compactness of the reference interval and growth at both volume extremes. This set has length at most $C$ since $\J_*(t)\le E_0/p_-$. Every point is therefore within distance $C+1$ of its complement. The oscillation of $\pi/R$ across this distance is at most $((C+1)D/p_-)^{1/2}$. This argument uses no time-uniform lower or upper bound on the solution volume.

On this compact pressure range the strictly convex remainder controls $|\pi-R|^2$. Writing $\pi(k+R/s)=(\pi k+R^2/s)+(\pi-R)R/s$ gives
\[
 \int R_x\big(|\pi-R|^2+|k+R/s|^2\big)\dx\le C_SD .
\]
By \eqref{I:eq:3.5} and \eqref{I:eq:3.7},
\[
 (R_x-F(R))_x=\frac{2sR_x}{R^2}(e_S(R)-e),\qquad
 |e_S(R)-e|\le C_S\big(|\pi-R|+|k+R/s|+|k+R/s|^2\big).
\]
Since $\int R_x=p_+-p_-$ and $R_x-F(R)$ tends to zero at the left endpoint, integration and Cauchy's inequality give
\[
 \|R_x-F(R)\|_\infty\le C_S(\sqrt D+D).
\]
Compare with $P_y'=F(P_y)$ from the common middle pressure at $y$. For each $B>0$, Gronwall's inequality on both sides gives
\[
 \sup_{|x-y|\le B}\big(|R-P_y|+|R_x-P_y'|\big)\le C_{S,B}\sqrt D
\]
for $D\le1$ sufficiently small. Reducing the threshold depending on $B$ makes $R_x$ at least half the strictly positive minimum of $P'$ on $[-B,B]$. We can now remove the factor $R_x$ on that interval, obtaining
\begin{equation}\label{I:eq:relax-local}
 \int_{|x-y|\le B}|U(t,x)-U^S(x-y)|^2\dx\le C_{S,B} D .
\end{equation}

\par\smallskip\noindent\textit{Calibration of the phase.}\enspace
By the recovery bound preceding \eqref{I:eq:5.3} the midpoint $y$ satisfies \eqref{I:ph:match}, with the constants used for the phase construction. Thus $|Y-y|\le L/2$.
Use \eqref{I:eq:relax-local} with $B=A+4L$ in the definition of $\mathcal M$ and in its material derivative preceding \eqref{I:ph:material}. It gives
\[
 |G_L(Y-y)-G_L(q_0)|+
 |(\p_t+\sigma\p_z)\mathcal M(t,Y)|\le C_{A}\sqrt D.
\]
Both $Y-y$ and $q_0$ lie in the interval of the slope bound for $G_L$. Also $-\p_z\mathcal M(t,Y)\ge d_S/4$. Consequently
\[
 |z(t)-y|+|\dot X(t)|\le C_A\sqrt D .
\]
The bounded derivative of the wave and compact volume range at these times give $H_A(t)\le C_A D$. At times above the fixed positive dissipation threshold the same bound, with a larger constant, follows from the uniform orbital estimate, the fixed offset $q_0$, the reference comparison \eqref{I:eq:5.2} and the uniform speed estimate. We have proved
\[
 H_A(t)+|\dot X(t)|^2\le C_A\D_*(t)\quad\text{for almost every }t.
\]
Integration of Proposition~\ref{I:dissI} gives the claimed integrability. For $t>b$, $|X(t)|\le |X(b)|+\sqrt{t-b}\|\dot X\|_{L^2(b,\infty)}$. Divide by $\sqrt t$, then let $t\to\infty$ followed by $b\to\infty$.

\par\smallskip\noindent\textit{Removal of exceptional times.}\enspace
Let $\zeta$ be a nonnegative smooth cutoff equal to one on $[-A,A]$ and vanishing outside $[-A-1,A+1]$. Write $\zeta_z=\zeta(x-z(t))$, $P_z=P(x-z(t))$ and likewise for the velocities. The function $N(t)=\int\zeta_z H\dx$ is absolutely continuous on finite intervals. In fact, with $u=h-\pi_x$, we have
\begin{align*}
 N'={}&-\dot z\int\zeta_z' H\dx
 +\int \p_x\big(\zeta_z(\pi-P_z)\big)u\dx
 -\int\zeta_z(h-h_z^S)\pi_x\dx\\
 &+\dot z\int\zeta_z\big\{ -P_z'(v-v_z^S)+(h_z^S)'(h-h_z^S)\big\}\dx .
\end{align*}
Here primes on translated functions are spatial derivatives. For the volume term repeat the time regularization of Section~\ref{I:fixedchain} with the moving cutoff and reference, pairing $v_t=u_x$ against $\zeta_z(P_z-\pi)$ in $L^2_tH^1_x$. The time derivatives of the cutoff and the reference give the first and last terms. The remaining chain rule uses $h_t=-\pi_x$ in $L^2$ on each finite time interval.

The orbital bound at $z$ controls the integrals of $v$ and $|h|^2$ on this window uniformly in time. By the estimate at the beginning of Section~\ref{I:beyond} and the argument below,
\[
 \|\pi_x\|^2\le C_S(1+\D_*),\qquad
 \|\pi\|_\infty\le 2p_++C\|\pi_x\|.
\]
For the second inequality, each component of $\{\pi>2p_+\}$ has length bounded by the entropy estimate and one integrates from an endpoint. On the window, $\|u\|_{L^2}\le C_A+\|\pi_x\|$. Cauchy's inequality in the preceding formula for $N'$ now gives $|N'|\le C_A(1+\D_*)$. Hence $N$ is uniformly continuous on the half-line, since $\D_*\in L^1(0,\infty)$. Also $0\le N\le\|\zeta\|_\infty H_{A+1}$. A nonnegative uniformly continuous integrable function tends to zero, proving the assertion for $H_A$. In the material derivative formula subtract the wave at $z(t)$ instead of $y$. The integrals of the absolute volume and velocity errors on the support of the averaging kernel tend to zero by Lemma~\ref{I:basic} and $H_{4L}(t)\to0$. The slope bound for $\mathcal M$ then yields $\dot X(t)\to0$.

\par\smallskip\noindent\textit{Equivalence of the three conditions.}\enspace
If $\J_\infty=0$, at every time take a minimizing midpoint $y$. Recovery gives $E_1(t,y-\sigma t)\to0$. On the averaging window, Lemma~\ref{I:basic} thus yields $|G_L(Y-y)-G_L(q_0)|\to0$. The slope bound gives $z-y\to0$, and \eqref{I:eq:5.2} gives \textup{(ii)}. Clearly \textup{(ii)} implies \textup{(iii)}. Conversely $\J_*(t)\le p_-^{-1}\int H\dx$ by the trial profile at $z(t)$. Take the lower limit in time with $A$ fixed, using $H_A(t)\to0$, then let $A\to\infty$ to obtain \textup{(i)}.
\end{proof}

\subsection{Convergence on the whole line}\label{I:s:escape}
A fixed observation window cannot detect energy that moves into the far fields.
We now identify the limiting minimum by measurements on actual translates.
We first localize the possible remainder outside intervals of diffusion length, then show that even this remainder vanishes.

\Needspace{5\baselineskip}
\begin{proposition}[Vanishing of the limiting cost]\label{I:p:escape}
Under the hypotheses and notation of Proposition~\ref{I:p:asymp}, put
$P_z(x)=P(x-z(t))$, $V_z=v^S(\cdot-z(t))$, $H_z=h^S(\cdot-z(t))$, and let $H$ be the relative entropy density there. Then
\begin{equation}\label{I:gap-limit}
 \lim_{t\to\infty}\int_\R\frac{H(t,x)}{P_z(x)}\,dx
 =\lim_{t\to\infty}\frac1{p_-}\inf_{b\in\R}E_{a_S}(t,b)
 =\J_\infty .
\end{equation}
Moreover, for every fixed $\lambda>0$,
\begin{align}
 &\lim_{T\to\infty}\frac1T\int_T^{2T}\int_{|x-z(t)|\le\lambda\sqrt T}
                         H(t,x)\,dx\,dt=0, \label{I:diff-window}\\
 &\J_\infty=\lim_{T\to\infty}\frac1T\int_T^{2T}
 \int_{|x-z(t)|>\lambda\sqrt T}\frac{H(t,x)}{P_z(x)}\,dx\,dt .
 \label{I:escape-id}
\end{align}
In fact, without any further assumption on the tails,
\begin{equation}\label{I:zero-cost}
 \displaystyle \J_\infty=0,\qquad
       \lim_{t\to\infty}\int_\R H(t,x)\,dx=0.
\end{equation}
The convergence is with respect to the center $z(t)=\sigma t+X(t)-q_0$ and does not require $X(t)$ to have a limit.
\end{proposition}

\begin{proof}
Write $D=\D_*(t)$ at a time in the common full-measure set, and allow constants to depend on $E_0$. We first convert small dissipation into a global bound for a derivative. This step will avoid any assumption of spatial tightness.

\smallskip\noindent\textit{Step 1. Slope error on both tails.}
Let $R$ be a minimizer, $R(y)=r_m$, and set $b_R=R_x-F(R)$,
$m_R=\min\{R-p_-,p_+-R\}$. By the simple zeros of $F$ we have $m_R\le C_S F(R)$.
The dual formula for $L$ with parameter $-1$ gives
\[
 (1-\exp(-1))F(R)\le L(R_x,F(R))+R_x,
 \qquad \int_\R(m_R+|b_R|)\,dx\le C .
\]
Suppose $D$ is below the positive threshold used in Proposition~\ref{I:p:asymp}, with a fixed observation radius. In particular $1/2\le\pi/R\le2$. Integrate
$(b_R)_x=2sR_x(e_S(R)-e)/R^2$ from the nearer endpoint in pressure. The $R_x\,dx$ measure of that tail is $m_R(x)$. By the weighted square estimate in the preceding proof, the terms linear in $|\pi-R|+|h-h_c+R/s|$ cost at most $C\sqrt{m_R(x)D}$ and the quadratic velocity term at most $CD$. Thus
\[
 |b_R(x)|\le C_0\big(\sqrt{m_R(x)D}+D\big).
\]
On $|b_R|\le2C_0D$ integrate $|b_R|^2\le2C_0D|b_R|$.
On the complement integrate $|b_R|^2\le4C_0^2m_RD$.
This proves $\|b_R\|^2\le CD$.

In the proof of Lemma~\ref{I:recover}, the transformed difference on either half-line, denoted here by $w_i$, satisfies
$w_i'-\kappa_i w_i=\Phi_i'(R)b_R$ and $w_i(y)=0$.
Multiplication by $w_i$ and Cauchy's inequality on truncated intervals give
$|\kappa_i|\|w_i\|_{L^2}^2\le C_S\|w_i\|_{L^2}\|b_R\|_{L^2}$ there, with the outer boundary term of favorable sign. Taking the two limits and using the lower bound on $|\Phi_i'|$ gives $\|R-P_y\|^2\le CD$.
Since $F$ is Lipschitz, the same estimate holds for the derivatives. By $|z-y|\le C\sqrt D$ and square integrability of $P',P''$, we obtain
\begin{equation}\label{I:strong-slope}
 \|R-P_z\|_{H^1}^2+\|R-P_z\|_\infty^2\le CD .
\end{equation}
The decomposition $\pi_x-R_x=R(\pi/R)_x+R_x(\pi/R-1)$, the bound on $R_x$ and the weighted square estimate now yield
\[
 \|(\pi-P_z)_x\|^2+|\dot X|^2\le CD .
\]
This last estimate also holds above the threshold, by $\|\pi_x\|^2\le C(1+D)$ and the uniform speed bound. The derivative estimate thus holds for almost every time.

\smallskip\noindent\textit{Step 2. Comparison with the best rigid translation.}
Set $q=\pi-P_z$, $j=h-H_z$, $w=v-V_z$ and
$G(t)=\int H/P_z\,dx-\J_*(t)$. The trial reference $P_z$ and the nonnegative spacing cost give
\[
 0\le G(t)\le\int_\R [W(x,P_z)-W(x,R)]\,dx .
\]
At small $D$, both $\|q\|$ and $\|j\|$ are bounded by the orbit estimate at $z$ and the compact volume range. For $r$ between $P_z$ and $R$ the formula $W_r=(e_S(r)-e)/r^2$ gives
\[
 |W_r(x,r)|\le C\big(|q|+|j|+|R-P_z|+|j|^2\big).
\]
Multiply by $|R-P_z|$, using the supremum bound in \eqref{I:strong-slope} for the term in $|j|^2$ and Cauchy's inequality for the other terms. It follows that $G(t)\le C\sqrt D$. Above the threshold $G$ is uniformly bounded by the orbit estimate and the fixed offset $q_0$. Hence $G^2\le CD$ almost everywhere.

For completeness, differentiating the translated trial cost on every finite interval gives
\[
 G'(t)=B(t,P_z)-\dot z(t)\int_\R P_z'W_r(x,P_z)\,dx+\D_*(t),
\]
where $B$ denotes the frozen right side of \eqref{I:eq:4.1}. Its derivation for frozen minimizers applies unchanged to $P(\cdot-y)$ at any fixed $y$. Indeed $P(\cdot-y)-P\in L^2$, the translated pressure has the required endpoint limits and its first two derivatives are integrable and bounded, uniformly in $y$. To justify this formula, split each increment first in time at a fixed center and then in the center at fixed time. The frozen terms have the common integrable bound and Lebesgue points of Lemma~\ref{I:envelope}. The derivative in the center is continuous on compact time and center intervals. Indeed the formula for $W_r$ pairs translated smooth coefficients with $Q(v)$ and $(h-h_c)^2$. Subtracting a fixed smooth background leaves continuous $L^2$ terms and a continuous $L^1$ square, by Definition~\ref{I:class}. The background itself is bounded and the translated coefficients belong to $L^1\cap L^2\cap L^\infty$. These increment bounds imply absolute continuity and the stated differentiation rule.

The bounds $\|\pi\|_\infty+\|\pi_x\|\le C(1+\sqrt D)$, $\|j\|\le C$ and exponential decay of $P_z'$ show $|B(t,P_z)|\le C(1+D)$ directly in \eqref{I:eq:4.1}. For the center derivative use $Q(v)=\pi^{1-1/\gamma}/(\gamma-1)$ and $h-h_c=j-P_z/s$. Thus $|G'|\le C(1+D)$. As in Proposition~\ref{I:p:asymp}, $G$ is uniformly continuous. Since $G\in L^2(0,\infty)$ it tends to zero. Finally
\[
 \J_*(t)\le p_-^{-1}\inf_b E_{a_S}(t,b)\le\int_\R H/P_z\,dx .
\]
This proves \eqref{I:gap-limit} without a monotonicity assertion for either rigid comparison.

\smallskip\noindent\textit{Step 3. Velocity oscillations on a variable length scale.}
On $[T,2T]$, $T\ge1$, set $d_T=\int_T^{2T}\D_*(t)\,dt$. We have $d_T\to0$. Subtracting the wave equations in the original coordinates gives
\[
 w_t=j_x-q_{xx}+\dot X V_z',\qquad j_t=-q_x+\dot X H_z'.
\]
Here $w$ is uniformly bounded in $L^2+L^1$ by Lemma~\ref{I:basic}. Indeed, split at $v\in[v_+/2,2v_-]$.
Take a nonnegative even smooth probability density $\rho$ supported in $[-1,1]$.
For any $B\ge1$ put $\rho_B(x)=B^{-1}\rho(x/B)$,
\[
 K_B(x)=\mathbf1_{\{x>0\}}-\int_{-\infty}^x\rho_B(y)\,dy,\quad
 F_B=K_B*j,\quad j_B=j-\rho_B*j,\quad q_B=q-\rho_B*q .
\]
Then $(F_B)_x=j_B$ and $(F_B)_t=-q_B+\dot X K_B*H_z'$. Pairing the first equation with $F_B$ and differentiating the product yields
\begin{align*}
 \frac{d}{dt}\int w F_B\,dx
 ={}&-\int j j_B\,dx+\int q_xj_B\,dx-\int w q_B\,dx\\
 &+\dot X\int\big(V_z'F_B+w(K_B*H_z')\big)\,dx .
\end{align*}
Indeed on each finite interval $w\in L^2_tH^1_x$, $w_t\in L^2_tH^{-1}_x$ by the volume bounds and the pressure gradient estimate there, and $F_B\in L^2_tH^1_x$ with time derivative in $L^2_{t,x}$. Time smoothing proves the displayed product rule.

By the $L^2$ contraction of convolution, $2\int j j_B\ge\|j_B\|^2$.
The kernel has $L^1$, $L^2$ and supremum norms bounded respectively by $CB,C\sqrt B,C$. Hence $\|F_B\|\le CB$, $\|F_B\|_\infty\le C\sqrt B$, and $\|K_B*H_z'\|+\|K_B*H_z'\|_\infty\le C\sqrt B$.
Averaging the translation estimates for $q$ yields
\[
 \|q_B\|\le CB\|q_x\|,\qquad
 \|q_B\|_\infty\le C\sqrt B\,\|q_x\|.
\]
Pair the $L^2$ and $L^1$ parts of $w$ separately with these bounds. Each endpoint product costs at most $CB$, and the terms on the right other than $-\int j j_B$ cost at most $CB\sqrt D$ at each time. Integration gives
\[
 \int_T^{2T}\|j_B(t)\|^2\,dt\le CB(1+\sqrt{T d_T}) .
\]
Since $\|\rho_B*j\|_\infty\le C/\sqrt B$, on a window of radius $A$ the mean kinetic error is at most
\[
 \frac1T\int_T^{2T}\int_{|x-z(t)|\le A}|j|^2\,dx\,dt
 \le C\left[\frac BT+B\sqrt{\frac{d_T}T}+\frac AB\right].
\]

\smallskip\noindent\textit{Step 4. Choice of length and control of the volume.}
At small $D$, $\|q\|_\infty^2\le2\|q\|\|q_x\|\le C\sqrt D$, and $Q(v|V_z)\le C|q|^2$. The set of remaining times has length at most $C d_T$, and at these times the global relative entropy is bounded. The mean internal energy on this window is therefore at most
$C(A\sqrt{d_T/T}+d_T/T)$.
Choose
\[
 A=\lambda\sqrt T,\qquad
 B=\sqrt T\,(\sqrt{d_T}+T^{-1/2})^{-1/2}.
\]
For large $T$ we have $B\ge1$ and all the displayed errors tend to zero. This proves \eqref{I:diff-window}. Since $P_z\ge p_->0$, subtracting the mean over the window from the mean of \eqref{I:gap-limit} proves \eqref{I:escape-id}.

\smallskip\noindent\textit{Step 5. Estimates at one fixed length.}
We now prove \eqref{I:zero-cost}. The preceding localization leaves open the possibility of entropy moving arbitrarily far from the shock. To control this entropy we first bound the oscillation of $j$ on intervals of length one, with a bound integrable over the entire time axis. We will apply entropy identities to the spatially averaged solution. The averaging error must therefore be estimated in a norm that can be paired with its gradient.

Keep $w=v-V_z$, $j=h-H_z$, $q=\pi-P_z$ and $D=\D_*(t)$. By Steps 1 and 2, Proposition~\ref{I:p:asymp} and the uniform orbital estimate at $z$,
\begin{equation}\label{I:decay-D}
\begin{gathered}
 \|q_x\|^2+|\dot X|^2+H_2(t)\le CD,\qquad
 \int_0^\infty D\,dt<\infty, \\
 \sup_{t\ge0}\left(\|j\|+\|w\|_{L^2+L^1}+\int_\R H\,dx\right)\le C .
\end{gathered}
\end{equation}
All pointwise estimates involving $D$ are made on the common set of full measure. Constants hereafter may depend on the initial entropy and the wave. We use no time-uniform volume bounds on the solution.

Fix a sufficiently small $d_0>0$. When $D\le d_0$, the compact pressure range in Proposition~\ref{I:p:asymp} gives $\|q\|+\|w\|\le C$, and
$\|q\|_\infty^2\le 2\|q\|\|q_x\|\le C\sqrt D$.
By $H_2\le CD$ there is a point in $[z-1,z+1]$ at which $|q|\le C\sqrt D$. Integration from that point yields
\[
 |w(t,x)|\le C|q(t,x)|\le C\sqrt D\,\big(1+\sqrt{|x-z|}\big).
\]
Since $w=V(\pi)-V(P_z)$,
\[
 w_x=V'(\pi)q_x+\big(V'(\pi)-V'(P_z)\big)P_z'.
\]
The exponential decay of $P_z'$ and the preceding pointwise bound show that
\begin{equation}\label{I:decay-w}
 \|w_x\|\le C\sqrt D,\qquad
 \|w\|_\infty\le C D^{1/4}\qquad (D\le d_0).
\end{equation}

We will also need the bound
\begin{equation}\label{I:decay-source}
 \int_\R P_z'(|w|+|j|)\,dx\le C\sqrt D .
\end{equation}
For $D\le d_0$ the term with $w$ follows from the pointwise estimate. For $j$, let $R$ be a minimizing reference as in Step 1. Since $H_z=h_c-P_z/s$,
\begin{align*}
 \int P_z'|j|\,dx
 &\le \|P_z'-R_x\|\|j\|+\int R_x|h-h_c+R/s|\,dx\\
 &\quad +s^{-1}(p_+-p_-)\|P_z-R\|_\infty\le C\sqrt D .
\end{align*}
Indeed \eqref{I:strong-slope} controls the first and last terms, and Cauchy's inequality with the measure $R_x\,dx$ and the weighted square estimate in Proposition~\ref{I:p:asymp} control the middle term.
For $D>d_0$, the second line of \eqref{I:decay-D} and $P_z'\in L^2\cap L^\infty$ give a constant bound, which suffices after increasing $C$.

\smallskip\noindent\textit{Step 6. Time integrability of the velocity oscillation.}
In Step 3 take $B=1$ and choose $\rho$ to be the square of a nonzero even function in $C_c^\infty((-1,1))$, normalized to have integral one. Thus $\int_{\{\rho>0\}}|\rho'|^2/\rho<\infty$. Use bars for convolution with $\rho$, put $\Delta_y j(x)=j(x-y)-j(x)$, and define
\[
 \mathcal A(t)=\int_\R\rho(y)\|\Delta_y j\|^2\,dy
              =2\int_\R j(j-\bar j)\,dx .
\]
Jensen's inequality gives $\|j-\bar j\|^2\le\mathcal A$. Since $\int\rho'=0$, Cauchy's inequality in
$\bar j_x=\int\rho'(y)\Delta_y j\,dy$ gives
$\|\bar j_x\|^2\le C\mathcal A$.

We return to the product identity of Step 3 with $F_1=K_1*j$. Its pressure terms satisfy
\[
 \left|\int q_x(j-\bar j)\,dx\right|\le\frac14\mathcal A+CD,\qquad
 \left|\int w(q-\bar q)\,dx\right|\le CD .
\]
For the second inequality, if $D\le d_0$, evenness of $\rho$ gives
\[
 \int w(q-\bar q)\,dx
 =\frac12\int\rho(y)\int\Delta_y w\,\Delta_y q\,dx\,dy .
\]
Use $\|\Delta_y w\|\le |y|\|w_x\|$, the corresponding estimate for $q$ and \eqref{I:decay-w}. If $D>d_0$, pair $w\in L^2+L^1$ with $q-\bar q$. Its $L^2$ and $L^\infty$ norms are bounded by $C\|q_x\|$ by Step 3, and $\sqrt D\le D/\sqrt{d_0}$.

For the terms involving $\dot X$, note that $|V_z'|+|H_z'|\le CP_z'$ and $P_z'(x+y)\le CP_z'(x)$ for $|y|\le1$, because $(\log P')'=F'(P)$ is bounded. The kernel $K_1$ is bounded and supported in $[-1,1]$. Fubini's theorem and \eqref{I:decay-source} thus give
\[
 \int \big(|V_z'F_1|+|w|\,|K_1*H_z'|\big)\,dx
 \le C\int P_z'(|j|+|w|)\,dx\le C\sqrt D .
\]
Multiplication by $|\dot X|$ costs at most $CD$. We have proved
\[
 \frac{d}{dt}\int_\R wF_1\,dx+\frac14\mathcal A(t)\le CD .
\]
The endpoint pairing is bounded uniformly in time since
$\|F_1\|+\|F_1\|_\infty\le C\|j\|$ and $w$ is bounded in $L^2+L^1$. Integrating from zero to any finite time gives
\begin{equation}\label{I:decay-A}
 \int_0^\infty\big(D+\mathcal A(t)\big)\,dt<\infty .
\end{equation}

\smallskip\noindent\textit{Step 7. Equations for the averaged perturbation on the two sides.}
Set $Z=(\bar w,\bar j)^\top$ and $S_z=\rho*(V_z',H_z')^\top$. Convolution of the bounds in \eqref{I:decay-D} gives
\begin{equation}\label{I:decay-Z}
 \|Z\|+\|Z\|_\infty\le C,\qquad
 \|Z_x\|^2\le C(D+\mathcal A).
\end{equation}
For $\bar w_x$ use \eqref{I:decay-w} when $D\le d_0$, and otherwise convolve $w\in L^2+L^1$ with $\rho'$ to obtain a constant bound. Also
\begin{equation}\label{I:decay-band}
 \int_{|x-z|\le1}|Z|^2\,dx\le CD,\qquad
 \int_\R |S_z||Z|\,dx\le C\sqrt D .
\end{equation}
The first inequality follows from $H_2\le CD$ and the compact volume range at small $D$, and from \eqref{I:decay-Z} at larger $D$. For the second, apply the comparison of $P_z'$ at distances at most one twice and use \eqref{I:decay-source}.

For $i=-,+$ choose a smooth function $f_i$ on $\R$ such that
\[
 f_i(a)=p(v_i+a)-p_i\quad (|a|\le v_+/4),\qquad
 0<c_0^2\le -f_i'(a)\le c_1^2 .
\]
One may extend $-p'(v_i+a)$ by a smooth cutoff to a positive constant outside $|a|<v_+/2$, and integrate with $f_i(0)=0$.
Let $\Omega_-(t)=\{x<z+1\}$, $\Omega_+(t)=\{x>z-1\}$. Define the flux and the error by
\[
 \mathcal F_i(a,b)=(-b,f_i(a))^\top,\qquad
 \mathcal R_i=(-\bar q_x,f_i(\bar w)-\bar q)^\top .
\]
Convolving the two equations in Step 3 gives
\begin{equation}\label{I:decay-law}
 Z_t+\partial_x\mathcal F_i(Z)=\partial_x\mathcal R_i+\dot X S_z,
 \qquad \|\mathcal R_i\|_{L^2(\Omega_i(t))}\le C\sqrt D .
\end{equation}
We justify the bound on the second component. For $D\le d_0$, decrease $d_0$ if necessary so that $\|w\|_\infty\le v_+/4$. On $\Omega_i(t)$ the mean value theorem applied to $p(\cdot+w)-p(\cdot)$ gives
\[
 |f_i(w)-q|\le C|V_z-v_i||w|
 \le C e^{-c|x-z|}\sqrt D\,(1+\sqrt{|x-z|}).
\]
Here the extra unit interval in $\Omega_i(t)$ only changes the constant. Since $f_i$ is Lipschitz and
$\|\bar w-w\|+\|\bar q-q\|\le C(\|w_x\|+\|q_x\|)$, this proves the required estimate at small $D$.
For $D>d_0$ one has $\|q\|^2\le C(1+D)$. Indeed on $\{\pi\le2p_+\}$ the inequality $|q|^2\le C Q(v|V_z)$ follows by Taylor expansion and the growth of $Q(v|V_z)$ at infinity. The complementary set has bounded measure by the entropy bound, and $\|\pi\|_\infty\le C(1+\sqrt D)$ by Proposition~\ref{I:p:asymp}. Now use $\|f_i(\bar w)\|\le C\|\bar w\|$ and $1+D\le (1+d_0^{-1})D$. This proves \eqref{I:decay-law} on both sides.

\smallskip\noindent\textit{Step 8. Entropies detecting small amplitudes.}

The gradient estimate in \eqref{I:decay-Z} alone cannot exclude perturbations whose amplitude tends to zero while their spatial extent grows. We construct entropy pairs for the two fluxes $\mathcal F_i$ which agree with the mechanical pair near zero. Their entropy values tend to zero at each fixed state while their second derivatives remain uniformly bounded. This allows us to use the same time-integrable error estimate for every truncation.

Fix $M>\sup_{t\ge0}\|Z(t)\|_\infty$ and a smooth compactly supported function $\varphi$ equal to $b^2/2$ on $|b|\le1$. For $0<\delta<1$ and each $i$ let $c(a)=\sqrt{-f_i'(a)}$ and solve on $|a|\le M$, $b\in\R$,
\begin{equation}\label{I:decay-wave}
 e_{aa}=c(a)^2 e_{bb},\qquad
 e(0,b)=\delta^2\varphi(b/\delta),\qquad e_a(0,b)=0 .
\end{equation}
Here $e=e_{i,\delta}(a,b)$ denotes an auxiliary entropy. To see the required solvability and estimates directly, put $r_\pm=e_a\pm c e_b$. Then
\[
 (\partial_a\mp c\,\partial_b)r_\pm
 =\pm\frac{c'}{2c}(r_+-r_-),\qquad
 r_\pm(0,b)=\pm c(0)\delta\varphi'(b/\delta).
\]
Integration on the curves $db/da=\mp c(a)$ gives a pair of integral equations. On a sufficiently short $a$-interval the integral operator is a contraction in the supremum norm, since $c'/c$ is bounded. Iteration covers both halves of the strip. The same equations hold for every $b$-derivative, with differentiated data, giving smooth solutions. The identity
$\partial_a((r_+-r_-)/(2c))=\partial_b((r_++r_-)/2)$
recovers $e$ with the prescribed data. Gronwall's inequality first for $r_\pm$ and then for $\partial_b r_\pm$, followed by \eqref{I:decay-wave}, gives
\[
 |\nabla e_{i,\delta}|\le C_M\delta,\qquad
 |\nabla^2 e_{i,\delta}|\le C_M .
\]
All these bounds are independent of $\delta$.

The associated scalar flux $g=g_{i,\delta}$ is determined by
$g(0,0)=0$ and $\nabla g=(f_i'e_b,-e_a)$. The compatibility of these derivatives is exactly \eqref{I:decay-wave}. Since $e(0,0)=0$ and $\nabla e(0,0)=0$, for $\zeta=(a,b)$ in the strip,
\begin{equation}\label{I:decay-bounds}
 |\nabla e(\zeta)|\le C_M|\zeta|,\quad
 |e(\zeta)|+|g(\zeta)|\le C_M|\zeta|^2,\quad
 |e(\zeta)|\le C_M\delta|\zeta| .
\end{equation}
Furthermore, if $|b|+c_1|a|\le\delta$, the interval of dependence on the line $a=0$ lies within the quadratic part of the data. Uniqueness in that domain gives
\begin{equation}\label{I:decay-coercive}
 e_{i,\delta}(a,b)=\frac12 b^2-\int_0^a f_i(r)\,dr
 \ \ge\ c_* (a^2+b^2),\qquad c_*=\frac12\min(1,c_0^2)>0 .
\end{equation}
Indeed this formula solves the same equation and has the same initial data there. We need no sign condition on $e_{i,\delta}$ outside this region.

\smallskip\noindent\textit{Step 9. A uniform estimate and the order of the limits.}
Choose a smooth nondecreasing function $\chi_+$ equal to zero on $(-\infty,-1]$ and one on $[1,\infty)$, and put $\chi_-=1-\chi_+$. Write $\chi_i$ and $\chi_i'$ at $x-z(t)$ below. Define
\[
 \mathcal E_\delta(t)=\sum_{i=-,+}\int_\R\chi_i\,e_{i,\delta}(Z)\,dx .
\]
This is finite by \eqref{I:decay-Z} and \eqref{I:decay-bounds}. On each finite time interval the convolution formulas in Step 3 give $Z\in C_t L^2_x\cap L^2_t H^1_x$ and $Z_t\in L^2_t L^2_x$. Indeed the derivative on $j$ and one derivative on $q_{xx}$ can be put on the smooth kernel. The bounded Hessian and the estimate on $\nabla e$ justify the chain rule in $L^2$. Multiplying \eqref{I:decay-law} by the entropy gradient and integrating in space yields, with the index $\delta$ suppressed on $e_i,g_i$,
\begin{align*}
 \mathcal E_\delta'(t)
 ={}&\sum_i\int\chi_i'\big(g_i(Z)-\dot z\,e_i(Z)
                    -\nabla e_i(Z)\cdot\mathcal R_i\big)\,dx\\
 &-\sum_i\int\chi_i\, Z_x^\top\nabla^2 e_i(Z)\,\mathcal R_i\,dx
 +\dot X\sum_i\int\chi_i\,\nabla e_i(Z)\cdot S_z\,dx .
\end{align*}
There is no boundary term at infinity. One can first insert a compact cutoff and remove it using $g_i(Z)\in L^1$ and $\nabla e_i(Z)\cdot\mathcal R_i\in L^1(\Omega_i(t))$. The estimates below give the corresponding local integrability in time.

On the support of $\chi_i'$ we have $\int_{|x-z|\le1}|Z|^2\,dx\le CD$, and $\dot z=\sigma+\dot X$ is bounded. The first line is therefore bounded in absolute value by $CD$ by \eqref{I:decay-law} and \eqref{I:decay-bounds}. The first term of the second line is bounded by $C\sqrt{D+\mathcal A}\sqrt D$ using \eqref{I:decay-Z} and the uniform Hessian bound. The last term costs at most $C|\dot X|\sqrt D$ by \eqref{I:decay-band}. Consequently
\begin{equation}\label{I:decay-variation}
 |\mathcal E_\delta(t)-\mathcal E_\delta(t_0)|
 \le C\int_{t_0}^t\big(\D_*(r)+\mathcal A(r)\big)\,dr
 \qquad(0\le t_0<t),
\end{equation}
where $C$ is independent of $\delta,t_0,t$.

By \eqref{I:decay-A} choose a single sequence $t_n\to\infty$ in the common full-measure set with $\D_*(t_n)+\mathcal A(t_n)\to0$. Then
\[
 \|Z(t_n)\|_\infty^2\le 2\|Z(t_n)\|\|Z_x(t_n)\|\longrightarrow0 .
\]
Fix $\delta>0$ first. For all sufficiently large $n$, \eqref{I:decay-coercive} applies at every point for both fluxes. Since the two nonnegative cutoffs sum to one, \eqref{I:decay-variation} gives, for each fixed $t_0$,
\[
 c_*\limsup_{n\to\infty}\|Z(t_n)\|^2
 \le \mathcal E_\delta(t_0)+C\int_{t_0}^\infty
                      \big(\D_*(r)+\mathcal A(r)\big)\,dr .
\]
Now let $\delta\downarrow0$. At the fixed time $t_0$, the last estimate in \eqref{I:decay-bounds} gives pointwise convergence of the integrand to zero, while $C|Z(t_0)|^2$ is an integrable majorant independent of $\delta$. Hence $\mathcal E_\delta(t_0)\to0$ without an $L^1$ assumption on $Z(t_0)$. Finally let $t_0\to\infty$ and use \eqref{I:decay-A}. We obtain $\|Z(t_n)\|\to0$.

For all sufficiently large $n$, \eqref{I:decay-w} and Step 6 imply
\[
 \|w(t_n)-\bar w(t_n)\|^2+\|j(t_n)-\bar j(t_n)\|^2
 \le C\big(\D_*(t_n)+\mathcal A(t_n)\big)\longrightarrow0 .
\]
At these times $v$ remains in a fixed compact subinterval of $(0,\infty)$. Thus $\int H(t_n,x)\,dx\le C(\|w(t_n)\|^2+\|j(t_n)\|^2)\to0$. Testing the minimum with $P_z$ gives
\[
 0\le\J_\infty\le\J_*(t_n)\le p_-^{-1}\int_\R H(t_n,x)\,dx\longrightarrow0.
\]
The equivalence in Proposition~\ref{I:p:asymp} upgrades this subsequence to convergence of the whole-line relative entropy at all times as $t\to\infty$. This proves \eqref{I:zero-cost}.
\end{proof}

\subsection{Convergence of the physical velocity}\label{I:physical-decay}
We prove \eqref{I:physical-limit} for every global solution in part~\textup{(i)} of Theorem~\ref{I:cor:global}. By \eqref{I:zero-cost} it remains to recover the pressure gradient at each large time. The dissipation estimate gives its control only after integration in time.

\stephead{Regularity away from the initial time.}
Fix $0<\tau<T$ and work in the original coordinates. For $0<\delta<1$ put
$f^\delta(t)=\delta^{-1}\int_t^{t+\delta} f(r)\,dr$. By \eqref{I:eq:2.1},
\[
 (u^\delta)_x=\frac{v(t+\delta)-v(t)}{\delta},\qquad
 (\pi^\delta)_t=-a_\delta (u^\delta)_x,\qquad
 a_\delta=\int_0^1 d\big((1-r)v(t)+rv(t+\delta)\big)\,dr .
\]
In particular $u^\delta-u^S\in L^2(0,T;H^1)$ for fixed $\delta$, and the volume bounds on $[0,T+1]$ give $0<c_T\le a_\delta\le C_T$ independently of $\delta$. Averaging $u=h-\pi_x$ and using $h_t=-\pi_x$, we obtain
\[
 (u^\delta)_t=-(\pi^\delta)_x+\partial_x\big(a_\delta(u^\delta)_x\big).
\]
Choose $0\le\chi\le1$ smooth, vanishing near zero and equal to one on $[\tau,T]$. Test by $\chi(u^\delta-u^S)$, with the fixed background $u^S(x)$. The time derivative belongs to $L^2(0,T;H^{-1})$, so the $H^1,L^2,H^{-1}$ energy identity applies. Dropping the nonnegative terminal term gives
\[
\begin{aligned}
 \frac{c_T}{2}\int_\tau^T\|(u^\delta)_x\|^2\dt
 &\le C_{T,\tau}\int_0^T
 \big(\|u^\delta-u^S\|^2+\|(\pi^\delta)_x\|^2+\|(u^S)'\|^2\big)\dt .
\end{aligned}
\]
Indeed the mixed diffusion term is absorbed by Young's inequality, and the term containing $\chi'$ is bounded by the first norm on the right. The right side is bounded independently of $\delta$ by Definition~\ref{I:class} and $u=h-\pi_x$. Passing to the limit gives $v_t=u_x\in L^2((\tau,T)\times\R)$. The chain rule now yields $\pi_t=-d(v)u_x$ and
\[
 u_t=-\pi_x+\partial_x(d(v)u_x)\in L^2(\tau,T;H^{-1}).
\]
It follows that $u-u^S\in C([\tau,T];L^2)$ and $\pi_x=h-u\in C([\tau,T];L^2)$. These representatives agree on overlapping intervals. The identity $\partial_x\pi=h-u$, initially valid at almost every time, holds in spatial distributions at every time in $[\tau,T]$ by continuity of the two sides. Hence $\pi-P\in C([\tau,T];H^1)$ for $P=p(v^S)$. Composition with $V$ on the compact pressure range and the one-dimensional Sobolev embedding give $v-v^S\in C([\tau,T];H^1)$.

\stephead{An estimate independent of the terminal time.}
Use $W=v^S(\cdot-z(t))$, $B=u^S(\cdot-z(t))$, $P_z=p(W)$ and the errors $q,w,j$ of Proposition~\ref{I:p:escape}. We have $u-B=j-q_x$. The bounds $\|q_x\|^2\le C\D_*(t)$ and $\|\pi\|_\infty\le C(1+\sqrt{\D_*(t)})$ were proved above. Define
\[
 M(t)=\int_\R\big(Q(v|W)+\frac12|u-B|^2\big)\,dx .
\]
On every $[\tau,T]\subset(0,\infty)$ the preceding regularity gives absolute continuity of $M$. The potential part uses $v_t\in L^2$, and the kinetic part uses the same duality identity as above with the moving background $B$. Substituting the two physical equations gives
\begin{align*}
 M'={}&-\int_\R\big(q B'+(u-B)P_z'+\dot z P_z'w-\dot z(u-B)B'\big)\,dx\\
 &-\int_\R d(v)u_x(u_x-B')\,dx .
\end{align*}
Primes denote spatial derivatives. In particular $-\int q u_x+\int q(u-B)_x=-\int qB'$. These integrations by parts use the $L^2$ flux differences on finite time intervals. Since $d(v)=\gamma\pi^{1+1/\gamma}$ and $\gamma>1$, the last line is at most $\frac12\|d(v)\|_\infty\|B'\|^2\le C(1+\D_*)$. The remaining terms have the same bound by the bounded speed, the estimates for $\pi$ and $q_x$, the uniform bounds for $\|j\|$ and $\|w\|_{L^2+L^1}$, and exponential decay of the profile derivatives. Hence
\[
 M'(t)\le C(1+\D_*(t)),\qquad
 M(t)\le 2\int H(t,x)\,dx+C\D_*(t)
\]
for almost every $t$. Given $\tau>0$ and $t>\tau$, choose a time $r\in[t-\tau,t]$ at which both bounds hold and
$\D_*(r)\le (2/\tau)\int_{t-\tau}^t\D_*(q)\,dq$. For fixed $\tau$ the latter tends to zero and \eqref{I:zero-cost} gives $M(r)\to0$. Integrating the first bound from $r$ to $t$ gives $\limsup_{t\to\infty}M(t)\le C\tau$. Letting $\tau\downarrow0$ gives $M(t)\to0$ and therefore $\|q_x(t)\|\to0$.

For any $\epsilon>0$ the set $|q|\ge\epsilon$ has length tending to zero, since there $Q(v|W)$ is bounded below by a positive constant depending on $\epsilon$ and the wave. For large times every point lies within distance one of its complement. Integration of $q_x$ yields $\limsup_t\|q(t)\|_\infty\le\epsilon$. Thus $\pi$ eventually stays in a compact positive interval and $\|q(t)\|_\infty\to0$. Quadratic comparison gives $\|w(t)\|\to0$, and the identity
$w_x=V'(\pi)q_x+(V'(\pi)-V'(P_z))P_z'$ gives $\|w_x(t)\|\to0$ as well.

\section{Proofs of the viscous shock theorems}\label{I:final}

\begin{proof}[Proof of Theorem~\ref{I:thm:contract}]
\textit{Step 1. Contraction of the minimum.}
Fix $T$ and a solution in Definition~\ref{I:class}. At every $t$, the trial wave
$R=P(\cdot-\sigma t)$ has zero spacing cost and finite entropy.
Lemma~\ref{I:minR} provides a minimizer $R$ with $R_x>0$.
Lemma~\ref{I:envelope} gives absolute continuity of $\J_*$ and identifies its derivative at almost every $t$ with the derivative computed by freezing \emph{any} such $R$.
For this frozen derivative Proposition~\ref{I:dissI} gives
\[
 \J_*'(t)=-\D(t,R)=-\D_*(t)\le0 .
\]
In particular, different minimizing references give the same number on that set. Integrating between arbitrary $t_1,t_2$ proves the identity in \eqref{I:eq:2.3}. On this common set of times, Section~\ref{I:rigidity} shows that zero dissipation forces $\pi=R$, $h=h_c-R/s$ and $R_x=F(R)$, hence precisely a translate.

\textit{Step 2. Equivalence with the orbit distance.}
A translate has no spacing cost, so \eqref{I:eq:3.4} gives the upper bound. In the converse direction take the unique point $y$ with $R(y)=r_m$. By Lemma~\ref{I:recover} and \eqref{I:eq:5.2},
\begin{align*}
 \inf_b E_1(t,b)
 &\le E_1(t,y-\sigma t)\\
 &\le C_S\left(\int\eta(U\mid S(R))\dx+\int L(R_x,F(R))\dx\right)
 \le C_S\J_*(t).
\end{align*}
This proves \eqref{I:eq:orbit-equivalence}. We have used the same middle level on both tails and no regularity of $y$ as a function of time.

\textit{Step 3. Strict decrease away from the orbit.}
If the endpoint values agree on $[t_1,t_2]$ with $t_1<t_2$, then \eqref{I:eq:2.3} gives $\D_*=0$ almost everywhere on this interval. Section~\ref{I:rigidity} shows that all these translates have the same shift relative to $\sigma t$, and time continuity includes both endpoints. Conversely a traveling wave is a zero-cost competitor at each time. The common endpoint value can therefore only be zero.
\end{proof}

\begin{proof}[Proof of Theorem~\ref{I:thm:orb}]
By Theorem~\ref{I:thm:contract}, $\J_*(t)\le\J_*(0)\le E_0/p_-$. The remaining issue is to select a continuously differentiable position without differentiating a minimizing profile.
At zero initial energy the rigidity argument of Section~\ref{I:rigidity} gives the reference wave and we take $X=0$. Otherwise Lemma~\ref{I:l:selection} yields $X\in C^1([0,T])$ starting at zero, the speed bound \eqref{I:ph:main} and $E_1(t,X(t))\le C_2 E_0$ at every time. Corollary~\ref{I:cor:increment} gives \eqref{I:ph:inc} for this same curve. Taking the larger of the two constants if needed gives a single $C_S$.

Finally the construction of $X$ used no prescribed spatial weight. Given $a\in\mathcal W$, by entropy nonnegativity and $m_S\le a\le M_S$ almost everywhere,
use the upper bound $M_S$ at terminal time and lower bound $m_S$ initially to get
\[
 E_a(t,X(t))\le M_SE_1(t,X(t))\le C_2M_SE_1(0,0)
 \le C_2\frac{M_S}{m_S}E_a(0,0).
\]

Taking the supremum proves \eqref{I:eq:2.2}. The comparison and averaging constants depend only on the pressure law and the shock states. In particular they are independent of $T$, $E_0$ and the volume bounds of the solution.
\end{proof}

\begin{proof}[Proof of Theorem~\ref{I:cor:global}]
\textit{(i) The half-line.}
For each integer $n\ge1$ apply Theorems~\ref{I:thm:contract} and~\ref{I:thm:orb} on $[0,n]$. In each application use the same $K$, $L=K(1+E_0)$ and the same cutoff in Lemma~\ref{I:l:selection}. The unique roots of \eqref{I:ph:phase} agree on intersections. The functions and their derivatives agree there by the implicit formula, so $X$ is $C^1$ on the half-line. Any pair $0\le r<t$ is contained in one of these intervals, which proves the two-time bound.

Dissipation identities on each $[0,n]$ involve the same instantaneous minimum
since neither reference class nor spatial functional involves terminal time. For a common dissipation representative on the half-line,
remove the countable union of exceptional sets in each $(0,n)$ and all nonnegative integers. On the complement take $-\J_*'$
and elsewhere zero. Integral identities on every finite $T$ persist.
On each $[0,n]$ the same selected curve satisfies
$\sup_{[0,n]}E_a(t,X(t))\le C_S(M_S/m_S)E_a(0,0)$.
The left side increases with $n$ to the half-line supremum, while the right is independent of $n$, proving \eqref{I:eq:global}.
Also $\J_*$ is nonincreasing and bounded below by zero, giving a finite limit $\J_\infty$.
In $\J_*(n)+\int_0^n\D_*(t)\,dt=\J_*(0)$ let $n\to\infty$
and apply monotone convergence to nonnegative dissipation to obtain
\[
 \int_0^\infty \D_*(t)\,dt
 =\J_*(0)-\lim_{t\to\infty}\J_*(t)\le \J_*(0).
\]

Proposition~\ref{I:p:asymp} applies to this choice of $Y$. It determines $G_L(q_0)=\mathcal M(0,0)$ and gives the integrability and decay of $\dot X$ as well as $X(t)=o(\sqrt t)$. Proposition~\ref{I:p:escape} now gives $\J_\infty=0$ and whole-line convergence with this same $q_0$. Substitution in the last display proves \eqref{I:eq:global-d}. Section~\ref{I:physical-decay} then gives \eqref{I:physical-limit} for the same center.

\textit{(ii) Regular physical data.}

Apply Proposition~\ref{II:p:exist} with $\nu=1$ and $b=\alpha=\gamma$. Keep the fixed smooth connections of that proposition. Their differences from $(v^S,u^S)$ belong to $H^k(\R)$ for every integer $k\ge0$ by Lemma~\ref{I:lem:profile}. Thus the hypotheses and the conclusions transfer between the two backgrounds, including the $L^2_tH^{m+1}_x$ estimate for the velocity on finite time intervals. The lower bound in the hypothesis and the Sobolev embedding give a compact positive initial volume range. The proposition gives global existence and uniqueness. Its proof uses the finite-interval estimates for general viscosities and is independent of the present global conclusion.

To apply the estimates we check every effective solution requirement for regular physical solutions.
On finite intervals $v$ and $v^S$ take values in a compact positive interval, with $v-v^S$ continuous in time in $H^m$.
By one-dimensional embedding $v(t)-v(r)$ vanishes uniformly as $t\to r$. Write
\[
 \p_xp(v(t))-\p_xp(v(r))
 =p'(v(t))\big(v_x(t)-v_x(r)\big)
   +\big(p'(v(t))-p'(v(r))\big)v_x(r).
\]
The first term vanishes in $L^2$ and so does the second since $p'$ is Lipschitz there and $v_x(r)\in L^2$.
Thus $\p_xp(v)\in C_tL^2_x$ and
$h-h^S=(u-u^S)+\p_x(p(v)-P)\in C_tL^2_x$.
Transforming equations as in Section~\ref{I:profiles} gives the effective system. Pass to traveling coordinates by the translation formula in Section~\ref{I:main},
so the effective state satisfies Definition~\ref{I:class} on each finite interval. At $t=0$,
\[
  h_0-h^S=u_0-u^S+\partial_x[p(v_0)-p(v^S)] .
\]
Both terms are square integrable by the initial $H^m$ bound and positivity. The same compact volume range gives $Q(v_0|v^S)\le C|v_0-v^S|^2$. Substitution gives the stated $E_0$ and part~\textup{(i)} now applies.
\end{proof}

\section{Uniform stability estimates for the viscous profile}\label{II:profiles}

We return to \eqref{II:ns}--\eqref{II:range}. Recall that
\[
 \delta=b\nu/\alpha,\qquad \vartheta=\alpha/\gamma,\qquad \beta=\gamma-\alpha.
\]
The two parameters $\delta$ and $\vartheta$ govern the width of the viscous layer and the power of the pressure in the diffusion, respectively. We shall use the same curve of effective states as in \eqref{I:intro:curve}, with a new parametrization by the spatial variable.

\subsection{Traveling wave equations and pressure parametrization}\label{II:sec:tw-front}
We construct a $1$-shock. Fix $v_->v_+>0$ and set $s=-\sigma>0$.
To distinguish volume and pressure differentiation, write
\[
 d(v)=-p'(v)=\gamma v^{-\gamma-1},\qquad
 \kappa(v)=-\frac{d}{dv}v^{-\alpha}=\alpha v^{-\alpha-1},\qquad
 g(r)=\frac{d}{dr}r^\vartheta=\vartheta r^{\vartheta-1}.
\]
Here $d(v)=\lambda(v)^2$ depends on the pressure law, $\kappa(v)$ on the viscosity exponent,
and $g$ differentiates in pressure level $r$ rather than volume $v$. All three functions are positive on the positive half-line. From $\gamma\vartheta=\alpha$ and $\beta=\gamma-\alpha$,
\[
 g(p(v))=\vartheta v^\beta,\qquad g(p(v))d(v)=\kappa(v),\qquad
 \delta\kappa(v)=\nu\mu(v)/v .
\]

Write $P^\nu=p(v^{S,\nu})$ where superscript $S,\nu$ denotes the profile for the given states at viscosity $\nu$.

For the profile equations write $(W,B,H,P)=(v^{S,\nu},u^{S,\nu},h^{S,\nu},P^\nu)$.
They depend only on $\xi=x-\sigma t$. A prime on these components denotes $d/d\xi$.
As in Section~\ref{I:intro:ode}, the physical equations and the effective equations reduce to
\begin{align}
 sW'=B',\qquad sB'+P'&=\nu\big(\mu(W)B'/W\big)',\label{II:eq:twIIphys}\\
 sW'-H'=-\delta(P^\vartheta)'',\qquad sH'+P'&=0,\qquad H=B+\delta(P^\vartheta)' .
 \label{II:eq:twIIeff}
\end{align}
Here $P=p(W)$ and $(W,B)(\pm\infty)=(v_\pm,u_\pm)$.
Since $sH+P$ is constant, $(P^\vartheta)'$ has limits at both ends.
They vanish because $P^\vartheta$ has finite limits. Thus $H(\pm\infty)=u_\pm$
and $P',W',B'$ tend to zero. Integration gives
\begin{equation}\label{II:eq:twIIphysint}
 B-u_-=s(W-v_-),\qquad
 s(B-u_-)+P-p_-=\nu\frac{\mu(W)}W B'.
\end{equation}
Letting $\xi\to+\infty$ recovers \eqref{II:rh}. Integrating \eqref{II:eq:twIIeff} similarly yields
\begin{equation}\label{II:eq:twIIeffint}
 s(W-v_-)-(H-u_-)=-\delta(P^\vartheta)',\qquad
 s(H-u_-)+P-p_-=0.
\end{equation}
The latter identity determines the effective state curve. With $r\in[p_-,p_+]$ denoting a pressure level put
\begin{equation}\label{II:eq:twIIstate}
 V(r)=p^{-1}(r)=r^{-1/\gamma},\qquad h_c=u_-+p_-/s=u_++p_+/s,\qquad
 S(r)=\big(V(r),h_c-r/s\big).
\end{equation}
The explicit velocities on the profile differ at pressure $r$ by
\[
 F(r)=\big(h_c-r/s\big)-\big(u_-+s(V(r)-v_-)\big)
     =s(v_--V(r))-\frac{r-p_-}{s}.
\]
We have $H-B=F(P)$ and by definition $H-B=\delta g(P)P'$.
Writing $F_\vartheta(r)=F(r)/g(r)$ and restoring the original profile notation yields
\begin{equation}\label{II:prof}
 \begin{gathered}
 (v^{S,\nu},h^{S,\nu})=S(P^\nu),\qquad
 u^{S,\nu}=u_-+s(v^{S,\nu}-v_-),\\
 \delta g(P^\nu)(P^\nu)'=F(P^\nu),
 \qquad \delta(P^\nu)'=F_\vartheta(P^\nu).
 \end{gathered}
\end{equation}
Conversely, \eqref{II:prof} gives both effective first integrals and
$\nu\mu(W)B'/W=-sF(P)=s(B-u_-)+P-p_-$. This verifies the physical equations as well.
The state curve $S$ is independent of viscosity. The slope along it depends on both
$\vartheta$ and $\delta$.
\subsection{Construction on the whole line}\label{II:tw:construction}
Fix the middle pressure $r_m=(p_-+p_+)/2$ to remove translation freedom. Given $\nu>0$, seek a smooth function
$P^\nu:\R\to(p_-,p_+)$ satisfying the ODE in \eqref{II:prof} and
\begin{equation}\label{II:profile:ivp}
 \frac{dP^\nu}{d\xi}=\frac1\delta F_\vartheta(P^\nu),\qquad
 P^\nu(0)=r_m,\qquad
 P^\nu(-\infty)=p_-,\quad P^\nu(+\infty)=p_+ .
\end{equation}
As in Lemma~\ref{I:lem:profile}, \eqref{II:rh} gives $F(p_\pm)=0$
and $F''=-sV''<0$ gives strict positivity between the endpoints.
Division by the smooth positive function $g$ preserves this sign and the simple zeros.
Their derivatives are
\begin{equation}\label{II:tw:rates}
 c_i:=F_\vartheta'(p_i)=\frac{F'(p_i)}{g(p_i)}
 =\frac{s^2-\lambda(v_i)^2}{s\,g(p_i)\lambda(v_i)^2}.
\end{equation}
Here $F'(r)=-sV'(r)-1/s$. By \eqref{I:char:lax} and $\sigma=-s<0$,
we have $\lambda(v_-)^2<s^2<\lambda(v_+)^2$. Thus $c_->0>c_+$.
The exponents in $\xi$ are $c_i/\delta$.
The separation of variables in the proof of Lemma~\ref{I:lem:profile} now gives
\begin{equation}\label{II:scale}
 K_\vartheta(r):=\int_{r_m}^r\frac{dz}{F_\vartheta(z)}
             =\int_{r_m}^r\frac{g(z)}{F(z)}\,dz,\qquad
 K_\vartheta(P^\nu(\xi))=\frac{\xi}{\delta}.
\end{equation}
Since the zeros are simple, the function
\[
 B_i(r)=\frac{1}{F_\vartheta(r)}-\frac1{c_i(r-p_i)}
\]
extends continuously to $p_i$ by Taylor's formula. Integrating from $r_m$, we have
\[
 K_\vartheta(r)=\frac1{c_i}\log\frac{|r-p_i|}{|r_m-p_i|}+\int_{r_m}^r B_i(z)\,dz .
\]
Thus $K_\vartheta(r)\to-\infty$ as $r\downarrow p_-$ and $K_\vartheta(r)\to+\infty$ as $r\uparrow p_+$.

Since $K_\vartheta'(r)=1/F_\vartheta(r)>0$, these limits and the intermediate value theorem make
$K_\vartheta$ a strictly increasing bijection from $(p_-,p_+)$ onto $\R$. Put
\[
 P_*=K_\vartheta^{-1},\qquad P^\nu(\xi)=P_*(\xi/\delta).
\]
The inverse is smooth, solves \eqref{II:profile:ivp} after rescaling, and is unique
with this normalization. Any connecting profile crosses the middle pressure, so
uniqueness for the scalar equation gives uniqueness up to translation. In particular
\[
 (v^{S,\nu})'=-\frac{(P^\nu)'}{\lambda(v^{S,\nu})^2}<0,\qquad
 (u^{S,\nu})'=s(v^{S,\nu})'<0,\qquad (h^{S,\nu})'=-\frac{(P^\nu)'}s<0 .
\]

For a $2$-shock apply the reflection of Section~\ref{II:main}. Under reflection the two velocities change sign and the direction of monotonicity of the pressure is reversed.
Returning to the $1$-shock orientation, for a position $y$ in the mass coordinate we put
\[
 P_y(x)=P^\nu(x-y),\qquad v_y^S=V(P_y),\qquad h_y^S=h_c-P_y/s .
\]
Then $\delta g(P_y)P_y'=F(P_y)$ for every $y$. In the following estimates we work in the original coordinates and keep track of $\delta$ explicitly.
\subsection{Estimates in the viscous layer}
Theorem~\ref{II:th:main} relies on the following viscous estimate. Write
\begin{equation}\label{II:z}
 Z^\nu(t)=\delta\int_\R\vartheta\,p(v^\nu)^{\vartheta-1}|\p_xp(v^\nu)|^2\dx,\qquad
 e_\nu=E_0^\nu+\delta.
\end{equation}
Here $Z^\nu$ is the weighted square integral of the pressure gradient. It comes from the velocity difference,
\[
 \int_\R(h^\nu-u^\nu)\p_xp(v^\nu)\,dx
 =\delta\int_\R\p_x[p(v^\nu)^\vartheta]\,\p_xp(v^\nu)\,dx=Z^\nu(t)\ge0.
\]
The quantity $e_\nu$ adds the layer scale to the initial effective relative entropy. Even if $E_0^\nu=0$, we have $e_\nu>0$.
Section~\ref{II:s:path} determines the position by averaging over intervals of length proportional to $e_\nu$.

\Needspace{5\baselineskip}
\begin{proposition}[Uniform orbital stability and shock displacement]\label{II:th:vis}
Under the end-state and exponent hypotheses of Theorem~\ref{II:th:main}, fix $\nu>0$, $T>0$ and for \eqref{II:ns} take any $\X_T$ solution.
There exists $X_\nu\in W^{1,\infty}(0,T)$, $X_\nu(0)=0$, such that for every $0\le t\le T$,
\begin{align}
 E^\nu(t,X_\nu(t))&\le C_SE_0^\nu,\qquad
 \int_0^t Z^\nu(r)\,dr\le C_S(E_0^\nu+t),\label{II:orbit}\\
 \int_\R\eta\big(U^\nu(t,x)|(\vb,\ub)(x-X_\nu(t))\big)\dx
 &\le C_S e_\nu,\label{II:steph}\\
 |v_--v_+|\,|X_\nu(t)-\sigma t|&\le C_S\sqrt{t E_0^\nu}.\label{II:prepath}
\end{align}
On every subinterval $0\le r<t\le T$ the same curve satisfies
\[
 |v_--v_+|\,|X_\nu(t)-X_\nu(r)-\sigma(t-r)|\le C_S\sqrt{(t-r)E_0^\nu},\qquad
 \int_r^t Z^\nu(q)\,dq\le C_S(E_0^\nu+t-r).
\]
Moreover for almost every $t$,
\begin{equation}\label{II:speed}
 |\dot X_\nu(t)|\le C_S\big(1+\sqrt{\delta Z^\nu(t)/e_\nu}\big).
\end{equation}
Here $C_S$ is independent of $\nu,T$ and perturbation size. For each fixed solution $Z^\nu\in L^\infty(0,T)$ with a possibly solution-dependent bound.
\end{proposition}

We use the same position in \eqref{II:orbit} and \eqref{II:steph}. Against the continuous profile the bound is proportional to initial effective relative entropy.
An error of order $O(\delta)$ due to the viscous layer enters only upon switching to the step. This distinction matters especially when $E_0^\nu\ll\delta$.

Integrating \eqref{II:speed} alone generally fails to yield \eqref{II:prepath} because the constant term integrates to an error proportional to $t$.
Section~\ref{II:s:path} estimates separately the instantaneous center speed and the net mass transported across a moving interval.
\par\smallskip\noindent\textit{Orbital stability uniform in the viscosity.}\enspace
For $a\in\mathcal W$ let
\[
 E_a^\nu(t,y)=\int_\R a(x-y)
   \eta\big(U^\nu(t,x)\mid U^{S,\nu}(x-y)\big)\,dx,\qquad
 \mathcal O_a^\nu(t)=\inf_{y\in\R}E_a^\nu(t,y).
\]
For the position of Proposition~\ref{II:th:vis}, \eqref{II:orbit} gives
$E_a^\nu(t,X_\nu(t))\le C_SM(a)E_a^\nu(0,0)/m(a)$.
In particular, for $a=p_{\min}/P^\nu$ with $p_{\min}=\min(p_-,p_+)$ the ratio $M(a)/m(a)=\max(p_-,p_+)/p_{\min}$ is independent of viscosity.

As in Corollary~\ref{I:cor:orbit}, one can start from the best unweighted translate at any time $0\le r<T$. For each fixed $\nu>0$, continuity and coercivity of $E^\nu(r,\cdot)$ follow from the same argument, since $h^{S,\nu}$ has distinct end values. Choose a minimizer $y_r$ and apply Proposition~\ref{II:th:vis} to the solution in the original coordinates translated to $(r,y_r)$. More precisely, put $\widetilde U^\nu(\tau,x)=U^\nu(r+\tau,x+y_r)$. The translated physical variables belong to $\X_{T-r}$ since translating the fixed connections changes them by smooth functions of compact support. If $\widetilde X_\nu$ is the resulting position, then $X_{\nu,r}(t)=y_r+\widetilde X_\nu(t-r)$ satisfies
\begin{equation}\label{II:orbit:min}
 \begin{aligned}
 \sup_{r\le t\le T} E_a^\nu(t,X_{\nu,r}(t))
   &\le C_S\frac{M(a)}{m(a)}\,\mathcal O_a^\nu(r),\qquad a\in\mathcal W,\\
 |v_--v_+|\,|X_{\nu,r}(t)-X_{\nu,r}(\tau)-\sigma(t-\tau)|
   &\le C_S\sqrt{(t-\tau)\mathcal O_1^\nu(r)},\qquad r\le\tau<t\le T .
 \end{aligned}
\end{equation}
Indeed, use the unweighted estimate first and then $\mathcal O_1^\nu(r)\le\mathcal O_a^\nu(r)/m(a)$. Here $X_{\nu,r}$ is the total position, whereas $X_r$ in \eqref{I:orbit:min} is the shift relative to $\sigma t$. When the reference is the step, the bound in \eqref{II:steph} becomes $C_S(\mathcal O_1^\nu(r)+\delta)$. The same sum replaces $e_\nu$ in \eqref{II:speed}. The constant in \eqref{II:orbit:min} is independent of $\nu$, although the Lipschitz bound obtained from \eqref{II:speed} may depend on $\nu$.

For global solutions the averaging radius in Section~\ref{II:s:path} can be fixed independently of the terminal time. With $r$ and the initial minimizing translation fixed, this gives a single $X_{\nu,r}\in W_{\loc}^{1,\infty}([r,\infty))$. In the passage to the inviscid limit we use the original normalization $X_\nu(0)=0$ to retain the prescribed initial interface.

\subsection{Time traces at fixed viscosity}
Fix $\nu$ and suppress its superscript. We have
$v_t=u_x\in L^2_tH^1_x$, so $v-\underline v\in C_tH^1_x$.
For $z=u-\underline u$ the stress derivative is bounded in $L^2_x$ by
$C(\|u_{xx}\|+\|v_x\|\|u_x\|_\infty)$, with $C$ depending on the fixed
solution and viscosity. This bound belongs to $L^2_t$, as does $\|\p_x p(v)\|$.
Thus $z_t\in L^2_tL^2_x$. Apply the intermediate space trace argument of
Section~\ref{I:local} to $z$ and $\p_x z$, using $z\in L^2_tH^2_x$.
We obtain $z\in C_tH^1_x$ up to both endpoints. Since
$\p_x[p(v)^\vartheta]=-\kappa(v)v_x\in C_tL^2_x$, the effective velocity
also has the prescribed initial trace. These conclusions concern each fixed viscosity.
\section{Variational contraction for power-law viscosities}\label{II:s:pre}\label{II:s:orb}\label{II:s:diss}\label{II:s:match}

This section and the next prove Proposition~\ref{II:th:vis}. Fix $\nu>0$. It suffices to treat $\sigma=-s<0$. For the given $\X_T$ solution suppress superscript $\nu$,
writing $U=(v,h)$, $\pi=p(v)$. Unqualified space integrals are over $\R$.
Retain profile superscript $S$ to distinguish the actual solution. Subscript $y$ denotes the translation position and $y_t$ a real number chosen at time $t$. First we find for every $t$ a position such that
\[
 E^\nu(t,y_t)\le C_SE_0^\nu,\qquad
 \int_0^t Z^\nu(r)\,dr\le C_S(E_0^\nu+t).
\]
The argument of Sections~\ref{I:minimum} and~\ref{I:dissipation} requires
a new spacing weight for $\vartheta\ne1$. We derive it below and track the factors
of $\delta$ in the slope and dissipation estimates.
\subsection{Weak formulation, profile decay and relative quantities}\label{II:sub:twII}
On finite time intervals a fixed solution takes volume values in a compact subinterval of $(0,\infty)$. Thus $\kappa$, $p$ and their derivatives are bounded on its range.
By $v_t=u_x\in L^2_tH^1_x$ and $v_x\in L^\infty_t L^2_x$ the Sobolev chain rule gives
\[
 \p_t(\pi^\vartheta)=-\kappa(v)u_x,\qquad
 \p_x(\pi^\vartheta)=-\kappa(v)v_x .
\]
Here $\kappa(v)u_x\in L^2_tH^1_x$ since the first term in its spatial derivative,
$\kappa'(v)v_xu_x$, is controlled by $u_x\in L^2_tL^\infty_x$ and the second is $\kappa(v)u_{xx}$.
Commuting mixed derivatives distributionally cancels the viscous terms as in Section~\ref{II:main}, giving
\begin{equation}\label{II:eff}
 v_t=u_x=h_x-\delta(\pi^\vartheta)_{xx},\qquad h_t=-\pi_x,\qquad
 u_t=\delta(\kappa(v)u_x)_x-\pi_x.
\end{equation}
In particular $h_t\in L^\infty_tL^2_x$. In the first equation $h_x$ and $(\pi^\vartheta)_{xx}$ may individually be distributions.
When separating them one first integrates by parts in divergence form. At fixed viscosity, for $\phi\in C_c^\infty([0,T)\times\R)$,
\begin{align*}
 0={}&\int_0^T\!\!\int_\R\big(v\phi_t-h\phi_x-\delta\pi^\vartheta\phi_{xx}\big)\dx\,dt
       +\int_\R v_0^\nu\phi(0,x)\dx,\\
 0={}&\int_0^T\!\!\int_\R\big(h\phi_t+\pi\phi_x\big)\dx\,dt
       +\int_\R h_0^\nu\phi(0,x)\dx.
\end{align*}
In the first identity the last two spatial terms combine into $-\int u\phi_x$.
The initial pairings follow from the preceding time traces. Since $h_0^\nu$ already contains a volume derivative, the change of system also transforms the data.
The endpoint expansion in Section~\ref{II:tw:construction} gives
$|P_*(\zeta)-p_i|\asymp e^{c_i\zeta}$ on the corresponding half-line,
with $\zeta=\xi/\delta$.
To estimate all components let $J$ be any of $r,V(r),h_c-r/s,u_-+s(V(r)-v_-)$.
Set $J_0=J$, $J_{k+1}=F_\vartheta J_k'$.
Differentiating in $\zeta$ a total of $k$ times yields $(d/d\zeta)^k[J(P_*)]=J_k(P_*)$.
For $k\ge1$, $J_k$ is smooth and vanishes at both ends. Hence for any integer $N\ge1$,
\[
 |J(P^\nu(\xi))-J(p_\pm)|
 +\sum_{k=1}^N\delta^k\left|\frac{d^k}{d\xi^k}J(P^\nu(\xi))\right|
 \le C_{S,N} e^{-c_S|\xi|/\delta},\qquad \pm\xi\ge0 .
\]
Thus every positive-order profile derivative belongs to $L^1\cap L^\infty$ and the profile minus its smooth background of Section~\ref{II:main} belongs to every $H^N$.
For any $1\le q<\infty$ raise the first term above to power $q$ and integrate on the half-line to obtain
$C_{S,q}\delta$. Taking $q=2,1$ respectively yields
\begin{align}
 \|P^\nu-p(\vb)\|^2+\|v^{S,\nu}-\vb\|^2+
 \|h^{S,\nu}-\ub\|^2+\|u^{S,\nu}-\ub\|^2&\le C_S\delta,\label{II:tail}\\
 \|P^\nu-p(\vb)\|_{L^1}+\|v^{S,\nu}-\vb\|_{L^1}&\le C_S\delta.\label{II:tailL}
\end{align}
For pressure derivatives we have an exact formula. By $r=P^\nu(\xi)$ and \eqref{II:prof},
\begin{equation}\label{II:gradP}
 \|(P^\nu)'\|^2
 =\int_{\R}\frac{F_\vartheta(P^\nu)}\delta (P^\nu)'\,d\xi
 =\frac1\delta\int_{p_-}^{p_+}F_\vartheta(r)\,dr .
\end{equation}
The same substitution yields
\[
 \delta\int_{\R}g(P^\nu)|(P^\nu)'|^2\,d\xi=\int_{p_-}^{p_+}F(r)\,dr>0 .
\]
Thus even on an exact traveling wave the quantity $Z^\nu$ of Section~\ref{II:profiles} is a viscosity-independent positive number.
This explains why the integrated bound \eqref{II:orbit} includes a term proportional to $t$.

\par\smallskip\noindent\textit{Translation and change of reference.}\enspace
For $y,z\in\R$ write $P_y(x)=P^\nu(x-y)$, $P_z(x)=P^\nu(x-z)$. Subscripts here denote translations rather than derivatives. We need both translation estimates
\begin{equation}\label{II:shiftP}
 \|P_y-P_z\|^2\le C_S\min\{|y-z|,|y-z|^2/\delta\}.
\end{equation}
Indeed for $y<z$, $P_y-P_z=\int_y^z(P^\nu)'(\cdot-a)\,da$.
By monotonicity its $L^1$ norm is $(p_+-p_-)|y-z|$, yielding the first bound by uniform boundedness.
The second bound follows by the integral triangle inequality and \eqref{II:gradP}.
\Needspace{5\baselineskip}
\begin{lemma}[Change of reference and local mass]\label{II:l:compare}
For any $r,z\in[p_-,p_+]$ and $v>0$ we have
\begin{align}
 Q(v|V(z))&\le C_S\{Q(v|V(r))+|r-z|^2\},\label{II:3pt}\\
 |v-V(r)|&\le C_S\{\sqrt{Q(v|V(r))}+Q(v|V(r))\}.\label{II:lone}
\end{align}
If relative to a step at some position $\int\eta((v,h)|(\vb,\ub)(\cdot-y))\dx\le A$
with any finite bound $A$, then for every finite interval $I$ of Lebesgue length $|I|$,
\begin{align}
 \int_I|v-\vb(x-y)|\dx&\le C_S(\sqrt{A|I|}+A),\label{II:masserr}\\
 \int_I(v+|h|^2)\dx&\le C_S(|I|+A).\label{II:mass}
\end{align}
\end{lemma}
\begin{proof}
Lemma~\ref{I:basic} gives \eqref{II:3pt} since $V$ is Lipschitz on the pressure
interval. Its quadratic and linear lower bounds give \eqref{II:lone} inside and
outside $[v_+/2,2v_-]$, respectively. Integrate with $r=p(\vb(x-y))$ and
apply Cauchy--Schwarz to the square root to obtain \eqref{II:masserr}.
Then use $2\sqrt{A|I|}\le A+|I|$ and $h^2\le2(h-\ub)^2+2\ub^2$ for \eqref{II:mass}.
\end{proof}

In particular if $R_1,R_2$ are measurable functions valued in $[p_-,p_+]$,
then by \eqref{II:3pt} and the affine pressure dependence of the second component of $S$,
\begin{equation}\label{II:change}
 \int\eta(U|S(R_2))\dx\le C_S\left(\int\eta(U|S(R_1))\dx+\|R_1-R_2\|^2\right).
\end{equation}
This is the integrated form of \eqref{I:eq:5.2}. For $R_1=P_y$ and
$R_2=p(\vb(\cdot-y))$ the last squared norm is $O(\delta)$ by \eqref{II:tail}.
\par\smallskip\noindent\textit{Effect of power-law diffusion on relative entropy.}\enspace
Compare directly with a fixed profile in traveling coordinates to see the effect of $\vartheta$ on diffusion.
For smooth solutions write $P=P^\nu$, $(W,H)=(v^{S,\nu},h^{S,\nu})$,
$D=\pi-P$, $K=h-H$, $L=(\pi^\vartheta-P^\vartheta)_\xi$,
$\eta_{\rm rel}=\eta((v,h)|(W,H))$. Subtracting \eqref{II:eq:twIIeff} from the two traveling-frame equations yields
\[
 v_t=\sigma(v-W)_\xi+K_\xi-\delta L_\xi,\qquad
 h_t=\sigma K_\xi-D_\xi .
\]
Using $(\eta_{\rm rel})_t=-Dv_t+Kh_t$ and
$(\eta_{\rm rel})_\xi=-Dv_\xi+P'(v-W)+KK_\xi$ we obtain
\begin{equation}\label{II:eq:powrelative}
 \p_t\eta_{\rm rel}+\p_\xi(DK-\sigma\eta_{\rm rel}-\delta DL)
 =\sigma W'p(v|W)-\delta D_\xi L.
\end{equation}
The remaining transport term is $\sigma(DW'-P'(v-W))$, giving the first term upon substitution of $P'=p'(W)W'$.
Diffusion contributes
\[
 -\delta D_\xi L
 =-\delta g(\pi)|D_\xi|^2-\delta\big(g(\pi)-g(P)\big)P'D_\xi.
\]
For $\vartheta=1$ we have $g\equiv1$ and the last term vanishes identically. For $\vartheta<1$,
$g$ varies with the actual pressure and $P'$ can be of order $1/\delta$ inside the layer.
We now compare with $S(R)$ in original coordinates, retaining the full power in the pressure ratio derivative.
At low regularity we use the divergence form of \eqref{II:eff} directly without assuming $h_\xi$ is a function.

\subsection{Variational problem and minimizing equation}

Let $R$ denote trial pressure with reference state $S(R)$.
Shift the velocity origin to $h_c$ and write
\[
 k=h-h_c,\qquad e=Q(v)+k^2/2,\qquad e_S(r)=Q(V(r))+r^2/(2s^2).
\]
Expansion gives
\begin{align}
 \frac{\eta(U|S(r))}{r}
 &=\frac e r+v+\frac{k}s+\frac{r}{2s^2}
       -\frac{Q(V(r))}r-V(r),\notag\\
 \p_r\left(\frac{\eta(U|S(r))}{r}\right)&=\frac{e_S(r)-e}{r^2}.
 \label{II:rhoid}
\end{align}
As in Section~\ref{I:sec:spacing}, the factor $1/r$ removes the terms
linear in $v,k$ upon differentiation. The diffusion term changes the
appropriate slope variable. Indeed, completing the pressure square below
leaves the combination
\[
 R_{xx}+(\vartheta-1)R_x^2/R=(R^\vartheta)_{xx}/g(R)
\]
in \eqref{II:mixed}. We therefore measure the spacing in $R^\vartheta$,
whose derivative on the profile is $F(R)/\delta$.
At fixed time let $\mathcal A$ consist of locally absolutely continuous functions $R:\R\to[p_-,p_+]$ satisfying
\[
R_x\ge0\quad\text{a.e.},\qquad
 \lim_{x\to-\infty}R(x)=p_-,\qquad \lim_{x\to+\infty}R(x)=p_+
\]
where $R_x$ denotes the a.e. derivative. Below $q$ denotes the reference slope times the viscosity coefficient and $f$ its profile counterpart at the same pressure.
For $q,f\ge0$ put
\[
 L(q,f)=q\log(q/f)-q+f
       =\sup_{\theta\in\R}\{\theta q-(e^\theta-1)f\}.
\]
For $q,f>0$ choose $\theta=\log(q/f)$ to verify the dual formula.
This extends to the boundary with $L(0,f)=f$, $L(q,0)=+\infty$ for $q>0$, and $L(0,0)=0$.
In particular $L\ge0$ with equality only if $q=f$.
The spacing weight $A(r)$ has positive upper and lower bounds on the closed interval depending only on the shock and equation parameters.
Here $\J(t,R)$ denotes the total cost with reference $S(R(x))$ and $\J_*(t)$ the infimum over variable pressure-level positions. Define
\begin{equation}\label{II:action}
\begin{gathered}
 A(r)=\frac{g(r)}{(1+\vartheta)s},\qquad
 \J_*(t)=\inf_{R\in\mathcal A}\J(t,R),\\
 \J(t,R)=\int\left\{\frac{\eta((v,h)|S(R))}{R}
             +A(R)L(\delta R_x,F_\vartheta(R))\right\}\dx.
\end{gathered}
\end{equation}
The solution $U(t,\cdot)$ stays fixed in minimization. Both the entropy weight $1/R$ and spacing weight $A(R)$ depend on the trial reference.
Since $L(cq,cf)=cL(q,f)$ for $c>0$ and $g(R)R_x=(R^\vartheta)_x$, the second integrand term is precisely
\[
 \frac1{(1+\vartheta)s}\,L\big(\delta(R^\vartheta)_x,F(R)\big).
\]
The coefficient $1/((1+\vartheta)s)$ follows by completing the velocity square, see \eqref{II:vcompletion}.

The quantity $\delta$ also sets the spacing scale. At fixed time let
$\widetilde U(z)=U(t,\delta z)$, $\widetilde R(z)=R(\delta z)$. Then
\[
 \J(t,R)=\delta\int_\R
 \left\{\frac{\eta(\widetilde U|S(\widetilde R))}{\widetilde R}
 +A(\widetilde R)L(\widetilde R_z,F_\vartheta(\widetilde R))\right\}dz .
\]
The rescaling maps the admissible classes bijectively onto one another, so the factor $\delta$ remains after minimization.
For a smooth reference with positive derivative the substitution
$x(r)=R^{-1}(r)$ gives the same stretch penalty as in Section~\ref{I:sec:spacing},
now with $z(r)=F_\vartheta(r)/(\delta R_x(x(r)))$ and
\[
 \int A(R)L(\delta R_x,F_\vartheta(R))\dx
 =\delta\int_{p_-}^{p_+} A(r)(z(r)-1-\log z(r))\,dr .
\]
Formula \eqref{II:action} also includes flat pieces. A segment of length $l$
at pressure $r$ contributes $lA(r)F_\vartheta(r)$ to the spacing cost.
Taking $R=P_y$ eliminates the second term, so
\[
 0\le\J_*(t)\le p_-^{-1}\inf_y E^\nu(t,y)<\infty .
\]
We derive the minimizing equation. The upper bound on $\delta R_x$ will allow us to estimate $Z^\nu$ by entropy dissipation.
\Needspace{5\baselineskip}
\begin{lemma}[Existence, equation and slope of a minimizing reference]\label{II:l:el}
At each time the identity $\J(t,R)=\J_*(t)$ holds for a minimizer $R$. Its derivative $R_x$ has an everywhere positive locally absolutely continuous representative $R_x\in AC_{\loc}(\R)$ satisfying almost everywhere
\begin{equation}\label{II:el}
 \delta\left(\frac{R_{xx}}{R_x}+(\vartheta-1)\frac{R_x}{R}\right)
 =\frac{F'(R)}{g(R)}+\frac{e_S(R)-e}{A(R)R^2}.
\end{equation}
Furthermore,
\begin{equation}\label{II:slope}
 0<\delta R_x\le C_S,\qquad R_x(\pm\infty)=0.
\end{equation}
\end{lemma}
\begin{proof}
Use the compactness argument of Lemma~\ref{I:minR} at fixed $\delta>0$.
Here $A$ is bounded above and away from zero, and $F_\vartheta$ is bounded.
Thus $A(r)L(\delta q,F_\vartheta(r))/q\to\infty$ uniformly in $r$ as
$q\to\infty$. A minimizing sequence has locally uniformly integrable
derivatives and, after extraction, converges locally uniformly with
derivatives converging weakly in local $L^1$. For lower semicontinuity,
test the dual formula for $L$ on bounded intervals with bounded measurable
$\theta$. The coefficients $A(R_n),F_\vartheta(R_n)$ converge uniformly
there. Taking pointwise maxima over successive finite sets of rational
test values starting with zero recovers the integral by monotone convergence.
Fatou's lemma handles the entropy term. In particular
$h-h_c+R/s\in L^2$, so $R-P^\nu\in L^2$ since $h-h^{S,\nu}\in L^2$.
The two monotone limits of $R$ must therefore be $p_\pm$.
\par\smallskip\noindent\textit{Local variations at fixed endpoints.}\enspace
To derive stationarity under the order constraint put
\[
 z=\int_{p_-}^R A(r)\,dr,\qquad
 f(z)=(AF_\vartheta)(R)=\frac{F(R)}{(1+\vartheta)s},\qquad
 W(x,z)=\frac{\eta(U(x)|S(R))}{R}+f(z).
\]
Here $z=z(x)$ is a new pressure coordinate. Since $A>0$, one recovers $R$ uniquely from $z$ and
$z=(R^\vartheta-p_-^\vartheta)/((1+\vartheta)s)$. The symbol $W_z$ denotes partial differentiation in this coordinate holding $x$ and the solution fixed.
Fix both boundary values on a finite interval $[l,r]$. By $A(R)L(\delta R_x,F_\vartheta(R))=L(\delta z_x,f(z))$
minimization is equivalent to minimizing over nondecreasing functions the integral
\[
 \int_l^r\{\delta H(z_x)+W(x,z)\}\dx,\qquad H(q)=q\log q,\quad H(0)=0.
\]
Indeed at $z_x>0,f(z)>0$ expand
\[
 L(\delta z_x,f(z))=\delta H(z_x)+f(z)
 +\delta z_x\big(\log\delta-1-\log f(z)\big).
\]
The integral of the last term depends only on endpoint values and equals
the integral of $\delta(\log\delta-1-\log f)$ between $z(l)$ and $z(r)$.
The zeros of $f$ are simple, so this is finite. The substitution holds even
on flat portions by truncating the logarithm and using the chain rule for
absolutely continuous monotone functions. In particular $H(z_x)$ is integrable.
By \eqref{II:rhoid} the derivative of the potential term is
\begin{equation}\label{II:Wz}
 W_z(x,z)=\frac{e_S(R)-e}{A(R)R^2}+\frac{F'(R)}{g(R)}.
\end{equation}
It is bounded in absolute value by $C_S(1+e)$ uniformly in $z$.
Choose $[l,r]$ with $z(r)>z(l)$ and define
\[
 \rho(x)=c\exp\left(\delta^{-1}\int_l^x W_z(y,z(y))\,dy\right),\qquad
 \int_l^r\rho=z(r)-z(l).
\]
The normalization gives $c>0$. As in the fixed-endpoint argument of
Lemma~\ref{I:minR}, compare with $\widehat z(l)=z(l)$,
$\widehat z_x=\rho$ by convex interpolation. Minimality, convexity of $H$
and dominated convergence in the potential term yield
\[
 0\le \int_l^r \{W_z(x,z)(\widehat z-z)
                  +\delta(H(\rho)-H(z_x))\}\dx
 =-\delta\int_l^r L(z_x,\rho)\dx .
\]
The equality uses $W_z=\delta(\log\rho)_x$ and the common endpoints.
Thus $z_x=\rho$ almost everywhere. Such intervals exhaust the line, so
$z_x$ has a positive locally absolutely continuous representative and
$\delta(\log z_x)_x=W_z$.
By $R_x=z_x/A(R)$, $R_x$ is locally absolutely continuous as well. Using
\[
 (\log z_x)_x=\frac{R_{xx}}{R_x}+\frac{A'(R)}{A(R)}R_x
             =\frac{R_{xx}}{R_x}+(\vartheta-1)\frac{R_x}{R},
\]
in \eqref{II:Wz} gives \eqref{II:el}. In particular $R$ is strictly between the end pressures at every finite point.

\par\smallskip\noindent\textit{One-sided slope control.}\enspace
By \eqref{II:Wz} and $e\ge0$,
\[
 \delta(\log z_x)_x\le
 \max_{p_-\le r\le p_+}
 \left(\frac{e_S(r)}{A(r)r^2}+\frac{|F'(r)|}{g(r)}\right)=:C_* .
\]
Only an upper derivative bound enters here, avoiding pointwise control of $e$.
Integrating $x-\delta<y<x$ yields $\log z_x(x)-\log z_x(y)\le C_*(x-y)/\delta\le C_*$,
i.e., $z_x(y)\ge\exp(-C_*)z_x(x)$. Integrating in $y$ and using $R_x=z_x/A(R)$ gives
\[
 \delta R_x(x)\le C_S\delta z_x(x)
 \le C_S\int_{x-\delta}^x z_x(y)\,dy
 \le C_S\int_{p_-}^{p_+}A(r)\,dr .
\]
The local integral in the middle vanishes as $x\to\pm\infty$, giving both end limits.
For the subsequent integrations by parts we also need the total variation of $R_x$. By
$\delta z_{xx}\le C_S z_x$ and $z_x(\pm\infty)=0$ first write on $[-n,n]$
\[
 \int_{-n}^n|z_{xx}|\dx
 =2\int_{-n}^n(z_{xx})_+\dx+z_x(-n)-z_x(n),
 \qquad a_+=\max(a,0).
\]
Letting $n\to\infty$ and using $\int z_x=\int_{p_-}^{p_+}A(r)\,dr$ yields
$\delta\|z_{xx}\|_{L^1}\le C_S$. Next from $z_{xx}=A(R)R_{xx}+A'(R)R_x^2$ and
$\delta\int R_x^2\le\|\delta R_x\|_\infty(p_+-p_-)$ we get
\[
 \delta\|R_{xx}\|_{L^1}+\delta\|R_x\|^2\le C_S .
\]
These scales agree with the exact profile derivatives.
\end{proof}

There is a useful integral form of \eqref{II:el}. Multiplying by $g(R)R_x$ and using $g'/g=(\vartheta-1)/R$ and $g/A=(1+\vartheta)s$ yield
\[
 \big(\delta g(R)R_x-F(R)\big)_x=(1+\vartheta)s\,\frac{R_x}{R^2}\big(e_S(R)-e\big).
\]
The right side is integrable by \eqref{II:slope} and the fixed-time energy bound. Integrating from $-\infty$ to $x$ determines the slope correction at each pressure level. Integration over the whole line gives only its vanishing total integral.

\subsection{Dissipation along solutions}

In \eqref{II:el} the changed viscosity law adds $(\vartheta-1)\delta R_x/R$ on the left.
After completing the pressure gradient square, one integration by parts reproduces precisely this term.
\Needspace{5\baselineskip}
\begin{proposition}[Variational dissipation identity]\label{II:p:diss}
For each fixed viscosity, the minimum in \eqref{II:action} is absolutely continuous. Writing $\D_*=-\J_*'$ at its differentiability times and setting $\D_*=0$ elsewhere, we have
\begin{equation}\label{II:contract:all}
 \displaystyle
 \J_*(t)+\int_r^t\D_*(q)\,dq=\J_*(r)
 \qquad(0\le r\le t\le T).
\end{equation}
For almost every $t$ and every current minimizer $R$,
\begin{align}
 -\J_*'(t)
 ={}&\delta\int\frac{g(\pi)}{R}\left(\pi_x-\frac{\pi R_x}R\right)^2\dx\notag\\
 &+\int\frac{R_x}{R^2}
 \left\{\frac{sY}{2}\left(k+\frac{\pi}{sY}\right)^2
          +G_R(1)-G_R(Y)\right\}\dx\ge0,\label{II:diss}
\end{align}
where
\begin{align*}
 Y&=(\pi/R)^{1+\vartheta},\qquad
 d_1=\frac{1-\vartheta}{1+\vartheta},\qquad d_2=\frac{\gamma-1}{\gamma(1+\vartheta)},\\
 G_r(y)&=\frac{r^2}{2s}y^{d_1}
   +\left(se_S(r)+\frac{r^2F'(r)}{1+\vartheta}\right)y
   -sQ(V(r))y^{1+d_2},\quad y>0.
\end{align*}
Furthermore $Z^\nu(t)\le C_S(1-\J_*'(t))$ almost everywhere.
\end{proposition}
\begin{proof}
We apply the argument of Lemma~\ref{I:envelope} with the reference
frozen in the original coordinates. The spacing term is independent of
time. For every $R$ minimizing at a time $\tau$,
\[
 \|R-P^\nu\|\le s\left(\sqrt{2p_+\J_*(\tau)}
                       +\|h(\tau)-h^{S,\nu}\|\right),\qquad
 \J_*(\tau)\le E^\nu(\tau,0)/p_- .
\]
Time continuity gives a common bound for these quantities at fixed
viscosity. Hence the entropy gradients $(1-\pi/R,k/R+1/s)$ are
uniformly bounded in $L^2_x$ over these references and times, and the
entropy Hessian is bounded on the volume range of the solution.
By \eqref{II:eff}, $U_t=(u_x,-\pi_x)\in L^2_tL^2_x$. The increment
of each frozen cost on $[t_1,t_2]$ is bounded in absolute value by
$C\int_{t_1}^{t_2}\|U_t\|\,dt$. Comparing with the minimizers at both
endpoints proves the same bound for the minimum, hence absolute continuity.

At a differentiability time of $\J_*$ where the $L^2_x$ derivative of
$U-U^{S,\nu}$ exists and satisfies \eqref{II:eff}, Taylor's formula
has remainder $O(\|U(t+a)-U(t)\|^2)=o(|a|)$ for every current minimizer.
This full-measure set is independent of $R$. The frozen cost touches
the minimum from above, giving
\begin{equation}\label{II:envelope}
 \J_*'(t)=\p_t\J(t,R)
 =\int(1-\pi/R)u_x\dx-\int(k/R+1/s)\pi_x\dx .
\end{equation}
No time derivative of the minimizer is needed.
\par\smallskip\noindent\textit{Endpoint fluxes.}\enspace
Take a positive integer $n$. In the first term of \eqref{II:envelope} write $u_x$ as $(u-h_c)_x$ and integrate by parts on $[-n,n]$. Since
$\pi-P^\nu,u-u^{S,\nu}\in H^1$ and $R(\pm\infty)=p_\pm$,
continuous representatives of one-dimensional $H^1(\R)$ functions vanish at infinity, giving $\pi(\pm\infty)=p_\pm$ and $u(\pm\infty)=u_\pm$.
Hence the boundary term $[(1-\pi/R)(u-h_c)]_{-n}^n$ vanishes. Here $[f]_a^b=f(b)-f(a)$.
Substitution of $u-h_c=k-\delta g(\pi)\pi_x$ yields
\[
 (\pi/R)_x(u-h_c)-(k/R+1/s)\pi_x
 =-\delta\frac{g(\pi)}R\pi_x^2+
 \frac{R_x}{R^2}\{\delta g(\pi)\pi\pi_x-\pi k\}-\frac{\pi_x}s .
\]
The first two terms are absolutely integrable by \eqref{II:slope} and solution regularity. Retain the full endpoint difference in the last term,
\[
 -\frac1s\int_{-n}^n\pi_x\dx=-\frac{\pi(n)-\pi(-n)}s
 \longrightarrow-\frac{p_+-p_-}{s}.
\]
Combining gives
\begin{equation}\label{II:frozen}
 \J_*'(t)=-\delta\int\frac{g(\pi)}R\pi_x^2\dx
 +\int\frac{R_x}{R^2}\{\delta g(\pi)\pi\pi_x-\pi k\}\dx-\frac{p_+-p_-}{s}.
\end{equation}

\par\smallskip\noindent\textit{Completing the pressure gradient and velocity squares.}\enspace
Extract from the pressure derivative term of \eqref{II:frozen} the negative square in the first line of \eqref{II:diss}.
Integrate the remainder by parts using $\vartheta\pi^\vartheta\pi_x=\vartheta(\pi^{1+\vartheta})_x/(1+\vartheta)$,
\begin{align}
 &\delta\int g(\pi)\left(-\frac{R_x\pi\pi_x}{R^2}
                  +\frac{R_x^2\pi^2}{R^3}\right)\dx\notag\\
 &=\frac{\delta\vartheta}{1+\vartheta}
   \int\pi^{1+\vartheta}\left\{
      \left(\frac{R_x}{R^2}\right)_x+(1+\vartheta)\frac{R_x^2}{R^3}\right\}\dx\notag\\
 &=\frac{\delta\vartheta}{1+\vartheta}
   \int\frac{\pi^{1+\vartheta}}{R^2}
       \left(R_{xx}+(\vartheta-1)\frac{R_x^2}{R}\right)\dx .\label{II:mixed}
\end{align}
Since $\pi$ is bounded for a fixed solution, $R_x(\pm\infty)=0$, $R_{xx}\in L^1$, global integration by parts is justified.
After substitution of \eqref{II:el} and removal of the common factor $R_x/R^2$ the remaining integrand becomes
\begin{align*}
 \frac{\vartheta}{1+\vartheta}\pi^{1+\vartheta}
 \left(\frac{F'(R)}{g(R)}+\frac{e_S(R)-e}{A(R)R^2}\right)
 =Y\left\{\frac{R^2 F'(R)}{1+\vartheta}+s(e_S(R)-e)\right\}.
\end{align*}
Here we used precisely $A(R)=\vartheta R^{\vartheta-1}/((1+\vartheta)s)$.
Combining with \eqref{II:frozen} and its term $-\pi k$ gives the velocity contribution
\begin{equation}\label{II:vcompletion}
 -\frac{sY}2 k^2-\pi k
 =-\frac{sY}2\left(k+\frac{\pi}{sY}\right)^2+\frac{R^2}{2s}Y^{d_1}.
\end{equation}
The exponent comes from $\pi=R\,Y^{1/(1+\vartheta)}$. Hence
\[
 \frac{\pi^2}{Y}=R^2Y^{2/(1+\vartheta)-1}=R^2Y^{d_1},\qquad
 \frac{Q(v)}{Q(V(R))}
   =\left(\frac{\pi}{R}\right)^{(\gamma-1)/\gamma}=Y^{d_2}.
\]
Thus
\[
 -\pi k+Y\left\{s(e_S(R)-e)+\frac{R^2F'(R)}{1+\vartheta}\right\}
 =-\frac{sY}{2}\left(k+\frac{\pi}{sY}\right)^2+G_R(Y).
\]
This also determines a weight constant. If one writes $A=cg$ before fixing $c$, the quadratic term on the left of \eqref{II:vcompletion}
is $-Yk^2/(2c(1+\vartheta))$. When solution and reference are the same profile,
$\pi=R$, $Y=1$, $k=-R/s$. To maximize the quadratic in $k$ at this state,
we must have $c=1/((1+\vartheta)s)$.

\par\smallskip\noindent\textit{Sign and cancellation of the remainder.}\enspace
It remains to show that $G_r$ for every reference pressure $r$ attains its maximum at $1$.
Since $0\le d_1<1$, $d_2>0$, for each $y>0$ we have
\[
 G_r''(y)=\frac{r^2}{2s}d_1(d_1-1)y^{d_1-2}
       -s Q(V(r))(1+d_2)d_2 y^{d_2-1}<0 .
\]

We must also check stationarity at $y=1$. Since $V(r)=r^{-1/\gamma}$,
$d(V(r))=\gamma r^{1+1/\gamma}$, direct calculation gives
\[
 d_2Q(V(r))=\frac{r^{1-1/\gamma}}{\gamma(1+\vartheta)}
           =\frac{r^2}{(1+\vartheta)d(V(r))},\qquad
 \frac{1+d_1}{2}=\frac1{1+\vartheta}.
\]
Differentiate $G_r$ and use $e_S(r)=Q(V(r))+r^2/(2s^2)$ to eliminate internal energy from the linear term, obtaining
\begin{align*}
 G_r'(1)&=\frac{(1+d_1)r^2}{2s}
         +\frac{r^2}{1+\vartheta}\left(\frac{s}{d(V(r))}-\frac1s\right)
         -sd_2Q(V(r))=0,\\
 G_r(1)&=\frac{r^2}s+\frac{r^2F'(r)}{1+\vartheta}.
\end{align*}
In particular the difference takes the form
\begin{align*}
 G_r(1)-G_r(Y)
 ={}&\frac{r^2}{2s}\{1+d_1(Y-1)-Y^{d_1}\}\\
 &+sQ(V(r))\{Y^{1+d_2}-1-(1+d_2)(Y-1)\}.
\end{align*}
For $\vartheta=1$ the first remainder vanishes, as in
Proposition~\ref{I:dissI}. For $0<\vartheta<1$ both are nonnegative.
By the endpoint conditions,
\[
 \int\frac{R_x}{R^2}G_R(1)\dx
 =\frac{p_+-p_-}{s}+\frac{F(p_+)-F(p_-)}{1+\vartheta}
 =\frac{p_+-p_-}{s}.
\]
This cancels the endpoint flux retained in \eqref{II:frozen} and proves \eqref{II:diss}.

\par\smallskip\noindent\textit{Pressure discrepancy in three regimes.}\enspace
We quantify the remainder to avoid constants depending on bounds for the actual pressure.
Write $D_r(y)=G_r(1)-G_r(y)$. For all $r\in[p_-,p_+]$ and $y>0$,
\[
 c_S\,\mathfrak h(y)\le D_r(y)\le C_S\,\mathfrak h(y),\qquad
 \mathfrak h(y)=
 \begin{cases}
 1,&0<y<1/2,\\
 |y-1|^2,&1/2\le y\le2,\\
 y^{1+d_2},&y>2 .
 \end{cases}
\]
Indeed in the middle range
\[
 D_r(y)=(y-1)^2\int_0^1(1-\theta)
       [-G_r''(1+\theta(y-1))]\,d\theta .
\]
The bracket in the integrand has uniform positive lower and upper bounds. For $y<1/2$
we have $D_r(y)\ge D_r(1/2)$, and both remainders give the upper bound directly, including $d_1=0$.
As $y\to\infty$, $D_r(y)/y^{1+d_2}$ tends uniformly to $sQ(V(r))>0$.
On the remaining compact interval use continuity and strict positivity.
Thus dissipation controls quadratic deviations near the reference and the full higher power at high pressures.
Both comparison constants may depend on the fixed equation exponents.

\par\smallskip\noindent\textit{Control of the actual pressure gradient.}\enspace
To estimate the original pressure dissipation note that $Q(V(r))$ is bounded below positively on the reference interval.
The preceding comparison gives for all $r\in[p_-,p_+]$ and $y>0$
\[
 y\le C_S\big(1+G_r(1)-G_r(y)\big).
\]
Using $g(\pi)\pi^2=\vartheta R^{1+\vartheta}Y$ and \eqref{II:slope} yields
\begin{align*}
 Z^\nu(t)&\le 2\delta\int g(\pi)\left(\pi_x-\frac{\pi R_x}R\right)^2\dx
       +2\vartheta\int R^{\vartheta-1}(\delta R_x)R_xY\dx\\
 &\le -2p_+\J_*'(t)+C_S\int R_xY\dx
 \le C_S(1-\J_*'(t)).
\end{align*}
The last step uses
\[
 \int R_xY\dx
 \le C_S(p_+-p_-)+C_Sp_+^2\int\frac{R_x}{R^2}\{G_R(1)-G_R(Y)\}\dx,
\]
where $\int R_x\dx=p_+-p_-$ and the second line of \eqref{II:diss} controls the remainder.
Thus solution-dependent regularity bounds enter only for differentiation. The final dissipation estimate is uniform in viscosity and solution.
\end{proof}
\par\smallskip\noindent\textit{Equality and integrated dissipation.}\enspace
On the full-measure set of Proposition~\ref{II:p:diss} suppose $-\J_*'(t)=0$. By $R_x>0$ and strict concavity of $G_R$,
we get $Y=1$, hence $\pi=R$ and $k=-R/s$. These first imply $U=S(R)$.
To identify a traveling profile one must still determine its slope at each pressure level.
Substituting $e=e_S(R)$ into \eqref{II:el} and multiplying by $g(R)R_x$ gives
\[
 \delta(g(R)R_x)_x=F'(R)R_x .
\]
Both limits vanish, so $\delta g(R)R_x=F(R)$ and \eqref{II:scale} implies $R=P_y$.
Conversely the exact translate is a zero-cost competitor and at interior differentiability times of the minimum we have $\J_*'=0$. Integrating \eqref{II:diss} gives \eqref{II:contract:all}. If the minimum has equal values at two distinct times, then $\D_*=0$ almost everywhere between them. The preceding characterization forces $\J_*=0$ there and continuity includes both endpoints. Consequently the contraction is strict on any interval starting with positive minimum.
Integrating the gradient bound from Proposition~\ref{II:p:diss} gives
\[
 \int_0^t Z^\nu(r)\,dr\le C_S(t+\J_*(0)-\J_*(t))\le C_S(t+E_0^\nu).
\]
This proves the second bound of \eqref{II:orbit}.
\subsection{Recovery of a single translated profile}

\Needspace{5\baselineskip}
\begin{lemma}\label{II:l:recover}
If $R$ is a minimizer and $R(y)=r_m$, then
\begin{equation}\label{II:recover}
 \int_\R |R(x)-P^\nu(x-y)|^2\,dx\le C_S\int_\R L(\delta R_x,F_\vartheta(R))\,dx .
\end{equation}
\end{lemma}
\begin{proof}
Set $z=(x-y)/\delta$ and $R_*(z)=R(y+\delta z)$. Since $0<R_*',F_\vartheta(R_*)\le C_S$, uniform convexity of $q\log q$ on this range gives
\[
 |R_*'-F_\vartheta(R_*)|^2\le C_S L(R_*',F_\vartheta(R_*)).
\]
Apply the proof of Lemma~\ref{I:recover} with $F_\vartheta$ in place
of $F$. Indeed $\Phi_i=\exp(c_iK_\vartheta)$ on the half-interval
joining $p_i$ to $r_m$ satisfies $\Phi_i' F_\vartheta=c_i\Phi_i$ and
$0<c_S\le|\Phi_i'|\le C_S$ by the endpoint expansion in
Section~\ref{II:tw:construction}. The two half-line estimates with
$R_*(0)=P_*(0)=r_m$ give
$\|R_*-P_*\|^2\le C_S\|R_*'-F_\vartheta(R_*)\|^2$.
Returning to $x$ multiplies both integrals by $\delta$.
\end{proof}

Now take at $t$ any minimizer $R$ and set $R(y_t)=r_m$. By Lemma~\ref{II:l:recover},
\eqref{II:change} and the positive lower bound of $A$ we first obtain
\begin{align*}
 E^\nu(t,y_t)&\le C_S\int\eta(U|S(R))\dx+C_S\int|R-P_{y_t}|^2\dx\\
 &\le C_S\int\left(\frac{\eta(U|S(R))}{R}
                  +A(R)L(\delta R_x,F_\vartheta(R))\right)\dx.
\end{align*}
The second line also uses $R\le p_+$. Thus
\begin{equation}\label{II:equiv}
 E^\nu(t,y_t)\le C_S\J_*(t)\le C_S\J_*(0)\le C_SE_0^\nu.
\end{equation}
Conversely using $P_y$ as competitor yields $\J_*(t)\le p_-^{-1}\inf_y E^\nu(t,y)$.
Hence $\J_*$ is equivalent to relative entropy minimized over translations.
Below we need only $E^\nu(t,y_t)\le C_SE_0^\nu$, so at $t=0$ take $y_0=0$ directly.

\section{The shock position and the local mass flux}\label{II:s:path}\label{II:s:time}

For $\delta=\vartheta=1$ the quantity $v-\p_x h$ satisfies a conservation law with flux $-h$. For $\vartheta\ne1$, the two pressure derivatives in \eqref{II:eq:effIIintro} no longer cancel in that combination. We shall therefore select a position from the specific volume and estimate the resulting physical flux relative to a translate of the viscous profile.

The position supplied by \eqref{II:equiv}, denoted by $y_t$, compares two states only at a given instant.
To control temporal variation we select another shift through mass conservation.
Write $E=E_0^\nu$, $e_\nu=E+\delta$, $j_y^S=j^{S,\nu}(\cdot-y)$, $j=v,u,h$.
By \eqref{II:equiv}, \eqref{II:change} and \eqref{II:tail},
\begin{equation}\label{II:anycenter}
 \int\eta(U|(\vb,\ub)(x-y_t))\dx\le C_S e_\nu .
\end{equation}
When $0\le\beta\le1$, by $u-h=-\delta g(\pi)\pi_x$, Cauchy's inequality and \eqref{II:mass},
for every finite interval $I$ we have
\begin{equation}\label{II:corr}
 \int_I|u-h|\dx\le
 \sqrt{\delta Z^\nu(t)}\left(\int_I g(\pi)\dx\right)^{1/2}
 \le C_S\sqrt{\delta Z^\nu(t)(|I|+e_\nu)} .
\end{equation}
Here we used $g(\pi)=\vartheta v^\beta$ and $0\le\beta\le1$. The bound is independent of interval location.

\subsection{Position from local averages of specific volume}

Both the layer width and the perturbation determine the averaging scale. Take a smooth even nonnegative probability kernel
supported on $[-1,1]$, denoted by $K$, strictly positive near zero.
Suppose $\ell>0$ and set $K_\ell(x)=\ell^{-1}K(x/\ell)$.
If $\int\eta(U|(\vb,\ub)(\cdot-y_t))\dx\le C_S e_\nu$ apply \eqref{II:masserr}
on $[y-\ell,y+\ell]$ to obtain
\[
 \sup_y\left|\int K_\ell(x-y)\big(v-\vb(x-y_t)\big)\dx\right|
 \le C_{S,K}\left(\sqrt{e_\nu/\ell}+e_\nu/\ell\right).
\]
Replacing $K$ by $K'$ gives the same estimate with constants depending on $K$. Since $(K')_\ell=\ell(K_\ell)'$, this bounds the slope error times $\ell$.
The average step has slope of order $1/\ell$ near the center,
so choosing $\ell$ a sufficiently large multiple of $e_\nu$ makes the errors in average and scaled slope simultaneously small.
Conversion from average error to location error, however, requires another factor $\ell$.
Retaining the step as reference here, even at $E=0$ this method would yield only
an error of order $C_{S,K}(\sqrt{\ell\delta}+\delta)$.

Use the step first to prove existence and uniqueness of the midpoint of averaged volume, then the viscous profile to estimate its distance from $y_t$.
The second comparison matters especially when $E$ lies below the profile width $\delta$.
\Needspace{5\baselineskip}
\begin{lemma}[Shift determined by local averaging]\label{II:l:center}
Fix a smooth even probability kernel $\rho$ supported on $[-1,1]$ and positive on $(-1,1)$. There is an $M$ depending only on the kernel, the shock and the constitutive parameters such that, for $\ell=M e_\nu$, equation \eqref{II:center} has a unique root $Y_\nu(t)$ at every time. The position $X_\nu=Y_\nu-Y_\nu(0)$ belongs to $W^{1,\infty}(0,T)$ and simultaneously satisfies
\eqref{II:orbit}, \eqref{II:steph} and \eqref{II:speed}.
\end{lemma}
\begin{proof}
Use this same kernel throughout the section.
Set $\ell =M e_\nu$ with $M$ a sufficiently large constant fixed below, $\rho_\ell(x)=\rho(x/\ell)/\ell$.
Here $\ell$ denotes averaging radius. Choosing it proportional to $E+\delta$ makes local mass error divided by $\ell$ uniformly small.
Define $Y_\nu(t)$ as the root in the real variable $y$ of
\begin{equation}\label{II:center}
 B(t,y):=\int\rho_\ell(x-y)v(t,x)\dx=\frac{v_-+v_+}{2}
\end{equation}
To prove existence and uniqueness replace $v$ by $\vb(x-y_t)$ and denote the left side by $B_0(t,y)$.
By \eqref{II:masserr} uniformly in $y$ we have
\begin{align*}
 |B-B_0|+\ell |\p_y B-\p_y B_0|
 &\le\frac{C}{\ell}\int_{|x-y|\le \ell}|v(t,x)-\vb(x-y_t)|\dx\\
 &\le C_S(M^{-1/2}+M^{-1}).
\end{align*}
Here $\ell\|\rho_\ell'\|_\infty=\|\rho'\|_\infty/\ell$, so the same local mass bound applies after kernel differentiation.
Write the step as $v_++(v_--v_+)\mathbf 1_{\{x\le y_t\}}$ and set $z=(x-y)/\ell$ in the averaging integral.
Then $x\le y_t$ is equivalent to $z\le(y_t-y)/\ell$. Differentiating the upper limit and using evenness of $\rho$ yields
\[
 B_0(t,y)=v_++(v_--v_+)\int_{-\infty}^{(y_t-y)/\ell}\rho(z)\,dz,\qquad
 \p_y B_0=(v_+-v_-)\rho_\ell(y-y_t).
\]
The function $B_0$ takes the middle value at $y_t$. Set
\[
 c_1=(v_--v_+)\int_0^{1/2}\rho,\qquad
 c_2=(v_--v_+)\min_{[-1/2,1/2]}\rho .
\]
For $|y-y_t|\ge \ell/2$, $B_0$ differs from the middle value by at least $c_1>0$,
while for $|y-y_t|\le \ell/2$ we have $-\p_yB_0\ge c_2/\ell$.
Fix $M\ge1$ large enough that the errors above fall below $\min(c_1,c_2)/2$.
Then $B$ straddles the middle value at the central interval endpoints, never equals it outside and decreases strictly inside.
Hence the root is unique and
\begin{equation}\label{II:centerslope}
 |Y_\nu(t)-y_t|<\ell/2,\qquad
-\p_y B(t,y)\ge c_2/(2\ell)\quad\text{for }|y-y_t|\le \ell/2 .
\end{equation}
This permits $v(t,\cdot)$ itself to cross the midpoint repeatedly.
Equation \eqref{II:center} uses only the actual solution. No measurable choice of $y_t$ is needed.

Testing mass conservation with the translated kernel gives
\[
 \p_t B(t,y)=-\int\rho_\ell'(x-y)u(t,x)\dx,\qquad
 \p_y B(t,y)=-\int\rho_\ell'(x-y)v(t,x)\dx .
\]
The first identity is initially distributional in $t$. On any bounded $y$ interval the kernels share a compact support.
By temporal continuity of $u,v$ in local $L^2$ and continuity of the kernel and derivatives in $y$ into $L^2$,
both right sides are jointly continuous in $(t,y)$. Hence the first gives the classical time derivative as well.
To justify this passage denote the first right side by $D(t,y)$.
For fixed $y$ the continuous function
$B(t,y)-B(0,y)-\int_0^tD(r,y)\,dr$ has zero distributional derivative and vanishes at $t=0$,
hence vanishes on the closed interval. Joint continuity of $D$ gives that of $\p_tB$.
By the implicit function theorem and uniqueness the local curves join into one $C^1$ curve with one-sided endpoint derivatives.
Differentiating along $B(t,Y_\nu(t))=(v_-+v_+)/2$ gives
\[
 \dot Y_\nu(t)=-\frac{\p_t B(t,Y_\nu(t))}{\p_y B(t,Y_\nu(t))}.
\]
The denominator is bounded away from zero by \eqref{II:centerslope}. In the numerator retain the sign of the test derivative.
Taking absolute values inside the integral first would require estimating $\int_{I_t}|u-h|\dx$, where $I_t=[Y_\nu(t)-\ell,Y_\nu(t)+\ell]$.
When $\beta>1$, \eqref{II:mass} gives no upper bound for $\int_{I_t}v^\beta\dx$.
Hence we estimate $\int\rho_\ell'(x-Y_\nu(t))(u-h)\dx$ directly.

Set $w=\pi^\vartheta$, $w_1=\min(w,1)$, $w_2=(w-1)_+$.
The low-pressure part $w_1$ is bounded and its spatial derivative can be transferred to the kernel. At high pressure
$\p_x w_2={\bf1}_{\{\pi>1\}}g(\pi)\pi_x$ almost everywhere
and when $\pi>1$, $g(\pi)=\vartheta\pi^{\vartheta-1}\le\vartheta$.
Both truncations belong locally to $H^1$, so integration by parts introduces no interior boundary terms.
Abbreviate the kernel translated to $Y_\nu(t)$ by $\rho_{\ell,Y}$. Since $u-h=-\delta w_x$,
\begin{align}
 \ell\left|\int\rho_{\ell,Y}'(u-h)\dx\right|
 &\le \delta\ell\|\rho_\ell''\|_{L^1}
    +\delta\ell\|\rho_\ell'\|
       \left(\vartheta\int g(\pi)\pi_x^2\dx\right)^{1/2}\notag\\
 &\le C_S\left(\frac{\delta}{\ell}
       +\sqrt{\frac{\delta Z^\nu(t)}{\ell}}\right).
 \label{II:eq:clipped}
\end{align}
Here $\|\rho_\ell''\|_{L^1}=\ell^{-2}\|\rho''\|_{L^1}$,
$\|\rho_\ell'\|=\ell^{-3/2}\|\rho'\|$. On the other hand,
\[
 \ell\left|\int\rho_{\ell,Y}'h\dx\right|
 \le \ell\|\rho_\ell'\|\|h\|_{L^2(I_t)}
 \le C_S\ell^{-1/2}\sqrt{\ell+e_\nu}\le C_S .
\]
The last step used \eqref{II:mass} and $\ell=M e_\nu\ge e_\nu$. Since $\delta\le e_\nu$, substitution in the implicit derivative formula gives
\[
 |\dot Y_\nu(t)|\le C_S\left(1+\sqrt{\delta Z^\nu(t)/\ell}\right).
\]
Take
\[
 X_\nu(t)=Y_\nu(t)-Y_\nu(0).
\]
This gives \eqref{II:speed}. For fixed solution $\pi_x\in L^\infty_tL^2_x$, $g(\pi)$ is bounded,
so $Z^\nu\in L^\infty(0,T)$ and hence $X_\nu\in W^{1,\infty}(0,T)$.

To transfer \eqref{II:equiv} to this position apply the same kernel to the exact profile and let $d_\nu$ satisfy
\[
 \int\rho_\ell(x-d_\nu)v^{S,\nu}(x)\dx=\frac{v_-+v_+}2.
\]
Strict monotonicity and the end states determine $d_\nu$ uniquely. By \eqref{II:tailL},
\[
 \sup_y\left|\int\rho_\ell(x-y)(v^{S,\nu}(x)-\vb(x))\dx\right|
 \le C_S\delta/\ell \le C_S/M .
\]
Choose $M$ so this too lies below $c_1/2$. Then $|d_\nu|<\ell/2$.
This $d_\nu$ locates the average midpoint of the exact profile, unrelated to the earlier function $d(v)=-p'(v)$. It depends on radius and profile and may differ from zero, but is time independent.

In fact $|d_\nu|\le C_S\delta$. Write
$B_{\rm step}(y)=\int\rho_\ell(x-y)\vb(x)\dx$.
By $|d_\nu|<\ell/2$ and validity of $-\p_y B_{\rm step}\ge c_2/\ell$ on this interval,
\[
 \frac{c_2}{\ell}|d_\nu|
 \le |B_{\rm step}(d_\nu)-B_{\rm step}(0)|
 =\left|\int\rho_\ell(x-d_\nu)(\vb(x)-v^{S,\nu}(x))\dx\right|
 \le C_S\delta/\ell .
\]
Even with this finer bound, if $E/\delta$ is small, simply dropping $d_\nu$ when comparing two profiles may incur excessive error.
We therefore compare at the average midpoint of the same exact profile throughout.
For the translated profile $v^S_{y_t}$
the midpoint is precisely $y_t+d_\nu$. Hence
\begin{align*}
 \left|B(t,y_t+d_\nu)-\frac{v_-+v_+}2\right|
 &=\left|\int\rho_\ell(x-y_t-d_\nu)(v-v_{y_t}^S)\dx\right|\\
 &\le C_S(\sqrt{E/\ell}+E/\ell),
\end{align*}
using \eqref{II:lone}, \eqref{II:equiv} and Cauchy's inequality.
Both $y_t+d_\nu$ and $Y_\nu(t)$ lie in the interval of \eqref{II:centerslope}. The mean value theorem bounds their distance by $2\ell/c_2$ times the average error above, so
\[
 |Y_\nu(t)-y_t-d_\nu|\le C_S(\sqrt{\ell E}+E).
\]
At $t=0$ use the same estimate and $y_0=0$. Note
\[
 X_\nu(t)-y_t=(Y_\nu(t)-y_t-d_\nu)-(Y_\nu(0)-d_\nu).
\]
The same $d_\nu$ cancels between terms. Now $\ell =M(E+\delta)$ and $E\le \sqrt{(E+\delta)E}$ give
\[
 |X_\nu(t)-y_t|\le C_S\sqrt{(E+\delta)E}.
\]
For $E\ge\delta$ the right side is at most $C_SE$. For $E<\delta$ it is at most $C_S\sqrt{\delta E}$.
Apply respectively the linear and quadratic bounds of \eqref{II:shiftP}, namely
\[
 \|P_{X_\nu(t)}-P_{y_t}\|^2\le C_S
 \begin{cases}
 |X_\nu(t)-y_t|,& E\ge\delta,\\
 |X_\nu(t)-y_t|^2/\delta,&0\le E<\delta.
 \end{cases}
\]
Both lines are at most $C_SE$ even for exactly zero initial effective relative entropy.
Together with \eqref{II:change} and \eqref{II:equiv} this proves the first assertion of \eqref{II:orbit}.
Using the quadratic estimate requires no prior knowledge of $|X_\nu-y_t|<\delta$.
Both displacement bounds hold at any distance. Select them according to the relative sizes of $E$ and $\delta$.
The estimate of $\int_0^t Z^\nu$ follows already from Proposition~\ref{II:p:diss} and is independent of position selection.
Replacing the reference by the step at the same position via \eqref{II:tail} and \eqref{II:change} gives \eqref{II:steph}.

More explicitly suppose $p_z^{\rm step}(x)=p(\vb(x-z))$.
In both lines take $z=X_\nu(t)$ to obtain
\begin{align*}
 E^\nu(t,z)&\le C_S E^\nu(t,y_t)+C_S\|P_z-P_{y_t}\|^2,\\
 \int\eta(U|(\vb,\ub)(x-z))\dx
 &\le C_S E^\nu(t,z)+C_S\|P_z-p_z^{\rm step}\|^2 .
\end{align*}
The added squared norm in the second line equals
$\delta\|P_*-p_0^{\rm step}\|^2$, explaining the extra term in \eqref{II:steph} of size $\delta$.
For the normalized initial profile the first right side vanishes. Then $v,h$ is exactly the profile centered at $X_\nu(t)$, and effective velocity reconstruction gives $u$ as the corresponding physical translate.
Substitute these states in mass conservation and subtract the profile equation to find
$ (\dot X_\nu-\sigma)(v^{S,\nu})^{\prime}(x-X_\nu)=0$.
The strictly negative profile derivative and $X_\nu(0)=0$ imply $X_\nu(t)=\sigma t$.
Thus $Y_\nu(t)=\sigma t+d_\nu$. Subtracting the initial value from $Y_\nu(t)$ also removes the constant averaging bias.
\end{proof}

\subsection{Local flux of physical velocity}

It remains to estimate $X_\nu(t)-\sigma t$. In coordinates moving at speed $\sigma$
the right side of mass conservation is $(u+\sigma v)_x$. By \eqref{II:prof} at any position $y$ we have
$u_y^S+\sigma v_y^S=u_-+\sigma v_-$. We can therefore subtract the profile flux at $X_\nu$ at each time when testing mass conservation.
The preceding \eqref{II:orbit} and \eqref{II:lone} already give for each finite interval $I$
\begin{equation}\label{II:localE}
 \int_I(|v-v_{X_\nu}^S|+|h-h_{X_\nu}^S|)\dx\le C_S(\sqrt{|I|E}+E).
\end{equation}
Even when \eqref{II:corr} applies, a direct comparison of $u,h$ leaves positive error at $E=0$.
We subtract the profile correction as well and transfer the derivative in the difference to the test.
\Needspace{5\baselineskip}
\begin{lemma}[Local flux relative to a translated profile]\label{II:l:flux}
Fix final time $0<t\le T$ and spatial scale $L\ge\max\{t,e_\nu\}$. Here $L$ alone denotes length. Suppose $\psi=\psi(r,x)$ is measurable on $[0,t]\times\R$,
in $x$ of class $C^1$, supported at each time in an interval of length at most $4L$ and satisfies
$\|\psi\|_\infty+L\|\p_x\psi\|_\infty\le L^{-1}$. Then
\begin{equation}\label{II:flux}
 \int_0^t\left(\left|\int\psi(u-u_{X_\nu}^S)\dx\right|
            +\left|\int\psi(v-v_{X_\nu}^S)\dx\right|\right)dr
 \le C_S\sqrt{tE}.
\end{equation}
All quantities are evaluated at integration time $r$, e.g., $u_{X_\nu}^S=u^{S,\nu}(x-X_\nu(r))$.
\end{lemma}
\begin{proof}
By \eqref{II:localE} the two terms for $v,h$ have upper bounds
\[
 C_S\frac{t}{L}\left(\sqrt{LE}+E\right)\le C_St\sqrt{E/L}\le C_S\sqrt{tE},
\]
since $E,t\le L$. Also
\[
 \int\psi(u-u_{X_\nu}^S)\dx
 =\int\psi(h-h_{X_\nu}^S)\dx
   +\delta\int\psi_x(\pi^\vartheta-P_{X_\nu}^\vartheta)\dx,
\]
where $P_{X_\nu}$ is translated rigidly at each time, so its derivative is the same translate of the profile derivative.
More precisely at each fixed time
\[
 (u-u^S_{X_\nu})-(h-h^S_{X_\nu})
   =-\delta\p_x\{\pi^\vartheta-P_{X_\nu}^\vartheta\}
\]
as spatial distributions. The bracket on the right belongs locally to $H^1$ and $\psi$ has compact spatial support,
so there are no boundary terms. Only the integral involving $\psi_x$ needs estimation and no time derivative of $\psi$ is taken.
For $\pi\le 2p_+$ we have
\[
 |\pi^\vartheta-P_{X_\nu}^\vartheta|
 \le C_S\sqrt{Q(v|v^S_{X_\nu})}.
\]
Indeed on $V(2p_+)\le v\le2v_-$, $v\mapsto v^{-\alpha}$ is Lipschitz
while relative energy controls the squared volume difference. On $v>2v_-$ the left side is bounded and relative energy bounded below positively.
Hence on any interval of length at most $4L$, denoted $I$, the integral over this part is at most $C_S\sqrt{LE}$.

At fixed time let the high-pressure set be $H=\{\pi>2p_+\}$. On $H$, $v<V(2p_+)<v_+$,
so $Q(v|v^S_{X_\nu})$ stays uniformly away from zero. By \eqref{II:orbit} we have $|H|\le C_SE$.
Relative internal energy alone controls only pressure of order
$\pi^{(\gamma-1)/\gamma}$. For $\alpha>\gamma-1$ the quantity to integrate,
$\pi^\vartheta=\pi^{\alpha/\gamma}$, may grow faster. Dissipation controls the maximum pressure on $H$. Note
\[
 |(\pi^{(1+\vartheta)/2})_x|^2
     =\frac{(1+\vartheta)^2}{4\vartheta}g(\pi)\pi_x^2 .
\]
For $x\in H$ let $(a,b)$ be the component containing $x$, with $a,b$ denoting its endpoints only. Since $|H|<\infty$ and $\pi$ is continuous,
both endpoints are finite and pressure there equals $2p_+$. Thus
\[
 \pi(x)^{(1+\vartheta)/2}
 \le(2p_+)^{(1+\vartheta)/2}
     +C_\vartheta\sqrt{b-a}\left(\int_a^b g(\pi)\pi_x^2\dx\right)^{1/2}.
\]
By $b-a\le|H|$,
\begin{equation}\label{II:highmax}
 \|\pi\|_\infty^{1+\vartheta}\le C_S(1+EZ^\nu/\delta).
\end{equation}
Since $0<\vartheta\le1$ we have $\vartheta\le(1+\vartheta)/2$, whence
\[
 \int_H|\pi^\vartheta-P_{X_\nu}^\vartheta|\dx
 \le C_S|H|\big(1+\|\pi\|_\infty^{(1+\vartheta)/2}\big)
 \le C_SE\left(1+\sqrt{EZ^\nu/\delta}\right).
\]
Combining the two regions gives
\begin{equation}\label{II:high}
 \int_I|\pi^\vartheta-P_{X_\nu}^\vartheta|\dx
 \le C_S\left(\sqrt{LE}+E+E\sqrt{EZ^\nu/\delta}\right).
\end{equation}
This pointwise-in-time bound is independent of the location of $I$. Even for moving supports
apply it at each time on any enclosing interval of length at most $4L$,
then integrate the bound involving only $Z^\nu$. Measurability of interval endpoints is unnecessary.
The spatial integral itself is measurable in time by first restricting space to $[-n,n]$ and then letting $n\to\infty$.
Multiply by $\delta\|\psi_x\|_\infty\le\delta/L^2$ and integrate in time.
By Cauchy's inequality and $\int_0^t Z^\nu(r)\,dr\le C_S(E+t)$,
\begin{align*}
 \delta\int_0^t\left|\int\psi_x(\pi^\vartheta-P_{X_\nu}^\vartheta)\dx\right|dr
 &\le C_S\frac{\delta t}{L^2}\sqrt{LE}
   +C_S\frac{\sqrt{\delta}\,E^{3/2}}{L^2}\sqrt{t(E+t)}\\
 &\le C_S\sqrt{tE}.
\end{align*}
For the last step the preceding two terms are $C_S\sqrt{tE}$ times, respectively,
\[
 \frac{\delta}{L}\sqrt{\frac{t}{L}},\qquad
 \frac{E}{L}\sqrt{\frac{\delta}{L}}\sqrt{\frac{E+t}{L}},
\]
which are at most $1$ and $\sqrt{2}$ since $\delta,E,t\le L$. This proves \eqref{II:flux}.
\end{proof}

\subsection{Displacement on an arbitrary time interval}

We finish the proof of Proposition~\ref{II:th:vis}. Fix $0\le r<t\le T$, put $d=t-r$, $a=X_\nu(r)$ and retain the single averaging length $\ell=M e_\nu$ of Lemma~\ref{II:l:center}. We claim that
\begin{equation}\label{II:eq:two-times}
 |v_--v_+|\,|X_\nu(t)-a-\sigma d|\le C_S\sqrt{dE}.
\end{equation}

The starting time must not enter the constant. By Proposition~\ref{II:p:diss},
\[
 \int_r^t Z^\nu(\tau)\,d\tau
  \le C_S\big(d+\J_*(r)-\J_*(t)\big)\le C_S(d+E).
\]
Here $\J_*(r)\le\J_*(0)\le E/p_-$. This proves the claimed dissipation bound and permits the use of Lemma~\ref{II:l:flux} on $[r,t]$ with $L\ge\max\{d,e_\nu\}$ and right hand side $C_S\sqrt{dE}$. Indeed the time integrals of $1$ and $\sqrt{Z^\nu}$ in its proof are now bounded by $d$ and $C_S\sqrt{d(E+d)}$.

\proofstep{The case $d\le\ell$.}
Differentiate \eqref{II:center} at time $\tau$. By $\dot X_\nu=\dot Y_\nu$, $v_t=u_x$ and the constancy of $u^S+\sigma v^S$,
\[
 (\dot X_\nu-\sigma)\partial_yB(\tau,Y_\nu)
 =\int \rho_\ell'(x-Y_\nu)
  \big\{u-u^S_{X_\nu}+\sigma(v-v^S_{X_\nu})\big\}\,dx .
\]
By \eqref{II:centerslope}, $|\partial_yB|^{-1}\le C_S\ell$. The function
$c\ell\rho_\ell'(x-Y_\nu(\tau))$ satisfies the assumptions of the flux lemma at length $\ell$ for $c>0$ sufficiently small, since the first two derivatives of $\rho_\ell$ are bounded by $C\ell^{-2}$ and $C\ell^{-3}$, respectively. It follows that
\[
 |X_\nu(t)-a-\sigma d|\le\int_r^t|\dot X_\nu-\sigma|\,d\tau
 \le C_S\sqrt{dE}.
\]

\proofstep{The case $d>\ell$.}
The speed estimate \eqref{II:speed} and the preceding dissipation bound give
\[
 |X_\nu(t)-a-\sigma d|
 \le C_S d+C_S\sqrt{\delta d(E+d)/e_\nu}\le C_Sd.
\]
We can thus take $L=M_1d$ so large that this displacement is at most $L/2$. Let $\varphi(x)=\chi(x/L)$, with $\chi\in C_c^\infty(-2,2)$, $0\le\chi\le1$ and $\chi=1$ on $[-1,1]$. Put $A(\tau)=a+\sigma(\tau-r)$. Testing the mass equation gives
\[
 \frac{d}{d\tau}\int\varphi(x-A(\tau))v(\tau,x)\,dx
 =-\int\varphi'(x-A(\tau))\{u-u^S_{X_\nu}+\sigma(v-v^S_{X_\nu})\}\,dx .
\]
Only the test function is differentiated in the moving frame. The profile is subtracted afterwards using its constant mass flux. Take $\psi(\tau,x)=c\varphi'(x-A(\tau))$, where $c>0$ is chosen so that $c(\|\chi'\|_\infty+\|\chi''\|_\infty)\le1$. Lemma~\ref{II:l:flux} on $[r,t]$ bounds the time integral of the right hand side in absolute value by $C_S\sqrt{dE}$. At $r$ and $t$ replace $v$ by the wave at the corresponding position $X_\nu$. Each replacement costs at most $C_S(\sqrt{LE}+E)$ by \eqref{II:localE}. Hence, with $J_L(y)=\int\varphi(x)v^{S,\nu}(x-y)\,dx$,
\[
 |J_L(X_\nu(t)-a-\sigma d)-J_L(0)|
 \le C_S(\sqrt{dE}+\sqrt{LE}+E).
\]
Since $\varphi=1$ on $[-L,L]$, for $|y|\le L/2$ we have
\[
 J_L'(y)\ge v^{S,\nu}(-L/2)-v^{S,\nu}(L/2)
 \ge v_--v_+-C_S e^{-c_SL/(2\delta)} .
\]
Enlarging $M_1$ once, we get $J_L'(y)\ge(v_--v_+)/2$ since $d>\ell\ge\delta$. Now $L=M_1d$ and $E<d$ give \eqref{II:eq:two-times}. At $r=0$ we obtain \eqref{II:prepath}. Both cases use the same curve, which propagates with speed $\sigma$ when $E=0$. Reflection gives the result for a $2$-shock.\hfill$\square$

\section{Preparation of the data and compactness of the positions}\label{II:s:limit}

We first construct a family satisfying the stronger preparation in Theorem~\ref{II:th:main}\textup{(i)}. The uniform bounds and compactness estimates themselves require only an upper bound on $E_0^\nu$. We use the almost everywhere convergence in \eqref{II:prepared} when comparing the limiting initial volume with $v_0$, and $E_0^\nu\to\E_0$ when identifying the limiting averaging length and passing to the entropy bound.

\subsection{Smooth preparation and order of limits}\label{II:smooth}

Two competing errors occur. As smooth approximations of rough data improve, the derivative norm of a pressure power can increase.
At fixed smooth data this derivative times viscosity vanishes as viscosity tends to zero.
We combine these limits into a single family for all sufficiently small $\nu$.

\par\smallskip\noindent\textit{Smooth approximation with fixed end states.}\enspace
First construct smooth functions $(v_{0,n},u_{0,n})$ equal to their respective end states outside a compact set for each pair,
with $v_{0,n}$ bounded above and away from zero and
\begin{align}
&v_{0,n}\to v_0\quad\text{in }L^1_{\loc},\qquad
 \|u_{0,n}-u_0\|\to0,\notag\\
 &\int\eta((v_{0,n},u_{0,n})|(\vb,\ub))\dx\longrightarrow \E_0.\label{II:smoothprep}
\end{align}
Choose $n$ so large that $v_\pm\in[1/n,n]$, $|u_\pm|\le n$.
Outside $[-n,n]$ replace data by end states. Inside project specific volume onto $[1/n,n]$ and velocity onto $[-n,n]$.
Denote the results by $(w_n,z_n)$. Explicitly on $|x|\le n$,
\[
 w_n(x)=\max\{1/n,\min(v_0(x),n)\},\qquad
 z_n(x)=\max\{-n,\min(u_0(x),n)\}.
\] Since $Q(\cdot|w)$ has unique minimum at $w$, neither relative entropy component increases pointwise.
Indeed inside $[-n,n]$ each projection lies between the original and the corresponding end value. Outside, relative entropy vanishes.
In particular $|z_n-u_0|\le |u_0-\ub|$ almost everywhere with square-integrable right side on the line.
By dominated convergence the entropy tends to $\E_0$ and $\|z_n-u_0\|\to0$.
By \eqref{II:lone}, $v_0$ is integrable on bounded intervals. Also $w_n\le v_0+\max v_\pm+1$,
so $w_n\to v_0$ in $L^1_{\loc}$.

Fix $n$, choose $0<\epsilon<1$ and mollify both components with the kernel $\rho_\epsilon(x)=\epsilon^{-1}\rho(x/\epsilon)$ of Section~\ref{II:s:path}.
Write $w_{n,\epsilon}(x)=\int\rho_\epsilon(x-y)w_n(y)\,dy$ and similarly for $z_{n,\epsilon}$.
The resulting volume remains in $[1/n,n]$ and both functions coincide with their truncations outside $[-n-1,n+1]$ ($\epsilon<1$).
On this compact interval we have $L^1,L^2$ approximation. The derivative of relative internal energy in the first variable is bounded on the fixed positive interval,
which contains both reference states. Thus the absolute change in total entropy under mollification is bounded by
\[
 C_n\|w_{n,\epsilon}-w_n\|_{L^1}
 +\frac12\|z_{n,\epsilon}-z_n\|
 \big(\|z_{n,\epsilon}-\ub\|+\|z_n-\ub\|\big)
\]
Both computations use the same reference at each point, allowing mollification across the interface near zero.
One can verify mollifier convergence directly on differences on the line. For instance let
$b_n=w_n-\underline v$. Then $b_n$ is bounded with compact support. For $q=1,2$,
\[
 \|w_{n,\epsilon}-w_n\|_{L^q}
 \le \int\rho_\epsilon(y)\|b_n(\cdot-y)-b_n\|_{L^q}\,dy
          +\epsilon\|\underline v'\|_{L^q} .
\]
The first term vanishes by translation continuity in $L^q$ and the second comes from integrating the derivative of the connection.
Use background $\underline u$ similarly for velocity. This avoids global integrability of functions with nonzero far fields.
For each fixed $n$ choose $\epsilon=\epsilon_n$ to keep both norm errors and total entropy error below $1/n$, giving \eqref{II:smoothprep}.
For simultaneous pointwise convergence choose increasing $n_k$ so
\[
 \int_{-k}^k|v_{0,n_k}-v_0|\dx+\|u_{0,n_k}-u_0\|^2<2^{-k}.
\]
To verify almost everywhere convergence, fix any positive integer $m$. For $k\ge m$ we have $[-m,m]\subset[-k,k]$, so Tonelli's theorem gives
\[
 \int_{-m}^m\sum_{k\ge m}
   \left(|v_{0,n_k}-v_0|+|u_{0,n_k}-u_0|^2\right)\dx
 \le\sum_{k\ge m}2^{-k}<\infty .
\]
Hence the summands tend to zero off a null set there. Taking the countable union of these null sets over $m$
gives almost everywhere convergence on the line for both components. Keep $n$ for this subsequence.

\par\smallskip\noindent\textit{Vanishing viscosity for fixed smooth data.}\enspace
Write $H_n=\|\p_x p(v_{0,n})^\vartheta\|<\infty$.
By $\delta=b\nu/\alpha$ and the effective velocity definition,
\begin{align*}
 &\|(u_{0,n}+\delta\p_x p(v_{0,n})^\vartheta
       -u^{S,\nu}-\delta\p_x(P^\nu)^\vartheta)-(u_{0,n}-\ub)\|\\
 &\hspace{12mm}\le \delta H_n+\|u^{S,\nu}-\ub\|
           +\delta\|g(P^\nu)(P^\nu)'\|\le \delta H_n+C_S\sqrt{\delta}.
\end{align*}
The last step uses \eqref{II:tail}, \eqref{II:gradP}.
For internal energy, $\p_r Q(v|V(r))=v-V(r)$ and \eqref{II:tailL} give
\[
 \int\left|Q(v_{0,n}|v^{S,\nu})-Q(v_{0,n}|\vb)\right|\dx
 \le(\|v_{0,n}\|_\infty+\max\{v_-,v_+\})\|P^\nu-p(\vb)\|_{L^1}\le C_n\delta.
\]
Thus for fixed $n$ initial effective relative entropy tends to the entropy in \eqref{II:smoothprep} indexed by $n$.

\par\smallskip\noindent\textit{Diagonal choice.}\enspace
Choose $\nu_n\downarrow0$, $\nu_{n+1}<\nu_n/2$ so that for all $0<\nu\le\nu_n$
the velocity difference norm and internal energy error above are below $1/n$ and $\delta H_n<1/n$.
For $\nu_{n+1}<\nu\le\nu_n$ take $(v_0^\nu,u_0^\nu)=(v_{0,n},u_{0,n})$.
Since $\|u_{0,n}-\ub\|$ is uniformly bounded, the squared norm error is at most
$n^{-1}(2\|u_{0,n}-\ub\|+n^{-1})$, also tending to zero.
This gives \eqref{II:prepared} and all convergences in the first assertion for the full continuous parameter $\nu\downarrow0$.
One null set independent of $\nu$ suffices since the data are constant on each parameter interval.
We require no growth rate for $H_n$ in $n$. For $\nu>\nu_1$ retain the first smooth pair.

For instance bound the two errors by
$\delta H_n+C_*\sqrt\delta$ and $B_n\delta$ with $C_*\ge1$ depending only on profile data
and $B_n\ge1$ determined by $\|v_{0,n}\|_\infty$ and \eqref{II:tailL}.
One may take explicitly $\nu_0=1$,
\[
 \nu_n=\min\left\{\frac{\nu_{n-1}}3,\,
 \frac\alpha b\frac1{3n(1+H_n)},\,
 \frac\alpha b\frac1{9n^2 C_*^2},\,
 \frac\alpha b\frac1{2nB_n}\right\}.
\]
so the errors on each parameter interval are at most $2/(3n)$ and $1/(2n)$ respectively.
To check local convergence as well let
$D^\nu=Q(v_0^\nu|v^{S,\nu})$, $D=Q(v_0|\vb)$.
We know $\int D^\nu\to\int D$ and, outside a null set, $D^\nu\to D$.
Dominated convergence for $\min(D^\nu,D)$ gives $\|D^\nu-D\|_{L^1}\to0$.
Similarly $\|(h_0^\nu-h^{S,\nu})-(u_0-\ub)\|\to0$
since profile error, smoothing error and $\delta H_n$ each vanish.
Thus total effective relative entropy density converges globally in $L^1$ to the prescribed physical relative entropy density.
Here we used separate estimates for the two terms.

Finally verify the observation in Remark~\ref{II:rem:KV} on the same initial family. In $h_0^\nu-h^{S,\nu}$ changing both correction coefficients
from $b\nu/\alpha$ to $\nu$ costs in $L^2$ norm at most
\[
 \left|1-\frac b\alpha\right|
 \left(\nu\|\p_x[(v_0^\nu)^{-\alpha}]\|
       +\nu\|\p_x[(v^{S,\nu})^{-\alpha}]\|\right)=o(1).
\]
The first term in parentheses vanishes by diagonal selection. Since profile pressure lies between $p_-$ and $p_+$, by \eqref{II:gradP}
the second term is at most $C_S\sqrt{\nu}$.
Since $h_0^\nu-h^{S,\nu}$ remains bounded in $L^2$ and relative internal energy is unchanged, the two initial relative entropies have the same limit.
For this preparation the replacement relies on $\delta H_n\to0$
and the profile scaling estimate. Convergence of total effective relative entropy alone need not make the initial velocity correction vanish,
see Section~\ref{II:sec:trace-example}.

The weak equations also verify preparation directly. For $\phi\in C_c^\infty(\R)$,
\[
 \left|\int(h_0^\nu-u_0)\phi\dx\right|
 \le\big(\|u_0^\nu-u_0\|+\delta\|\p_x[(v_0^\nu)^{-\alpha}]\|\big)\|\phi\|\to0.
\]
Similarly $\left|\int(v_0^\nu-v_0)\phi\dx\right|$ is bounded by
$\|\phi\|_\infty\|v_0^\nu-v_0\|_{L^1(\supp\phi)}$.
These pairings enter the initial boundary terms of effective momentum and mass conservation respectively.
Section~\ref{II:sub:joint} still needs positive-time estimates to show that continuous limiting representatives attain these values.
The two convergences serve different purposes, so convergence of total entropy alone cannot replace both.

Each initial pair differs smoothly and compactly from the fixed connections and hence satisfies the hypotheses in Appendix~\ref{II:app:exist}
of Proposition~\ref{II:p:exist}, which gives global existence. We need only existence, with no uniformity in $\nu$ of the continuation constants.

\subsection{Uniform bounds and weak compactness}\label{II:bounds}

Consider any data satisfying \eqref{II:prepared} and corresponding solutions. Let $I$ denote any bounded open interval. Restore superscripts $\nu$, $\delta=b\nu/\alpha$, $e_\nu=E_0^\nu+\delta$. Initial entropy convergence bounds $e_\nu$ uniformly on the sequence.
Directly from \eqref{II:mass} and \eqref{II:steph},
\begin{equation}\label{II:compact}
 \sup_{t\le T}\int_I(v^\nu+|h^\nu|^2)\dx\le C_S(|I|+e_\nu).
\end{equation}
Before comparing velocities we specify the logical order of the local square estimates.
The first estimate in Lemma~\ref{II:lem:impII}, namely \eqref{II:ii:pu}, uses only \eqref{II:compact}, \eqref{II:orbit}, \eqref{II:steph} and the equations.
It is independent of the compactness argument. Under $0<\delta\le1$ it combines with \eqref{II:compact} to give
\[
 \int_0^T\!\!\int_I|u^\nu-h^\nu|^2\dx\dt\le C_{I,T}.
\]
The constant may also depend on $\sup_\nu e_\nu$. This bound alone does not force the difference to vanish.
We first integrate the difference where volume is bounded and then use smallness of the high-volume set.

Fix $M\ge1$, suppress $\nu$ temporarily and set $I_1=I\cap\{v\le M\}$, $I_2=I\setminus I_1$,
both sets possibly time dependent. Since $g(\pi)=\vartheta v^\beta$ and $h-u=\delta g(\pi)\pi_x$,
\begin{align*}
 \left(\int_{I_1}|u-h|\dx\right)^2
 &\le\delta Z^\nu(t)\int_{I_1}g(\pi)\dx
 \le C_S\delta M^{(\beta-1)_+} Z^\nu(t)(|I|+e_\nu),\\
 \left(\int_{I_2}|u-h|\dx\right)^2
 &\le \frac{C_S(|I|+e_\nu)}{M}\int_I|u-h|^2\dx .
\end{align*}
In the first line use on $v\le M$ the estimate $v^\beta\le M^{(\beta-1)_+}(1+v)$
and in the second use $|I_2|\le M^{-1}\int_Iv\dx$. Integrate in time before adding to obtain
\begin{equation}\label{II:eq:splitlarge}
 \int_0^T\left(\int_I|u^\nu-h^\nu|\dx\right)^2\dt
 \le C_{I,T}\big(\delta M^{(\beta-1)_+}+M^{-1}\big).
\end{equation}
For $\beta>1$ take $M=\delta^{-1/\beta}$. For $\beta\le1$ put $M\to\infty$,
or square \eqref{II:corr} directly and integrate, retaining the initial entropy dependence. Thus
\begin{equation}\label{II:uh}
 \|u^\nu-h^\nu\|_{L^2(0,T;L^1(I))}^2
 \le\begin{cases}
 C_S\delta(|I|+e_\nu)(E_0^\nu+T), &0\le\beta\le1,\\
 C_{I,T}\delta^{1/\beta},&\beta>1 .
 \end{cases}
\end{equation}
Taking spatial integrals of the first power first in the mixed norm allows use of the length of the second region.
This is essential for using pressure dissipation for general $\beta\ge0$.

Extract weak-star convergent subsequences on intervals $(-k,k)$ for increasing integers $k$ and diagonalize to obtain
$h^\nu\rightharpoonup^* u_\infty$ on every $L^\infty(0,T;L^2(I))$.
The predual $L^1(0,T;L^2(I))$ is separable and the weak limits agree on restrictions.
By \eqref{II:uh} the difference of $u^\nu$ and $h^\nu$ even tends strongly to zero in $L^2(0,T;L^1(I))$.
Thus physical velocity has the same limit against continuous compactly supported tests. For $\beta\le1$ this step can dispense with \eqref{II:ii:pu}.
More explicitly for a continuous test supported in $[0,T]\times I$, denoted by $\Phi$,
\[
 \left|\iint\Phi(u^\nu-h^\nu)\dx\,dt\right|
 \le \|\Phi\|_{L^2_tL^\infty_x}\|u^\nu-h^\nu\|_{L^2_tL^1(I)}.
\]
For the $\iint \Phi h^\nu$ term use $\Phi\in L^1_tL^2(I)$ directly. This also allows subsequent mass tests nonzero initially.

Take also $\varphi\in C_c^1(I)$. By mass conservation and Cauchy's inequality,
\[
 \left|\int\varphi(x)(v^\nu(t,x)-v^\nu(r,x))\dx\right|
 \le\|\varphi'\|_\infty |t-r|^{1/2}
       \|u^\nu\|_{L^2(0,T;L^1(I))}.
\]
Indeed integrate mass conservation between $r,t$, transfer $\p_x$ to the test $\varphi$ and use Cauchy's inequality in time.
The last norm is bounded uniformly by the following estimate and \eqref{II:compact}, \eqref{II:uh},
\[
 \|u^\nu\|_{L^2_tL^1(I)}\le
 \|u^\nu-h^\nu\|_{L^2_tL^1(I)}
 +\sqrt{T|I|}\,\|h^\nu\|_{L^\infty_tL^2(I)} .
\]
Hence the mass pairings are uniformly bounded and equicontinuous on $[0,T]$.
On each $(-k,k)$ take a countable smooth compactly supported test family dense in uniform norm.
Arzel\`a--Ascoli and diagonal selection give simultaneous uniform convergence of the pairings.
To see that this subsequence handles all tests write
$K_I=\sup_{\nu,t}\int_Iv^\nu(t,x)\dx$, using only parameters in the vanishing sequence.
Given $\varphi\in C_c(I)$ and an approximation $\varphi_j$ in the family, we have
\begin{align*}
 \sup_t\left|\int\varphi(v^\nu-v^{\nu'})\dx\right|
 &\le 2K_I\|\varphi-\varphi_j\|_\infty\\
 &\quad+\sup_t\left|\int\varphi_j(v^\nu-v^{\nu'})\dx\right|.
\end{align*}
Here $\nu,\nu'$ are two subsequence parameters. First choose $j$ making the first term arbitrarily small. Then let both parameters vanish to get the Cauchy property in $C([0,T])$.
The limiting pairings have uniform-norm operator bound $K_I$ on this interval.
At each time the positive linear functional thus defines by Riesz representation a nonnegative measure $dv_\infty(t)$,
\begin{equation}\label{II:vtight}
 \sup_{0\le t\le T}
 \left|\int\varphi(x)v^\nu(t,x)\dx-\int\varphi(x)\,dv_\infty(t)\right|
 \longrightarrow0 .
\end{equation}
giving continuous pairings for this representative. The same argument yields a useful strengthening.
If $\mathcal K\subset C_c(I)$ is compact in uniform norm then \eqref{II:vtight} holds uniformly for
$\varphi\in\mathcal K$. Indeed cover by finitely many balls of uniform radius $\epsilon$ the set $\mathcal K$. In the previous difference estimate replace the second measure by the limit.
The error is at most the maximum error at the centers plus $2K_I\epsilon$.
For any continuous compactly supported space-time test $\Phi$ and sufficiently large $I$,
$\{\Phi(t,\cdot):0\le t\le T\}$ is such a compact family. Integrating gives
\[
 \lim_{\nu\downarrow0}\int_0^T\!\!\int\Phi(t,x)v^\nu(t,x)\dx\,dt
 =\int_0^T\!\!\int\Phi(t,x)\,dv_\infty(t)\,dt
\]
(all subsequent limits follow the chosen subsequence). The inner integral on the right is continuous by local mass bounds and continuity of pairings.
This gives \eqref{II:conv}. In particular no additional concentration in time occurs.
To verify directly the meaning of $dv_\infty(t)\,dt$, for bounded open $O\subset\R$
approximate $\mathbf{1}_O$ increasingly by nonnegative continuous compactly supported functions. Thus $t\mapsto v_\infty(t)(O)$ is measurable.
On bounded open intervals finiteness of the measure and the monotone class theorem extend this to all Borel subsets.
Exhausting the line gives measurability of the family of positive measures. Thus integrating first in space and then time
defines a locally finite space-time measure agreeing with the earlier limit on continuous tests.

For $\varphi\in C_c^1([0,T)\times\R)$ passage to the limit gives
\[
 \int_0^T\!\!\int\varphi_t\,dv_\infty(t)\,dt
 -\int_0^T\!\!\int\varphi_x u_\infty\dx\,dt
 +\int\varphi(0,x)\,dv_\infty(0)=0 .
\]
In particular for $\psi\in C_c^1(\R)$ this identity and continuity of pairings give for all $0\le r\le t\le T$
\[
 \int\psi\,dv_\infty(t)-\int\psi\,dv_\infty(r)
 =-\int_r^t\!\!\int\psi'(x)u_\infty(\tau,x)\dx\,d\tau .
\]
Thus the interior evolution uniquely determines the endpoint pairings as well.
By \eqref{II:vtight}, $dv_\infty(0)$ is the local measure limit of $v_0^\nu\,dx$ on the subsequence.
Fatou's lemma for nonnegative compactly supported tests also gives $dv_\infty(0)\ge v_0\,dx$.
Thus the trace can differ from prescribed volume only by a nonnegative measure.
This proves the first equivalence in the discussion of initial traces following the main theorem. Local $L^1$ convergence implies local measure convergence.
Conversely if initial measures converge along this subsequence to $v_0\,dx$, then for any $0\le\chi\in C_c(\R)$
\[
 \int\chi |v_0^\nu-v_0|\dx
 =\int\chi v_0^\nu\dx+\int\chi v_0\dx-2\int\chi\min(v_0^\nu,v_0)\dx\longrightarrow0.
\]
The last term uses almost everywhere convergence of \eqref{II:prepared} and $0\le\min(v_0^\nu,v_0)\le v_0\in L^1_{\loc}$.
Taking $\chi=1$ on the desired compact interval gives the second equivalence. The preceding preparation satisfies this condition.

\subsection{Short-time pressure integrals and velocity traces}\label{II:sub:joint}
The estimate \eqref{II:uh} alone does not restrict the weak space-time limit of $h^\nu$ to a prescribed time slice.
Effective momentum requires a short-time bound on integrated pressure.
We use uniform bounds on \eqref{II:orbit}, \eqref{II:steph} without the viscosity-dependent lower volume bound of the appendix.

\Needspace{10\baselineskip}
\Needspace{5\baselineskip}
\begin{lemma}\label{II:lem:impII}
For the $\X_T$ solutions of \eqref{II:ns} satisfying \eqref{II:orbit} and \eqref{II:steph}, assume $0<\delta\le1$ and $\sup_\nu e_\nu<\infty$.
Fix a nondegenerate bounded closed interval $J$. For $0\le r<t\le T$ write $\tau=t-r$.
Then
\begin{align}
 \int_r^t\!\!\int_J|u^\nu|^2\dx\,dq &\le C(\tau+\delta),\label{II:ii:pu}\\
 \sup_{x\in J}\int_r^t p(v^\nu(q,x))\,dq
 &\le C(\tau+\sqrt{\delta\tau})^{(\gamma-1)/(3\gamma-1)}
       \qquad (0<\tau\le\tau_0).\label{II:ii:pi}
\end{align}
Here $C,\tau_0>0$ may depend on $J,T,\sup_\nu e_\nu$, the end states and parameters but are independent of $r,t,\nu$.
\end{lemma}
\begin{proof}
Suppress $\nu$ and set $\pi=p(v)$, $w=\pi^\vartheta$.
We may enlarge bounded intervals in advance. On any such $I$, by \eqref{II:compact}, \eqref{II:steph} and $Q'=-p$,
\[
 \sup_{q\in[0,T]}\int_I(v+v^{1-\gamma}+h^2)\dx\le C_I .
\]
First estimate $w$. Take $L>2\max(1,p_-,p_+)$. The uniform positive lower bound on relative internal energy on $\{\pi>L\}$
bounds the length of this open set. On each component integrate from the left endpoint with $m=(1+\vartheta)/2$ to get
\[
 \pi^m-L^m\le C\|(\pi^m)_x\|,\qquad
 \|(\pi^m)_x\|^2=\frac{m^2}{\vartheta\delta} Z^\nu .
\]
This uses pressure continuity for the fixed solution. Since $2\vartheta\le 1+\vartheta$, by \eqref{II:orbit} we have
\begin{equation}\label{II:ii:wc}
 \delta^2\int_r^t(1+\|w(q)\|_\infty^2)\,dq
 \le C\left(\delta^2\tau+\delta\int_r^t Z^\nu(q)\,dq\right)\le C\delta.
\end{equation}

Take $\chi=\zeta^2$ with $\zeta$ smooth, compactly supported and equal to one on $J$. Set
$\Psi(z)=\int_1^z(1-y^{-\alpha})\,dy$.
Direct integration gives $0\le\Psi(z)\le C(1+z+z^{1-\gamma})$, using for $\alpha=1$
$|\log z|\le C_\gamma z^{1-\gamma}$ on $0<z\le1$.
By $h-u=-\delta\p_x\Psi'(v)$ and $u_x=v_t$,
\begin{equation}\label{II:ii:psiu}
 \int\chi u(h-u)\dx
 =\delta\frac d{dq}\int\chi\Psi(v)\dx+\delta\int\chi'u\Psi'(v)\dx .
\end{equation}
At fixed viscosity the chain rule here uses only the individual positive upper and lower bounds on $v$ and $v_t\in L^2_t H^1_x$.
After integration the absolute first contribution is at most $C\delta$.
Use $\chi|uh|\le\chi u^2/4+\chi h^2$,
$\delta|\chi'u\Psi'|\le\chi u^2/4+4\delta^2|\zeta'|^2|\Psi'|^2$,
combine with \eqref{II:ii:wc} and absorb the two squares to obtain \eqref{II:ii:pu}.

Write $D=\tau+\sqrt{\delta\tau}$, $P_{r,q}(x)=\int_r^q\pi(z,x)\,dz$.
Choose a closed interval with $J$ in its interior, denoted $I$, and a smooth $0\le\chi\le1$ supported inside $I$ and equal to one on $J$.
Effective momentum gives
\[
 \p_x P_{r,q}=h(r)-h(q),\qquad
 |P_{r,q}(x)-P_{r,q}(y)|\le C_I|x-y|^{1/2}\quad(x,y\in I).
\]
This leaves a spatial constant undetermined. Set $m_0=\min_I P_{r,t}$. By positivity of pressure,
$0\le P_{r,q}\le P_{r,t}\le m_0+C_I$ for $r\le q\le t$.
Differentiate $\int\chi P_{r,q}v(q)\dx$ and use $v_q=u_x$ to get
\begin{align*}
 \int\chi P_{r,t}v(t)\dx
 &=\int_r^t\!\!\int\chi v^{1-\gamma}\dx\,dq
 -\int_r^t\!\!\int\chi(h(r)-h(q))u(q)\dx\,dq\\
 &\quad-\int_r^t\!\!\int\chi'P_{r,q}u(q)\dx\,dq
 \le C_I D(1+m_0).
\end{align*}
The last step uses the bound from \eqref{II:ii:pu}, namely $\int_r^t\|u(q)\|_{L^2(I)}\,dq\le C_I D$.
For any subinterval $A\subset J$, by H\"older's inequality,
\[
 |A|^\gamma\le\left(\int_A v(t)\dx\right)^{\gamma-1}\int_A v(t)^{1-\gamma}\dx,
 \qquad \int_Av(t)\dx\ge c_I |A|^{\gamma/(\gamma-1)} .
\]
Taking $A=J$ yields weighted integral lower bound $c_Jm_0$. Since $D\le\tau+\sqrt\tau$
we can choose $\tau_0$ uniformly small to absorb the term containing $m_0$ on the right. Thus
$m_0\le CD$ and $\int_J P_{r,t}v(t)\dx\le CD$.
Now let $A$ be the interval in $J$ containing a maximum point of $P_{r,t}$ and having length $\ell$. By the spatial oscillation bound,
\[
 \max_J P_{r,t}\le C\sqrt{\ell}+CD\ell^{-\gamma/(\gamma-1)}.
\]
Choose $\ell=D^{2(\gamma-1)/(3\gamma-1)}$ and decrease $\tau_0$ if necessary to obtain \eqref{II:ii:pi}.
\end{proof}

For $\phi\in C_c^1(I)$ the estimate \eqref{II:ii:pi} gives
\[
 \left|\int_I\phi(h^\nu(t)-h^\nu(r))\dx\right|
 \le\|\phi'\|_{L^1}\sup_{\overline I}P_{r,t}
 \le C\|\phi'\|_{L^1}(\tau+\sqrt\tau)^{(\gamma-1)/(3\gamma-1)}.
\]
On each $(-k,k)$ diagonalize for uniform convergence against countably many smooth tests dense in $L^2$.
By \eqref{II:compact} changing the test from $\phi_j$ to $\phi$ introduces pairing error at most
$C_I\|\phi_j-\phi\|$ uniformly in $t,\nu$. Thus a locally square-integrable function represents the limit at every time.
Its pairings are continuous and time integration identifies it with the preceding $u_\infty$.
Representatives on different intervals agree everywhere by pairing continuity. By \eqref{II:ii:pu} and \eqref{II:uh},
physical velocity is locally bounded in space-time $L^2$ with known limit on smooth tests. Density yields \eqref{II:weak:timeh}.
At $t=0$ the convergence $\|h_0^\nu-u_0\|\to0$ in (i) gives the claimed initial value.
For general preparations we identify only the weak limit of initial effective velocity, without replacing it by the pointwise physical velocity limit.

\subsection{Convergence of positions}\label{II:centers}

By \eqref{II:speed}, \eqref{II:orbit} and $\delta/e_\nu\le1$,
\[
 \int_0^T|\dot X_\nu|^2\,dt
 \le C_S\left(T+\frac{\delta}{e_\nu}(E_0^\nu+T)\right).
\]
The right side is uniformly bounded, so $|X_\nu(t)-X_\nu(r)|\le |t-r|^{1/2}\|\dot X_\nu\|_{L^2(0,T)}$ gives a common modulus.
Together with $X_\nu(0)=0$ this implies uniform boundedness. Arzel\`a--Ascoli gives a further subsequence with $X_\nu\to X_\infty$ in $C([0,T])$.
By \eqref{II:prepath} we obtain the displacement estimate starting at zero.
For fixed $0\le r<t\le T$ replace on the left of \eqref{II:eq:two-times} the position $X_\nu$ by
$X_\infty$ at a cost of at most $2|v_--v_+|\|X_\nu-X_\infty\|_{C([0,T])}$.
This is independent of $r,t$, hence the same limit satisfies
\[
 |v_--v_+|\,|X_\infty(t)-X_\infty(r)-\sigma(t-r)|
 \le C_S\sqrt{(t-r)\E_0}.
\]
This controls long-time average deviations but division by $t-r$ generally gives an unbounded quotient near the diagonal.
For Lipschitz continuity we must exploit the viscosity factor in \eqref{II:speed}.

For solutions on the half-line, after diagonal selection below this also yields
\[
 \sup_{r\ge0}\left|\frac{X_\infty(r+D)-X_\infty(r)}D-\sigma\right|
 \le\frac{C_S}{|v_--v_+|}\sqrt{\frac{\E_0}{D}},\qquad D>0.
\]
Hence the limiting mean speed in Corollary~\ref{II:cor:speed} is uniform in the starting time as well.
The square derivative bound directly gives only a H\"older modulus of order $1/2$.
To obtain a Lipschitz constant independent of $T$ distinguish two initial entropy regimes.
If $\E_0=0$ we already have $X_\infty(t)=\sigma t$. Indeed
\[
 \sup_{t\in[0,T]}|X_\nu(t)-\sigma t|
 \le \frac{C_S}{|v_--v_+|}\sqrt{T E_0^\nu}\longrightarrow0 .
\]
This remains valid even when $\delta/e_\nu$ is close to one.
If $\E_0>0$ then $\delta/e_\nu\to0$ and by \eqref{II:speed},
\[
 |X_\nu(t)-X_\nu(r)|\le C_S|t-r|
 +C_S\sqrt{\delta |t-r|(E_0^\nu+T)/e_\nu}.
\]
Pass to the limit to obtain the second bound of \eqref{II:pathbound}. The limiting Lipschitz constant is thus independent of $\E_0,T$.

One can also examine speeds exceeding a fixed constant. When $\E_0>0$,
take $C_0$ to be the constant in \eqref{II:speed}. Then
\[
 \int_0^T (|\dot X_\nu|-C_0)_+^2\dt
 \le C_0^2\frac{\delta}{e_\nu}\int_0^T Z^\nu(t)\dt\longrightarrow0 .
\]
Here $a_+=\max(a,0)$. Truncate $\dot X_\nu$ to $[-C_0,C_0]$ and denote the result by $b_\nu$.
For any $\varphi\in C_c^\infty(0,T)$,
\[
 -\int_0^T X_\infty\varphi'\dt
 =\lim_{\nu\downarrow0}\int_0^T b_\nu\varphi\dt,\qquad
 \left|\int_0^T b_\nu\varphi\dt\right|\le C_0\|\varphi\|_{L^1} .
\]
The first equality uses uniform position convergence and $\|\dot X_\nu-b_\nu\|\to0$.
Thus the distributional derivative obeys the same bound. When $\E_0=0$, the ratio $\delta/e_\nu$ need not tend to zero. The displacement bound \eqref{II:prepath} still gives uniform convergence to $\sigma t$. At any fixed viscosity with $E_0^\nu=0$, Lemma~\ref{II:l:center} gives $X_\nu(t)=\sigma t$ exactly.

\Needspace{5\baselineskip}
\begin{proposition}[Regularity and strong convergence of the selected position]\label{II:p:smoothpath}
Consider a sequence of $\X_T$ solutions satisfying \eqref{II:prepared}. Fix the kernel $\rho$ and the constant $M$ in Lemma~\ref{II:l:center}.
On any subsequence for which \eqref{II:vtight} and \eqref{II:weak:timeh} hold, the positions $X_\nu$ converge uniformly on $[0,T]$ without further extraction. Their limit satisfies
\[
 X_\infty\in C^{1,\kappa_\gamma}([0,T]),\qquad
 \kappa_\gamma=\frac{3(\gamma-1)}{3\gamma-1}.
\]
If $\E_0>0$, then $X_\nu\to X_\infty$ strongly in $H^1(0,T)$.
In this case put $\ell_*=M\E_0$. The first equality below has a unique root $Y_*(t)$ for each $t$, and this root determines the limiting position by the second equality.
\[
 \int_\R \rho_{\ell_*}(x-Y_*(t))\,dv_\infty(t)=\frac{v_-+v_+}{2},
 \qquad X_\infty(t)=Y_*(t)-Y_*(0).
\]
The H\"older seminorm of the speed may depend on $T$ and $\E_0$. The bound on the speed itself remains the one in \eqref{II:pathbound}.
\end{proposition}

\begin{proof}
When $\E_0=0$ the preceding displacement estimate gives uniform convergence to $\sigma t$. Assume henceforth $\E_0>0$. We work with a $1$-shock and obtain the other family by reflection. The averaging radius $\ell_\nu=M e_\nu$ tends to $\ell_*>0$.
Write $B_\nu$ for the left side of \eqref{II:center} and set
\[
 B_*(t,y)=\int_\R\rho_{\ell_*}(x-y)\,dv_\infty(t),\qquad
 G_*(t,y)=-\int_\R\rho_{\ell_*}'(x-y)u_\infty(t,x)\,dx .
\]
For every compact interval $J$ of positions choose a bounded open interval $I$ containing all kernel supports for $y\in J$ and $\ell_*/2\le\ell\le2\ell_*$. These translated kernels and each of their first two spatial derivatives form compact families in both the uniform and $L^2(I)$ norms, by continuity in $(y,\ell)$.
Using finite nets, the local bounds \eqref{II:compact} and the uniform convergence of the pairings in \eqref{II:vtight} and \eqref{II:weak:timeh}, we obtain, uniformly on $[0,T]\times J$,
\begin{align*}
 B_\nu&\longrightarrow B_*,
 &\partial_y B_\nu&\longrightarrow\partial_y B_*,
 &-\int\rho_{\ell_\nu}'(x-y)h^\nu(t,x)\,dx&\longrightarrow G_*(t,y).
\end{align*}
In particular the limits are jointly continuous. By the mass equation,
$\partial_tB_\nu=-\int\rho_{\ell_\nu}'(x-y)u^\nu(t,x)\,dx$. The difference between this derivative and the last pairing above has $L^2(0,T;C(J))$ norm at most
\[
 C_{\ell_*}\|u^\nu-h^\nu\|_{L^2(0,T;L^1(I))}\longrightarrow0
\]
by \eqref{II:uh}. Integrating in time and taking the limit proves
$\partial_tB_*=G_*$, with one-sided derivatives at the endpoints. Thus $B_*$ is $C^1$.

We verify that the limiting level is simple and unique. The roots $Y_\nu(t)$ stay bounded on $[0,T]$ since $|Y_\nu(0)|\le\ell_\nu/2$ by \eqref{II:centerslope} with $y_0=0$, and $X_\nu=Y_\nu-Y_\nu(0)$ satisfies \eqref{II:prepath}.
Fix $t$ and denote by $y_t^\nu$ the comparison point in \eqref{II:centerslope}. These points are bounded as well. Choose a cluster point $a$ of $y_t^\nu$. Along the corresponding subsequence pass to the limit in the comparison with the averaged step in the proof of Lemma~\ref{II:l:center}. The errors in the value and in the slope multiplied by the radius are at most $\min(c_1,c_2)/2$, with $c_1,c_2$ as in that proof. The limiting averaged step is
\[
 v_++(v_--v_+)\int_{-\infty}^{(a-y)/\ell_*}\rho(z)\,dz .
\]
Hence $B_*(t,y)$ exceeds the middle value by at least $c_1/2$ for $y\le a-\ell_*/2$ and lies below it by at least $c_1/2$ for $y\ge a+\ell_*/2$. Between these endpoints $-\partial_y B_*(t,y)\ge c_2/(2\ell_*)$. This proves the claimed uniqueness independently of the cluster point used in the verification.

The implicit function theorem now gives $Y_*\in C^1([0,T])$. In fact $Y_\nu\to Y_*$ uniformly. Otherwise one could choose times $t_\nu\to t$ along a further subsequence with $Y_\nu(t_\nu)$ converging to a value distinct from $Y_*(t)$. Local uniform convergence of $B_\nu$ would give another root at $t$. Subtracting the initial values identifies $X_\infty$. The implicit derivative formulas are
\[
 \dot X_\nu=-\frac{\partial_t B_\nu(t,Y_\nu)}{\partial_y B_\nu(t,Y_\nu)},
 \qquad
 \dot X_\infty=-\frac{G_*(t,Y_*)}{\partial_y B_*(t,Y_*)}.
\]
Taking $J$ to contain all roots, the numerators converge in $L^2(0,T)$ by the preceding $L^2(0,T;C(J))$ convergence and uniform continuity of $G_*$. The denominators converge uniformly and are bounded away from zero by \eqref{II:centerslope}. This proves strong $H^1$ convergence.

We finish by estimating the time increments of the numerator. The spatial integral of the pressure impulse has a better modulus than its pointwise maximum. Put
\[
 a_\gamma=\frac{\gamma-1}{3\gamma-1},\qquad
 \tau=t-r,\quad D=\tau+\sqrt{\delta\tau},\qquad
 P_{r,t}(x)=\int_r^t p(v^\nu(q,x))\,dq .
\]
On a closed interval $I_1$ containing all the kernel supports, the proof of Lemma~\ref{II:lem:impII} gives, for $0<\tau\le\tau_0$,
\[
 \int_{I_1} P_{r,t}\,v^\nu(t)\,dx\le CD,\quad
 \sup_{I_1}P_{r,t}\le CD^{a_\gamma},\quad
 \int_{I_1}v^\nu(t)^{1-\gamma}\,dx\le C .
\]
H\"older's inequality now yields
\begin{align*}
 \int_{I_1}P_{r,t}\,dx
 &\le\left(\int_{I_1} P_{r,t}v^\nu(t)\,dx\right)^{(\gamma-1)/\gamma}
     \left(\int_{I_1} P_{r,t}v^\nu(t)^{1-\gamma}\,dx\right)^{1/\gamma}\\
 &\le C D^{(\gamma-1+a_\gamma)/\gamma}= C D^{3a_\gamma}.
\end{align*}
Testing the effective momentum equation against the derivative of the limiting kernel gives, uniformly in $y\in J$,
\[
 \left|\int_I\rho_{\ell_*}'(x-y)
       \big(h^\nu(t,x)-h^\nu(r,x)\big)\,dx\right|
 \le \|\rho_{\ell_*}''\|_\infty\int_{I_1}P_{r,t}\,dx
 \le C D^{3a_\gamma}.
\]
Passing to the limit at fixed $r,t$ gives
$|G_*(t,y)-G_*(r,y)|\le C\tau^{3a_\gamma}$ uniformly on $J$.
Both $G_*$ and $\partial_y B_*$ are Lipschitz in $y$ on this compact set, by differentiating the kernels and using the local mass and velocity bounds. Also $\partial_y B_*$ is Lipschitz in time since
\[
 \partial_y B_*(t,y)-\partial_y B_*(r,y)
 =\int_r^t\partial_y G_*(q,y)\,dq .
\]
The derivative under this integral is continuous by the same compact family argument. Composing with the Lipschitz curve $Y_*$ and using the lower bound on the denominator proves the stated H\"older estimate for $\dot X_\infty$.
\end{proof}

\begin{remark}
The choice of the position matters for strong convergence of its time derivative. For the exact wave at $\sigma t+1$ the initial relative entropy has a positive limit. The comparison positions $\widehat X_\nu=\sigma t+\nu\sin(t/\nu)$ start at zero and converge uniformly to $\sigma t$. Their distances to the wave and their speeds are uniformly bounded, so \eqref{II:change} and \eqref{II:shiftP} give orbital bounds of the same order. Nevertheless $\int_0^T|\dot{\widehat X}_\nu-\sigma|^2\,dt\to T/2$.
\end{remark}

\section{Stability at the interface and initial traces}\label{sec:interface}
The estimates on each side of the discontinuity do not by themselves determine the cost of a concentration on its trajectory. We first prove the lower semicontinuity statement at a fixed interface and then move with the selected positions. This gives bounds at every time, including the initial time.

\subsection{Relative internal energy at a fixed interface}\label{II:s:lsc}
With a continuous positive reference, affine minorants of relative internal energy treat the singular part directly.
For a step we must handle interfacial mass separately. For instance concentrate a smooth nonnegative unit-mass kernel from the left at zero
on top of $\vb$. Since $Q$ decreases, the change in the $Q$ term on the kernel support
is at most a constant times its length while the linear contribution equals $p_-$.
Concentration from the right gives $p_+$. An interface coefficient exceeding the smaller value
can therefore destroy lower semicontinuity. We show that the smaller value works.
\Needspace{5\baselineskip}
\begin{lemma}[Lower semicontinuity with concentration at the interface]\label{II:l:lsc}
Let $\mu_n,\mu$ denote specific volume measures replacing the variable in \eqref{II:mq} denoted by $v$. If nonnegative measures $d\mu_n$ converge weak-star in $\M_{\loc}(\R)$ to $d\mu$, then
\[
 \int_\R dQ(\mu|\vb)\le\liminf_{n\to\infty}\int_\R dQ(\mu_n|\vb).
\]
\end{lemma}
\begin{proof}
On the two open half-lines the reference $w$ equals $v_-$ and $v_+$ respectively. For $r$ ranging over positive rationals set
\[
 T_{r,w}(z)=Q(r)+rp(r)-Q(w)-wp(w)+(p(w)-p(r))z.
\]
This is tangent to $Q(\cdot|w)$ at $r$. Including zero, the supremum of these affine functions is $Q(z|w)$.
At $z>0$ take $r\to z$. At $z=0$ use
$Q(r)+rp(r)=\gamma r^{1-\gamma}/(\gamma-1)\to+\infty$ as $r\downarrow0$.
On the other hand taking $r\to\infty$ gives supremum slope $p(w)$.
For measures integrate the constant and linear terms against $dx$ and $d\mu$ respectively.
Fix on either open half-line a test $0\le\varphi\in C_c$. We claim
\begin{equation}\label{II:tangent}
 \int\varphi\,dQ(\mu|w)
 =\sup\sum_{j=1}^N\left\{\int\varphi_j a_j\dx+\int\varphi_j b_j\,d\mu\right\},
\end{equation}
where $a_j+b_jz$ ranges over these tangents including zero, and the supremum also runs over finite $N$ and nonnegative compactly supported continuous functions $\varphi_j$,
$\sum_j\varphi_j\le\varphi$. All tests on the right are supported in the same open half-line.
To prove this choose dominating measure $dm=dx+d\mu$. The density of the affine integral indexed by $j$ is
\[
 L_j=a_j\frac{dx}{dm}+b_j\frac{d\mu}{dm}.
\]
Write $d\mu=\mu_a\,dx+d\mu_s$ and take a Lebesgue null set $N_s$ carrying $d\mu_s$.
Off $N_s$ we have $\sup_j L_j=Q(\mu_a|w)/(1+\mu_a)$, while on $N_s$
we have $dx/dm=0$, $d\mu/dm=1$, $\sup_j L_j=p(w)$. Both assertions hold $m$-almost everywhere.
Thus as nonnegative extended integrals,
\[
 \int\varphi\,dQ(\mu|w)=\int\varphi\sup_j L_j\,dm .
\]
This allows $\mu_a$ to vanish on a set of positive measure and requires no a priori local finiteness of relative internal energy.
Since $\sup_jL_j\ge0$, every admissible test satisfies
$\sum_j\varphi_jL_j\le\varphi\sup_jL_j$, proving one direction of \eqref{II:tangent}.

For the reverse inequality we must select different tangents using continuous functions. Fix the first $N$ tangents (starting with zero),
where $N$ counts the affine functions. Set $L^{(N)}=\max_{j\le N}L_j$, $A_N=\max_{j\le N}(|a_j|+|b_j|)$.
Partition $K=\supp\varphi$ into measurable pieces $B_j$ according to the least maximizing index.
By regularity of $m$ choose compact subsets $K_j\subset B_j$ with $\sum_jm(B_j\setminus K_j)<\epsilon$.
The finitely many nonempty $K_j$ are separated from one another and from zero.
Choose continuous cutoffs $0\le\xi_j\le1$ of disjoint support in the same open half-line
equal to one on $K_j$ and zero for empty sets. Set $\varphi_j=\varphi\xi_j$.
On $\bigcup K_j$ we have exactly $\sum_j\varphi_jL_j=\varphi L^{(N)}$,
while elsewhere both absolute values are at most $\|\varphi\|_\infty A_N$. Hence
\[
 0\le\int\varphi L^{(N)}\,dm-\sum_j\int\varphi_jL_j\,dm
 \le 2\|\varphi\|_\infty A_N\epsilon.
\]
First let $\epsilon\downarrow0$, then apply monotone convergence in $L^{(N)}\uparrow\sup_jL_j$
to obtain \eqref{II:tangent}. This order avoids a common absolute bound on all tangent slopes.
In \eqref{II:tangent} each sum for fixed tests is continuous for local weak-star convergence. The supremum thus gives lower semicontinuity of weighted relative energy away from zero.

To include zero take $0<\tau<\min p_\pm$. Choose $r$ large so that $p(r)<\tau$.
For both end states $Q(z|w)\ge(\min p_\pm-\tau)z-C_\tau$, with the corresponding lower bound for the singular part.
These bounds use tangents at the same $r$. Indeed for $w=v_-,v_+$,
\[
 p(w)-p(r)\ge\min(p_-,p_+)-\tau,\qquad
 Q(r)+rp(r)-Q(w)-wp(w)\ge-C_\tau ,
\]
where one may take $C_\tau=\max_{w=v_-,v_+}\{Q(w)+wp(w)\}$. Since $z\ge0$ substitute both inequalities into $T_{r,w}(z)$.
On the singular part $p(w)\ge\min(p_-,p_+)$, so the bound holds for the whole measure with constant term multiplied only by $dx$.
Choose continuous $0\le\chi_\epsilon\le1$ equal to $1$ on $[-\epsilon,\epsilon]$ and supported in
$(-2\epsilon,2\epsilon)$. Split the energy using $1-\chi_\epsilon$ and $\chi_\epsilon$.
Multiply the first part by a compact cutoff $0\le\omega_R\uparrow1$ with radius $R$, equal to $\omega_R=1$ on $[-R,R]$ and decreasing linearly on $R<|x|<2R$ as $|x|$ increases in absolute value, zero elsewhere.
The restrictions of $\omega_R(1-\chi_\epsilon)$ to both open half-lines are admissible.
For the second apply the affine bound to $d\mu_n$ including any atom already at zero.
Writing $p_*=\min p_\pm$, for fixed $R,\epsilon,\tau$ we have
\begin{align*}
 \liminf_n\int dQ(\mu_n|\vb)
 &\ge \int\omega_R(1-\chi_\epsilon)\,dQ(\mu|\vb)\\
 &\quad +(p_*-\tau)\int\chi_\epsilon\,d\mu-4C_\tau\epsilon .
\end{align*}
Here the lower limit of a sum of nonnegative integrals dominates the sum of their lower limits.
First let $R\to\infty$ by monotone convergence. For fixed $\tau$ local finiteness gives
convergence of the second line to $(p_*-\tau)\mu(\{0\})$ as $\epsilon\downarrow0$.
On the first part Fatou's lemma recovers at least the full cost on both open half-lines.
Specifically write $\Lambda=dQ(\mu|\vb)$. Even if $\Lambda$ fails to be finite near zero,
we have
\[
 \liminf_{\epsilon\downarrow0}\int (1-\chi_\epsilon)\,d\Lambda
 \ge \int\mathbf{1}_{\R\setminus\{0\}}\,d\Lambda .
\]
On the other hand, $\mu(\{0\})\le\int\chi_\epsilon\,d\mu\le
\mu([-2\epsilon,2\epsilon])$. Both bounds tend to the same value by local finiteness of $\mu$.
Hence the lower bound is
$\Lambda(\R\setminus\{0\})+(p_*-\tau)\mu(\{0\})$.
Finally let $\tau\downarrow0$ to obtain the full integral of \eqref{II:mq} since a singleton has Lebesgue measure zero.
The same argument permits any nonnegative continuous compactly supported weight $\phi$ by multiplication by $\phi$ before splitting.
The interfacial term becomes $p_*\phi(0)\mu(\{0\})$ and the cutoff error gains a factor $\|\phi\|_\infty$.
\end{proof}

\par\smallskip\noindent\textit{Optimality of the interface coefficient.}\enspace
The proof used $p_*$. We exhibit an approximating sequence attaining this coefficient. Suppose $p_*=p_-$.
Inside $(-1,0)$ choose a smooth nonnegative compactly supported kernel $\rho^-$ of integral one.
Set $w_n=\vb+m n\rho^-(nx)$, $m>0$. Substitution against continuous compactly supported tests gives
$w_n\,dx\rightharpoonup\vb\,dx+m\mathfrak d_0$ where $\mathfrak d_0$ denotes unit point mass.
Inside $(-1/n,0)$ we have
\[
 -Q(v_-)\le Q(w_n)-Q(v_-)\le0,\qquad
 \int_{-1/n}^0 p_-(w_n-v_-)\dx=mp_-.
\]
Since $w_n=\vb$ outside $(-1/n,0)$, it follows that
\[
 mp_--\frac{Q(v_-)}{n}\le
 \int_{-1/n}^0 Q(w_n|v_-)\dx
 =\int_\R Q(w_n|\vb)\dx\le mp_-.
\]
Thus the total relative internal energy tends to $mp_-$, exactly the cost of the interfacial atom.
For right approximation replace $p_-$ by $p_+$.
In particular the arithmetic mean of the two coefficients would violate lower semicontinuity for the first sequence.
This example concerns static measures. Below we give a different concentration construction compatible with viscous initial data.

\subsection{Convergence in moving coordinates}
Move the coordinate origin at each time to $X_\nu(t)$, fixing the comparison interface.
For $\varphi\in C_c(\R)$ consider
$\int\varphi(x-X_\nu(t))v^\nu(t,x)\dx$.
Since $X_\nu$ is uniformly bounded on $[0,T]$ the translated tests share a compact support.
Replacing $X_\nu$ by $X_\infty$ costs at most the local mass bound times the modulus of continuity of $\varphi$, hence uniformly vanishing error.
The test family $\{\varphi(\cdot-X_\infty(t)):0\le t\le T\}$ is compact in uniform norm.
The strengthening following \eqref{II:vtight} now gives uniformly in $t$
\[
 \int\varphi(x-X_\nu(t))v^\nu(t,x)\dx
 \longrightarrow \int\varphi(x-X_\infty(t))\,dv_\infty(t).
\]
Denote the translated measure on the right by $d\widehat v(t)$ and the corresponding left measure by $d\widehat v^\nu(t)$.
Thus for any bounded Borel set $B$,
\[
 \widehat v(t)(B)=v_\infty(t)(B+X_\infty(t)),\qquad
 d\widehat v^\nu(t,x)=v^\nu(t,x+X_\nu(t))\,dx .
\]
Translation preserves Lebesgue measure and carries null sets to null sets. Hence the new density equals
$(v_\infty)_a(t,\cdot+X_\infty(t))$ and the singular part is precisely the translated singular part. In particular
\[
 \int dQ(\widehat v(t)|\vb)
   =\int dQ(v_\infty(t)|\vb(\cdot-X_\infty(t))).
\]
Any interfacial atom on either side is charged at $\min p_\pm$.
By Lemma~\ref{II:l:lsc} this quantity at every $t$ is bounded by the lower limit of $\int dQ(\widehat v^\nu(t)|\vb)$.
Moreover since $d\widehat v(t)$ is weak-star continuous in time, another application of the lemma to any $t_j\to t$
gives lower semicontinuity in time.

On the other hand by \eqref{II:steph}, $h^\nu(t,x+X_\nu(t))-\ub(x)$ is uniformly bounded on all of
$L^2((0,T)\times\R)$. For smooth compactly supported space-time tests $\varphi$ change variables in the pairing to get
\[
 \iint h^\nu(t,x)\varphi(t,x-X_\nu(t))\dx\,dt-\iint\ub(x)\varphi(t,x)\dx\,dt.
\]
All varying tests have support in a common bounded cylinder and converge uniformly there,
hence strongly in $L^1_tL^2_x$. By local weak-star convergence of $h^\nu$ the limiting pairing is
\[
 \iint\{u_\infty(t,x+X_\infty(t))-\ub(x)\}\varphi(t,x)\dx\,dt.
\]
The global square bound limits its absolute value to $C\|\varphi\|_{L^2_{t,x}}$.
Hence the limiting velocity difference belongs to global space-time $L^2$ and density gives weak convergence there.
Only space-time compactness enters here. We use pointwise-in-time convergence separately below.
Specifically denote translated velocity differences by $H_\nu$ and the limit above by $H$.
Uniform norm bounds extend the limiting functional from smooth tests continuously to space-time $L^2$.
Its Riesz representative agrees with the locally integrable $H$ distributionally, hence almost everywhere.
For an arbitrary test $g\in L^2$ approximate by smooth compactly supported $g_j$ to obtain
\[
 |\langle H_\nu-H,g\rangle|
 \le |\langle H_\nu-H,g_j\rangle|
       +(\|H_\nu\|+\|H\|)\|g-g_j\| ,
\]
where norms are on $(0,T)\times\R$. First take $\nu\downarrow0$ and then $j\to\infty$.
In particular loss of square mass at spatial infinity does not prevent use of global norm lower semicontinuity.

\par\smallskip\noindent\textit{Mass conservation in moving coordinates.}\enspace
We passed to the limit first in mass conservation at fixed coordinates. To see the effect of translation when the moving interface meets concentrated volume,
put $\widehat u(t,z)=u_\infty(t,z+X_\infty(t))$.
For $\psi\in C_c^1([0,T)\times\R)$,
\begin{align*}
 0={}&\int_0^T\!\!\int
       \big(\psi_t(t,z)-\dot X_\infty(t)\psi_z(t,z)\big)
          \,d\widehat v(t,z)\dt\\
 &-\int_0^T\!\!\int\psi_z(t,z)\widehat u(t,z)\,dz\dt
   +\int\psi(0,z)\,dv_\infty(0,z).
\end{align*}
Indeed take smooth curves $X_j$ approximating $X_\infty$ uniformly with $\dot X_j\to\dot X_\infty$ in $L^1(0,T)$.
Mollify $X_\infty$ after constant extension at both ends.
Use $\psi(t,x-X_j(t))$ in the limiting mass equation. The tests share a bounded support cylinder $[0,T]\times I$.
Replacing $\dot X_j$ in the time derivative by $\dot X_\infty$ costs at most
\[
 \|\psi_z\|_\infty\sup_{t\le T}v_\infty(t)(I)
       \|\dot X_j-\dot X_\infty\|_{L^1(0,T)} .
\]
All other errors vanish by continuity, uniform convergence of positions and local mass bounds. The initial term uses $X_\infty(0)=0$.
Thus transport involves the entire measure $d\widehat v$, including interfacial mass translated with the coordinates.
As a sign check, if $\widehat v=\vb\,dz$, $\widehat u=\ub$ then at interior times we obtain
$(u_+-u_-)+\dot X_\infty(v_+-v_-)=0$, precisely the first jump condition.
This uses only linearity of mass conservation. For general positive initial entropy
weak convergence alone does not identify the nonlinear pressure limit in momentum conservation.

\subsection{From time averages to stability at every time}\label{II:everytime}

For nonnegative $\zeta\in C_c(0,T)$ multiply \eqref{II:steph} by $\zeta$ and integrate.
Use weak lower semicontinuity for velocity and Lemma~\ref{II:l:lsc} at each time followed by Fatou's lemma for volume to get
\[
 \int_0^T\zeta\left\{
 \frac12\int|u_\infty-\ub(x-X_\infty)|^2\dx+
 \int dQ\big(v_\infty|\vb(\cdot-X_\infty)\big)
 \right\}\dt
 \le C_S\E_0\int_0^T\zeta(t)\dt.
\]
To explain the joint limit write $B_\nu(t)=\int dQ(\widehat v^\nu(t)|\vb)$,
$B(t)=\int dQ(\widehat v(t)|\vb)$. Here $B$ is unrelated to the local average of Section~\ref{II:s:path}.
Multiplication by $\sqrt\zeta$ is bounded linear on space-time $L^2$ and preserves weak convergence. Thus
\begin{align*}
 \frac12\|\sqrt\zeta H\|^2+\int_0^T\zeta B\,dt
 &\le \liminf_{\nu\downarrow0}\frac12\|\sqrt\zeta H_\nu\|^2
      +\liminf_{\nu\downarrow0}\int_0^T\zeta B_\nu\,dt\\
 &\le \liminf_{\nu\downarrow0}
    \int_0^T\zeta(t)\left(\frac12\int|H_\nu(t,x)|^2\dx+B_\nu(t)\right)dt\\
 &\le \liminf_{\nu\downarrow0} C_S e_\nu\int_0^T\zeta(t)\,dt .
\end{align*}
The first line uses $B\le\liminf B_\nu$ and nonnegativity for internal energy.
Both terms in the second line still share one entropy bound, requiring no separate subsequences realizing each lower limit.
The right side uses $e_\nu=E_0^\nu+\delta\to\E_0$.
Temporarily denote by $F(t)$ the quantity $\frac12\int|H(t,x)|^2\dx+B(t)$, i.e., total relative entropy in original coordinates.
It is measurable in time by lower semicontinuity of the internal part. Choosing $\zeta$ equal to one on an arbitrary compact subinterval
gives $F\in L^1_{\loc}(0,T)$. Hence the integral inequality for nonnegative tests implies
$F\le C_S\E_0$ almost everywhere, proving first the almost everywhere version of \eqref{II:limitbound}.

For instance at any interior Lebesgue point of $F$ denoted by $t_0$ take a smooth nonnegative kernel
$\zeta_\epsilon(t)=\epsilon^{-1}\rho((t-t_0)/\epsilon)$.
For $\epsilon<\min(t_0,T-t_0)$ its temporal support lies inside $(0,T)$ and its integral is one.
As $\epsilon\downarrow0$ the left side tends to $F(t_0)$. This avoids extracting pointwise velocity slices directly from weak space-time convergence.
For internal energy alone, times strictly exceeding the bound form a relatively open subset of $[0,T]$ by lower semicontinuity.
Being null it is empty, including both endpoints.

\par\smallskip\noindent\textit{Pointwise lower limits along the same subsequence.}\enspace
We now use the velocity representative of Section~\ref{II:sub:joint}. More generally if $t_\nu\to t$ in $[0,T]$ then
\[
d\widehat v^\nu(t_\nu)\rightharpoonup d\widehat v(t)\quad\text{in }\M_{\loc},
\qquad H_\nu(t_\nu)\rightharpoonup H(t)\quad\text{in }L^2(\R).
\]
The first follows from uniform convergence of moving tests and continuity of limiting pairings.
For the second take smooth compactly supported $\phi$ and replace $\phi(\cdot-X_\nu(t_\nu))$ by
$\phi(\cdot-X_\infty(t))$. The translation difference vanishes in $L^2$ with common compact support,
so \eqref{II:compact} makes the error vanish. Apply \eqref{II:weak:timeh} and weak continuity to the remaining fixed test.
Finally \eqref{II:steph} provides a global square bound at each time. Thus $H(t)\in L^2(\R)$ represents the limiting functional
and density extends convergence to all globally square-integrable tests. By Lemma~\ref{II:l:lsc} and weak lower semicontinuity of the velocity norm,
\[
 \frac12\|H(t)\|^2+B(t)
 \le\liminf_{\nu\downarrow0}
 \big(\frac12\|H_\nu(t_\nu)\|^2+B_\nu(t_\nu)\big)
 \le C_S\E_0 .
\]
This proves \eqref{II:limitbound} including $t=0,T$. The velocity converging at every time is effective.
We require no such compactness of $u^\nu(t_\nu)$.

In particular $(v_\infty)_a(t,x)>0$ for each fixed $t$ and almost every $x$, since otherwise internal energy would be infinite.
Write $K=2\max\{v_-,v_+\}$, let $f=(v_\infty)_a(t,\cdot)$ denote the density and $dv_{\infty,s}(t)$ the singular part, and put $z_+=\max\{z,0\}$. Write
\[
 dv_\infty(t)=\min(f,K)\,dx+
       \big\{(f-K)_+\,dx+dv_{\infty,s}(t)\big\}.
\]
The first density is bounded by $K$. For $z>K$, $w=v_\pm$ we have $Q(z|w)\ge c_S z$,
and the singular coefficient is at least $\min p_\pm$, so the positive measure in braces has total mass at most $C_S\E_0$.
This gives a decomposition, uniform in time, into a bounded density and a finite nonnegative measure.
In particular $dQ(v_\infty|\vb(\cdot-X_\infty))\in L^\infty(0,T;\M(\R))$
in the weak-star measurable sense. To verify measurability first work at fixed interface and for nonnegative $\phi\in C_c(\R)$ integrate relative internal energy against $\phi$.
Lemma~\ref{II:l:lsc} still applies upon multiplication by $\phi$, so this integral is lower semicontinuous in time.
In original coordinates the tests become $\phi(\cdot+X_\infty(t))$. Position continuity permits uniform approximation by tests piecewise constant in time.
The essential total mass bound, taking positive and negative parts and uniform approximation yield measurability for every $C_0(\R)$ test. Here $C_0(\R)$ consists of continuous functions vanishing at both ends.
Moreover from
\[
 \|\ub(\cdot-X_\infty(t))-\ub\|^2=|u_--u_+|^2|X_\infty(t)|
\]
and the position bound we obtain $u_\infty-\ub\in L^\infty(0,T;L^2(\R))$.

\subsection{Physical velocity and relative pressure against the same step}\label{II:physical}

We change the comparison position from $X_\nu(t)$ to the exact position $\sigma t$.
Write $(\vb_t,\ub_t)(x)=(\vb,\ub)(x-\sigma t)$, with subscript $t$ denoting translation only.
Without yet assuming vanishing initial effective relative entropy take $0<\delta\le1$, $E_0^\nu\le M_0$,
where $M_0\ge1$ is fixed. Here $C_{S,T}$ may depend on $M_0$.
At any fixed $t$ the two steps differ at most between $X_\nu(t)$ and $\sigma t$. Thus
\[
 \|p(\vb(\cdot-X_\nu(t)))-p(\vb(\cdot-\sigma t))\|^2
 =(p_+-p_-)^2|X_\nu(t)-\sigma t|.
\]
In \eqref{II:change} insert these two step pressures successively into $R_1,R_2$. By $S(p_\pm)=(v_\pm,u_\pm)$
and then \eqref{II:prepath} and \eqref{II:steph} we obtain without extraction
\[
 \sup_{0\le t\le T}\int\eta\big(U^\nu(t,x)|(\vb,\ub)(x-\sigma t)\big)\dx
 \le C_S\left(E_0^\nu+\delta+\sqrt{T E_0^\nu}\right)=:A_\nu.
\]

Here $A_\nu$ need not be small. For small $A_\nu$ the estimates below retain the decay rate of the right side.

\par\smallskip\noindent\textit{Global square error of physical velocity.}\enspace
To estimate pressure we test momentum by a primitive of the volume difference.
Since the mass flux uses physical velocity we first need \eqref{II:eq:physall}.
The mixed norm in \eqref{II:uh} alone allows concentration of squared velocity on narrow intervals.
Constants $C_{S,T}$ may depend on fixed smooth connections but are independent of initial physical kinetic energy.
Suppress viscosity superscripts, write $w=v^{-\alpha}$, $\pi=p(v)$ and put
\[
 y=u-\underline u,\qquad z=h-\underline u,\qquad
 N(t)=\int_\R\Psi(v\mid\underline v)\dx,
\]
\[
 \Psi(v\mid a)=\Psi(v)-\Psi(a)-\Psi'(a)(v-a),
\]
where $\Psi$ denotes the primitive of Lemma~\ref{II:lem:impII}. For $a$ in a fixed positive compact interval
we have $0\le\Psi(v\mid a)\le C Q(v\mid a)$. Both functions vanish quadratically at $a$
and grow at most linearly at infinity where $Q(v\mid a)$ grows linearly. Near zero use $\alpha\le\gamma$.
The functions $\vb_t$ and $\underline v$ differ only on an interval of length at most $2+|\sigma|T$.
In \eqref{II:change} take $R_1=p(\vb_t)$ and $R_2=p(\underline v)$. Since $\underline v$ connects states monotonically,
both pressures lie between end pressures and $\|R_1-R_2\|^2\le C_S(2+|\sigma|T)$.
Apply the step estimate to the right and discard nonnegative kinetic energy on the left to get $\sup_{t\le T}N(t)\le C_{S,T}$.

Since $v_t=y_x+\underline u'$ and $h-u=\delta w_x$, integrating by parts globally on background differences gives
\begin{align}
 \int_\R y(z-y)\dx
 &=\delta N'(t)+\delta\int_\R(w-\underline v^{-\alpha})\underline u'\dx
       +\delta\int_\R y(\underline v^{-\alpha})'\dx .\label{II:eq:orthogII}
\end{align}
At fixed viscosity $w-\underline v^{-\alpha}\in C_tH^1_x$ and both background derivatives have compact support.
Using \eqref{II:ii:pu} and $w\le1+\pi$, split $[0,T]$ into finitely many intervals of length at most $\tau_0$ and apply \eqref{II:ii:pi}
to obtain
\[
 \left|\int_0^T\!\!\int_\R y(y-z)\dx\,dt\right|\le C_{S,T}\delta .
\]
Bounds on $N$ at the two endpoints suffice. No norm of $u(0)$ occurs.

We also estimate the step paired with $y-z$. Take $L>2\max(1,p_-,p_+)$.
The positive lower bound of $Q(v|\vb_t)$ on $\{\pi>L\}$ now bounds the length of this set by $C_S A_\nu$.
Let $m=(1+\vartheta)/2$. On each high-pressure component integrate from its boundary as before \eqref{II:ii:wc} to obtain
\[
 \|w(t)\|_\infty\le 1+\|\pi(t)\|_\infty^m
 \le C_S\left(1+\sqrt{A_\nu}\sqrt{Z^\nu(t)/\delta}\right).
\]
By \eqref{II:orbit} and $\delta\le C_S A_\nu$,
\[
 \delta\int_0^T\|w\|_\infty\dt\le C_{S,T}
  \big(\delta+\sqrt{\delta A_\nu}\big)\le C_{S,T} A_\nu .
\]
The compactly supported function $\ub_t-\underline u$ has distributional derivative
$[u]\delta_{x=\sigma t}-\underline u'\dx$ of uniformly bounded total variation. Since $y-z=-\delta w_x$,
integration by parts for the continuous representative at fixed viscosity gives
\[
 \left|\int_\R(\ub_t-\underline u)(y-z)\dx\right|
 =\delta\left|[u]w(t,\sigma t)-\int_\R w\underline u'\dx\right|
 \le C_S\delta\|w(t)\|_\infty .
\]
Finally expand
\[
 \int_\R|y-z|^2\dx
 =\int_\R \{y(y-z)-(h-\ub_t)(y-z)-(\ub_t-\underline u)(y-z)\}\dx .
\]
For the middle term Young's inequality absorbs half the left side, leaving a remainder controlled by $\|h-\ub_t\|^2\le2A_\nu$.
Time integration yields $\int_0^T\|u-h\|^2\dt\le C_{S,T}A_\nu$.
Using $u-\ub_t=(u-h)+(h-\ub_t)$ then gives the global square error bound.

\par\smallskip\noindent\textit{Relative pressure from a local primitive of the volume difference.}\enspace
As $v$ tends to zero, the ratio of $p(v|\vb_t)$ to $Q(v|\vb_t)$ diverges.
To recover the missing factor $v^{-1}$ extract actual pressure from momentum and multiply by the volume difference.
Monotonicity controls the sign. Integrating volume difference from negative infinity may be ill-defined,
so subtract a local mean before taking a primitive.

In this calculation write
\[
 e=v-\vb_t,\quad z=h-\ub_t,\quad y=u-\ub_t,\quad
 q=p(v)-p(\vb_t),\quad L=p(v|\vb_t).
\]
This differs from $y,z$ measured against smooth connections above. The two Rankine--Hugoniot identities cancel the moving interfacial atoms exactly, so distributionally
\begin{equation}\label{II:eq:differenceII}
 \p_t e=\p_x y,\qquad \p_t z=-\p_x q.
\end{equation}
Take $a=\min(v_-,v_+)$, $e_1=e\,{\bf1}_{\{|e|\le a/2\}}$, $e_2=e-e_1$.
By strict convexity of $Q$ and linear growth of relative energy at infinity,
\[
 \sup_{t\le T}(\|e_1(t)\|^2+\|e_2(t)\|_{L^1}+\|z(t)\|^2)\le C_S A_\nu,
 \qquad \int_0^T\|y(t)\|^2\dt\le C_{S,T} A_\nu .
\]
Choose an even kernel $0\le\rho\in C_c^\infty(-1,1)$ of integral one. For $\ell>0$ put
\[
 \rho_\ell(x)=\ell^{-1}\rho(x/\ell),\qquad
 K_\ell(x)={\bf1}_{\{x>0\}}-\int_{-\infty}^x \rho_\ell(s)\,ds,
 \qquad F=K_\ell*e,\quad m=\rho_\ell*e .
\]
Here $K_\ell$ has support in $[-\ell,\ell]$, $|K_\ell|\le1$, and distributional derivative $\delta_0-\rho_\ell$,
with $\delta_0$ unit mass at zero. Thus
\[
 F_x=e-m,\qquad F_t=y-\rho_\ell*y .
\]
In convolution inequalities use for $e_1$ the $L^2$ bound and for $e_2$ the $L^1$ bound throughout. Consequently
\begin{align*}
 \|m\|_\infty&\le C_S(\ell^{-1/2}\sqrt{A_\nu}+\ell^{-1}A_\nu),\\
 \|m\|&\le C_S(\sqrt{A_\nu}+\ell^{-1/2}A_\nu),\\
 \|F\|&\le C_S(\ell\sqrt{A_\nu}+\ell^{1/2}A_\nu).
\end{align*}
Since $A_\nu$ is uniformly bounded fix $\ell\ge1$ large enough that $\|m\|_\infty\le a/4$.
Then $\|m\|+\|F\|\le C_{S,T}\sqrt{A_\nu}$.

At fixed viscosity $e,z\in C_tL^2_x$, $q\in L^2_tL^2_x$, hence $F\in C_tH^1_x$,
$F_t\in L^2_tL^2_x$, $z_t\in L^2_tH^{-1}_x$. Therefore by \eqref{II:eq:differenceII},
\begin{equation}\label{II:eq:primII}
 \left[\int_\R z F\dx\right]_0^T
 =\int_0^T\!\!\int_\R q(e-m)\dx\dt+
   \int_0^T\!\!\int_\R z(y-\rho_\ell*y)\dx\dt .
\end{equation}
More precisely mollify $z,q$ in space with the same even kernel, test by $F$ and integrate by parts in time.
The regularizations of $z$ converge in $C_tL^2_x$ and those of $q$ in $L^2_tL^2_x$,
allowing limits at endpoints and in both right-hand terms. This avoids classical differentiation of steps.
The absolute endpoint sum on the left is at most $C_{S,T}A_\nu$.
For the last right-hand term $\|\rho_\ell*y\|\le\|y\|$ and space-time Cauchy give the same bound.

On $v<a/2$ we have $e-m\le-a/4$, $q>0$, $0\le L\le q$.
On $v\ge a/2$ we have $qe\le0$ and $L+q^2\le C_S Q(v|\vb_t)$.
For the latter estimate use Taylor expansion near both end states. At infinity use boundedness of $q$ and at most linear growth of $L$.
Compactness handles the remainder. Estimating both regions separately yields
\[
 q(e-m)\le -(a/4)L+C_S Q(v|\vb_t)+C_S |m|^2 .
\]
Substitution in \eqref{II:eq:primII} gives \eqref{II:eq:pressall}. Since also
$|q|\le L+|p'(\vb_t)e|$, using \eqref{II:masserr} and integrating in time gives \eqref{II:eq:pressloc}.
In particular, the argument just given proves \eqref{II:eq:physall}--\eqref{II:eq:pressloc} also for $E_0^\nu\le M_0$ with constants allowed to depend on $M_0$. For later use, if $0<\delta\le1$ and $\sup_\nu E_0^\nu\le M_0<\infty$, it gives
\begin{equation}\label{II:uniform:pressure}
 \sup_\nu\int_0^T\!\!\int_\R p(v^\nu\mid\vb_t)\,dx\,dt
 \le C_{S,T,M_0}<\infty .
\end{equation}
This bound requires no convergence of the initial entropies to zero.

\subsection{A criterion for the absence of a pressure defect}\label{II:criterion}

\Needspace{5\baselineskip}
\begin{proposition}[Limiting pressure and momentum conservation]\label{II:prop:criterion}
Under the assumptions of Theorem~\ref{II:th:main}\textup{(ii)}, take a subsequence satisfying \eqref{II:vtight} and \eqref{II:weak:timeh}. Write
$dv_\infty(t)=f(t,x)\dx+dv_{\infty,s}(t)$.
We have local measure convergence on $[0,T]\times\R$,
\[
 p(v^\nu)\dx\dt\rightharpoonup d\Pi=p(f)\dx\dt+d\mathcal D,
 \qquad \mathcal D\ge0,\qquad \mathcal D([0,T]\times\R)<\infty .
\]
The measure $\Pi$ charges no fixed time slice. The following three conditions are equivalent.
\begin{enumerate}[label=\textup{(\roman*)},leftmargin=2em]
\item $\mathcal D=0$.
\item On $(0,T)\times\R$ we have $\p_t u_\infty+\p_x p(f)=0$.
\item For every bounded interval $I$, $p(v^\nu)\to p(f)$ in $L^1((0,T)\times I)$.
\end{enumerate}
Under any of the equivalent conditions \textup{(i)}--\textup{(iii)}, $v^\nu\to f$ in measure on each bounded space-time cylinder. If also
$dv_{\infty,s}(t)=0$ for almost every $t$, convergence holds in local space-time $L^1$.
\end{proposition}

\begin{proof}
Write $dV=dv_\infty(t)\dt$, $dV_s=dv_{\infty,s}(t)\dt$.
Here $f$ can be taken jointly measurable by differentiation using interval averages.
The singular part is carried by points of infinite upper spatial density by the differentiation theorem.
Using intervals of radius $1/n$ to define the upper limit gives a jointly measurable set whose time slices are Lebesgue null.
Thus $dV=f\dx\dt+dV_s$ is also the space-time Lebesgue decomposition.

By \eqref{II:uniform:pressure} and the local volume bound \eqref{II:compact}, refine any subsequence so that the pressures converge locally weak-star on the closed time interval to $\Pi$.
Integrating \eqref{II:ii:pi} on any time interval of length $\tau\le\tau_0$ and bounded spatial interval $J$
bounds the corresponding pressure mass by $C_J(\tau+\sqrt{\tau})^{(\gamma-1)/(3\gamma-1)}$.
Approximating each time by relatively open neighborhoods shows $\Pi$ has no time atoms, even at endpoints.

By convexity of $p$ for every positive rational $b_1$ and nonnegative continuous compactly supported test pass to the limit in
$p(v^\nu)\ge p(b_1)+p'(b_1)(v^\nu-b_1)$.
Comparing the absolutely continuous parts gives
\[
 \frac{d\Pi_a}{dx\,dt}\ge p(b_1)+p'(b_1)(f-b_1).
\]
Taking a countable supremum yields $d\Pi\ge p(f)\dx\dt$, where $0<f<\infty$ almost everywhere.
We still need global finiteness of the difference measure. Choose fixed smooth connection $\underline v$
differing from $\vb_t$ only on a common bounded interval. Then
\[
 p(v^\nu|\underline v)\le
 p(v^\nu|\vb_t)+C_S(1+v^\nu){\bf1}_{\{|x|\le1+|\sigma|T\}}.
\]
By \eqref{II:compact} and \eqref{II:uniform:pressure} the left side has uniformly bounded total space-time integral.
Using $\underline v$ makes the linear coefficient continuous where mass may concentrate at the interface.
Expand the left and pass to the limit to obtain
\[
 p(v^\nu|\underline v)\dx\dt\rightharpoonup
 p(f|\underline v)\dx\dt-p'(\underline v)dV_s+d\mathcal D .
\]
All three right-hand terms are nonnegative. Compact cutoffs increasing to one thus bound the total mass of $\mathcal D$.

Effective momentum and \eqref{II:weak:timeh} yield $\p_t u_\infty+\p_x\Pi=0$.
Any two cluster points differ by a difference of finite defect measures with zero spatial derivative.
For any $\zeta\in C_c^\infty(0,T)$ integrate first in time against $\zeta$.
The resulting finite spatial measure has zero derivative, hence vanishes. Indeed it annihilates all smooth compactly supported functions of zero integral,
so is a multiple of Lebesgue measure and finiteness forces zero.
Absence of endpoint atoms and density of product tests identify the cluster points. Thus pressure converges along the original chosen subsequence.
Applying the same argument to $\mathcal D$ itself gives equivalence of \textup{(i)} and \textup{(ii)}.

We detail how strict convexity excludes pressure oscillations. Assuming \textup{(i)},
refine an arbitrary subsequence so the truncation $\min(p(v^\nu),j)$ for each positive integer $j$ converges locally weak-star in $L^\infty$ to $b_j$.
Measure convergence alone gives $b_j\le p(f)$. We need the reverse bound.
Fix positive rational $r$ and put $\ell_r(s)=p(r)+p'(r)(s-r)$.
Since $\ell_r$ decreases, when $j\ge\ell_r(0)$
$\min(p(s),j)\ge\ell_r(s)$ holds for each $s>0$.
As before compare absolutely continuous parts to obtain
\[
 b_j\ge\ell_r(f)\quad(j\ge\ell_r(0)),\qquad
b_j\uparrow p(f)\quad\text{a.e.}.
\]
Consequently, on any bounded closed cylinder $D=[0,T]\times\overline I$,
\[
 \lim_{j\to\infty}\limsup_\nu\int_D(p(v^\nu)-j)_+\dx\dt
 =\lim_{j\to\infty}\int_D(p(f)-b_j)\dx\dt=0 .
\]
Here $\Pi$ gives no mass to the boundary of the cylinder. This proves uniform integrability of the pressures. We must still exclude bounded oscillations.

To this end write $P=p(v^\nu)$, $P_*=p(f)$, $V(r)=r^{-1/\gamma}$. Passing to a further subsequence, we may assume that
$\min(v^\nu,j)$ converges locally weakly star to $c_j\le f$. For a positive rational $r$ and $j\ge V(r)-rV'(r)$ we have
\[
 H_{j,r}^\nu=\min(v^\nu,j)-V(r)-V'(r)(P-r)\ge0.
\]
Integrate over an arbitrary measurable subset of $D$. By uniform integrability and the known measure limit, the integral of the pressure converges to the integral of $P_*$.
Indeed, one may approximate the indicator of the set in measure by continuous functions taking values in $[0,1]$. Thus the limit of the integral is bounded above by
$\int (V(P_*)-V(r)-V'(r)(P_*-r))$ over the same subset.
First restrict attention to $1/k\le P_*\le k$. Approximate $P_*$ pointwise to within $\epsilon$ by a simple function taking finitely many positive rational values.
Choose these values in $[1/(2k),2k]$ and take $j$ larger by at least one than the vertical intercepts of all the tangents on this interval.
Sum over the corresponding level sets. Taylor's formula bounds the resulting upper estimate by $C_k|D|\epsilon^2$.
Given $\eta>0$, if $|P-P_*|\ge\eta$ and $\epsilon<\eta/2$, then $|P-r|\ge\eta/2$.
When $v^\nu>j$ we have $H_{j,r}^\nu\ge1$. Otherwise, by strict convexity of $V$ and divergence of its difference from its tangent at either endpoint,
we have $H_{j,r}^\nu\ge c_{k,\eta}>0$ uniformly in the above choices of $r$. Letting $\epsilon\downarrow0$ and then $k\to\infty$,
we obtain convergence in measure of the pressure. Uniform integrability yields \textup{(iii)}. The same extraction applies to every subsequence, proving the assertion for the given sequence.

The converse follows from uniqueness of the measure limit. Since $P_*>0$ almost everywhere, inversion gives convergence of $v^\nu\to f$ in measure.
Finally, if $dV_s=0$, then $\int_D v^\nu\to\int_D f$.
Since $\min(v^\nu,f)\to f$ converges in measure and is dominated by $f$, we obtain $\int_D|v^\nu-f|\to0$.
\end{proof}

\subsection{Initial traces and the excess mass}\label{II:sec:trace-example}

In Theorem~\ref{II:th:main}\,(ii), condition \eqref{II:prepared} requires only that the sum of the two terms in the effective relative entropy
converge to the prescribed physical relative entropy. We first give a condition under which each term converges separately,
then show that convergence of the sum alone does not exclude concentration of the initial specific volume.
Throughout this subsection the initial data are expressed in the original coordinates and the effective velocity is still defined by \eqref{II:hv}.

By \eqref{II:vtight} and the argument following it, we can write
\[
 dv_\infty(0)=v_0\,dx+d\omega,\qquad d\omega\ge0 .
\]
The excess measure may have both an absolutely continuous and a singular part. Write
$D_\nu=Q(v_0^\nu|v^{S,\nu})$, $D=Q(v_0|\vb)$,
$k_\nu=h_0^\nu-h^{S,\nu}$, $k=u_0-\ub$.
At the interface take $p_*$ and denote the resulting pressure step by $p_0^S=p(\vb)$.
Along the chosen subsequence we have
\begin{equation}\label{II:eq:budget}
 \displaystyle
 \int_\R p_0^S\,d\omega+
 \limsup_{\nu\downarrow0}\frac12\|k_\nu\|^2
 \le\frac12\|k\|^2 .
\end{equation}
In particular, even under \eqref{II:prepared} alone, if $u_0=\ub$ almost everywhere, the prescribed initial trace of the specific volume is necessarily attained.
Almost everywhere convergence of the data themselves allows us to estimate the entire mass of $d\omega$ with the linear pressure coefficient.

To prove \eqref{II:eq:budget} fix $\varphi\in C_c(\R)$ satisfying $0\le\varphi<p_0^S$.
On its support, for all sufficiently small $\nu$ we have $\varphi\le P^\nu$.
Indeed, near the origin this follows from $\varphi(0)<p_*$ and $P^\nu\ge p_*$.
On the remaining compact set it follows from uniform convergence to the corresponding end state.
On the support expand
\[
 D_\nu-\varphi v_0^\nu
 =Q(v_0^\nu)+(P^\nu-\varphi)v_0^\nu
   -Q(v^{S,\nu})-P^\nu v^{S,\nu}\ge-C_S .
\]
Outside the support $D_\nu\ge0$, so we may use the same integrable lower bound.
By \eqref{II:prepared} the left-hand side tends almost everywhere to $D-\varphi v_0$.
Apply Fatou's lemma to this difference and use convergence of the measure pairings of $\varphi$ to obtain
\[
 \liminf_\nu\int D_\nu\dx\ge\int D\dx+\int\varphi\,d\omega.
\]
We may take $\varphi\uparrow p_0^S$. For instance, on the high-pressure side, over a distance $1/n$ from the interface let the weight increase linearly from
$p_*$ to the pressure on that side. Elsewhere retain the prescribed pressure.
Multiply by $1-1/n$ and by continuous compactly supported cutoffs increasing to one with $n$, for $n\ge2$.
The sequence also converges to the prescribed value at the interface. Monotone convergence and
$\frac12\|k_\nu\|^2+\int D_\nu\to\frac12\|k\|^2+\int D$ yield \eqref{II:eq:budget}.
To explain the upper limit in this formula, put
$K_\nu=\|k_\nu\|^2/2$ and $K=\|k\|^2/2$. Since the total has a finite limit,
\[
 \limsup_\nu K_\nu=K+\int D\dx-\liminf_\nu\int D_\nu\dx .
\]
The lower limit in the last term on the right is taken along the same subsequence. We have not assumed separate convergence of the kinetic energy.
Direct lower semicontinuity of the relative internal energy on measures generally fails to give the same coefficient for excess mass.
For instance, if $d\omega=b_0(x)\,dx$ is absolutely continuous, with $b_0\ge0$, then
\[
 Q(v_0+b_0|\vb)-Q(v_0|\vb)
 =p_0^S b_0+Q(v_0+b_0)-Q(v_0)\le p_0^S b_0.
\]
The inequality is strict wherever $b_0>0$.
Subtracting $\varphi v_0^\nu$ before using almost everywhere convergence retains precisely the term $Q(v_0)$.
Hence \eqref{II:eq:budget} also accounts for absolutely continuous excess mass.

We can also retain the kinetic energy of the velocity trace. By \eqref{II:weak:timeh}, \eqref{II:tail} and the uniform bound on $\|k_\nu\|$,
$k_\nu\rightharpoonup u_\infty(0)-\ub$ in $L^2(\R)$.
Thus \eqref{II:eq:budget} implies
\[
 \int_\R p_0^S\,d\omega+\frac12\|u_\infty(0)-\ub\|^2\le\frac12\|u_0-\ub\|^2.
\]
In particular, if $u_\infty(0)=u_0$, then $\omega=0$. In this case \eqref{II:eq:budget} and weak lower semicontinuity show
that the norm of $k_\nu$ converges as well, whence $k_\nu\to k$ in $L^2(\R)$.

By $p_0^S\ge p_*$ the excess measure is finite on the whole line and
$\omega(\R)\le \|u_0-\ub\|^2/(2p_*)$.
The example at the end of the subsection attains this bound.

We next identify the weak velocity trace from a local condition on the physical initial velocities. We also obtain strong convergence of the internal energy density.

\Needspace{10\baselineskip}
\Needspace{5\baselineskip}
\begin{proposition}[A local criterion for both initial traces]\label{II:prop:trace-l2}
Assume the hypotheses of Theorem~\ref{II:th:main}\,\textup{(ii)}. On an extracted subsequence put $B_0=u_\infty(0)$. For every bounded open interval $I$,
\begin{equation}\label{II:trace-cost}
 \int_I |B_0-u_0|\,dx
 \le\liminf_{\nu\downarrow0}\int_I |u_0^\nu-u_0|\,dx .
\end{equation}
If $\sup_\nu\|u_0^\nu\|_{L^1(I)}<\infty$ on every such interval, then on this subsequence
\[
 u_0^\nu\,dx\rightharpoonup B_0\,dx
 \quad\text{locally as signed measures}.
\]
Within this locally bounded class, both prescribed traces are attained if and only if $u_0^\nu\to u_0$ in distributions. In particular, if the physical initial velocities of the original sequence are uniformly integrable on each bounded interval, then the full sequence satisfies
\begin{align*}
 &v_0^\nu\longrightarrow v_0\quad\text{in }L^1_{\loc}(\R),\\
 &Q(v_0^\nu|v^{S,\nu})\longrightarrow Q(v_0|\vb)\quad\text{in }L^1(\R),\\
 &h_0^\nu-h^{S,\nu}\longrightarrow u_0-\ub\quad\text{in }L^2(\R).
\end{align*}
Consequently every extracted limit has $dv_\infty(0)=v_0\,dx$ and $u_\infty(0)=u_0$.
\end{proposition}

\begin{proof}
Fix $I$. If the lower limit in \eqref{II:trace-cost} is finite, pass to a further subsequence attaining it. On this subsequence the physical initial velocities are bounded in $L^1(I)$. Set $q_\nu=\delta(v_0^\nu)^{-\alpha}$. By \eqref{II:prepared}, $q_\nu\to0$ almost everywhere. The entropy bound gives a local $L^2$ bound on $h_0^\nu$, so
\[
 \int_I|(q_\nu)_x|\,dx
 =\int_I|h_0^\nu-u_0^\nu|\,dx\le C_I .
\]
Use continuous representatives at fixed viscosity. A point of almost everywhere convergence in $I$ and this variation estimate give $\sup_\nu\|q_\nu\|_{L^\infty(I)}<\infty$. Hence $q_\nu\to0$ in $L^1(I)$ by dominated convergence. For any $\phi\in C_c^\infty(I)$,
\[
 \int_I\phi u_0^\nu\,dx
 =\int_I\phi h_0^\nu\,dx+\int_I\phi' q_\nu\,dx
 \longrightarrow\int_I\phi B_0\,dx .
\]
Taking the supremum over $|\phi|\le1$ after subtracting $\int\phi u_0$ proves \eqref{II:trace-cost}. An infinite lower limit requires no argument. If the local $L^1$ bounds hold along the entire extracted subsequence, this computation applies there directly. Uniform approximation extends convergence to continuous compactly supported tests. Thus distributional convergence to $u_0$ is equivalent to $B_0=u_0$. The budget \eqref{II:eq:budget} then forces $\omega=0$, proving the criterion.

Suppose now that $\{u_0^\nu\}$ is uniformly integrable on each bounded interval. Almost everywhere convergence gives $u_0^\nu\to u_0$ in $L^1(I)$ by Vitali's theorem. The same calculation shows $h_0^\nu\to u_0$ in distributions on the original sequence. The local $L^2$ bound upgrades this to weak $L^2(I)$ convergence by density. The argument also covers any uniform local $L^{1+\epsilon}$ bound with $\epsilon>0$, in particular a local $L^2$ bound.

Write $k_\nu=h_0^\nu-h^{S,\nu}$, $k=u_0-\ub$,
$D_\nu=Q(v_0^\nu|v^{S,\nu})$, $D=Q(v_0|\vb)$.
By \eqref{II:tail} and the global square-integrability bound on $k_\nu$, local weak convergence and density of compactly supported tests give
$k_\nu\rightharpoonup k$ in $L^2(\R)$. Moreover, $D_\nu\to D$ almost everywhere, so
\[
 \liminf_\nu \frac12\|k_\nu\|^2\ge\frac12\|k\|^2,\qquad
 \liminf_\nu\int D_\nu\dx\ge\int D\dx .
\]
The sum of the two terms converges to the sum of the right-hand sides. Subtract the lower limit of each term from the limiting sum to bound the upper limit of the other.
Thus both terms converge separately. Weak convergence and convergence of the norms imply $k_\nu\to k$ in $L^2$.
Also $0\le\min(D_\nu,D)\le D$. Integrating
$|D_\nu-D|=D_\nu+D-2\min(D_\nu,D)$ yields convergence in $L^1$.

Finally, for measurable $A\subset I$ we have by \eqref{II:lone}
\[
 \int_A v_0^\nu\dx
 \le (\max v_\pm)|A|+
 C_S\left(|A|^{1/2}\left(\int_A D_\nu\dx\right)^{1/2}+\int_A D_\nu\dx\right).
\]
Since $D_\nu\to D$ in $L^1(\R)$, the right-hand side tends to zero as $|A|\to0$ uniformly in $\nu$.
Applying almost everywhere convergence and uniform integrability to $v_0^\nu$ gives the required local convergence in $L^1$.
The final trace assertion follows from \eqref{II:vtight}.
\end{proof}

The condition concerns only the initial time. The proof requires no uniform global relative kinetic energy bound on $\{u_0^\nu\}$.
Nor does it yield a strong initial trace in time for the limiting physical velocity.

We now construct a smooth preparation attaining equality in \eqref{II:eq:budget}. The initial specific volume will develop an atom, while the initial effective velocity agrees with that of the profile.
Fix any reference shock of family $1$. Choose a nonzero real function $f\in C_c^\infty((-3,-2))$
and prescribe the physical data $v_0=\vb$, $u_0=\ub+f$. Thus
\[
 \E_0=\frac12\|f\|^2>0.
\]
We construct smooth data satisfying \eqref{II:prepared} for which the effective velocity always coincides with the reference effective velocity.
The relative internal energy of the approximating data can then account for the entire prescribed kinetic energy $\E_0$.
Write $a=-1$, $m=\E_0/p_-$, and denote by $\mathfrak d_a$ the unit point mass at $a$.

First perturb the specific volume slightly near the support of $f$. For each sufficiently small $\delta=b\nu/\alpha$,
use $2^{-n-1}<\delta\le2^{-n}$ to determine the positive integer $n$ and put $N=4^n$.
Choose a smooth nonnegative $1$-periodic function $b_n$ with unit integral and support of length at most $2^{-n}$ per period.
For instance, extend a smooth probability density supported in $(0,2^{-n})$ periodically.
Set $\psi_n(y)=\int_0^y(1-b_n(z))\,dz$. Since the integrand has mean zero over a period,
$\psi_n$ is also $1$-periodic and $\|\psi_n\|_\infty\le 2$. Define
\[
 w^\nu(x)=\left\{(v^{S,\nu}(x))^{-\alpha}
              -\frac{f(x)\psi_n(Nx)}{\delta N}\right\}^{-1/\alpha}.
\]
By $1/(\delta N)<2^{1-n}$ and the positive lower and finite upper bounds for the profile,
the expression in braces stays in a fixed compact subinterval of the positive axis for large $n$. Hence $w^\nu$ is smooth and positive,
and $w^\nu-v^{S,\nu}$ is supported in $(-3,-2)$ with uniform norm at most $C_f2^{-n}$.
Here $C_f$ may also depend on $f$ and the fixed equation and shock data.

Using the smooth kernel $\rho_\delta$ introduced earlier, chosen nonincreasing to the right of zero, add at $a$ a mass $m$ by setting
\[
 v_0^\nu=w^\nu+m\rho_\delta(\cdot-a),\qquad
 u_0^\nu=h^{S,\nu}-\delta\p_x[(v_0^\nu)^{-\alpha}].
\]
This ensures $h_0^\nu=h^{S,\nu}$ identically. Each pair of data coincides with the physical viscous profile outside a compact set.
Exponential decay of the profile therefore gives the hypotheses of Proposition~\ref{II:p:exist} in Appendix~\ref{II:app:exist} at every order.
For the remaining larger $\nu$ use the profile itself. In the following verification we take $\delta$ sufficiently small that the two modifications have disjoint supports.

Differentiation of the defining formula in $(-3,-2)$ gives
\[
 u_0^\nu-u^{S,\nu}
 =f(x)(1-b_n(Nx))+N^{-1}f'(x)\psi_n(Nx).
\]
The last term tends uniformly to zero. Since $N$ is an integer and the interval has length one,
the set on which $b_n(Nx)\ne0$ has length at most $2^{-n}$.
This set is the same for all $\nu$ in a given parameter range, and the lengths are summable over the ranges.
Thus almost every $x$ eventually lies outside these sets, and the first term there tends to $f(x)$.
Near $a$ the extra mass and the resulting change in velocity occur only in $|x-a|\le\delta$.
For each $x\ne a$ the modification eventually vanishes. Together with the limit of the profile at $x\ne0$,
this gives $(v_0^\nu,u_0^\nu)\to(v_0,u_0)$ almost everywhere.

We now compute the total entropy. The effective velocity term vanishes. In $(-3,-2)$, quadratic comparison on a compact positive interval
bounds the relative internal energy integral by $C_f4^{-n}$. In $|x-a|\le\delta$ write $w=v^{S,\nu}(x)$,
$z=m\rho_\delta(x-a)\ge0$. Since $Q$ is positive and decreasing,
\[
 Q(w+z|w)=Q(w+z)-Q(w)+P^\nu(x)z,\qquad
 -Q(w)\le Q(w+z)-Q(w)\le0 .
\]
The integral of the difference of the first two terms over this interval is $O_S(\delta)$.
Since $a<0$, we have uniform convergence of $P^\nu$ on a fixed closed neighborhood of $a$ to $p_-$. Thus
\[
 E_0^\nu=m\int P^\nu(x)\rho_\delta(x-a)\dx+o(1)
 \longrightarrow mp_-=\E_0 .
\]
This verifies all the conditions in \eqref{II:prepared}. On the other hand, for any $\phi\in C_c(\R)$,
the $L^1$ error between the profile and the step is $O_S(\delta)$, while the perturbation of the profile by $w^\nu$ vanishes in $L^1$.
Consequently
\[
 \lim_{\nu\downarrow0}\int\phi v_0^\nu\dx
   =\int\phi\vb\dx+m\phi(a).
\]
By \eqref{II:vtight} the initial trace of the specific volume of every extracted limit is $\vb\,dx+m\mathfrak d_a$.

In this example $k_\nu=0$, $\omega=m\mathfrak d_a$ and $p_0^S(a)=p_*=p_-$,
so equality holds in \eqref{II:eq:budget} and also in the global bound on excess mass.
We can locate quantitatively the loss of the local square-integrability bound for the physical velocity.
Since $f$ is continuous and nonzero, we can choose a closed interval $I\subset(-3,-2)$ of positive length on which $|f|\ge c_f>0$.
The unit integral and the support length per period give, by the Cauchy--Schwarz inequality,
$\int_0^1 b_n^2\ge2^n$. The interval $I$ contains at least $N|I|-2$ complete periods, hence

\[
 \int_I |f(x)b_n(Nx)|^2\dx
 \ge c_f^2\big(|I|-2/N\big)2^n .
\]
On $I$ the remaining velocity terms are uniformly bounded. Thus $\|u_0^\nu\|_{L^2(I)}\to\infty$.
This computation also shows that although the large oscillatory corrections are confined to sets of vanishing measure,
the almost everywhere limit of the physical velocity and the weak limit of the effective velocity can differ by a nonzero smooth function.

Here $u_\infty(0)=\ub$ since $h_0^\nu=h^{S,\nu}$. For the bump at $a$ take the smooth even kernel $\rho$ nonincreasing on $[0,1]$. For every bounded open interval $I$ we claim
\begin{equation}\label{II:trace-sharp}
 \lim_{\nu\downarrow0}\int_I |u_0^\nu-u_0|\,dx
 =\int_I|f|\,dx=\int_I|u_\infty(0)-u_0|\,dx .
\end{equation}
Indeed, on $(-3,-2)$ the difference from $u_0$ equals $-f(x)b_n(Nx)$ up to an error tending to zero in $L^1$. For any interval intersecting this region,
$\int_I |f(x)|b_n(Nx)\,dx\to\int_I |f(x)|\,dx$.
To see this, integrate by parts using $b_n(Nx)-1=-N^{-1}\partial_x\psi_n(Nx)$. The error is at most
$2N^{-1}(2\|f\|_\infty+\|f'\|_{L^1})$, including the two endpoints.
Near $a$ put $V=v^{S,\nu}$, $b_\delta=m\rho_\delta(\cdot-a)$. Since $V\ge v_+$ and $V$ is monotone, the integral of the part of $\partial_x(V+b_\delta)^{-\alpha}$ involving $V'$ is bounded by $\alpha v_+^{-\alpha-1}(v_--v_+)$. The remaining part has integral in absolute value at most
\[
 \int\alpha(v_++b_\delta)^{-\alpha-1}|b_\delta'|\,dx\le2v_+^{-\alpha}
\]
by monotonicity on either side of $a$. The velocity correction from the bump is therefore $O(\delta)$ in $L^1$. The physical profile differs from the step by $O(\delta)$ in the same norm by its exponential tails. This proves \eqref{II:trace-sharp}. In particular a uniform local $L^1$ bound alone allows both traces to change, and the coefficient one in \eqref{II:trace-cost} is optimal.

For the same $(v_0,u_0)$ apply the preparation of Theorem~\ref{II:th:main}\,(i).

The corresponding initial trace of the specific volume is $\vb\,dx$. Denote by $\mu(t)$ a subsequential limit of the specific volume for the preparation with the extra atom, and by $\widetilde\mu(t)$ the corresponding limit for the preparation of part (i). Choose $\phi\in C_c^\infty(\R)$ satisfying $\phi(a)=1$.
Since the two measure pairings are continuous on $[0,T]$ and at $t=0$ differ by $m$,
there exists $0<\tau<T$ such that
\[
 \int\phi\,d\mu(t)-\int\phi\,d\widetilde\mu(t)\ge m/2,\qquad 0<t<\tau .
\]
Multiplying by a nonnegative smooth function supported in $(0,\tau)$ with integral one and integrating,
we see that the limits also differ as space-time measures on the open time strip.
The two families have the same almost everywhere limit of the initial physical data and the same limit of the initial effective relative entropy. Their initial specific volumes have different measure limits.
This example leaves open uniqueness for a fixed measure trace and falls outside the zero-entropy case of part (iii).

Consider again the preparation with concentrated mass. Keep the equation, parameters and physical profile fixed.
If the correction coefficient in the effective velocities of both the data and the profile is changed from $\delta$ to $\nu$,
the new initial effective velocity difference is
\[
 \left(\frac{\nu}{\delta}-1\right)
 \delta\p_x\big[(v_0^\nu)^{-\alpha}-(v^{S,\nu})^{-\alpha}\big].
\]
Since $h_0^\nu=h^{S,\nu}$, this difference equals $-(\alpha/b-1)(u_0^\nu-u^{S,\nu})$. On the interval $I$ above, $\|u_0^\nu\|_{L^2(I)}\to\infty$ while $u^{S,\nu}$ stays uniformly bounded. Thus for $b\ne\alpha$ the modified kinetic part alone tends to infinity. The preparation condition can therefore fail if one changes only the coefficient of the correction.
If instead the parameter pair $(\nu,b)$ is simultaneously rewritten as $(b\nu/\alpha,\alpha)$,
both the product $b\nu$ in the equation and the coefficient in the effective velocity remain unchanged.
This equivalent parametrization applies to every preparation, in agreement with Remark~\ref{II:rem:KV} and the earlier comparison in this section.

\subsection{Estimates on time intervals following the same interface}\label{II:sub:interval}

Part \textup{(iii)} of Theorem~\ref{II:th:main} requires comparison with the prescribed $x=\sigma t$.
Even for a pure translation of a step, the integral of the squared velocity difference equals $[u]^2$ times the displacement error.
Changing the reference back to $\sigma t$ therefore introduces $\sqrt{TE_0^\nu}$.
Centering at the curve $X_\nu$ already constructed removes both this term and the dependence on the starting time.
In return, the computation must retain the two source terms from the moving interface.

\Needspace{10\baselineskip}
\Needspace{5\baselineskip}
\begin{proposition}[Whole-line estimates from arbitrary starting times]\label{II:prop:window}
Under the hypotheses of Proposition~\ref{II:th:vis}, put $X=X_\nu$, $(\vb_X,\ub_X)(q,x)=(\vb,\ub)(x-X(q))$.
Given $0\le r<t\le T$, write $d=t-r$, $e_\nu=E_0^\nu+\delta$. Then
\begin{align}
 \int_r^t\!\!\int_\R (|u^\nu-\ub_X|^2+|u^\nu-h^\nu|^2)\dx\,dq
 &\le C_S e_\nu(d+\delta),\label{II:eq:winphys}\\
 \int_r^t\!\!\int_\R p(v^\nu|\vb_X)\dx\,dq
 &\le C_S e_\nu(d+e_\nu).\label{II:eq:winpress}
\end{align}
The constants are independent of $r,t,T,\nu$ and the size of the initial perturbation.
Both estimates use the same curve as Proposition~\ref{II:th:vis}. No new shift is chosen at $r$.
\end{proposition}

\begin{proof}
We suppress the viscosity superscript and abbreviate $e_0=e_\nu$, $E=E_0^\nu$. By \eqref{II:speed} and the local dissipation bound in the proof of \eqref{II:eq:two-times},
\begin{equation}\label{II:eq:winpath}
 \int_r^t Z^\nu\,dq\le C_S(E+d),\qquad
 \int_r^t|\dot X|\,dq\le C_S\big(d+\sqrt{\delta d(E+d)/e_0}\big)
 \le C_S(d+\delta).
\end{equation}
The last step uses $\delta\le e_0$, $E\le e_0$ and $2\sqrt{\delta d}\le\delta+d$.

\par\smallskip\noindent\textit{Moving background and physical kinetic energy.}\enspace
Choose a fixed smooth monotone function $V_0$ which for $\pm x\ge1$ equals $v_\pm$ and put
\[
 V(q,x)=V_0((x-X(q))/e_0),\quad W=V^{-\alpha},\quad w=v^{-\alpha},
 \qquad N=\int\Psi(v\mid V)\dx.
\]
Here $V$ is the smooth background for this subsection. Set $y=u-\ub_X$, $z=h-\ub_X$.
By $\Psi(v|V)\le C_S Q(v|V)$, \eqref{II:change} and \eqref{II:steph},
\[
 N+\|z\|^2\le C_S e_0,\qquad
 \left|\int W_x(v-V)\dx\right|\le C_S,\qquad
 \|W_x\|\le C_S e_0^{-1/2}.
\]
For the middle term use $\|W_x\|_\infty\le C_S/e_0$ and
$\int_{|x-X|\le e_0}v\dx\le C_S e_0$. This choice gives $N\le C_S e_0$
and also ensures $\delta^2\|W_x\|^2\le C_S e_0$.

At fixed viscosity $W_q=-\dot X W_x$, $y_x=v_q-[u]\mathfrak d_X$,
where $\mathfrak d_X$ denotes the unit mass at the spatial point $X(q)$. We have
\begin{align*}
 N'&=-\int(w-W)v_q\dx-\dot X\int W_x(v-V)\dx,\\
 \int y(z-y)\dx
 &=\delta\int y(w-W)_x\dx+\delta\int y W_x\dx\\
 &=\delta N'+\delta\dot X\int W_x(v-V)\dx
   +\delta[u](w-W)(q,X(q))+\delta\int yW_x\dx .
\end{align*}
Here $w-W\in H^1$ has a continuous representative. The point value in the second identity comes from the distributional derivative $y_x$.
The first identity follows by the chain rule on the compact positive range of the fixed solution, since
$v-V$ is absolutely continuous in time with values in $L^2$ and $V_q$ is supported in a moving bounded interval.

By \eqref{II:steph}, for fixed sufficiently large $L$ we have $|\{\pi>L\}|\le C_S e_0$.
Integrating $\pi^{(1+\vartheta)/2}$ from an endpoint of the high-pressure region as in the derivation of \eqref{II:ii:wc} gives
\[
 \|w(q)\|_\infty\le C_S(1+\sqrt{e_0 Z^\nu(q)/\delta}).
\]
Consequently
\begin{align*}
 \delta\int_r^t(1+\|w(q)\|_\infty)\,dq
 &\le C_S\big(\delta d+\sqrt{\delta e_0 d(E+d)}\big)
 \le C_S e_0(d+\delta).
\end{align*}
Indeed the square root term is at most $e_0\sqrt{\delta d}+e_0d$.
Next, by $\|y\|^2=\int yz\dx-\int y(z-y)\dx$,
use $\|y\|^2/4+\|z\|^2$ and $\|y\|^2/4+\delta^2\|W_x\|^2$
to bound the terms containing $yz$ and $\delta yW_x$, respectively. Integrate over $[r,t]$ and use $N(t)\ge0$ to discard the terminal term.
Control the initial term by $\delta N(r)\le C_S\delta e_0$ and the moving part by \eqref{II:eq:winpath}.
Absorption yields $\int_r^t\|y\|^2\,dq\le C_S e_0(d+\delta)$.
Finally $u-h=y-z$ gives \eqref{II:eq:winphys}.

\par\smallskip\noindent\textit{A localized primitive and the two interface sources.}\enspace
Set $a=\min(v_-,v_+)$, $e=v-\vb_X$, $Q_p=\pi-p(\vb_X)$, $c=\dot X-\sigma$.
By $[u]=-\sigma[v]$ and $[p]=\sigma[u]$ we have in distributions
\[
 e_q=y_x+c[v]\mathfrak d_X,\qquad z_q=-(Q_p)_x+c[u]\mathfrak d_X .
\]
Use again the odd kernel in \eqref{II:eq:primII}, now choosing $\ell=M_2 e_0$, with $M_2$ sufficiently large depending only on the end states, the constitutive parameters and the fixed kernel.
Write $F=K_\ell*e$, $m=\rho_\ell*e$. By \eqref{II:steph} the squared norm of the part on $|e|\le a/2$ is at most $C_S e_0$ and the $L^1$ norm of the remaining part is at most $C_S e_0$. Thus
\begin{align*}
 \|m\|_\infty&\le C_S(M_2^{-1/2}+M_2^{-1})\le a/4,\qquad
 \|m\|\le C_S\sqrt{e_0},\\
 \|F\|&\le C_S(\ell\sqrt{e_0}+\sqrt\ell e_0)\le C_S e_0^{3/2},\\
 \|F\|_\infty&\le C_S(\sqrt{\ell e_0}+e_0)\le C_S e_0 .
\end{align*}
The last line uses $\|K_\ell\|\le C\sqrt\ell$ and $\|K_\ell\|_\infty\le1$, respectively.
By $F_q=y-\rho_\ell*y+c[v]K_\ell(\cdot-X)$ we obtain
\begin{align}
 \left[\int zF\dx\right]_r^t
 &=\int_r^t\!\!\int\{Q_p(e-m)+z(y-\rho_\ell*y)\}\dx\,dq\notag\\
 &\quad+\int_r^t c(q)\left([u]F(q,X(q))
  +[v]\int z(q,x)K_\ell(x-X(q))\dx\right)dq .\label{II:eq:winid}
\end{align}
This product rule holds for $F\in C_t H^1_x$, $F_q\in L^2_tL^2_x$,
$z\in C_tL^2_x$ and $z_q\in L^2_tH^{-1}_x$. Indeed, mollify $z$ in space,
use continuity of the point values of $H^1$ for terms involving a point mass and pass to the limit by the above bounds.

The absolute values of both endpoint pairings are at most $C_S e_0^2$.
The absolute value of the bracket in the second line is bounded by a constant times $\|F\|_\infty+\|z\|\|K_\ell\|$, hence by $C_S e_0$.
By \eqref{II:eq:winpath} this line therefore contributes at most $C_S e_0(d+\delta)$.
The integral involving $z$ in the first line has the same bound by \eqref{II:eq:winphys} and $\|\rho_\ell*y\|\le\|y\|$.
Finally use the pointwise estimate
\[
 Q_p(e-m)\le -(a/4)p(v|\vb_X)+C_S\{Q(v|\vb_X)+m^2\}.
\]
For $v<a/2$ use $e-m\le-a/4$ and $0\le p(v|\vb_X)\le Q_p$.
On the complementary region use $Q_pe\le0$ and $Q_p^2+p(v|\vb_X)\le C_S Q(v|\vb_X)$.
Substitution in \eqref{II:eq:winid} and integration give \eqref{II:eq:winpress}.
\end{proof}

\Needspace{5\baselineskip}
\begin{corollary}[Limiting pressure near the moving interface]\label{II:cor:winlimit}
Along the subsequence of Proposition~\ref{II:prop:criterion} let $B(q,x)=\vb(x-X_\infty(q))$,
$\lambda_B=-p'(B)$, taking the smaller of the two values at the interface. Write $dV_s=dv_{\infty,s}(q)\,dq$. Then for every $0\le r<t\le T$,
\begin{equation}\label{II:eq:winlimit}
 \int_r^t\!\!\int_\R p(f|B)\dx\,dq+
 \int_{[r,t]\times\R}\lambda_B\,dV_s+
 \mathcal D([r,t]\times\R)
 \le C_S\E_0(t-r+\E_0).
\end{equation}
\end{corollary}
\begin{proof}
Write $p(v|\vb_X)$ as $\pi-p(\vb_X)+p'(\vb_X)\vb_X-p'(\vb_X)v$.
The first term converges to $\Pi$, and the middle two step terms converge locally in $L^1$. The last term is a positive measure.
Let $\lambda_\nu=-p'(\vb_X)$. Every local weak-star cluster point of $\lambda_\nu v^\nu\dx\,dq$, denoted by $\Lambda$,
coincides off the limiting graph with $\lambda_B\,dv_\infty(q)\,dq$, since on any compact set disjoint from the graph we eventually have $\lambda_\nu=\lambda_B$.
Everywhere $\lambda_\nu\ge\min(-p'(v_-),-p'(v_+))$. Thus on the graph as well the cluster point dominates the product of the chosen coefficient and the specific volume measure.
Test against nonnegative compactly supported functions and combine the terms to obtain the desired lower bound. Neither $\Pi$ nor $dv_\infty(q)\,dq$ charges time slices.
We may therefore first use cutoffs in $(r,t)$, then approximate both endpoints and the whole line monotonically. Apply $e_\nu\to\E_0$ to the right-hand side.
\end{proof}

Here the coefficient of singular specific volume is $-p'(B)$, while the corresponding coefficient for relative internal energy in \eqref{II:limitbound} is $p(B)$.
These are the respective slopes at infinity of the two convex functions. The bound was obtained before identifying the pressure. By Theorem~\ref{II:close} below, the term $\mathcal D([r,t]\times\R)$ in \eqref{II:eq:winlimit} is zero. The integral against $dV_s$ remains.

\Needspace{5\baselineskip}
\begin{corollary}[Large-scale limit viewed from any starting time]\label{II:cor:scaleII}
Suppose a solution with fixed $\nu>0$ belongs to the corresponding solution class on every finite time interval.
For every starting time $r\ge0$ and every scale $L>0$, write
\[
 (v_L,u_L,h_L)(\tau,y)=(v,u,h)(r+L\tau,X_\nu(r)+Ly).
\]
For fixed $T>0$ put
$B_L=e_\nu/L+\sqrt{T E_0^\nu/L}$, $V_\sigma=\vb(y-\sigma\tau)$,
$U_\sigma=\ub(y-\sigma\tau)$. Then
\begin{align*}
 \sup_{0\le\tau\le T}\int_\R\eta((v_L,h_L)|(V_\sigma,U_\sigma))\,dy
 &\le C_S B_L,\\
 \int_0^T\!\!\int_\R\left(|u_L-U_\sigma|^2+p(v_L|V_\sigma)\right)dy\,d\tau
 &\le C_S(T B_L+e_\nu^2/L^2).
\end{align*}
In particular, both left-hand sides tend to zero as $L\to\infty$ uniformly in the starting time $r$.
The conclusion also applies to families in which both viscosity and initial data vary with $e_\nu/L\to0$.
\end{corollary}
\begin{proof}
Put $Y_L(\tau)=(X_\nu(r+L\tau)-X_\nu(r))/L$. By \eqref{II:eq:two-times},
$\sup_{\tau\le T}|Y_L(\tau)-\sigma\tau|\le C_S\sqrt{T E_0^\nu/L}$.
With the step at $Y_L$ as reference, by $dx=L\,dy$ and \eqref{II:steph},
the first left-hand side is at most $C_S e_\nu/L$. Using \eqref{II:change} to return to $\sigma\tau$,
we bound the additional contribution by a constant times the length of the interval on which the steps differ.

For the second estimate first compare with $Y_L$. By $dx\,dt=L^2\,dy\,d\tau$ and Proposition~\ref{II:prop:window},
the upper bound is $C_S(e_\nu T/L+e_\nu^2/L^2)$.
To change the reference, use the squared triangle inequality for the velocity and the following bound for the pressure,
\[
 p(v|a_2)\le C_S\big(p(v|a_1)+{\bf1}_{\{a_1\ne a_2\}}\big),
 \qquad a_1,a_2\in\{v_-,v_+\}.
\]
When $a_1\ne a_2$, the ratio of the left-hand side to $1+p(v|a_1)$ tends to one at zero and at infinity tends to
$p'(a_2)/p'(a_1)$. Hence the ratio is bounded on the entire positive half-line.
The remaining term is thus at most $C_S T\sup_{\tau\le T}|Y_L-\sigma\tau|$.
Combining these bounds proves the claim. Here we rescale both space and time. Convergence on the original scale for a single fixed viscosity requires a separate argument, given in Appendix~\ref{II:app:decay}.
\end{proof}

\section{Identification of the pressure in mass coordinates}\label{II:ident}

The extra power of the density is important here. If $y$ denotes Eulerian position and $\rho=1/v$, then $dx=\rho\,dy$. In particular the pressure integral in mass coordinates is the integral of $\rho^{\gamma+1}$ in Eulerian coordinates. Convergence of the Eulerian momentum flux alone does not give convergence at this higher power. We first exclude oscillations by compactness in Eulerian coordinates. To exclude concentration we return to mass coordinates and approximate the momentum by entropies whose fluxes grow more slowly than the pressure.

\Needspace{6\baselineskip}
\begin{theorem}[Pressure and physical velocity for arbitrary prepared families]\label{II:close}
Under the hypotheses of Theorem~\ref{II:th:main}\,\textup{(ii)}, use the subsequence fixed by the volume and effective velocity pairings in Sections~\ref{II:bounds} and~\ref{II:sub:joint}. Write $dv_\infty(t)=f(t,x)\dx+dv_{\infty,s}(t)$. Then for every bounded interval $I$ and $D_I=(0,T)\times I$,
\begin{equation}\label{II:closed}
 \begin{aligned}
 &d\Pi=p(f)\dx\dt,\qquad
   p(v^\nu)\longrightarrow p(f)\quad\text{in } L^1(D_I),\\
 &v^\nu\longrightarrow f\quad\text{in measure on }D_I,\qquad
 u^\nu\longrightarrow u_\infty\quad\text{in }L^2(D_I).
 \end{aligned}
\end{equation}
The measure identity holds on $[0,T]\times\R$. If $dv_{\infty,s}(t)=0$ for almost every $t$, then $v^\nu\to f$ in $L^1(D_I)$. For $\phi\in C_c^\infty([0,T)\times\R)$ the two equations with the actual traces are
\begin{align*}
 &\int_0^T\!\int_\R \phi_t\,dv_\infty(t)\dt
 -\int_0^T\!\int_\R \phi_xu_\infty\dx\dt
 +\int_\R\phi(0)\,dv_\infty(0)=0,\\
 &\int_0^T\!\int_\R(\phi_tu_\infty+\phi_x p(f))\dx\dt
 +\int_\R\phi(0)u_\infty(0)\dx=0.
\end{align*}
\end{theorem}

Only boundedness of the initial effective relative entropy is used in the compactness estimates below. We do not impose bounds uniform in viscosity on initial physical kinetic energy, upper or lower pointwise bounds on specific volume, or any of the criteria in Proposition~\ref{II:prop:criterion}. Start from an arbitrary further subsequence. Fix $0<\tau<T$ and suppress the viscosity index in estimates. We give the proof in steps.

\stephead{Step 1. Physical dissipation on positive time intervals.}
In this proof write $V=\underline v$, $H=\underline u$ and $W=p(V)$ for the fixed smooth backgrounds. The letter $\rho$ now denotes density. Set $\rho=1/v$ in mass coordinates. By \eqref{II:highmax} and \eqref{II:orbit}, $\nu\|\rho\|_\infty^{\gamma+\alpha}\le C(\nu+Z^\nu)$. The estimate against the step at $\sigma t$ in Section~\ref{II:physical} and a change of reference therefore give
\[
 \sup_{0\le t\le T}\int_\R\big[Q(v|V)+|h-H|^2\big]\dx
 +\int_0^T Z^\nu\dt+\nu\int_0^T\|\rho\|_\infty^{\gamma+\alpha}\dt\le C_T .
\]
Note that $Z^\nu=b\nu\gamma\int_\R\rho^{\alpha+\gamma+2}v_x^2\dx$. By the integrated velocity bound of Section~\ref{II:physical} and the uniform bound on $\|\ub_t-H\|$ for $0\le t\le T$, there exists $s_\nu\in(\tau/2,\tau)$ such that $\|u(s_\nu)-H\|^2\le C_T/\tau$. Set $F_V=\int_\R[Q(v|V)+|u-H|^2/2]\dx$. From \eqref{II:ns} integration by parts at fixed viscosity yields
\begin{align*}
 F_V'+b\nu\int_\R \rho^{\alpha+1}u_x^2\dx
 &=-\int_\R\big(W'(u-H)+H'(\pi-W)\big)\dx
    \\ &\quad +b\nu\int_\R H'\rho^{\alpha+1}u_x\dx .
\end{align*}
Young's inequality absorbs half the dissipation from the final term, leaving a time integral at most
$C\nu\int_0^T\|\rho\|_\infty^{\alpha+1}\dt\le C_T\nu^{(\gamma-1)/(\gamma+\alpha)}$.
The two background terms are integrable uniformly in $\nu$ by \eqref{II:ii:pu}, \eqref{II:ii:pi} and compact support of the derivatives. For the pressure term subdivide $[0,T]$ into finitely many intervals of length at most $\tau_0$. Integrate the identity starting at $s_\nu$ to obtain
\begin{equation}\label{II:pres:eq:pdiss}
 \sup_{\tau\le t\le T} F_V(t)+
 b\nu\int_\tau^T\!\int_\R \rho^{\alpha+1}u_x^2\dx\dt\le C_{\tau,T}.
\end{equation}
No uniform control of $F_V(0)$ is needed. Moreover by \eqref{II:ii:pu} on any bounded $I$ we have
$\limsup_{\nu\to0}\int_0^\tau\int_I u^2\dx\dt\le C_{I,T}\tau$ (enlarge the interval containing $I$). We will use this estimate to extend velocity convergence to time zero.

\stephead{Step 2. Local correspondence of mass labels and physical positions.}
Using mass balance define physical position and its inverse by
\[
 \mathsf{Y}^\nu(t,x)=\int_0^x v^\nu(0,z)\dd z+\int_0^t u^\nu(s,x)\dd s,
 \qquad \mathsf{X}^\nu(t,\mathsf{Y}^\nu(t,x))=x .
\]
These two maps act on space as well as time. They are distinct from the root $Y_\nu(t)$ of the averaging equation and the calibrated comparison position $X_\nu(t)=Y_\nu(t)-Y_\nu(0)$. At fixed viscosity the time regularity established in Section~\ref{II:profiles} gives $v,u\in C_tH^1_{\loc,x}$, so the coordinate map is $C^1$ with
$\mathsf{Y}_x^\nu=v^\nu,\ \mathsf{Y}_t^\nu=u^\nu$. In Eulerian coordinates use $\rho,U_e$ for $(1/v,u)\circ \mathsf{X}^\nu$ and put $m=\rho U_e$. Thus $\mathsf{X}_y^\nu=\rho,\ \mathsf{X}_t^\nu=-m$.
For all $t\in[0,T]$,
\[
 \int_J(v+v^{1-\gamma})\dx\le C_T(1+|J|),\qquad
 \int_J v\dx\ge c_T |J|-C_T
\]
on each bounded interval $J$. The second follows since on $v<\inf V/2$ the quantity $Q(v|V)$ is bounded below by a positive constant. Initially $\mathsf{Y}^\nu$ is uniformly bounded on $[-1,1]$ and $\int_{-1}^1|\mathsf{Y}^\nu(t,x)|\dx$ is controlled uniformly by \eqref{II:ii:pu} and Cauchy--Schwarz. Monotonicity and the two bounds therefore control $\mathsf{Y}^\nu(t,0)$ uniformly. In either direction the image of a fixed compact interval stays in a fixed compact interval. In particular $\mathsf{Y}^\nu(t,\cdot)$ is onto the line.

Let $J_y$ be a bounded physical interval. By $dy=v\dx$, \eqref{II:ii:pi} and \eqref{II:pres:eq:pdiss},
\begin{equation}\label{II:pres:eq:ebase}
 \sup_{[\tau,T]}\int_{J_y}(\rho^\gamma+\rho U_e^2)\dd y
 +\int_\tau^T\!\int_{J_y}\rho^{\gamma+1}\dd y\dt
 +b\nu\int_\tau^T\!\int_\R
   (\rho^\alpha |(U_e)_y|^2+\gamma\rho^{\alpha+\gamma-3}\rho_y^2)\dd y\dt
 \le C_{\tau,T,J_y}.
\end{equation}
Here $\rho_y=-\rho^3v_x$ and $(U_e)_y=\rho u_x$. Moreover $\rho$ and $m$ are bounded in $L^\infty_tL^\gamma_{\loc,y}$ and $L^\infty_t L^{2\gamma/(\gamma+1)}_{\loc,y}$ respectively, the latter by $m=\sqrt\rho\,\sqrt\rho U_e$. Thus $\mathsf{X}^\nu$ in the variable $y$ has a uniform H\"older modulus of order $1-1/\gamma$ and in time a local $L^1_y$ Lipschitz bound. For $\mathsf{X}^\nu(t,y)-\mathsf{X}^\nu(s,y)$ average over a neighborhood of radius $r$ and compare with point values to obtain the bound $C(r^{1-1/\gamma}+|t-s|/r)$. After extraction, $\mathsf{X}^\nu\to \mathsf{X}_e$ locally uniformly on $[\tau,T]\times\R$, with a continuous limit nondecreasing in $y$. Here and below we use countable diagonal extraction as $\tau\downarrow0$.

\stephead{Step 3. Entropy kernels and viscous errors in both coordinate systems.}
Put
\[
 \theta=(\gamma-1)/2,\quad k(\rho)=\sqrt\gamma\,\rho^\theta/\theta,\quad
 \lambda_c=(1-\theta)/(2\theta),
\]
\[
 \langle f\rangle=c_\gamma\int_{-1}^1 f(z)(1-z^2)^{\lambda_c}\dd z,
 \quad\langle1\rangle=1 .
\]
Distinguish $\theta$ from the viscosity exponent ratio $\vartheta$. For a $C^2$ generator $\psi$ write $S=U_e+kz$ and define
\begin{equation}\label{II:pres:eq:pairkern}
 \begin{aligned}
 L_\psi&=\langle\psi(S)\rangle,&
 J_\psi&=\rho\theta k\langle z\psi(S)\rangle,\\
 \eta_\psi^e&=\rho L_\psi,&
 q_\psi^e&=mL_\psi+J_\psi .
 \end{aligned}
\end{equation}
In mass coordinates use $u$ in place of $U_e$. Since $\lambda_c>-1$, integrating by parts with $(1-z^2)^{1+\lambda_c}$ gives
\[
 (1+\theta)\langle z\psi(S)\rangle
 =\theta k\langle(1-z^2)\psi'(S)\rangle .
\]
Thus $(J_\psi)_u=-(L_\psi)_v$ and
\[
 (J_\psi)_v=-\rho^2\theta k
 \big((1+\theta)\langle z\psi(S)\rangle+\theta k\langle z^2\psi'(S)\rangle\big)
 =p'(v)(L_\psi)_u .
\]
In particular $\langle z^2\rangle=\theta/\gamma$ (apply the preceding identity to the linear generator) and for $\psi(s)=s$ we have $J_\psi=p(v)$. Substituting \eqref{II:ns} in the chain rule and writing $l=(L_\psi)_u$ gives
\begin{equation}\label{II:pres:eq:lagker}
 \p_t L_\psi+\p_x J_\psi
 =\p_x(b\nu\rho^{\alpha+1}l u_x)-b\nu\rho^{\alpha+1}u_x l_x .
\end{equation}
In Eulerian coordinates mass conservation cancels derivatives of the coordinate transformation, giving
\begin{equation}\label{II:pres:eq:euker}
 \p_t\eta_\psi^e+\p_y q_\psi^e
 =\p_y(b\nu\rho^\alpha l (U_e)_y)-b\nu\rho^\alpha (U_e)_y l_y .
\end{equation}
Equivalently substitute the pulled-back Eulerian test $\phi(t,\mathsf{Y}^\nu(t,x))$ in \eqref{II:pres:eq:lagker} and check directly with the terms $\phi_t+u\phi_y$ and $v\phi_y$. Positive upper and lower bounds at fixed viscosity and Sobolev regularity allow mollification and passage to the limit in tests.
Since
\[
 l_y=\langle\psi''(S)\rangle(U_e)_y
 +\sqrt\gamma\,\rho^{\theta-1}\langle z\psi''(S)\rangle\rho_y ,
\]
the cross term is a product of the two gradients in \eqref{II:pres:eq:ebase}, since $\alpha+\theta-1=\alpha/2+(\alpha+\gamma-3)/2$. The change $dy=v\dx$ preserves its integral in the two formulations. Thus the nondivergence terms in both systems have global space-time $L^1$ norms at most $C_{\tau,T}\|\psi''\|_\infty$. For bounded $\psi'$ the quantities inside the divergences have $L^1$ norms on the respective compact cylinders at most
\begin{equation}\label{II:pres:eq:divb}
 C\|\psi'\|_\infty\left(\nu\int_\tau^T\|\rho\|_\infty^{\alpha+1}\dt\right)^{1/2},
 \qquad C\sqrt\nu\,\|\psi'\|_\infty .
\end{equation}
The second bound uses $\alpha\le\gamma$. For $\psi\in C^{1,1}$ mollification and uniform second derivative bounds also give the integral estimates below.

\stephead{Step 4. Truncated cubic moments.}
Using a quadratically growing generator directly in the divergence estimate produces $\rho^\alpha |U_e|^2$ near low density. When $\alpha<1$ physical kinetic energy cannot control this. Keep uniform second derivative bounds and truncate the first derivative at a viscosity-dependent level tending to infinity. Put
\[
 \psi_R(s)=\int_0^s\min\{|z|,R\}\dd z,\qquad R\ge1,\qquad
 M_e=\max\{|U_e|,k\}.
\]
Integration on the two sides of the truncation point shows that $\psi_R$ is odd, nondecreasing and satisfies
\[
 \frac12|s|\min(|s|,R)\le|\psi_R(s)|\le |s|\min(|s|,R).
\]
\Needspace{5\baselineskip}
\begin{lemma}[A truncated cubic moment]\label{II:pres:lem:clip}
For $0<\tau<T$ and each bounded interval $J_y$, uniformly in $R\ge1$ and small $\nu$,
\begin{equation}\label{II:pres:eq:cub}
 \int_\tau^T\!\int_{J_y}\rho M_e^2\min(M_e,R)\dd y\dt
 \le C_{\tau,T,J_y}(1+\sqrt\nu R).
\end{equation}
\end{lemma}
\begin{proof}
We first show that for some $a_\gamma>0$ independent of $R$ we have $q_{\psi_R}^e\ge a_\gamma\rho M_e^2\min(M_e,R)$. By reflection suppose $U_e\ge0$. Pairing $z$ and $-z$ shows both $U_e\langle\psi_R\rangle$ and $\theta k\langle z\psi_R\rangle$ are nonnegative. For $U_e\ge k/2$ on $0<z<1/4$ we have $U_e\pm kz\ge U_e/2$, so the first term gives the bound. For $U_e<k/2$ on $3/4<z<7/8$ we have $U_e+kz\ge3k/4$ and $U_e-kz\le-k/4$, so the second term suffices.

Put $a=(v_-^{-1},u_-/v_-)$, $Z_e=(\rho,m)$ and $F_e(Z_e)=(m,m^2/\rho+\rho^\gamma)$. Subtract from $\eta_{\psi_R}^e$ the tangent plane at $a$ and from $q_{\psi_R}^e$ subtract
$q_{\psi_R}^e(a)+D\eta_{\psi_R}^e(a)(F_e(Z_e)-F_e(a))$. Denote the results by $\eta_R^r,q_R^r$.
The tangent coefficients are uniformly bounded and in the left far field
\[
 |\eta_R^r|\le C\big\{\rho |U_e-u_-|^2+
       \rho Q(1/\rho|v_-)\big\}.
\]
Indeed near $a$ use the uniform second derivative bound from $\|\psi_R''\|_\infty\le1$. Elsewhere use $|\eta_{\psi_R}^e|\le C(\rho U_e^2+\rho^\gamma)$, noting that the relative internal energy density is bounded below by a positive constant near vacuum and controls $\rho^\gamma$ at high density. On compact positive density ranges with velocity discrepancy bounded away from zero use kinetic energy. As the left background transition position $\mathsf{Y}^\nu(t,-1)$ is uniformly bounded, \eqref{II:pres:eq:pdiss} and \eqref{II:pres:eq:ebase} give for fixed $b_0$
$\sup_{\tau\le t\le T}\int_{-\infty}^{b_0}|\eta_R^r|\dd y\le C_{\tau,T,b_0}$.
On $J_y$ and its fixed neighborhood,
$q_R^r\ge q_{\psi_R}^e-C(1+\rho^\gamma+\rho U_e^2)$.

Choose smooth nonincreasing $\chi$ equal to one on the far left and zero on the far right with $-\chi'$ bounded below by a positive constant on $J_y$. In the relative form of \eqref{II:pres:eq:euker} only $l$ inside the divergence needs replacing by $l-l(a)$. Multiplying by $\chi$ and integrating gives
\begin{align*}
 \int_\tau^T\!\int(-\chi')q_R^r\dd y\dt
 &=-\left[\int\chi\eta_R^r\dd y\right]_\tau^T
 -b\nu\int_\tau^T\!\int\chi'\rho^\alpha (l-l(a))(U_e)_y\dd y\dt\\
 &\quad-b\nu\int_\tau^T\!\int\chi\rho^\alpha(U_e)_y l_y\dd y\dt .
\end{align*}
One may first cut off at the left end and then remove the cutoff. For fixed viscosity and $R$, the far-field relative flux is quadratic in the state difference, while $l-l(a)$ and the velocity derivative are square integrable on that half-line. Hence boundary terms vanish. The right-hand terms are bounded respectively by $C,C\sqrt\nu R,C$. The lower bounds now yield \eqref{II:pres:eq:cub}.
\end{proof}

\stephead{Step 5. Using compensated compactness to exclude oscillations.}
We invoke the Chen--Perepelitsa compactness criterion \cite[Sections 5--7]{CP} in the formulation of \cite[Theorem 1.2]{HP}. It requires locally uniform integral bounds on $\rho^{\gamma+1}$ and $\rho^{\gamma+\theta}+\rho|U_e|^3$ and compactness of entropy productions for all compactly supported $C^2$ generators in $H^{-1}_{\loc}$. Under these three conditions the density and momentum converge almost everywhere along a subsequence. This criterion applies to state sequences, even when they no longer solve viscous equations. For the convention $p=\theta^2\rho^\gamma/\gamma$ rescale velocity and time to $\theta U_e/\sqrt\gamma$ and $\sqrt\gamma\,t/\theta$ respectively. With $c_*=\theta/\sqrt\gamma$ put $\widetilde t=t/c_*$. For the normalized pressure law the sound-speed primitive is $\rho^\theta=c_* k$, so a new generator $\widetilde\psi$ corresponds to the old $\psi(s)=\widetilde\psi(c_*s)$. By \eqref{II:pres:eq:pairkern} the entropy density is unchanged, the flux is multiplied by $c_*$ and the time derivative by $c_*$. Thus local compactness of entropy productions is preserved. We use only the state-sequence criterion in \cite{HP}. Theorem 1.1 there on convergence of solutions imposes further initial-data and viscosity-exponent conditions.

\smallskip\noindent\textit{Entropy production of the original sequence.}\enspace
For fixed $\psi\in C_c^2$ the divergence term of \eqref{II:pres:eq:euker} vanishes in $W^{-1,r}_{\loc}$, where
$1/r=1/2+\alpha/(2(\gamma+1))<1$. Indeed the expression inside the divergence is controlled by
the square bound for $\sqrt{b\nu}\rho^{\alpha/2}(U_e)_y$ and
convergence of $\sqrt{b\nu}\rho^{\alpha/2}l$ to zero in $L^{2(\gamma+1)/\alpha}_{\loc}$. The remainder is bounded in locally finite measures, hence relatively compact in $W^{-1,r}_{\loc}$ in two space-time dimensions. For $1<r<2$ we used the dual of the compact embedding of $W^{1,r'}_0$ into continuous functions.

To upgrade to $H^{-1}$, choose $q>2$ so that $\eta_\psi^e,q_\psi^e$ are uniformly bounded in $L^q_{\loc}$. For $k>1$ the integrand is supported on an interval of length at most $C_\psi/k$ and there $|U_e|\le k+C_\psi$. Integrating powers at the endpoints bounds the kernel mass on that interval by $C_\psi k^{-\min(1,1+\lambda_c)}$. Consequently
\[
 |\eta_\psi^e|+|q_\psi^e|\le C_\psi(\rho+\rho^d),\qquad
 d=\max\{1,(1+\theta)/2\},\qquad 2d<\gamma+1 .
\]
For $k\le1$ velocity is bounded wherever the integrand is nonzero, giving the same estimate. By \eqref{II:pres:eq:ebase} take $2<q<(\gamma+1)/d$. Multiply by cutoffs on interior rectangles and interpolate differences in negative Sobolev spaces,
$\|D\|_{H^{-1}}\le C\|D\|_{W^{-1,r}}^\xi\|D\|_{W^{-1,q}}^{1-\xi}$ with $1/2=\xi/r+(1-\xi)/q$. This proves compactness.

\smallskip\noindent\textit{Simultaneous truncation of both components.}\enspace
Take $R=R_\nu=\nu^{-1/4}$ and set
\[
 \rho_c=\min\big\{\rho,(\theta R/\sqrt\gamma)^{1/\theta}\big\},\qquad
 U_c=\max\{-R,\min(U_e,R)\}.
\]
Then $\rho_c\le\rho$ and
\[
 \rho_c^{\gamma+\theta}+\rho_c|U_c|^3
 \le C\rho\min(M_e,R)^3\le C\rho M_e^2\min(M_e,R).
\]
Estimate \eqref{II:pres:eq:cub} controls both terms, including for $\gamma>3$. The two state sequences differ only on $M_e>R$. A bound on $\int_{J_y}\rho U_e^2$ still permits large velocities at low density, so split the velocity estimate further by density. Indeed, for any $\epsilon>0$,
\[
 |\{\rho>\epsilon,\ M_e>R\}|\le C\big(R^{-(\gamma+1)/\theta}+\epsilon^{-1}R^{-2}\big)
\]
on a fixed cylinder, while on $\rho\le\epsilon<1$ both compactly generated entropy pairs are bounded by $C_\psi\epsilon$. Using their common $L^q$ bound, first let $\nu\to0$ then $\epsilon\to0$. The entropy pairs differ by a quantity tending to zero in $L^2_{\loc}$. No equation for the truncated states is needed. To see the uniform compactness assertion, denote the difference of the two entropy pairs by $(a^\nu,b^\nu)$. On any relatively compact open cylinder $D$, testing against $\phi\in H^1_0(D)$ gives
\[
 |\langle\p_t a^\nu+\p_y b^\nu,\phi\rangle|
 \le \|(a^\nu,b^\nu)\|_{L^2(D)}\|\nabla_{t,y}\phi\|_{L^2(D)}.
\]
The right-hand side tends to zero uniformly on the unit ball of $H^1_0(D)$. Hence the truncated entropy productions inherit the $H^{-1}_{\loc}$ compactness of the original productions.

Apply the criterion inside $(\tau,T)$. For the half-line formulation in \cite{HP} translate $\tau$ to zero and extend the truncated sequence by vacuum beyond $T$. The endpoint term is a jump of the entropy density, bounded in local spatial $L^\gamma$ by $|\eta_\psi^e|\le \|\psi\|_\infty\rho$. The trace map from $H^1$ to $H^{1/2}$ on that time slice, the compact embedding of one-dimensional $H^{1/2}$ into every finite $L^p$ and duality give compactness in $H^{-1}$. To verify the interior terms across the endpoint, first extend the original sequence by vacuum, multiply the right-hand terms of \eqref{II:pres:eq:euker} by the time interval indicator and add the endpoint term. The divergence involves only $y$, leaving the estimates unchanged. The $L^2$ difference between truncated and original extended entropy pairs still vanishes.

The criterion gives almost everywhere convergence of $(\rho_c,\rho_c U_c)$. The density truncation error vanishes locally in measure. For the momentum error on $\rho\le\epsilon$ we have $\int |m-\rho_cU_c|\le C\sqrt\epsilon$. Elsewhere the momenta agree off sets of vanishing measure. Taking a further subsequence yields
\[
 (\rho^\nu,m^\nu)\to(\rho_\infty,m_\infty)
 \quad\text{a.e.},\qquad \rho^\nu\to\rho_\infty\ \text{in }L^1_{\loc}.
\]
By local integral bounds for $m^2/\rho$ we have $m_\infty=0$ in vacuum. Here Fatou applies to the lower semicontinuous extension of $m^2/\rho$, which is zero at $(0,0)$ and infinite at $(0,m)$ for $m\ne0$. No uniform integrability of $\rho^{\gamma+1}$ is used at this stage.

\stephead{Step 6. Returning to mass coordinates and identifying the singular part.}
Local uniform convergence and $\mathsf{X}_y^\nu=\rho^\nu$ yield $(\mathsf{X}_e)_y=\rho_\infty$. For almost every $t$, the map $\mathsf{X}_e(t,\cdot)$ is absolutely continuous, monotone and onto, by the compact interval bounds in both coordinate systems. Write $\mathsf{Y}_e(t,x)$ for the generalized inverse, chosen as $\inf\{y:\mathsf{X}_e(t,y)\ge x\}$. Only countably many fibers contain intervals of positive length, a null set of labels. Monotone absolute continuity maps $\{\rho_\infty=0\}$ to a null set by the one-dimensional substitution formula
$\int g(\mathsf{X}_e)\rho_\infty\dd y=\int g(x)\dx$ for nonnegative Borel $g$. More precisely for $E=\{y:\rho_\infty(t,y)=0\}$ and bounded $J$ the area formula gives $|\mathsf{X}_e(t,E\cap J)|\le\int_{E\cap J}\rho_\infty(t,y)\dd y=0$. The inverse $\mathsf{Y}_e$ is measurable because $\mathsf{Y}_e(t,x)<b$ holds exactly when some rational $r<b$ satisfies $\mathsf{X}_e(t,r)\ge x$.

Fix $\tau>0$ and take $\phi\in C_c((\tau,T)\times\R)$. At fixed viscosity,
\[
 \iint\phi(t,x)v^\nu\dx\dt=\iint\phi(t,\mathsf{X}^\nu(t,y))\dd y\dt .
\]
The transformed supports stay in a fixed compact set. We may take $\tau$ arbitrarily small, so the following identification holds throughout the open slab. Letting $\nu\to0$ gives on the right the pushforward of $dy\,dt$ under $(t,\mathsf{X}_e)$. Product tests with a countable dense family of spatial tests give for almost every $t$ the identity $dv_\infty(t)=\mathsf{X}_e(t,\cdot)_\#dy$. The vacuum contribution to this pushforward is singular by the area formula above. On $\rho_\infty>0$ insert $\rho_\infty/\rho_\infty$, use $\mathsf{Y}_e(t,\mathsf{X}_e(t,y))=y$ almost everywhere with respect to $\rho_\infty\dd y$ and monotone substitution to obtain
\[
 f(t,x)=1/\rho_\infty(t,\mathsf{Y}_e(t,x))\quad\text{a.e.}.
\]
For every bounded continuous $g(v,u)$,
\begin{align*}
 \iint\phi g(v^\nu,u^\nu)\dx\dt
 &=\iint\phi(t,\mathsf{X}^\nu)\rho^\nu g(1/\rho^\nu,m^\nu/\rho^\nu)\dd y\dt\\
 &\longrightarrow\iint\phi(t,x)g(f,U_L)\dx\dt,\qquad
 U_L=(m_\infty/\rho_\infty)\circ \mathsf{Y}_e .
\end{align*}
At vacuum the density factor forces the integrand to zero, and uniform integrability of densities allows Vitali's theorem. On interior compact cylinders use $g=\arctan v,\arctan u$ and their squares, extending tests to $L^1$ by boundedness. Convergence of first and second moments gives strong $L^2$ convergence of both bounded transforms. For example, in the expansion of the squared difference of the arctangents one tests the first moment by the bounded limiting arctangent times the cylinder indicator and the second by the indicator. Inversion gives convergence in measure of the original states since their limits are finite almost everywhere. The weak velocity convergence in Section~\ref{II:bounds} identifies the limit in measure, so $U_L=u_\infty$. Indeed the local $L^2$ bound makes the velocity uniformly integrable in $L^1$ on compact cylinders. For $R_\nu\ge L$, estimate \eqref{II:pres:eq:cub} and change of coordinates further yield
\[
 \int_\tau^T\!\int_{I\cap\{|u^\nu|>L\}}|u^\nu|^2\dx\dt\le C_{\tau,T,I}/L .
\]
In particular, for fixed $L$ the estimate applies eventually as $\nu\downarrow0$. Letting $L\to\infty$ gives uniform integrability of the squares along the sequence on $[\tau,T]\times I$ (the finitely many earlier terms are individually integrable). By convergence in measure and Vitali's theorem we have strong $L^2$ convergence there. By \eqref{II:ii:pu} the limsup of the squared norm over $(0,\tau)\times I$ is bounded by $C_{I,T}\tau$, and the limit satisfies the same estimate by weak lower semicontinuity. Now let $\tau\downarrow0$.

\stephead{Step 7. Truncated momentum excludes pressure concentration.}
Choose even $\chi\in C_c^\infty$ equal to one on $[-1,1]$. This time take
$\psi_R(s)=s\chi(s/R)$. We have $\|\psi_R'\|_\infty\le C$ and $\|\psi_R''\|_\infty\le C/R$. Oddness implies $L_{\psi_R}(v,0)=0$, hence
$|L_{\psi_R}|\le C|u|$. From $J_{\psi_R}$ subtract $\rho\theta k\langle z\psi_R(u)\rangle=0$ to obtain
\begin{equation}\label{II:pres:eq:twoflux}
 |J_{\psi_R}|\le C\rho k^2=C_\gamma p(v),\qquad
 |J_{\psi_R}|\le C_\gamma R\rho^{1+\theta}.
\end{equation}
For fixed $R$ the second exponent is strictly below $\gamma$, so in mass coordinates $J_{\psi_R}$ is locally bounded in $L^{\gamma/(1+\theta)}$ with exponent above one. Convergence in measure allows passage to the limit at fixed $R$ on the left of \eqref{II:pres:eq:lagker}. By \eqref{II:pres:eq:divb} and the nondivergence bound, for $\phi\in C_c^\infty((\tau,T)\times\R)$ we find
\[
 \left|\iint\big(L_{\psi_R}(f,u_\infty)\phi_t+
              J_{\psi_R}(f,u_\infty)\phi_x\big)\dx\dt\right|
 \le C_{\tau,T}\|\phi\|_\infty/R .
\]
Only now let $R\to\infty$. At each finite state the entropy pair eventually equals $(u_\infty,p(f))$. Proposition~\ref{II:prop:criterion} already gives $p(f)\dx\dt\le\Pi$. Thus the first bound of \eqref{II:pres:eq:twoflux} permits dominated convergence. This gives
$\p_t u_\infty+\p_x p(f)=0$ on $(\tau,T)\times\R$.

\stephead{Conclusion of the proof of Theorem~\ref{II:close}.}
Since $\tau>0$ is arbitrary, the preceding distributional identity is exactly condition \textup{(ii)} of Proposition~\ref{II:prop:criterion}. In particular $\partial_x\mathcal D=0$. On a bounded spatial domain a measure constant in space would escape this test. On the whole line the finite total mass established using \eqref{II:uniform:pressure} forces it to vanish. The absence of time atoms at $0,T$ gives the assertion on the closed slab. Conditions \textup{(i)} and \textup{(iii)} of that proposition now yield the claimed pressure limit and the assertion about strong volume convergence when $dV_s=0$.

The extraction started with an arbitrary further subsequence. Its limits $f,u_\infty$ and $\Pi$ are fixed by the original pairings and Proposition~\ref{II:prop:criterion}. The subsequence principle proves \eqref{II:closed} along the original selected subsequence. Finally integrate mass and effective momentum against $\phi$ up to the initial time. The mass identity retains the entire volume measure and uses the strong convergence of $u^\nu$ in space-time. For the effective momentum equation, \eqref{II:weak:timeh} gives convergence of both the time integral against $\phi_t$ and the initial pairing of $h_0^\nu$ with $\phi(0,\cdot)$. The strong pressure convergence gives the flux term. Thus the initial velocity in this identity is determined by $h_0^\nu$, even when the physical initial velocities fail to converge weakly to it.\hfill$\square$

\section{Proof of the vanishing viscosity theorem}\label{II:final}
\begin{proof}[Proof of Theorem~\ref{II:th:main}]
We use Proposition~\ref{II:th:vis} with the fixed averaging rule of Lemma~\ref{II:l:center} on each finite interval. The constants are as specified in Section~\ref{II:main}. The regularity estimates in Appendix~\ref{II:app:exist} will be used to construct the solutions in part~\textup{(i)}.

\par\smallskip\noindent\textit{(i) Construction of a prepared family.}\enspace
In Section~\ref{II:smooth} let $(v_{0,n},u_{0,n})$ denote the smooth approximations with the prescribed end states. They converge almost everywhere, with $v_{0,n}\to v_0$ in $L^1_{\loc}$ and $u_{0,n}-u_0\to0$ in $L^2$. Their entropy relative to the step tends to $\E_0$. Fix $n$. The quantity
\[
  \delta\|\partial_x(v_{0,n}^{-\alpha})\|
\]
tends to zero. At this fixed $n$, replacing the step by the smooth viscous profile in the initial entropy costs $o(1)$ as $\nu\downarrow0$, by the estimate in Section~\ref{II:smooth}. Choose decreasing thresholds $\nu_n\downarrow0$ so that both errors are at most $1/n$ whenever $\nu\le\nu_n$. Take the $n$th pair when $\nu_{n+1}<\nu\le\nu_n$. This proves \eqref{II:prepared} and all three stronger convergences in \textup{(i)}. For each fixed $\nu$ these smooth data have a positive lower volume bound and equal the prescribed end states outside a compact set. Proposition~\ref{II:p:exist} therefore gives the stated global regular solution.

\medskip\noindent\phantomsection\label{II:pfstable}\textbf{(ii) Stability for an arbitrary prepared family.}
Now discard the particular construction and use only \eqref{II:prepared} and membership in $\X_T$. In particular $e_\nu=E_0^\nu+\delta\to\E_0$.

\smallskip\noindent\textit{One subsequence for the solution and the position.}
By Sections~\ref{II:bounds} and~\ref{II:sub:joint} there is a subsequence giving \eqref{II:conv} and \eqref{II:weak:timeh}. For every compactly supported spatial test the volume pairings converge uniformly on $[0,T]$. The estimate of Lemma~\ref{II:lem:impII} supplies this uniform convergence for the effective velocity pairings as well. Density then gives all $L^2(I)$ tests in \eqref{II:weak:timeh}. Passing in the mass equation gives $\partial_t v_\infty=\partial_xu_\infty$ with the indicated continuous representatives.

Use precisely $X_\nu=Y_\nu-Y_\nu(0)$ from \eqref{II:center}, keeping $\rho$ and $M$ fixed. Proposition~\ref{II:p:smoothpath} gives uniform convergence of these positions along this same subsequence, the asserted regularity of $X_\infty$ and, for $\E_0>0$, strong convergence in $H^1(0,T)$. The limit of \eqref{II:eq:two-times} proves the displacement bound for all $r,t$ in \eqref{II:pathbound}. If $\E_0>0$, then for $d=t-r$ the integrated contribution from the square root in \eqref{II:speed} is at most
\[
 C_S\sqrt{\frac{\delta}{e_\nu}\,d(E_0^\nu+d)}\longrightarrow0.
\]
If $\E_0=0$, the displacement estimate itself forces $X_\infty(t)=\sigma t$. These two arguments give the claimed Lipschitz bound in both cases.

\smallskip\noindent\textit{Stability including the time endpoints.}
Fix any $t\in[0,T]$. The convergence of the pairings just established and the convergence of $X_\nu(t)$ allow us to translate the measures and the velocity at this time by the same position, as proved in Section~\ref{II:everytime}. Lemma~\ref{II:l:lsc} applies with the interface now fixed at zero. The kinetic term is weakly lower semicontinuous first on bounded intervals and then on the line. Writing $(\vb_X,\ub_X)=(\vb,\ub)(\cdot-X_\infty(t))$, we find
\begin{align*}
 \frac12\|u_\infty(t)-\ub_X\|^2+\int_\R dQ(v_\infty(t)\mid\vb_X)
 &\le \liminf_{\nu\downarrow0}\int_\R
  \eta\big(U^\nu(t,x)\mid(\vb,\ub)(x-X_\nu(t))\big)\dx\\
 &\le C_S\lim_{\nu\downarrow0}e_\nu=C_S\E_0 .
\end{align*}
The second inequality uses \eqref{II:steph}. The extraction preceded the choice of $t$, so the same limit satisfies this bound at every time.

\smallskip\noindent\textit{Pressure and physical velocity.}
The compactness of the pairings was obtained before any nonlinear identification. Apply Theorem~\ref{II:close} to those pairings. It gives all three convergences in \eqref{II:closed} along the same subsequence and the momentum equation with the absolutely continuous volume density. The last assertion about volume convergence follows from Proposition~\ref{II:prop:criterion}.

\smallskip\noindent\textit{Initial traces.}
At $t=0$ the local weak limit of $h_0^\nu$ gives $u_\infty(0)$. Almost everywhere convergence of the positive volumes gives $dv_\infty(0)=v_0\,dx+d\omega$, $\omega\ge0$. By \eqref{II:eq:budget}, retaining the weak lower bound for the initial kinetic term,
\[
 \int p(\vb)\,d\omega+\frac12\|u_\infty(0)-\ub\|^2
 \le\frac12\|u_0-\ub\|^2 .
\]
This proves finiteness of $\omega$. Vanishing of $\omega$ gives local convergence of the masses on every bounded interval because $v_0\,dx$ has no endpoint atoms. Integrating
$|v_0^\nu-v_0|=v_0^\nu+v_0-2\min(v_0^\nu,v_0)$
and using dominated convergence proves local strong convergence. The converse follows by testing. The stronger preparation from \textup{(i)} gives both prescribed traces. The assertions under local assumptions on the physical velocities follow from Proposition~\ref{II:prop:trace-l2}.

For global solutions the averaging rule in Section~\ref{II:s:path} is independent of the final time. Diagonalize over nested subsequences on $[0,k]$, $k\in\mathbb N$. Uniform convergence of the pairings gives consistent representatives, including at the endpoints. For any $t\ge0$ use $k>t$ in \eqref{II:limitbound}. The extraction bounds may depend on $k$, but $C_S$ in \eqref{II:steph} is independent of $k$.

\medskip\noindent\phantomsection\label{II:pfzero}\textbf{(iii) The entire family at zero limiting entropy.}
Only $E_0^\nu\to0$ is needed here. By Proposition~\ref{II:th:vis}, changing the reference from the step at $X_\nu(t)$ to the step at $\sigma t$ costs at most $C_S\sqrt{TE_0^\nu}$ in the comparison estimate. Section~\ref{II:physical} consequently bounds the effective entropy relative to this second step by $A_\nu$. For $\delta,E_0^\nu\le1$ that section also proves \eqref{II:eq:physall} by the integrated identity \eqref{II:eq:orthogII}, and \eqref{II:eq:pressall}--\eqref{II:eq:pressloc} by the localized primitive in \eqref{II:eq:primII}. Each estimate is for the original sequence.

No almost everywhere convergence of the physical initial data is needed. For sufficiently small $\nu$ take $M_0=1$. Then
$A_\nu=C_S(E_0^\nu+\delta+\sqrt{TE_0^\nu})\to0$.
Using \eqref{II:masserr} and the quadratic part of the relative entropy gives, for each bounded interval $I$,
\[
 \sup_{t\le T}\|v^\nu(t)-\vb_t\|_{L^1(I)}\le C_S(\sqrt{|I|A_\nu}+A_\nu),
 \qquad \sup_{t\le T}\|h^\nu(t)-\ub_t\|^2\le 2A_\nu .
\]
By \eqref{II:eq:physall} the space-time integral of the squared error over the whole line tends to zero. At each time apply
$\int_I|u^\nu-\ub_t|\dx\le\sqrt{|I|}\|u^\nu-\ub_t\|$, then square and integrate to obtain convergence in the mixed norm.
Convergence of the relative pressure and local convergence of the pressure follow from \eqref{II:eq:pressall} and \eqref{II:eq:pressloc}.
These estimates include times arbitrarily close to zero and prove \textup{(iii)} for the entire family.
\end{proof}
\par\smallskip\noindent\textit{Rates in the zero-entropy case.}\enspace
For $B_\nu=E_0^\nu+\delta\le1$ we have $A_\nu\le C_{S,T}\sqrt{B_\nu}$. Hence the global space-time $L^2$ velocity error, the local $L^\infty_tL^1_x$ volume error and the local space-time $L^1$ pressure error are $O_{S,T,I}(B_\nu^{1/4})$. If $E_0^\nu=O(\delta^2)$, then $A_\nu=O_{S,T}(\delta)$ and all three are $O(\sqrt\delta)$. For the exact profile $E_0^\nu=0$, so $A_\nu=C_S\delta$ accounts for the change to a step. No optimality is asserted.

\setcounter{section}{0}
\renewcommand{\thesection}{\Alph{section}}
\renewcommand{\theHsection}{app.\arabic{section}}
\renewcommand{\theHequation}{\theHsection.\arabic{equation}}
\renewcommand{\theHtheorem}{\theHsection.\arabic{theorem}}
\renewcommand{\theHremark}{\theHsection.\arabic{remark}}

\section{Global regular solutions at fixed viscosity}\label{II:app:exist}
We prove the global existence assertion for both Theorem~\ref{I:cor:global}\textup{(ii)} and Theorem~\ref{II:th:main}\textup{(i)}. We first give a common local construction for any smooth positive coefficient of $u_x$ in the stress. The a priori estimates will then use the specific viscosity law. We refer to \cite{BH,KVglobal} for related global existence results.

\subsection{Local existence and continuation criterion}\label{I:local}
Denote the coefficient in the momentum equation by $a(v)$, assumed only smooth and strictly positive on $(0,\infty)$. Consider
\[
 v_t=u_x,\qquad u_t=\p_x\{a(v)u_x-p(v)\}.
\]
Let $(V(x),B(x))$ be bounded smooth connections tending at $\pm\infty$ to $v_\pm,u_\pm$, respectively, with
$\inf V>0$ and $V',B'\in H^k(\R)$ for all integers $k\ge0$.
Write $P=p(V)$, $w=v-V$, $z=u-B$ and $Y_m=\|w\|_{H^m}^2+\|z\|_{H^m}^2$.
Let $m\ge3$ be an integer and suppose $Y_m(0)<\infty$ and $0<c_0\le v_0\le C_0$.
The initial end states may differ. All Sobolev norms below therefore apply to differences from the background or to derivatives of positive order.
We claim there exists $\tau>0$ such that the system with initial data $(v_0,u_0)$ has a unique solution on $[0,\tau]$ satisfying
\[
 c_0/2\le v\le 2C_0,\qquad
 (w,z)\in C([0,\tau];H^m)^2,\qquad z\in L^2(0,\tau;H^{m+1}).
\]
For fixed coefficients, connections and $m$, the lifetime $\tau>0$ can be chosen in terms only of $c_0,C_0$ and an upper bound on $Y_m(0)$.

\par\smallskip\noindent\textit{Higher-order estimates.}\enspace
Use the equivalent norm $\|f\|_{H^m}^2=\sum_{j=0}^m\|\p_x^jf\|^2$.
We derive estimates for smooth solutions and then construct solutions by an approximation preserving these estimates.
Write $D=\p_x$ and let $D^j$ denote the spatial derivative of order $j$, with $D^0$ the identity. Rewrite the system as
\[
 w_t=z_x+B',\qquad z_t=D F-P',\qquad
 F=a(v)(z_x+B')-(p(v)-P).
\]
Take a compact interval $K\Subset(0,\infty)$, that is, a bounded closed interval $K$ with positive left endpoint.
Below $c_K,C_K$ may depend on $K$, the fixed coefficients, connections and differentiation order. As long as $v(t,x)\in K$ we have
\begin{equation}\label{I:cont:high}
 Y_m'+c_K\|z_x\|_{H^m}^2
 \le C_K(1+\|v_x\|_\infty^2+\|u_x\|_\infty^2)(1+Y_m).
\end{equation}
Indeed, for $1\le j\le m$ set
$[D^j,a(v)]z_x=D^j(a(v)z_x)-a(v)D^jz_x$. The composition and this commutator satisfy
\begin{align*}
 \|D^j f(v)\|&\le C_K(1+\|w\|_{H^j}),\qquad f=p,a,\\
 \|[D^j,a(v)]z_x\|
 &\le C_j\big(\|Da(v)\|_\infty\|D^jz\|+
                  \|D^ja(v)\|\|z_x\|_\infty\big).
\end{align*}
Here $Da(v)$ stands for $\p_x[a(v)]$, and $C_j$ depends only on the order.
The first inequality follows from the chain rule and the following Gagliardo--Nirenberg interpolation inequality ($1\le\ell\le j$),
$\|D^\ell v\|_{L^{2j/\ell}}\le C_j\|v\|_\infty^{1-\ell/j}\|D^jv\|^{\ell/j}$
which can first be applied to $\chi(x/R)v$ and then passed to the limit $R\to\infty$,
where $0\le\chi\le1$ is smooth, compactly supported and equal to one near zero. Indeed, expand $D^j(\chi(x/R)v)$.
If $i$ derivatives fall on the cutoff, then for $1\le i<j$ the $L^2$ norm of this term is at most
$C R^{-i}\|D^{j-i}v\|$, and for $i=j$ it is at most
$C R^{1/2-j}\|v\|_\infty$. Thus the highest derivative on the right converges in $L^2$. Apply Fatou's lemma on the left.
More explicitly, each chain rule term is a constant multiple of
$f^{(k)}(v)\prod_{i=1}^kD^{\ell_i}v$ with $\ell_i\ge1$ and $\sum_i\ell_i=j$.
By H\"older's inequality the $L^2$ norm of the product of derivatives is bounded by
\[
 \prod_{i=1}^k\|D^{\ell_i}v\|_{L^{2j/\ell_i}}
 \le C_j\|v\|_\infty^{k-1}\|D^jv\|.
\]
This explains the linear dependence on the highest norm.
For the second estimate, use the product rule directly when $j=1$. For $j>1$ put $A=Da(v)$ and $H=z_x$.
The commutator is a linear combination of $(D^i A)(D^{j-1-i}H)$ with $0\le i\le j-1$.
Write $\theta=i/(j-1)$ and pair with exponents $2/\theta,2/(1-\theta)$, taking infinity for a zero denominator.
The same interpolation gives
\[
 \|(D^i A)(D^{j-1-i}H)\|
 \le C_j\big(\|D^{j-1}A\|\|H\|_\infty\big)^\theta
         \big(\|A\|_\infty\|D^{j-1}H\|\big)^{1-\theta}.
\]
At the endpoints use one factor directly. At intermediate orders use the weighted arithmetic mean to obtain the commutator bound.
In applying the product rule to $a(v)B'$ only boundedness of the undifferentiated $a(v)$ is needed. In the remaining terms put the appropriate derivatives of $B'$ in $L^\infty$.
For $p(v)-p(V)$ we may bound the derivatives on a larger compact positive interval containing the ranges of $K$ and $V$.
To see which quantities require control at each time, denote the lower-order flux by $L_j$. Then
\[
 L_j=D^j F-a(v)D^jz_x
    =[D^j,a(v)]z_x+D^j(a(v)B')-D^j(p(v)-P).
\]
For $j=0$ the commutator vanishes and the last term is estimated by $\|p(v)-P\|\le C_K\|w\|$.
For $j\ge1$ the three differentiated terms above satisfy, respectively,
\begin{align*}
 \|[D^j,a(v)]z_x\|
 &\le C_K\|v_x\|_\infty\|z\|_{H^m}\\
 &\quad+C_K(1+\|w\|_{H^m})(\|u_x\|_\infty+\|B'\|_\infty),\\
 \|D^j(a(v)B')\|+\|D^j(p(v)-P)\|
 &\le C_K(1+\|w\|_{H^m}).
\end{align*}
Squaring and adding gives
\[
 \sum_{j=0}^m\|D^jF-a(v)D^j z_x\|^2
 \le C_K(1+\|v_x\|_\infty^2+\|u_x\|_\infty^2)(1+Y_m).
\]
Differentiate both equations $j$ times and pair respectively with $D^jw,D^jz$ to obtain
\begin{align*}
 &\frac12\frac d{dt}\big(\|D^jw\|^2+\|D^jz\|^2\big)
     +\int a(v)|D^j z_x|^2\dx\\
 &=\int D^jw(D^jz_x+D^jB')\dx-\int D^jz\,D^jP'\dx\\
 &\quad-\int D^jz_x\big(D^jF-a(v)D^jz_x\big)\dx .
\end{align*}
By Young's inequality each term containing $D^jz_x$ is bounded by a quarter of the dissipation and the corresponding squared error divided by $\min_K a$.
Summing from $j=0$ to $m$ yields \eqref{I:cont:high}.

\par\smallskip\noindent\textit{Fourier truncation and a common lifetime.}\enspace
In the Fourier variable $\zeta$ let $J_N$ retain the frequencies $|\zeta|\le N$ and set the rest to zero.
This orthogonal projection commutes with $D$. Write $w_0=v_0-V$ and $z_0=u_0-B$. Let $w_N,z_N$ solve
\[
 \begin{cases}
 (w_N)_t=J_N((z_N)_x+B'),\\
 (z_N)_t=J_N(D F_N-P'),\\
 (w_N,z_N)(0)=(J_Nw_0,J_Nz_0),
 \end{cases}
\]
where $F_N$ is obtained from $F$ by substituting $V+w_N$ for $v$ and $z_N$ for $z$.
First extend the coefficients smoothly from a compact positive interval containing the ranges of $[c_0/2,2C_0]$ and $V$.
Multiplying by a smooth cutoff equal to one there makes the coefficients and all derivatives globally bounded. At fixed $N$,
$\|Df\|_{H^m}\le N\|f\|_{H^m}$ on the projected space.
For example, for $v_i=V+w_i$ and $i=1,2$,
\[
 f(v_1)-f(v_2)=(w_1-w_2)\int_0^1 f'(v_2+\theta(w_1-w_2))\,d\theta .
\]
When the $w_i$ are bounded in $H^m$, the integral factor is bounded in $L^\infty$ and its derivatives of orders one through $m$
are bounded in $L^2$. By one-dimensional Sobolev embedding, $\|D^k(w_1-w_2)\|_\infty\le C\|w_1-w_2\|_{H^m}$ for $0\le k\le m-1$,
so the $H^m$ norm of the product is at most a constant times $\|w_1-w_2\|_{H^m}$. The same estimate applies to the product of a coefficient with $(z_N)_x$.

On the closed subspace $(J_N H^m)^2$ differentiation is bounded. The product estimates and the integral formula for differences of compositions
make the vector field bounded and Lipschitz on bounded balls. The ordinary differential equation can therefore be solved up to norm blowup.
Since $J_N$ is self-adjoint and $D^j w_N,D^j z_N$ still belong to its range, we can drop the outer projection in the energy pairing. Hence \eqref{I:cont:high} holds for the approximations.
Set $K=[c_0/2,2C_0]$ and $M=2(1+Y_m(0))$.
Insert $w_N,z_N$ into $Y_m$ and denote the result by $Y_{m,N}$. On any interval where $V+w_N\in K$ and $Y_{m,N}\le M$, the embedding theorem and the first equation give
\[
 Y_{m,N}(t)+c_K\int_0^t\|(z_N)_x\|_{H^m}^2\,dr
 \le Y_m(0)+C_{K,M}t,\qquad
 \|w_N(t)-w_N(0)\|_{H^m}\le C_{K,M}(\sqrt t+t).
\]
Indeed, since $m\ge3$, one-dimensional Sobolev embedding on this interval gives
$\|\p_x(V+w_N)\|_\infty+\|\p_x(B+z_N)\|_\infty\le C(1+\sqrt M)$.
This bounds the right side of \eqref{I:cont:high} by $C_{K,M}$. For the second estimate $J_N$ has norm at most one on $H^m$, hence
\[
 \|w_N(t)-w_N(0)\|_{H^m}
 \le \sqrt t\left(\int_0^t\|(z_N)_x\|_{H^m}^2\,dr\right)^{1/2}
       +t\|B'\|_{H^m}.
\]
Now use $\sqrt{t(Y_m(0)+C_{K,M}t)}\le\sqrt{tY_m(0)}+\sqrt{C_{K,M}}t$ to conclude.
While both assumptions hold, the first inequality excludes norm blowup at a finite right endpoint. The projection error at time zero is also uniform on bounded sets of data.
By Plancherel's identity and $H^1\subset L^\infty$,
\[
 \|(I-J_N)w_0\|_\infty
 \le C_m(1+N^2)^{-(m-1)/2}\|w_0\|_{H^m}.
\]
First choose $N$ large enough that this error is below $c_0/8$. Then $V+w_N(0)$ lies strictly inside $K$ and
$Y_{m,N}(0)\le Y_m(0)<M$. Write $C_{\rm emb}$ for the constant in $H^m\hookrightarrow L^\infty$,
increasing the preceding $C_{K,M}$ to at least one. To make $\tau$ independent of $N$,
we may impose simultaneously
\[
 \tau\le\min\left\{1,\frac{M-Y_m(0)}{2C_{K,M}},
           \left(\frac{c_0}{32C_{\rm emb}C_{K,M}}\right)^2\right\}.
\]
Thus while the assumptions hold the approximations satisfy
\[
 Y_{m,N}\le \frac{M+Y_m(0)}2,\qquad
 \|V+w_N(t)-v_0\|_\infty\le c_0/8+c_0/16<c_0/4 .
\]
If a norm or volume boundary were first reached before $\tau$, continuity would still give both strict improvements at that time,
a contradiction. If the ODE at fixed $N$ reached its maximal time first, the Lipschitz and norm bounds on bounded balls would permit continuation.
Thus in choosing a common time it suffices to discard finitely many small values of $N$.

\par\smallskip\noindent\textit{Passage to the limit and time continuity.}\enspace
By the composition bounds above and the estimate on $\|(z_N)_x\|_{L^2_tH^m}$, the flux $F_N$ is uniformly bounded in $L^2_tH^m$. Thus $(w_N)_t,(z_N)_t$ are bounded respectively in
$L^2_tH^m,L^2_tH^{m-1}$. Local compact embedding and equicontinuity in time give a strongly convergent subsequence in
$C_tH^{m-1}_{\rm loc}$. By weak compactness the limit inherits the whole-line estimates.
Take a diagonal sequence on $[-k,k]$ for $k=1,2,\dots$. For $f_N=w_N,z_N$ we have
\[
 \|f_N(t)-f_N(r)\|_{H^{m-1}}\le
 |t-r|^{1/2}\|\p_t f_N\|_{L^2(0,\tau;H^{m-1})}.
\]
At each time the restrictions are bounded in $H^m(-k,k)$. For curves with values in $H^{m-1}(-k,k)$
apply the Arzel\`a--Ascoli theorem. The weak-star limit in $L^\infty_tH^m$ on the line and the weak limits associated with the $L^2$ bounds
agree on compactly supported tests with this local limit and its corresponding distributional derivatives.
Local convergence gives the initial values and the volume bounds. It also gives locally uniform convergence of $V+w_N$ and strong convergence of $(z_N)_x$ in $L^2$ on bounded cylinders.
Thus the weak flux limit equals $F$. For instance, for $v_N=V+w_N$ and any bounded space-time cylinder $Q_0$ we have
\begin{align*}
 \|a(v_N)(z_N)_x-a(v)z_x\|_{L^2(Q_0)}
 &\le C_K\|(z_N)_x-z_x\|_{L^2(Q_0)}\\
 &\quad + C_K\|v_N-v\|_{L^\infty(Q_0)}\|z_x\|_{L^2(Q_0)}\longrightarrow0.
\end{align*}
Here the time interval of $Q_0$ lies in $[0,\tau]$. The pressure term passes to the limit by the same Lipschitz estimate.
To recover the equations, move the projection to the tests. The global $L^2$ flux bound and
strong convergence $J_N\to I$ remove the projection. For instance, for $\varphi\in C_c^\infty((0,\tau)\times\R)$,
\[
 \left|\iint F_N (J_N-I)D\varphi\dx\,dt\right|
 \le\|F_N\|_{L^2_{t,x}}\|(J_N-I)D\varphi\|_{L^2_{t,x}}\to0 .
\]
No compact support of $J_N\varphi$ is needed. Since the limiting volume lies in $K$, the extended coefficients agree with the original ones in the limiting equations.
From $w_t\in L^2_tH^m$ we obtain $w\in C_tH^m$.
Moreover $z\in L^2_tH^{m+1}$ and $z_t\in L^2_tH^{m-1}$. For $H^{m+1}\subset H^m\subset H^{m-1}$
apply the Hilbert triple differentiation formula with pivot space $H^m$ to get
$z\in C_tH^m$. This also justifies the top-order pairing in \eqref{I:cont:high} by $H^{-1},H^1$ duality.

We supply the time trace argument for the intermediate space to clarify strong continuity at the endpoints.
Let $f\in L^2(0,\tau;H^1)$ and $f_t\in L^2(0,\tau;H^{-1})$.
For any $N>M$ put $g=(J_N-J_M)f$. The frequency restriction gives $g_t\in L^2_t L^2_x$,
so Hilbert space integration gives
\[
 \sup_{0\le t\le\tau}\|g(t)\|^2
 \le \tau^{-1}\int_0^\tau\|g(r)\|^2\,dr
      +2\|g_t\|_{L^2_tH^{-1}}\|g\|_{L^2_tH^1}.
\]
Fix $r$, compare the squared norms at $t$ and $r$, and average in $r$ to obtain this inequality.
All three norms are frequency tails. By Plancherel and dominated convergence the right-hand side vanishes as $M\to\infty$, uniformly in $N>M$.
Thus $J_Nf$ converges in $C_tL^2$ to a continuous representative of $f$.
Pass to the limit in the integrated identity for $J_Nf$ by uniform convergence on the left and strong convergence of $L^2_tH^1$ and $L^2_tH^{-1}$ on the right.
In the application first set $f=D^jz$. The continuous representatives at different orders satisfy the weak derivative identities for almost every time.
Testing and using continuity in time extends these identities to every time, giving the continuous representative in $H^m$ and the corresponding norm identity.

More precisely, for $j\le m$ we have $D^j z\in L^2_t H^1$ and $D^j z_t\in L^2_tH^{-1}$.
For any $r,t\in[0,\tau]$,
\[
 \frac12\|D^jz(t)\|^2-\frac12\|D^jz(r)\|^2
 =\int_r^t\langle D^jz_t(\ell),D^jz(\ell)\rangle_{H^{-1},H^1}\,d\ell .
\]
The distributional derivative term here satisfies
$\langle D^{j+1}F,D^jz\rangle=-\int D^jF\,D^{j+1}z\dx$.
Thus we can repeat the high-order estimates on the limiting equations. The values of both whole-line continuous representatives at $t=0$
are determined uniquely by their initial traces on bounded intervals.

\par\smallskip\noindent\textit{Uniqueness and continuation.}\enspace
Consider two regular solutions with volumes in $K\Subset(0,\infty)$ on a common closed time interval.
Write $\Delta v=v_1-v_2$ and $\Delta u=u_1-u_2$. Subtraction gives
\[
 \p_t\Delta v=(\Delta u)_x,\qquad
 \p_t\Delta u=\p_x\big(a(v_1)(\Delta u)_x+L\big),\qquad
 L=(a(v_1)-a(v_2))u_{2,x}-p(v_1)+p(v_2).
\]
Multiply each equation by the corresponding difference and integrate on the line to obtain
\[
 \frac12\frac d{dt}\|(\Delta v,\Delta u)\|^2+
 \int a(v_1)|(\Delta u)_x|^2\dx
 =\int(\Delta v-L)(\Delta u)_x\dx.
\]
Set $a_*=\min_K a>0$. By the mean value theorem $|\Delta v-L|\le C_K(1+|u_{2,x}|)|\Delta v|$.
Thus Cauchy--Schwarz and $2AB\le a_* A^2+B^2/a_*$ give
\[
 \left|\int(\Delta v-L)(\Delta u)_x\dx\right|
 \le \frac{a_*}2\|(\Delta u)_x\|^2
      +\frac{C_K}{2a_*}(1+\|u_{2,x}\|_\infty^2)\|\Delta v\|^2 .
\]
Move the first term to the left and multiply both sides by $2$ to obtain
\[
 \frac d{dt}\|(\Delta v,\Delta u)\|^2+c_K\|(\Delta u)_x\|^2
 \le C_K(1+\|u_{2,x}\|_\infty^2)\|(\Delta v,\Delta u)\|^2 .
\]
Since $u_{2,x}=B'+(z_2)_x$ is square integrable in time with values in the space of bounded functions,
the coefficient on the right is integrable. For identical data Gronwall's inequality gives zero difference.
Uniqueness joins all local solutions with the same data into a maximal solution.

By the choice of local lifetime and \eqref{I:cont:high}, if before a finite endpoint $T_*$ we have
\begin{equation}\label{I:cont:test}
 v\in K\Subset(0,\infty),\qquad
 \int_0^{T_*}(\|v_x\|_\infty^2+\|u_x\|_\infty^2)\,dt<\infty,
\end{equation}
then for all $0\le t<T_*$,
\[
 1+Y_m(t)\le(1+Y_m(0))\exp\left(
 C_K\int_0^t(1+\|v_x\|_\infty^2+\|u_x\|_\infty^2)\,dr\right).
\]
Use the two endpoints of $K$ and the uniform bound on the right in the local existence statement. This gives a common lifetime $\tau_*>0$ independent of the restarting time.
Restart at $t_0<T_*$ with $t_0+\tau_*>T_*$. Uniqueness on the overlap extends the solution beyond $T_*$.
This requires no prior strong limit at $T_*$ in $H^m$.

\subsection{A priori estimates and global continuation}
We return to the notation of the main text. The definition of $\X_T$ uses the background $\underline v,\underline u$.
The coefficient of the viscous stress is $a(v)=\delta\kappa(v)$.

\Needspace{5\baselineskip}
\begin{proposition}[Global regular solutions at fixed viscosity]\label{II:p:exist}
Under \eqref{II:range} and the end-state conditions of Proposition~\ref{II:th:vis}, let $m\ge3$ be an integer and suppose that
$0<c_0\le v_0\le C_0$, $(v_0-\underline v,u_0-\underline u)\in H^m(\R)^2$.
Then \eqref{II:ns} admits a unique global regular solution. For every finite $T>0$ we have
\[
 0<c_T\le v\le C_T,\qquad
 (v-\underline v,u-\underline u)\in C([0,T];H^m)^2,\qquad
 u-\underline u\in L^2(0,T;H^{m+1}).
\]
\end{proposition}

\begin{proof}
Take $a(v)=\delta\kappa(v)=\nu b v^{-\alpha-1}$, smooth and strictly positive on $(0,\infty)$.
The fixed connection $(\underline v,\underline u)$ is bounded, $\inf\underline v>0$, and both derivatives are smooth and compactly supported.
The local construction of Section~\ref{I:local} therefore gives the stated regularity and uniqueness.
Set $T_*=\min(T,T_{\max})$, where $T_{\max}$ denotes the maximal existence time.
By the continuation criterion there, it suffices to show that on $[0,T_*)$ the specific volume $v$ is bounded above and away from zero and that
\begin{equation}\label{II:higher}
 \int_0^{T_*}(\|v_x\|_\infty^2+\|u_x\|_\infty^2)\,dt<\infty .
\end{equation}
We work on $[0,t_1]\subset[0,T_*)$. The constants $C_T,c_T$ may depend on $\nu$, the data and the end states,
but are independent of $t_1$ and of the specific volume bounds given by local theory on this interval. By reflection it suffices to consider a $1$-shock.

Set $w=v-\underline v$, $z=u-\underline u$ and $P=p(\underline v)$.
In this appendix $P$ is the pressure of the fixed smooth connection, which generally does not solve the traveling wave equations. We keep $P^\nu$ for the exact wave pressure.
Below $D(t)$ denotes an integral quantity, distinct from the differential operator $\p_x$ in the preceding subsection.
First we use the variational estimate on the interval of existence to control the length of the region of high pressure and the time integral of the pressure. The energies of the two velocities then control
$\p_x(v^{-\alpha})$, yielding a lower bound for the specific volume at each time. With this bound, we combine $h_x$ and the specific volume into an auxiliary variable
and derive an upper bound on the specific volume from a one-sided differential inequality. Only then can we use uniform positivity of the viscous stress coefficient in the momentum equation to prove \eqref{II:higher}.

On each closed interval of existence $[0,t_1]$, the local solution already has positive lower and finite upper bounds for the specific volume.
Moreover, $w,z\in C_tH^m$ and $z\in L^2_tH^{m+1}$, so the solution belongs to $\X_{t_1}$.
We can thus apply Proposition~\ref{II:th:vis} directly since it only assumes existence on the given interval.
To specify the meaning of the derivatives, first use composition estimates on this interval to get
\[
 \pi-P,\ v^{-\alpha}-\underline v^{-\alpha}\in C_tH^m,\qquad
 h-\underline u\in C_tH^{m-1},\qquad \pi=p(v).
\]
The mass equation gives $v_t\in C_tH^{m-1}$. Differentiating the identity
$\delta(v^{-\alpha})_t=-\delta\kappa(v)u_x$ in space and adding the momentum equation,
we obtain $h_t=-\pi_x\in C_tH^{m-1}$. The momentum equation itself gives $u_t\in C_tH^{m-2}$.
For now these norms may depend on $t_1$.

\par\smallskip\noindent\textit{Control of the high-pressure region by dissipation.}\enspace
The initial relative entropy in effective variables is finite since $h(0)-u_0=-\delta\kappa(v_0)(v_0)_x\in L^2$,
the profile differs from the connection by a square integrable function, and quadratic comparison holds on the compact subinterval of positive specific volumes containing the initial range.
Choose the pressure threshold $L=3p_+$ and set $\Omega(t)=\{x:\pi(t,x)>L\}$. By \eqref{II:orbit} and \eqref{II:steph},
\[
 D(t)=Z^\nu(t)/\delta=\int g(\pi)\pi_x^2\dx,\qquad
 \int_0^{t_1}D(t)\,dt\le C_T,\qquad
 \sup_{[0,t_1]}|\Omega(t)|\le C_T.
\]
These bounds have different origins. The first follows directly from
$\int_0^{t_1}D\,dt\le C_S(E_0^\nu+T)/\delta$. For the second,
on $\Omega(t)$ we have $v<3^{-1/\gamma}v_+$, so that
\[
 c_*:=\min_{w\in\{v_-,v_+\}} Q(3^{-1/\gamma}v_+|w)>0,\qquad
 c_*|\Omega(t)|\le\int Q(v|\vb(\cdot-X_\nu(t)))\dx\le C_S e_\nu .
\]
This uses only that $Q(\cdot|w)$ decreases on $(0,w)$ and requires no bound on the shift.
Since $\pi$ is continuous, each nonempty component of $\Omega(t)$ is a bounded interval $(l,r)$ with $\pi(l)=L$.
For any $\zeta>0$ and $x\in(l,r)$, the fundamental theorem of calculus and the Cauchy--Schwarz inequality give
\[
 \pi(x)^\zeta-L^\zeta
  =\int_l^x (\pi^\zeta)_y\,dy
  \le (x-l)^{1/2}\left(\int_l^x|(\pi^\zeta)_y|^2\,dy\right)^{1/2}.
\]
As $x-l\le|\Omega(t)|$, we can take a common upper bound for all components, namely
\[
 \pi(x)^\zeta-L^\zeta\le |\Omega(t)|^{1/2}\|(\pi^\zeta)_x\| .
\]
If the high-pressure set is empty, $\|\pi\|_\infty\le L$, so the upper bounds derived below remain valid.
To estimate the derivative norm on the right directly by $D(t)$, observe that
$|(\pi^\zeta)_x|^2=\zeta^2\pi^{2\zeta-2}|\pi_x|^2$. Setting $2\zeta-2=\vartheta-1$
gives $\zeta=(1+\vartheta)/2$. Hence by $g(\pi)=\vartheta\pi^{\vartheta-1}$,
$\|(\pi^{(1+\vartheta)/2})_x\|^2=(1+\vartheta)^2 D/(4\vartheta)$.
Integrating this derivative from an endpoint of each component of $\Omega(t)$ yields
\[
 \|\pi(t)\|_\infty^{(1+\vartheta)/2}
 \le L^{(1+\vartheta)/2}+C_T\sqrt{D(t)}.
\]
Observe that $\kappa(v)=\alpha\pi^{\vartheta+1/\gamma}$ and that both $1$ and $\vartheta+1/\gamma$ are less than
$1+\vartheta$. More generally, for $0<q\le1+\vartheta$,
\[
 \int_0^{t_1}\|\pi\|_\infty^q\,dt
 \le C_T\int_0^{t_1}(1+D^{q/(1+\vartheta)})\,dt
 \le C_T\left(2T+\int_0^{t_1}D\,dt\right).
\]
Choosing $q=1,\vartheta+1/\gamma$ in turn gives
\begin{equation}\label{II:exist:int}
 \int_0^{t_1}(\|\pi\|_\infty+\|\kappa(v)\|_\infty)\,dt\le C_T.
\end{equation}

\par\smallskip\noindent\textit{Energy identities for both velocities and a lower bound for the specific volume.}\enspace
To obtain a bound at each time, consider simultaneously the energies of both velocities relative to the fixed connection.
For $j=u$ and $j=h$ denote the respective relative entropies by $A_u$ and $A_h$, i.e.,
\[
 A_j=\int\left(Q(v|\underline v)+\frac12|j-\underline u|^2\right)\dx,\qquad j=u,h.
\]
Since $Q'=-p$, the derivative of the internal energy term is $\int(P-\pi)u_x\dx$.
We may differentiate the relative quantities directly on the line. Indeed, for $v_1,v_2$ taking values in the range of the local specific volume
and satisfying $v_i-\underline v\in L^2$, we have
\[
 \left|\int\big(Q(v_2|\underline v)-Q(v_1|\underline v)
             -(P-p(v_1))(v_2-v_1)\big)\dx\right|
 \le C(t_1)\|v_2-v_1\|^2 .
\]
Apply this estimate at two nearby times and divide by the time increment to obtain the derivative. For both kinetic terms use the differentiation rule for the $L^2$ inner product.
Substituting $u_t=-\pi_x+\delta(\kappa(v)u_x)_x$ and $h_t=-\pi_x$,
respectively, we get
\begin{align*}
 \int(u-\underline u)u_t\dx
 &=-\int(u-\underline u)\pi_x\dx-\delta\int (u_x-\underline u')\kappa(v)u_x\dx,\\
 \int(h-\underline u)h_t\dx
 &=-\int(u-\underline u)\pi_x\dx-\int(h-u)\pi_x\dx .
\end{align*}
When combining the first term common to both lines with the internal energy derivative, we need only integrate by parts in the differences $u-\underline u$ and $\pi-P$.
Writing $u_x$ as $(u-\underline u)_x+\underline u'$, integrating by parts and combining with the kinetic terms yields
\begin{align*}
 A_u'+\delta\int\kappa(v)u_x^2\dx
   &=B+\delta\int\kappa(v)\underline u'u_x\dx,\\
 A_h'+\delta D&=B,\qquad
 B=-\int P'(u-\underline u)\dx-\int\underline u'(\pi-P)\dx.
\end{align*}
The second identity uses $h_t=-\pi_x$ and $(h-u)\pi_x=\delta g(\pi)\pi_x^2$.
Local regularity and the chain rule justify these operations, since $\pi-P,u-\underline u$ both lie in $H^1$ in the integration by parts.
In particular, $B$ already accounts for the flux due to unequal end states.
Since $P'\in L^2$ and $\underline u'\in L^1\cap L^2$,
\[
 |B|\le C(1+\sqrt{A_u}+\|\pi\|_\infty),\qquad
 \left|\int\kappa(v)\underline u'u_x\dx\right|
 \le \frac12\int\kappa(v)u_x^2\dx+
     \frac12\|\kappa(v)\|_\infty\|\underline u'\|^2 .
\]
Set $A=A_u+A_h$. Adding the two identities and using $\sqrt{A_u}\le1+A$ gives
\[
 A'+\frac{\delta}{2}\int\kappa(v)u_x^2\dx+\delta D
 \le C\big(1+A+\|\pi\|_\infty+\delta\|\kappa(v)\|_\infty\big).
\]
Here $C$ depends only on the fixed background and the equation parameters.
More explicitly, let
\[
 M(t)=1+\|\pi(t)\|_\infty+\delta\|\kappa(v(t))\|_\infty .
\]
Temporarily dropping the two nonnegative integrals on the left and using the integrating factor $\exp(-Ct)$ gives
\[
 A(t)\le e^{Ct}\left(A(0)+C\int_0^t e^{-Cr}M(r)\,dr\right).
\]
The initial assumptions give $A(0)<\infty$ and \eqref{II:exist:int} yields $\int_0^{t_1}M\,dt\le C_T$.
With a bound on $\sup A$, integrate the inequality retaining the dissipation terms and use $A(t_1)\ge0$ to control both nonnegative integrals.
Thus by \eqref{II:exist:int} and Gronwall's inequality,
\begin{equation}\label{II:phys}
 \sup_{[0,t_1]}(A_u+A_h)+\int_0^{t_1}\!\!\int\kappa(v)u_x^2\dx\,dt\le C_T .
\end{equation}
We now have $\delta\|(\pi^\vartheta)_x\|=\|h-u\|\le C_T$ at every time.
Using the length of the high-pressure set once more gives
\[
 \|\pi(t)\|_\infty^\vartheta
 \le L^\vartheta+|\Omega(t)|^{1/2}\|(\pi^\vartheta)_x\|\le C_T .
\]
Hence $v\ge c_T>0$. This second integration from an endpoint of the high-pressure set uses $\zeta=\vartheta$.
Although $\vartheta$ may be smaller than $(1+\vartheta)/2$, the new derivative norm
$\|(\pi^\vartheta)_x\|\le\delta^{-1}(\sqrt{2A_h}+\sqrt{2A_u})$
is now bounded at each time. Since $\vartheta>0$ and $v=(\pi^\vartheta)^{-1/(\gamma\vartheta)}$, the specific volume cannot approach zero in finite time.

\par\smallskip\noindent\textit{An auxiliary variable and an upper bound for the specific volume.}\enspace
To bound the specific volume from above, we seek to eliminate from the time derivative of $G(v)-h_x$ the term involving $u_x$.
Since $h-u=-\delta\kappa(v)v_x$ and $\pi_x=p'(v)v_x$,
choosing $G'=-p'/(\delta\kappa)$ gives $\pi_x=G'(v)(h-u)$.
On differentiating the right-hand side in space, the term $-G'u_x$ then cancels $G(v)_t$.
To this end take the primitive $G$ normalized by $G(1)=0$, i.e.,
\[
 G(v)=\frac1{\delta\vartheta}\int_1^v r^{-\beta}\,dr,\qquad W=G(v)-h_x .
\]
For $0\le\beta<1$ we have $G(v)=(v^{1-\beta}-1)/(\delta\vartheta(1-\beta))$.
When $\beta=1$ the power integral becomes a logarithm, while for $\beta>1$
the function $G(v)=(1-v^{1-\beta})/(\delta\vartheta(\beta-1))$ has a finite limit at infinity.
We use an upper tangent bound on $G$, avoiding inversion of $G$ at infinity. Throughout the exponent range,
\[
 G'(v)=\frac{-p'(v)}{\delta\kappa(v)}
       =\frac{v^{-\beta}}{\delta\vartheta}>0,\qquad
 G''(v)=-\frac{\beta v^{-\beta-1}}{\delta\vartheta}\le0 .
\]
Differentiating $\pi_x=G'(v)(h-u)$ once more gives
\[
 \pi_{xx}=G'(v)(h_x-u_x)+G''(v)v_x(h-u).
\]
Here the term $-G'(v)u_x$ on the right cancels $G(v)_t$ exactly.
By $\pi_x=G'(v)(h-u)$, $h-u=-\delta\kappa(v)v_x$ and $G''\le0$, we have
\begin{align*}
 W_t&=G'(v)u_x+\pi_{xx}
      =G'(v)h_x-\delta G''(v)\kappa(v)v_x^2\\
    &\ge G'(v)(G(v)-W).
\end{align*}
Since $m\ge3$ and $h_x(0)\in H^{m-2}$, the initial value $W(0)$ is bounded. To justify pointwise comparison in time, observe that
\[
 W-G(\underline v)\in C_tH^{m-2},\qquad
 W_t=G'(v)u_x+\pi_{xx}\in C_tH^{m-2}.
\]
Since $m-2\ge1$, evaluation at fixed $x$ is a continuous linear functional on this Sobolev space.
Thus we may choose continuous representatives such that $W(\cdot,x)$ is continuously differentiable. By continuity the differential inequality holds everywhere.
For fixed $x$, subtracting the constant $G(c_T)$ yields
\[
 (W-G(c_T))_t+G'(v)(W-G(c_T))
 \ge G'(v)(G(v)-G(c_T))\ge0 .
\]
Multiplying by the integrating factor $\exp(\int_0^t G'(v(r,x))\,dr)\ge1$ and integrating in time gives
\[
 W(t,x)\ge\min\{\inf W(0,\cdot),G(c_T)\}\ge-C_T .
\]
We need only the lower bound one for the integrating factor. Indeed, writing
$I(t,x)=\int_0^tG'(v(r,x))\,dr$, we have
\[
 W(t,x)\ge e^{-I(t,x)}W(0,x)+(1-e^{-I(t,x)})G(c_T).
\]
On the other hand, concavity gives $G(v)\le G(c_T)+G'(c_T)(v-c_T)$.
For $\beta=0$ this is an equality, and for $\beta>0$ it follows from $G^{\prime\prime}<0$, including the logarithmic case.
Consequently,
\[
 v_t-\delta(\kappa(v)v_x)_x=h_x=G(v)-W\le C_T(1+v).
\]
The order of these estimates matters. Even when $\beta>1$ and $G$ is bounded above on $(0,\infty)$, all we need is
an upper bound on $h_x=G(v)-W$. In particular, we need never invert $G(v)$ to recover $v$.
Once $v\ge c_T$ is known, for all values of $\beta$ we have
\[
 G(v)-W\le G(c_T)-c_T G'(c_T)+C_T+G'(c_T)v,
\]
with constants depending only on the lower bound already obtained and the initial value of $W$, apart from the fixed parameters. Although the diffusion coefficient may be small at large specific volumes,
the positive-part comparison uses only its sign. We invoke uniform parabolicity for the higher-order estimates only after bounding the specific volume from above.

Choose $M'=C_T(1+M)$ with $M(0)>\sup v_0$. Since $v-\underline v\in C([0,t_1];H^1)$,
the function $v$ tends uniformly in time to its far-field states, so $q=(v-M)_+$ has support in a fixed compact set.
Here $M$ depends only on time and $q$ is the positive part of the difference. The time image of $v-\underline v$ is compact in $H^1$, so the one-dimensional embedding gives uniform convergence at infinity. Since $q_x=\mathbf{1}_{\{v>M\}}v_x$ almost everywhere, testing the difference inequality with $q$ gives
\[
 \frac12\frac d{dt}\|q\|^2+\delta\int\kappa(v)|q_x|^2\dx
 \le C_T\|q\|^2 .
\]
One may use the chain rule on a bounded interval containing the common support,
$\frac{d}{dt}\int q^2\dx=2\int q(v_t-M')\dx$.
Integration by parts preserves the positive sign of the diffusion coefficient. Thus no uniform positive lower bound for it is needed at this step.
Since $q(0)=0$, we obtain
\[
 v(t,x)\le M(t)=(1+M(0))\exp(C_Tt)-1,\qquad 0\le t\le t_1 .
\]
Enlarging $C_T$ if necessary gives $c_T\le v\le C_T$ independently of $t_1$.

\par\smallskip\noindent\textit{Derivative estimates and global continuation.}\enspace
Now $\kappa(v)$ is bounded above and away from zero. By \eqref{II:phys} and $\delta\kappa(v)v_x=u-h$,
$\sup_{[0,t_1]}(\|v_x\|+\|\pi_x\|)\le C_T$.
Pairing the momentum equation with $-u_{xx}$ gives
\[
 \frac12\frac d{dt}\|u_x\|^2+\delta\int\kappa(v)u_{xx}^2\dx
 =\int\big(\pi_x-\delta\kappa'(v)v_xu_x\big)u_{xx}\dx.
\]
By $\|u_x\|_\infty^2\le2\|u_x\|\|u_{xx}\|$, the mixed term is bounded in modulus by
$C_T\|u_x\|^{1/2}\|u_{xx}\|^{3/2}$.
Young's inequality absorbs half the dissipation on the left, leaving at most $C_T(1+\|u_x\|^2)$ on the right.
More explicitly, set $k_*=\min_{[c_T,C_T]}\kappa>0$. Use conjugate exponents $4/3$ and $4$ for the mixed term,
and exponents $2$ and $2$ for the pressure term, absorbing $\delta k_*\|u_{xx}\|^2/4$ in each case. Thus
\[
 \frac d{dt}\|u_x\|^2+\delta k_*\|u_{xx}\|^2\le C_T(1+\|u_x\|^2).
\]
Gronwall's inequality first bounds $\sup_t\|u_x\|$, and integration gives $\int_0^{t_1}\|u_{xx}\|^2\,dt\le C_T$.
Combining
\[
 \int_0^{t_1}\|u_x\|_\infty^2\,dt
 \le 2\sqrt{T}\sup_{[0,t_1]}\|u_x\|
                 \left(\int_0^{t_1}\|u_{xx}\|^2\,dt\right)^{1/2}
\]
with $\|u\|_\infty\le\|\underline u\|_\infty+C\|u-\underline u\|_{H^1}$,
and using in \eqref{II:phys} the term $A_u$ to control the zeroth order velocity difference, we obtain
\[
 \sup_{[0,t_1]}\big(\|u_x\|^2+\|u\|_\infty^2\big)
 +\int_0^{t_1}\big(\|u_{xx}\|^2+\|u_x\|_\infty^2\big)\,dt\le C_T .
\]
\par\Needspace{21\baselineskip}
\stephead{Control of the effective velocity and continuation.}
It remains to bound the integral in \eqref{II:higher} involving $v_x$.
By $v_x=(u-h)/(\delta\kappa(v))$, since the denominator is bounded away from zero and $u$ is uniformly bounded at every time,
it suffices to control the spatial supremum norm of $h$. Using $\pi_x=G'(v)(h-u)$, rewrite the effective momentum equation as
$h_t+G'(v)h=G'(v)u$. At fixed $x$, using the function $I$ introduced above, we have
\[
 h(t,x)=e^{-I(t,x)}h(0,x)
 +\int_0^t e^{I(r,x)-I(t,x)}G'(v(r,x))u(r,x)\,dr .
\]
The kernel multiplying $u$ is nonnegative with time integral $1-e^{-I(t,x)}$.
By initial regularity $h(0)$ is bounded, whence
$\|h(t)\|_\infty\le\max\{\|h(0)\|_\infty,\sup_{[0,t_1]}\|u\|_\infty\}$.
Substitution into $\delta\kappa(v)v_x=u-h$ yields $\|v_x(t)\|_\infty\le C_T$.
Letting $t_1\uparrow T_*$ proves \eqref{II:higher}, and thus $T_{\max}$ cannot be finite.
Indeed, if $T_{\max}<\infty$, fix any $T>T_{\max}$. The above constants are uniform for all $t_1<T_{\max}$.
Taking $K=[c_T,C_T]$ in \eqref{I:cont:test} gives a uniform lifespan $\tau_*>0$ upon restarting.
Solving the local problem again at $\max(0,T_{\max}-\tau_*/2)$ and using uniqueness on the overlap
extends existence beyond $T_{\max}$, a contradiction.
For smooth prepared data satisfying the initial hypotheses at every order, each higher-order solution lies on every finite interval in the space required for lower-order uniqueness.
Thus the solutions at all orders agree. The argument applies for each fixed $\nu>0$. The factor $1/\delta$ arising when recovering the spatial derivative from the velocity difference
may grow as $\nu$ tends to zero.
\end{proof}

\section{Whole-line convergence at fixed viscosity}\label{II:app:decay}

We extend the argument of Section~\ref{I:beyond} to fixed $\nu>0$. When $\vartheta<1$, $g(\pi)$ is unbounded at low pressure. We therefore use the physical energy to control the velocity correction at times of large variational dissipation. All constants in this appendix may depend on the fixed viscosity and the data. The argument does not interchange the large-time and vanishing viscosity limits.

\Needspace{5\baselineskip}
\begin{proposition}[Relaxation to a moving shock at fixed viscosity]\label{II:p:fixeddecay}
Under the hypotheses of Proposition~\ref{II:th:vis}, fix $\nu>0$ and suppose the solution belongs to $\X_T$ for every finite $T$. For a $1$-shock take $Y_\nu$, $d_\nu$ and $X_\nu=Y_\nu-Y_\nu(0)$ from the proof of Lemma~\ref{II:l:center}. Put
\[
 z(t)=Y_\nu(t)-d_\nu=X_\nu(t)+Y_\nu(0)-d_\nu .
\]
Then, with the notation of \eqref{II:action},
\begin{gather*}
 \lim_{t\to\infty}\J_*(t)=0,\qquad
 \lim_{t\to\infty}E^\nu(t,z(t))=0,\\
 \|v^\nu(t)-v^S_{z(t)}\|_{H^1}
 +\|u^\nu(t)-u^S_{z(t)}\|+\|h^\nu(t)-h^S_{z(t)}\|\longrightarrow0,\\
 \dot X_\nu-\sigma\in L^2(0,\infty),\qquad
 \dot X_\nu(t)\to\sigma,\qquad X_\nu(t)-\sigma t=o(\sqrt t).
\end{gather*}
For a $2$-shock the statements hold by reflection, defining the minimum in the reflected coordinates. No additional $L^1$ condition on the perturbation is imposed.
\end{proposition}

\begin{proof}
We suppress $\nu$ on the solution. Use the abbreviations
\[
 \begin{gathered}
 P=P_z,\qquad W=v_z^S,\qquad B=u_z^S,\qquad H=h_z^S,\\
 w=v-W,\quad j=h-H,\quad q=\pi-P,\quad
 \Lambda=\delta(\pi^\vartheta-P^\vartheta),\quad b_z=\dot z-\sigma .
 \end{gathered}
\]
Here $B=u^{S,\nu}(\cdot-z(t))$ denotes the translated physical velocity, distinct from the scalar average in \eqref{II:center}. Primes on profiles are spatial derivatives. In particular $u-B=j-\Lambda_x$. Subtraction of the traveling wave equations in the original coordinates gives
\begin{equation}\label{II:rel-system}
 w_t=j_x-\Lambda_{xx}+b_z W',\qquad j_t=-q_x+b_z H'.
\end{equation}
Set $D=-\J_*'$ on the full-measure set in Proposition~\ref{II:p:diss}. Then $D\ge0$, $\int_0^\infty D\,dt\le\J_*(0)$ and $Z^\nu\le C(1+D)$. By \eqref{II:orbit}, \eqref{II:change} and \eqref{II:shiftP}, the constant offset from $X_\nu$ gives
\begin{equation}\label{II:rel-orbit}
 \sup_{t\ge0}\left(E^\nu(t,z(t))+\|j(t)\|+\|w(t)\|_{L^2+L^1}\right)<\infty .
\end{equation}
For the last bound split at $v\in[v_+/2,2v_-]$ and use the two growth regimes of $Q(v|W)$. The proof will treat separately the times when $D$ is small and the remaining set of finite measure.

\smallskip\noindent\textit{Step 1. The minimizing profile at small dissipation.}
At a time of validity of \eqref{II:diss} take any minimizer $R$ with midpoint $y$, so $R(y)=P^\nu(0)$. All estimates in this step assume $D\le d_0$, where the positive constant $d_0$ can be decreased finitely many times. With $\lambda=(1+\vartheta)/2$, the gradient square in \eqref{II:diss} controls
$\|((\pi/R)^\lambda)_x\|^2\le CD$, since its integrand is
$\delta\vartheta R^\vartheta |((\pi/R)^\lambda)_x|^2/\lambda^2$.
The set $|\pi/R-1|\ge1/4$ has bounded length because $Q(v|V(R))$ has a uniform positive lower bound there and $\J_*(t)\le\J_*(0)$. Each point lies within a bounded distance of the complement. Integrating the derivative of $(\pi/R)^\lambda$ over that distance gives $1/2\le\pi/R\le2$ if $d_0$ is small enough. Throughout this compact range the concavity remainder and the velocity square in \eqref{II:diss} give
\begin{equation}\label{II:rel-weight}
 \|(\pi/R)_x\|^2+
 \int R_x\big(|\pi-R|^2+|h-h_c+R/s|^2\big)\,dx\le CD .
\end{equation}
Indeed $Y=(\pi/R)^{1+\vartheta}$ stays bounded away from zero, $|Y-1|$ controls $|\pi-R|$, and $|\pi/Y-R|\le C|\pi-R|$.

Put $m=\delta g(R)R_x-F(R)$ and $a_R=\min(R-p_-,p_+-R)$. The simple endpoint zeros of $F$, the dual test $-1$ for the spacing cost in \eqref{II:action} and $\int R_x=p_+-p_-$ give
$\int(a_R+|m|)\,dx\le C$. Indeed $(1-e^{-1})F_\vartheta(R)\le L(\delta R_x,F_\vartheta(R))+\delta R_x$, where $L(\cdot,\cdot)$ denotes the spacing integrand. Equation~\eqref{II:el} gives
\[
 m_x=(1+\vartheta)s R_x\frac{e_S(R)-e}{R^2},\qquad
 |e_S(R)-e|\le C\big(|\pi-R|+|h-h_c+R/s|+|h-h_c+R/s|^2\big).
\]
Since $m(\pm\infty)=0$, integrate from the nearer endpoint in pressure. The $R_x\,dx$ measure of that tail is $a_R(x)$. By \eqref{II:rel-weight},
$|m(x)|\le C_0(\sqrt{a_R(x)D}+D)$.
Where $|m|\le2C_0D$ use $m^2\le2C_0D|m|$, and elsewhere use $m^2\le4C_0^2 a_R D$. Thus $\|m\|^2\le CD$.

On each half-line from $y$ use the functions $\Phi_i$ and $c_i=F_\vartheta'(p_i)$ from Lemma~\ref{II:l:recover}. The difference $T_i=\Phi_i(R)-\Phi_i(P_y)$ vanishes at $y$ and satisfies
\[
 \delta (T_i)_x=c_i T_i+\Phi_i'(R)m/g(R).
\]
Multiply by $T_i$ on finite intervals with one endpoint $y$. Since $c_->0>c_+$, the outer boundary term has favorable sign on each side. Cauchy's inequality gives $\|T_i\|_{L^2}\le C\|m\|$ on those intervals. Passing to the two half-lines and using the lower bound on $|\Phi_i'|$ controls $\|R-P_y\|$. The equation $\delta R_x=F_\vartheta(R)+m/g(R)$ then controls the derivative. We obtain
\[
 \|R-P_y\|_{H^1}+\|R-P_y\|_\infty\le C\sqrt D,\qquad
 \|R_x-P_y'\|_\infty\le C\sqrt D ,
\]
where the last estimate also uses the pointwise bound on $m$.

\smallskip\noindent\textit{Step 2. Calibration of the center.}
For each prescribed finite radius, $P_y'$ has a strictly positive minimum on the interval of that radius around $y$. For $d_0$ small enough, $R_x$ has at least half that lower bound there. By \eqref{II:rel-weight} and Step 1, the $L^2$ errors of $v,h$ against $v_y^S,h_y^S$ on this interval are at most $C\sqrt D$. Take radius $4\ell+4$, where $\ell$ is the fixed averaging radius in \eqref{II:center}. The slope bound \eqref{II:centerslope} applies with $y_t=y$ by the recovery estimate \eqref{II:equiv}. As $|d_\nu|<\ell/2$, the mean value theorem between $Y_\nu(t)$ and $y+d_\nu$ gives
\[
 |z-y|\le C\left|\int\rho_\ell(x-y-d_\nu)(v-v_y^S)\,dx\right|
 \le C\sqrt D .
\]
Thus all the preceding $H^1$ and local $L^2$ comparisons hold at $z$ as well, using a local radius $2\ell+2$ and the smoothness of the profiles. Moreover,
\[
 \pi_x-R_x=R(\pi/R)_x+R_x(\pi/R-1)
\]
has norm at most $C\sqrt D$ by \eqref{II:rel-weight} and \eqref{II:slope}. In particular $\|q_x\|\le C\sqrt D$. Integrating from a point of $[z-1,z+1]$ where $|q|\le C\sqrt D$ yields
\[
 |w|+|q|\le C\sqrt D\,(1+\sqrt{|x-z|}).
\]
For $\psi(r)=V(r)$ or $\delta r^\vartheta$, differentiate $\psi(\pi)-\psi(P)$ to get
$\psi'(\pi)q_x+(\psi'(\pi)-\psi'(P))P'$. The last term has norm at most $C\sqrt D$ by exponential decay. This gives
$\|w_x\|+\|\Lambda_x\|\le C\sqrt D$.
Differentiating \eqref{II:center}, subtract the constant $B+\sigma W$ inside the integral against $\rho_\ell'(x-Y_\nu)$ to obtain
\[
 |b_z|\le C\left|\int\rho_\ell'(x-Y_\nu)
             (j-\Lambda_x+\sigma w)\,dx\right|\le C\sqrt D .
\]
Finally $\int P' |w|\,dx\le C\sqrt D$ by the pointwise estimate, and
\[
 \int P'|j|\,dx\le
 \|P'-R_x\|\|j\|+\int R_x|h-h_c+R/s|\,dx
 +\frac{p_+-p_-}{s}\|R-P\|_\infty\le C\sqrt D .
\]
Here the weighted integral is bounded by \eqref{II:rel-weight}. Also $\|w\|_\infty^2\le2\|w\|\|w_x\|\le C\sqrt D$ by compactness of the volume range at these times and \eqref{II:rel-orbit}.

\smallskip\noindent\textit{Step 3. Physical energy at the remaining times.}
In general $g(\pi)$ can be large at low pressure, so $Z^\nu$ alone need not control $\|\Lambda_x\|^2$. We use the physical equations to bridge the times of large dissipation. First,
\begin{equation}\label{II:rel-large}
 \|\pi\|_\infty^{1+\vartheta}\le C(1+D),\qquad
 \|q\|+\|q\|_\infty\le C(1+D),\qquad
 |\dot z|\le C\sqrt{1+D}.
\end{equation}
In fact the set $\pi>2p_+$ has uniformly bounded length by \eqref{II:rel-orbit}. On each component integrate $(\pi^\lambda)_x$ from an endpoint using $\|(\pi^\lambda)_x\|^2\le C Z^\nu\le C(1+D)$. On the complementary set $q^2\le C Q(v|W)$ by Taylor expansion and linear growth at large volume. The speed estimate follows from \eqref{II:speed}.

Define the physical relative energy
\[
 M(t)=\int_\R\big(Q(v|W)+\frac12|u-B|^2\big)\,dx .
\]
On each finite interval the time regularity of $v,u$ proved in Section~\ref{II:profiles} justifies differentiation and integration by parts in \eqref{II:ns}. Specifically the gradients $-q,u-B$ of the relative energy are in $L^2$, and the flux differences $q,\delta\kappa(v)u_x$ are in $L^2$ at almost every time. Thus
\begin{align*}
 M'={}&\int_\R\big(-q B'-(u-B)P'-\dot z P'w+\dot z (u-B)B'\big)\,dx\\
 &-\delta\int_\R\kappa(v)u_x(u_x-B')\,dx .
\end{align*}
The terms $-\int q u_x$ and $\int (u-B)_x q$ have combined to give $-\int q B'$ in the following sign convention
\[
 -q v_t+(u-B)u_t=-q u_x-(u-B)\pi_x
                      +\delta(u-B)(\kappa(v)u_x)_x .
\]
Since $\kappa(v)=\alpha\pi^{\vartheta+1/\gamma}\le C(1+D)$ by \eqref{II:rel-large}, Young's inequality bounds the last integral with its prefactor from above by $\delta\int\kappa(v)|B'|^2/2\le C(1+D)$. By \eqref{II:rel-orbit} and \eqref{II:rel-large}, the first line is bounded in absolute value by $C(1+D)(1+M)$. Hence $M'\le C(1+D)(1+M)$.

For $D\le d_0$, Step 2 and $u-B=j-\Lambda_x$ give $M\le C$. Choose $M_0$ above this bound and $M(0)$. Wherever $M>M_0$ we have $D>d_0$ almost everywhere. The positive part below has derivative $\mathbf1_{\{M>M_0\}}M'/(1+M)$ almost everywhere. Using $1+D\le (1+d_0^{-1})D$ on this set gives
\[
 \frac{d}{dt}\left(\log\frac{1+M}{1+M_0}\right)_+\le CD .
\]
Integrating yields $\sup_{t\ge0}M(t)<\infty$. Thus $\|\Lambda_x\|\le\|j\|+\|u-B\|\le C$ even when $D>d_0$. On that set use also \eqref{II:rel-large} and the uniform bound on $\int P'(|w|+|j|)\,dx$ from \eqref{II:rel-orbit}. On this set $1+D\le (1+d_0^{-1})D$, so $|b_z|^2\le CD$. Combining with Step 2 yields, for almost every time,
\begin{equation}\label{II:rel-global}
 \|\Lambda_x\|+|b_z|+\int P'(|w|+|j|)\,dx\le C\sqrt D,\qquad
 M'\le C(1+D).
\end{equation}
In particular $\dot X_\nu-\sigma=b_z\in L^2(0,\infty)$. Integrate from any fixed $t_0$ to $t$, divide by $\sqrt t$ and apply Cauchy's inequality. Sending $t$ and then $t_0$ to infinity gives the claimed subdiffusive displacement.

\smallskip\noindent\textit{Step 4. Control of velocity oscillations.}
Let $\omega$ be the square of a smooth nonzero even function supported in $(-1,1)$, normalized to have integral one. Write $\widetilde f=\omega*f$ and
\[
 K(x)={\bf1}_{\{x>0\}}-\int_{-\infty}^x\omega(y)\,dy,\quad
 T=K*j,\qquad
 A_0(t)=\int\omega(y)\|j(\cdot-y)-j\|^2\,dy .
\]
Then $T_x=j-\widetilde j$, $T_t=-(q-\widetilde q)+b_z K*H'$ by \eqref{II:rel-system}. We have $2\int jT_x=A_0$ and
$\|T_x\|^2+\|\widetilde j_x\|^2\le C A_0$ by Jensen's inequality and Cauchy's inequality, using $\int\omega'=0$ and $\int_{\{\omega>0\}}|\omega'|^2/\omega<\infty$.
Pairing the first equation in \eqref{II:rel-system} with $T$ yields
\begin{align*}
 \frac{d}{dt}\int wT\,dx+\frac12 A_0
 ={}&\int \Lambda_x T_x\,dx-\int w(q-\widetilde q)\,dx\\
 &+b_z\int (W'T+w(K*H'))\,dx .
\end{align*}
All factors $w,T$ have $L^2$ time derivatives on each finite interval by the solution class and the displayed identities. The endpoint pairing is bounded uniformly because $K$ is bounded with compact support, $\|T\|+\|T\|_\infty\le C\|j\|$, and \eqref{II:rel-orbit} holds.

The first integral on the right is bounded by $A_0/4+CD$. At small $D$, writing $\Delta_y f=f(\cdot-y)-f$, evenness gives
\[
 \left|\int w(q-\widetilde q)\,dx\right|
 =\frac12\left|\int\omega(y)\int\Delta_y w\,\Delta_y q\,dx\,dy\right|
 \le C\|w_x\|\|q_x\|\le CD .
\]
For $D>d_0$ pair $L^2+L^1$ with $L^2\cap L^\infty$ and use \eqref{II:rel-large} to get $C(1+D)\le CD$ after enlarging the constant. Since $|W'|+|H'|\le CP'$ and $(\log P')'=F_\vartheta'(P)/\delta$ is bounded, $P'(x+y)\le CP'(x)$ whenever $|y|\le1$. Thus Fubini's theorem bounds the last term by $C|b_z|\int P'(|w|+|j|)\,dx\le CD$. Integration proves
\begin{equation}\label{II:rel-integrable}
 \int_0^\infty(D+A_0)\,dt<\infty .
\end{equation}

\smallskip\noindent\textit{Step 5. The averaged equations.}
Let $Z=(\widetilde w,\widetilde j)^\top$ and $S_z=\omega*(W',H')^\top$. Fixed-scale convolution of \eqref{II:rel-orbit}, also with $\omega'$, gives
\[
 \|Z\|+\|Z\|_\infty+\|Z_x\|\le C .
\]
Furthermore
\[
 \|Z_x\|^2\le C(D+A_0),\qquad
 \int_{|x-z|\le1}|Z|^2\,dx\le CD,\qquad
 \int |S_z||Z|\,dx\le C\sqrt D .
\]
For the first two bounds use Steps 2 and 4 when $D\le d_0$ and uniform boundedness otherwise. The last follows by the unit-distance comparison of $P'$ and \eqref{II:rel-global}.

For each $i=-,+$ extend $f_i(a)=p(v_i+a)-p_i$ from $|a|\le v_+/4$ to a smooth function on $\R$ with $0<c_*^2\le -f_i'\le (c^*)^2<\infty$. This is done by smoothly interpolating $-p'(v_i+a)$ to a positive constant before $|a|=v_+/2$, then integrating. Put $\mathcal F_i(a,b)=(-b,f_i(a))^\top$, $\Omega_-=\{x<z+1\}$, $\Omega_+=\{x>z-1\}$. By \eqref{II:rel-system},
\[
 Z_t+\partial_x\mathcal F_i(Z)=\partial_x R_i+b_z S_z,\qquad
 R_i=(-\widetilde \Lambda_x,f_i(\widetilde w)-\widetilde q)^\top .
\]
On each side we claim
\begin{equation}\label{II:rel-R}
 \|R_i\|_{L^2(\Omega_i)}\le
 \begin{cases}
 C\sqrt D,&D\le d_0,\\
 CD,&D>d_0 .
 \end{cases}
\end{equation}
The first component follows from \eqref{II:rel-global}. Decrease $d_0$ at the outset so that $\|w\|_\infty\le v_+/4$ for $D\le d_0$. On $\Omega_i$ the mean value theorem gives
\[
 |f_i(w)-q|\le C|W-v_i||w|
 \le Ce^{-c|x-z|}\sqrt D(1+\sqrt{|x-z|}).
\]
Here the extra unit interval only enlarges the constant. Use the Lipschitz bound on $f_i$ and $\|w-\widetilde w\|+\|q-\widetilde q\|\le C(\|w_x\|+\|q_x\|)$ to conclude. For $D>d_0$ use $\|\widetilde w\|\le C$ and \eqref{II:rel-large} directly. The weaker bound on this set suffices because $\|Z_x\|$ is uniformly bounded.

\smallskip\noindent\textit{Step 6. Entropies for small amplitudes.}

Apply the construction in Step~8 of Proposition~\ref{I:p:escape} to the two fluxes $\mathcal F_i$ just obtained, on a strip $|a|\le N$ with $N>\sup_t\|Z(t)\|_\infty$. Write $\epsilon$ for the entropy truncation parameter in \eqref{I:decay-wave}, reserving $\delta$ for the viscosity scale. By \eqref{I:decay-bounds} and \eqref{I:decay-coercive} the resulting entropy pairs $(e_i,g_i)$ satisfy
\[
  |\nabla^2 e_i|\le C,\qquad |\nabla e_i(\zeta)|\le C|\zeta|,\qquad
  |e_i(\zeta)|\le C\min\{|\zeta|^2,\epsilon|\zeta|\},\qquad
  |g_i(\zeta)|\le C|\zeta|^2 .
\]
For $\zeta=(a,b)$ with $|b|+c^*|a|\le\epsilon$,
$e_i(\zeta)=b^2/2-\int_0^a f_i(q)\,dq\ge c_0|\zeta|^2$,
where $c_0=\frac12\min(1,c_*^2)$. These constants are independent of $\epsilon$.

Take smooth nonnegative functions $\chi_-+\chi_+=1$, with $\chi_+$ zero on $(-\infty,-1]$ and one on $[1,\infty)$. Evaluate them at $x-z(t)$ below. For $\mathcal B_\epsilon(t)=\sum_i\int\chi_i e_i(Z)\,dx$ the averaged equations give
\begin{align*}
 \mathcal B_\epsilon'
 ={}&\sum_i\int\chi_i'\big(g_i(Z)-\dot z e_i(Z)-\nabla e_i(Z)\cdot R_i\big)\,dx\\
 &-\sum_i\int\chi_i Z_x^\top\nabla^2 e_i(Z)R_i\,dx
 +b_z\sum_i\int\chi_i\nabla e_i(Z)\cdot S_z\,dx .
\end{align*}
On finite intervals $Z_t\in L^2_tL^2_x$ by the solution class. The bounded Hessian justifies the chain rule, and the fluxes $g_i(Z)$ and $\nabla e_i(Z)\cdot R_i$ are integrable on the corresponding sides, so spatial cutoff errors vanish. For $D\le d_0$, the first line is $O(D)$ by the local square bound on $Z$ and \eqref{II:rel-R}. The Hessian term costs at most $C\sqrt{D+A_0}\sqrt D$. For $D>d_0$ use the uniform bounds for $\|Z\|,\|Z_x\|$ and \eqref{II:rel-large}, \eqref{II:rel-R} to control these same terms by $CD$. The last term always costs at most $C|b_z|\sqrt D$. We have shown
\[
 |\mathcal B_\epsilon(t)-\mathcal B_\epsilon(t_0)|
 \le C\int_{t_0}^t(D+A_0)\,dr,\qquad 0\le t_0<t ,
\]
uniformly in $\epsilon$.

\smallskip\noindent\textit{Step 7. Recovery at every time.}
By \eqref{II:rel-integrable} take $t_n\to\infty$ in the common full-measure set with $(D+A_0)(t_n)\to0$. Then $\|Z(t_n)\|_\infty^2\le2\|Z(t_n)\|\|Z_x(t_n)\|\to0$. For fixed $\epsilon$ the entire range of $Z(t_n)$ eventually lies in the cone. Thus
\[
 c_0\limsup_n\|Z(t_n)\|^2
 \le\mathcal B_\epsilon(t_0)+C\int_{t_0}^\infty(D+A_0)\,dr .
\]
Let $\epsilon\downarrow0$ with $t_0$ fixed. Pointwise convergence to zero and the integrable majorant $C|Z(t_0)|^2$ imply $\mathcal B_\epsilon(t_0)\to0$. Next let $t_0\to\infty$. This proves $\|Z(t_n)\|\to0$. At these times $\|w-\widetilde w\|^2+\|j-\widetilde j\|^2\le C(D+A_0)$ by Steps 2 and 4. The volume range is compact, so $E^\nu(t_n,z(t_n))\to0$. Testing with $P_z$ and using monotonicity shows $\J_*(t)\to0$.

At each time take a minimizing midpoint $y$. By \eqref{II:equiv}, $E^\nu(t,y)\le C\J_*(t)\to0$. The midpoint estimate from Lemma~\ref{II:l:center}, now using the actual error at $y$, gives
\[
 |z-y|\le C\left(\sqrt{\ell E^\nu(t,y)}+E^\nu(t,y)\right)\longrightarrow0 .
\]
Consequently \eqref{II:change} and \eqref{II:shiftP} give $E^\nu(t,z(t))\to0$ for the entire time variable.

Fix $\tau>0$. For $t>\tau$ choose $r\in[t-\tau,t]$ with $D(r)\le(2/\tau)\int_{t-\tau}^tD$, in the full-measure set. At large $t$, Step 2 gives $M(r)\le2E^\nu(r,z(r))+CD(r)\to0$. By \eqref{II:rel-global}, $\limsup_{t\to\infty}M(t)\le C\tau$. Letting $\tau\downarrow0$ yields $M(t)\to0$ and hence $\|\Lambda_x(t)\|\to0$ from $\Lambda_x=j-(u-B)$.

For any $\eta>0$ the set $|\Lambda|\ge\eta$ has length tending to zero since $Q(v|W)$ is bounded below positively there. Every point is eventually within unit distance of its complement. Integration of $\Lambda_x$ shows $\limsup_t\|\Lambda(t)\|_\infty\le\eta$. Thus $\Lambda\to0$ uniformly. For fixed $\delta>0$ this puts $v$ in a common compact positive range at large times and gives $\|v-W\|_\infty\to0$. Quadratic control gives $\|v-W\|\to0$. Differentiating $\Lambda=\delta(v^{-\alpha}-W^{-\alpha})$ gives
\[
 \|v_x-W'\|\le C\big(\|\Lambda_x\|+\|v-W\|_\infty\|W'\|\big)\longrightarrow0 .
\]
Finally the differentiated average in Step 2 now gives $|b_z|\le C(\|u-B\|+\|v-W\|)\to0$, completing the proof.
\end{proof}

\section{An inviscid uniqueness theorem for a single shock}\label{II:app:euler}

The zero-entropy assertion in Theorem~\ref{II:th:main} is a statement about approximations. Here we start with a solution of \eqref{II:eu} itself. Its initial data are exactly the two states of one shock. We impose entropy conditions on this solution and use no viscous equation. In this appendix $U=(v,u)$ denotes the physical Euler state and $F(U)=(-u,p(v))$. For any constant state $A=(v_A,u_A)$ put
\[
 e_A(U)=\eta(U\mid A),\qquad q_A(U)=(u-u_A)(p(v)-p(v_A)).
\]
An entropy pair $(e,q)$ satisfies $Dq=De\,DF$. Write $p_A=p(v_A)$ for constant states. By a convex pair we mean that $e$ is convex. The mechanical pair is $(Q(v)+u^2/2,up(v))$.

\Needspace{6\baselineskip}
\begin{theorem}[Single-shock data and local convex entropy inequalities]\label{II:EulerUnique}
Let $L=(v_-,u_-)$, $R=(v_+,u_+)$ be the end states of a single Lax shock of either family, with speed $\sigma$ and arbitrary nonzero strength. Suppose $U$ is a distributional solution of \eqref{II:eu} on $(0,T)\times\R$ with initial step $(\vb,\ub)$ in the weak formulation. Assume the mechanical entropy inequality with this initial term. Suppose that the essential range and both states lie in a compact subset of a bounded open rectangle
$\mathcal O\Subset(0,\infty)\times\R$, and that
\[
 \partial_t e(U)+\partial_x q(U)\le0
 \quad\text{in }\mathcal D'((0,T)\times\R)
\]
for every $C^2$ convex entropy pair on $\mathcal O$. Then
\[
 U(t,x)=(\vb,\ub)(x-\sigma t)\quad\text{for almost every }(t,x).
\]
No self-similarity, bounded variation, prescribed trace on a moving curve or viscosity approximation is assumed.
\end{theorem}

We use Talamini's trace theorem \cite[Theorems 1.8 and 1.10]{TalaminiTrace}. The use of the boundary of the constant exterior state and the localization of positive-part entropies are motivated by the inviscid argument in \cite[Theorems 2 and 3]{FanSelection}. We give the argument in mass coordinates, including the estimate needed when the two traces coincide. In particular we do not interchange a spatial essential supremum with a time integral in a trace theorem.

\subsection{Entropy pairs and the exterior constant state}
It suffices to treat a $1$-shock. Reflection in space together with reversal of the velocity interchanges the families and preserves the hypotheses. Set
\[
 \theta=\frac{\gamma-1}{2},\qquad
 c(v)=\sqrt{-p'(v)},\qquad H(v)=\frac{\sqrt\gamma}{\theta}v^{-\theta},
 \qquad z=u+H(v),\quad w=u-H(v).
\]
Thus $H'=-c$, $H''=-c'>0$ and $c=\theta H/v$. Use subscripts $L,R$ to denote evaluation at the end states. Strict Cauchy--Schwarz and Rankine--Hugoniot give
\begin{equation}\label{II:gapR}
 u_L-u_R=\left((v_L-v_R)\int_{v_R}^{v_L}c(a)^2\,da\right)^{1/2}
 >\int_{v_R}^{v_L}c(a)\,da=H_R-H_L>0.
\end{equation}
In particular $z_R<z_L$ and $w_R<w_L$.

For a smooth convex generator $\psi$ let $d\mu(s)=C_\gamma(1-s^2)^\lambda\,ds$ on $(-1,1)$, where $\lambda=(1-\theta)/(2\theta)>-1$ and $\mu$ has mass one. Define
\begin{equation}\label{II:hingepair}
 e_\psi(U)=\int\psi(u+Hs)\,d\mu(s),\qquad
 q_\psi(U)=c\int s\psi(u+Hs)\,d\mu(s).
\end{equation}
These are the mass-coordinate pairs of \eqref{II:pres:eq:pairkern}, since $\rho\theta H=c$. For clarity, $(q_\psi)_u=-(e_\psi)_v$ and $(q_\psi)_v=p'(v)(e_\psi)_u$ by the integration by parts in Step 3 of Section~\ref{II:ident}. Differentiating gives
\[
 (e_\psi)_{vv}=c^2(e_\psi)_{uu},\qquad
 |(e_\psi)_{vu}|\le c\int\psi''(u+Hs)\,d\mu=c(e_\psi)_{uu}.
\]
Thus the Hessian is positive semidefinite. Approximation by smooth convex generators gives the inequalities also for $\psi(r)=(r-k)_+$ and $\psi(r)=(k-r)_+$. For these generators $e_\psi\ge0$ and $|q_\psi|\le c e_\psi$.

\stephead{The initial term and finite propagation.}
The equations and mechanical inequality give $\partial_t e_A+\partial_x q_A\le0$ with the corresponding initial term. On the compact state set $|q_A|\le C e_A$ for $A=L,R$, by strict convexity and boundedness of $p'$. If $e\ge0$, $|q|\le C e$ and $\partial_t e+\partial_x q\le0$, then
\begin{equation}\label{II:cone}
 \int_a^b e(t,x)\dx\le\int_{a-Ct}^{b+Ct} e(0,x)\dx
\end{equation}
at Lebesgue times, provided the initial inequality holds. Indeed test between $0$ and $t$ with a smooth approximation to the indicator of the intervals $[a-C(t-s),b+C(t-s)]$. The two lateral terms have signs given by $q-Ce\le0$ and $-q-Ce\le0$. Use time cutoffs converging to the two endpoints. Applying this first on rational intervals gives $U=L$ on $x<-Ct$ and $U=R$ on $x>Ct$, up to null sets. Boundedness on the remaining interval of length $2Ct$ now gives the strong local initial trace for all continuous functions of the state. Thus the positive-part inequalities also have their prescribed initial terms. Applying \eqref{II:cone} to the two generators $(r-z_L)_+$ and $(w_R-r)_+$ gives
\begin{equation}\label{II:invariants}
 z\le z_L,\qquad w\ge w_R
\end{equation}
almost everywhere. Indeed the kernel is positive throughout $(-1,1)$ and the initial integrals are zero.

\stephead{A conserved quantity with one zero state.}
Set
\[
 A=c_L(v-v_L)-(u-u_L),\qquad
 B=-c_L(u-u_L)-(p(v)-p_L)=c_L A-p(v\mid v_L).
\]
These affine combinations of the two conservation laws satisfy $A_t+B_x=0$. Since $z\le z_L$,
\[
 A=z_L-z+H(v)-H_L+c_L(v-v_L)\ge H(v\mid v_L)\ge0.
\]
Equality $A=0$ forces $U=L$. Since $p''=2cH''$, Taylor's formula gives
\begin{equation}\label{II:supportspeed}
 0\le p(v\mid v_L)\le2\max(c(v),c_L)H(v\mid v_L).
\end{equation}
In particular $|B|\le C A$. Define
\[
 P(t,x)=\int_{-\infty}^x A(t,y)\,dy,\qquad
 h_*(t)=\sup\{x:P(t,x)=0\}.
\]
Here $h_*$ denotes a boundary curve, unrelated to effective velocity. The exterior constants imply $P_x=A$, $P_t=-B$ in distributions, with $P(0,x)=A(R)x_+$. Take the Lipschitz representative. The inequalities $-C P_x\le P_t\le C P_x$ imply, for $t\ge r$,
\[
 P(r,x-C(t-r))\le P(t,x)\le P(r,x+C(t-r)).
\]
One may first integrate along the two straight lines for smooth convolutions in the interior, then use continuity. As $A(R)>0$, the zero set at each time is a left half-line with finite endpoint, $h_*(0)=0$ and $|h_*(t)-h_*(r)|\le C|t-r|$. Moreover $U=L$ almost everywhere on $x<h_*(t)$.

\subsection{Traces at the boundary and control of the characteristic speed}
We verify precisely the hypotheses needed to take traces. For the flux of \eqref{II:eu} the ordered speeds are $-c,c$, with Riemann coordinates $(w,z)$. On a compact positive volume interval,
\[
 \partial_w(-c)=\partial_z c=-c'/(2c)>0,\qquad
 \sup(-c)<0<\inf c.
\]
For a strong shock a rectangle in $(w,z)$ containing the solution range may meet $z=w$, outside the original coordinate patch. The following extension avoids any restriction on the shock size.

Choose $V_0>\sup_{\mathcal O} v$. Keep $c$ unchanged up to $V_0$. Above $V_0$ extend it smoothly with strictly negative derivative and a strictly positive limit at infinity. For example, prescribe $-\widetilde c'$ as a smooth interpolation between $-c'$ and a positive integrable exponential tail, using a short transition interval and a small tail coefficient so that the integral from $V_0$ is less than $c(V_0)$. Integrate $\widetilde H'=-\widetilde c$ and $\widetilde p'=-\widetilde c^2$ matching the original functions at $V_0$. Now $\widetilde H$ maps $(0,\infty)$ onto $\R$ and the new coordinates map the physical state space diffeomorphically onto $\R^2$. Choose a closed rectangle in the new coordinates containing the image of $\overline{\mathcal O}$ in its interior. Its inverse image is compact, and both genuine nonlinearity and the separation of the two speeds are uniform there.

Every $C^2$ entropy of this extended system on the larger patch restricts to an entropy on $\mathcal O$ with bounded Hessian. Adding a sufficiently large multiple of the mechanical entropy makes it convex on $\mathcal O$. The entropy production of the restricted pair is thus the difference of two nonpositive Radon measures and has finite total variation on every relatively compact space-time cylinder. The solution satisfies the extended equations because its values stay in $\mathcal O$. This verifies the finite entropy hypothesis locally on the open time slab. By \cite[Theorems 1.8 and 1.10]{TalaminiTrace} the solution has one-sided approximate limits in the two portions of space-time balls cut out by $h_*$, at almost every point of the graph with respect to time. Write them as $L,S(t)$. In addition, on every closed interval $J\Subset(0,T)$,
\begin{equation}\label{II:side}
 \lim_{\epsilon\downarrow0}\frac1\epsilon\int_J\!\int_0^\epsilon
 |U(t,h_*(t)+y)-S(t)|\,dy\,dt=0 .
\end{equation}
The same statement holds on the left with value $L$. To see directly that the strip trace in \eqref{II:side} is the same as the approximate limit, average also over $|s-t|<\epsilon$, with $s$ the time of the graph point. The triangle inequality replaces $S(t)$ by $S(s)$ at a cost tending to zero by $L^1_{\rm loc}$ continuity of time translations. For each fixed $s$ the resulting strip segment lies in the right portion of a ball of radius $(2+\|\dot h_*\|_\infty)\epsilon$ centered at $(s,h_*(s))$. Fubini's theorem and dominated convergence applied to these ball averages give \eqref{II:side}. Use a slightly larger compact time interval in this calculation. The limits pass to continuous functions of the state by compactness.

At almost every such time write $a=\dot h_*(t)$. Blowing up the equations and the mechanical inequality at the graph point gives
\begin{equation}\label{II:Eulerjump}
 F(S)-F(L)=a(S-L),\qquad
 q_R(S)-a e_R(S)\le q_R(L)-a e_R(L).
\end{equation}
Indeed, rescale both coordinates by the same radius about the point. Differentiability of the graph and the two approximate limits give local $L^1$ convergence to the step across the line of slope $a$. The jump coefficients of the resulting distributions give \eqref{II:Eulerjump}.

If $S=L$, the jump relations give no speed information. We next prove that
\begin{equation}\label{II:continuousedge}
 S(t)=L\quad\Longrightarrow\quad \dot h_*(t)\ge -c_L
 \qquad\text{at almost every such time}.
\end{equation}
The needed bound is one-sided. We must exclude a large sound speed on a very small subset near a point of approximate continuity.

\Needspace{5\baselineskip}
\begin{lemma}[One-sided control at a point of approximate continuity]\label{II:hinge}
Suppose the mean of $|U-L|$ on balls centered at an interior point tends to zero with the radius. For every $\epsilon>0$ there is a ball about this point on which $w\ge w_L-\epsilon$ almost everywhere.
\end{lemma}
\begin{proof}
Use the pairs $(e_k,q_k)$ from \eqref{II:hingepair} generated by $(k-r)_+$. For $k<l$ write $a_j(s)=(j-u-Hs)_+$. With $D_{k,l}=e_kq_l-e_lq_k$, symmetrization gives
\[
 D_{k,l}=c\iint_{s<t}(t-s)
 [a_k(s)a_l(t)-a_k(t)a_l(s)]\,d\mu(s)d\mu(t)\ge0 .
\]
Indeed $a_k/a_l$ is nonincreasing where $a_l>0$, and $a_k=0$ where $a_l=0$. If $0<d\le1$, $l-k\ge d$ and $w\le k-d$, take $s+1\in[\beta d,2\beta d]$ and $t+1\in[3\beta d,4\beta d]$ with $4\beta(1+\sup H)<1$. Both arguments are below $k$. The bracket equals $H(t-s)(l-k)$. Each interval has $\mu$-mass at least $C^{-1}d^{1+\max(\lambda,0)}$. The positive lower bounds for $c,H$ therefore yield
\begin{equation}\label{II:hingelower}
 D_{k,l}\ge C^{-1}d^{\,5+2\max(\lambda,0)}
 \quad\text{on }\{w\le k-d\}.
\end{equation}

Rescale a ball to the unit ball in the $(t,x)$ plane. For concentric balls of radii $r<R_0\le1$ let $\chi$ be a nonnegative cutoff equal to one on the smaller ball, supported in the larger, with $|\nabla\chi|\le C/(R_0-r)$. The measures
$g_j=\partial_t(\chi e_j)+\partial_x(\chi q_j)$ satisfy
\[
 \|g_j\|_{\mathrm{TV}}\le\frac{C}{R_0-r}\int_{B_{R_0}}e_j .
\]
In fact $\chi(\partial_t e_j+\partial_x q_j)$ has one sign, so its total variation is bounded by the integral of $|e_j\chi_t+q_j\chi_x|$. The other part obeys the same bound.

For completeness, write $E_j=\chi e_j$, $G_j=\chi q_j$, extend by zero, and convolve these fields and their divergences in the plane with the same smooth nonnegative mollifier. For the smooth fields put $P_k(t,x)=\int_{-\infty}^x E_k(t,y)\,dy$. Then
\[
 (P_k)_t=\int_{-\infty}^x g_k(t,y)\,dy-G_k,\qquad
 \|P_k\|_\infty\le\|g_k\|_{L^1}.
\]
The bound follows from $E_k\ge0$ and integration of the divergence over the whole line and past times. Testing the divergence of $(E_l,G_l)$ by $P_k$ gives
\[
 \iint(E_kG_l-E_lG_k)
 =-\iint P_k g_l-\iint E_l(t,x)\int_{-\infty}^xg_k(t,y)\,dy\,dx\,dt.
\]
The spatial integral of $E_l$ is at most $\|g_l\|_{L^1}$ at every time. Passing to the limit by strong $L^2$ convergence of the fields and the uniform variation bounds gives
\begin{equation}\label{II:hingeupper}
 \int_{B_r}D_{k,l}\le
 \frac C{(R_0-r)^2}\left(\int_{B_{R_0}}e_k\right)
                       \left(\int_{B_{R_0}}e_l\right).
\end{equation}

Take $0<\epsilon\le1$, $r_n=1/2+2^{-n-1}$, $k_n=w_L-\epsilon+\epsilon 2^{-n-1}$ and $Y_n=|B_{r_n}\cap\{w<k_n\}|$. Apply \eqref{II:hingeupper} with $R_0=r_n$, $r=r_{n+1}$, $l=k_n$ and $k=(k_n+k_{n+1})/2$. Both entropies are bounded and vanish for $w\ge k_n$. In \eqref{II:hingelower} take $d=(k_n-k_{n+1})/2$. We obtain $Y_{n+1}\le C_\epsilon b_0^n Y_n^2$ with $b_0>1$ independent of the original ball radius. The constants use the bounds on the states in a single fixed neighborhood of the point. Approximate continuity makes $Y_0$ as small as desired. If $Y_0\le C_\epsilon^{-1}b_0^{-2}$, induction gives $Y_n\le C_\epsilon^{-1}b_0^{-n-2}$. The limit yields the assertion on the concentric half ball.
\end{proof}

At a point where both one-sided approximate traces equal $L$, the hypothesis of Lemma~\ref{II:hinge} holds. Combining it with \eqref{II:invariants} gives $H=(z-w)/2\le H_L+\epsilon/2$. Since $c$ increases as a function of $H$, \eqref{II:supportspeed} gives $B\ge-(c_L+o(1))A$ on this ball as $\epsilon\downarrow0$. Thus $P_t\le(c_L+o(1))P_x$. On the straight line starting from the graph point with speed $-(c_L+o(1))$, the nonnegative function $P$ remains zero for a short forward time. As before this follows by convolution inside the ball. Taking the right difference quotient of $h_*$ and then sending $\epsilon$ to zero proves \eqref{II:continuousedge}.

\subsection{The sign of the outgoing relative entropy flux}
\begin{proof}[Conclusion of the proof of Theorem~\ref{II:EulerUnique}]
We claim that at almost every time
\begin{equation}\label{II:outsign}
 q_R(S)-a e_R(S)\le0 .
\end{equation}
For $a\ge0$ this follows from \eqref{II:Eulerjump} since $q_R(L)=(u_L-u_R)(p_L-p_R)<0$. For a nontrivial jump with $a<0$, Rankine--Hugoniot and mechanical admissibility force $v_S<v_L$. Indeed the mechanical jump coefficient, with $b=v_S$, is
\[
 a\left(\int_{v_L}^{b}p(r)\,dr
       -(b-v_L)\frac{p_L+p(b)}2\right).
\]
By strict convexity the bracket is negative when $b>v_L$ and positive when $b<v_L$. Equality of volumes would imply equality of velocities.

Parametrize the entire $1$-shock curve from $L$ by $d=v_L-v_S\in(0,v_L)$,
\[
 s(d)=-\sqrt{\frac{p(v_L-d)-p_L}{d}},\qquad
 S_d=(v_L-d,u_L+s(d)d),\qquad s(0)=-c_L .
\]
The average of $c^2$ over $[v_L-d,v_L]$ increases strictly with $d$, so $s'(d)<0$. Put $G(d)=q_R(S_d)-s(d)e_R(S_d)$. Differentiating the jump relation gives
$(DF(S_d)-s(d)I)S_d'=s'(d)(S_d-L)$. The entropy identity therefore yields
\[
 \begin{aligned}
 G'(d)&=s'(d)\{De_R(S_d)\cdot(S_d-L)-e_R(S_d)\}\\
      &=s'(d)\{\eta(L\mid S_d)-\eta(L\mid R)\}.
 \end{aligned}
\]
Here $d\,|s(d)|$ is strictly increasing and $\partial_d Q(v_L\mid v_L-d)=d\,c(v_L-d)^2>0$. Hence $G$ increases up to $d=v_L-v_R$ and decreases thereafter. Its maximum is zero since $S_{v_L-v_R}=R$. This proves \eqref{II:outsign} for a nontrivial negative-speed jump. For $S=L$, \eqref{II:continuousedge} gives $q_R(L)-a e_R(L)\le G(0)\le0$.

Finally test the relative mechanical entropy inequality on the right of $h_*$. Use a spatial cutoff increasing linearly from zero to one on $[h_*(t),h_*(t)+\epsilon]$ and a second cutoff in the unchanged right state. Smooth approximation is permissible since all fields are bounded. The first cutoff contributes the average of $q_R-a e_R$ in that strip. By \eqref{II:side}, for Lebesgue times $0<r<t<T$,
\[
 \int_{h_*(t)}^\infty e_R(U(t,x))\dx
 \le\int_{h_*(r)}^\infty e_R(U(r,x))\dx+
       \int_r^t(q_R(S)-\dot h_* e_R(S))\,ds .
\]
The first term on the right is $O(r)$ by finite propagation and $h_*(0)=0$. The second is nonpositive. Thus $U=R$ on the right. The two states differ, so mass conservation now fixes $\dot h_*=\sigma$ almost everywhere, proving the theorem.
\end{proof}

\begin{remark}[Admissibility and the scope of the argument]
The Lax shock itself satisfies the local convex entropy inequalities. Indeed for any such pair the derivative of the jump coefficient along the curve above is $s'(d)e(L\mid S_d)\le0$, where $e(L\mid S_d)$ is the Taylor remainder of $e$. The coefficient starts at zero, and the segment of the shock curve ending at $R$ stays in $\mathcal O$ by monotonicity of both components. The same argument applies after reflection.

The proof uses entropy inequalities beyond mechanical energy in \eqref{II:invariants} and \eqref{II:hingeupper}, and finite production of local entropies to obtain the traces. Neither the distributional pressure law in \eqref{II:closed} nor a single mechanical inequality supplies these hypotheses in the argument. The theorem concerns one Riemann shock. It gives no uniqueness conclusion for arbitrary Cauchy data or for a solution with a singular volume measure.
\end{remark}

\subsection{Local bounds at positive times}
For one further extension it is useful to isolate the role of the compact range. The trace argument and Lemma~\ref{II:hinge} are local in space and time. The global bounds are needed initially to establish propagation and \eqref{II:invariants}. We can reverse these two steps.

\Needspace{5\baselineskip}
\begin{corollary}[An integrated condition at infinity]\label{II:EulerLocal}
Keep the two equations with the same single-shock data and the mechanical inequality including its initial term. All densities and fluxes in these three weak formulations are assumed locally integrable up to time zero. Suppose $v>0$ almost everywhere. On every relatively compact open cylinder in $(0,T)\times\R$ assume that the states are contained in a compact subset of an open bounded rectangle $\mathcal O\Subset(0,\infty)\times\R$ and that all $C^2$ convex pairs on that rectangle satisfy the interior entropy inequality there. The rectangle may depend on the cylinder. In place of a uniform compact range on the full slab assume that for every $T'<T$,
\begin{equation}\label{II:tailhyp}
 \int_0^{T'}\!\int_\R
  \left[e_{(\vb(x),\ub(x))}(U(t,x))+p(v(t,x)\mid\vb(x))\right]\dx\dt<\infty .
\end{equation}
Then $U$ is the single shock of Theorem~\ref{II:EulerUnique}.
\end{corollary}
\begin{proof}
Again take a $1$-shock. We justify the zero initial terms for the two nonnegative pairs used in \eqref{II:invariants}. For $A=L,R$ and $\phi\ge0$ smooth and compactly supported, the mechanical inequality and the equations yield at Lebesgue times
\[
 \int \phi e_A(U(t))\dx\le
 \int \phi e_A(U(0))\dx+\int_0^t\!\int |\phi' q_A(U)|\dx\,ds .
\]
The last term tends to zero by the assumed integrability. On compact intervals strictly to the left or right, use the matching constant to conclude that the integral of the corresponding relative entropy tends to zero. On $[-r,r]$ take a cutoff supported on $[-2r,2r]$ with $0\le\phi\le1$ and $\phi=1$ on $[-r,r]$. With either constant the limsup is at most $Cr$. These estimates hold along one set of full measure by using countably many cutoffs.

Both generators $\psi=(\,\cdot\,-z_L)_+$ and $\psi=(w_R-\,\cdot\,)_+$ are $1$-Lipschitz and vanish throughout $[w_A,z_A]$ for either end state. Hence
\[
 0\le e_\psi(U)\le |u-u_A|+|H(v)-H_A|\le C\sqrt{e_A(U)}.
\]
Indeed $|H(v)-H_A|^2\le C Q(v\mid v_A)$ by Taylor expansion near $v_A$, the identity $H^2=C_\gamma v^{1-\gamma}$ near zero and linear growth of relative energy at infinity. Cauchy--Schwarz, first outside $[-r,r]$ and then inside, gives local $L^1$ trace zero for both entropies after $r\downarrow0$.

For the flux, subtract $\psi(u)$ inside the odd moment of \eqref{II:hingepair}. Then $|q_\psi|\le cH\le C p(v)$. Below a fixed sufficiently small volume this is bounded by $C p(v\mid v_A)$. Above that threshold $c$ is bounded, so $|q_\psi|\le C\sqrt{e_A(U)}$. Thus these fluxes are locally integrable through $t=0$ and, by \eqref{II:tailhyp} with the appropriate end state on each half-line,
\[
 \frac1N\int_0^{T'}\!\!\int_{N<|x|<2N}|q_\psi|\,dx\,dt
 \le C_{T'}(N^{-1}+N^{-1/2})\longrightarrow0.
\]
Here $C_{T^\prime}$ may depend on the integral in \eqref{II:tailhyp}. Test their interior inequalities between Lebesgue times $r$ and $t<T'$ with a cutoff equal to one on $[-N,N]$, supported in $[-2N,2N]$ with derivative bounded by $C/N$. First send $r\downarrow0$ for fixed $N$ and then $N\to\infty$. Nonnegativity forces both entropies to vanish. This proves \eqref{II:invariants}.

It follows that $w_R\le u\le z_L$ and $2H(v)\le z_L-w_R$. In particular $v$ is uniformly bounded below by a positive constant. On this half-line of volumes $|p(v)-p_A|^2\le C Q(v\mid v_A)$, whence $|q_A|\le C e_A$. Thus \eqref{II:cone} again gives the exterior constant states. On $[-Ct,Ct]$ the same estimate, using the constant $R$, gives
\[
 \int_{-Ct}^{Ct} e_R(U(t))\dx\le Ct\,C_{L,R},
 \qquad
 \int_{-Ct}^{Ct}(1+v+u^2)\dx\le C' t .
\]
Here one can first use rational endpoints in \eqref{II:cone} and then approximate the interval for each Lebesgue time. The last estimate uses linear growth of $Q(v\mid v_R)$ at infinity.

Consequently $P$ has locally Lipschitz representatives for positive times and converges locally uniformly to $A(R)x_+$ at time zero. Indeed only $[-Ct,Ct]$ can contribute to the difference of the two primitives, and the preceding estimate bounds that contribution by $C't$. The constant in $|B|\le C A$ is uniform by \eqref{II:supportspeed}. The same comparison along lines makes $h_*$ Lipschitz down to zero. Apply the trace argument and Lemma~\ref{II:hinge} on a countable cover of the positive-time graph by relatively compact cylinders, using the local state bounds there. On a compact time interval in $(0,T)$ the corresponding graph is covered by finitely many of these cylinders, which gives \eqref{II:side} on that interval. At a point with both traces equal to $L$, the local rectangle contains $L$ since the solution equals $L$ on the exterior. The sign \eqref{II:outsign} follows unchanged, since the argument at a jump uses the two equations and the global mechanical inequality, independently of the local choice of rectangle. Finally the right-hand relative energy at time $r$ is $O(r)$ by the preceding cone estimate, increasing $C$ if needed. Letting $r\downarrow0$ in the last integral inequality of the theorem completes the proof.
\end{proof}

\section{Single-shock data under the mechanical entropy inequality}\label{II:app:mechanical}

We retain the single-shock initial data and the notation $L,R,F,e_A,q_A$ of Appendix~\ref{II:app:euler}. No inequality for another nonlinear entropy is used in this appendix. We first prove uniqueness for self-similar solutions without assuming bounded variation or a finite wave pattern. We then derive a scalar criterion for solutions with arbitrary time dependence. The criterion requires no trace on a moving curve.

\subsection{Self-similar solutions without a prescribed wave pattern}

\Needspace{6\baselineskip}
\begin{theorem}[Self-similar mechanical entropy solutions]\label{II:mechself}
Let $U(t,x)=U_*(x/t)$ solve \eqref{II:eu} distributionally for $0<t<T$, with $v>0$ almost everywhere. Assume $v,u,p(v),Q(v),u^2,up(v)$ are locally integrable in the open slab and
\[
 \partial_t\big(Q(v)+u^2/2\big)+\partial_x(up(v))\le0 .
\]
If $U(t,\cdot)$ tends in distributions as $t\downarrow0$ to the initial step of a single Lax shock, then $U(t,x)=(\vb,\ub)(x-\sigma t)$ almost everywhere. No uniform state bounds or entropy inequality on the initial time slice are required.
\end{theorem}

\begin{proof}
After reflection assume a $1$-shock and write $\xi=x/t$. We use $v,u$ for the functions of $\xi$ in this proof. For a state density $e$ and flux $q$, testing with $\beta(t)\varphi(x/t)$ and substituting $dx=t\,d\xi$ gives
\[
 \iint(e\partial_t+q\partial_x)(\beta(t)\varphi(x/t))\,dx\,dt
 =\int\beta(t)\,dt\int\big[(q-\xi e)\varphi'-e\varphi\big]\,d\xi .
\]
Here the first integrand denotes the action of the indicated differential operator on the test. We used $\int t\beta'(t)\,dt=-\int\beta(t)\,dt$ for $\beta\in C_c^\infty(0,T)$. In particular
\begin{equation}\label{II:raylaw}
 D=u+\xi v,\quad D'=v,\qquad
 B=p(v)-\xi u,\quad B'=-u,\qquad
 G_A=q_A-\xi e_A,\quad G_A'\le-e_A .
\end{equation}
The last inequality follows by subtracting an affine combination of the conservation laws. Thus $D,B$ are locally absolutely continuous and $G_A$ has a nonincreasing representative. We take $A=R$ throughout.

\stephead{Two inverse branches.}
Put $H=B+\xi D$. Then $H'=2\xi v$ and
\[
 p(v)+\xi^2v=H(\xi),\qquad u=D(\xi)-\xi v .
\]
For $\xi\ne0$, $b\mapsto p(b)+\xi^2 b$ is strictly convex, tends to infinity at both ends of $(0,\infty)$ and has its minimum at $j(\xi)$ determined by $c(j(\xi))=|\xi|$, with $c=\sqrt{-p'}$. The continuous function
\[
 W(\xi)=H(\xi)-p(j(\xi))-\xi^2 j(\xi)
\]
is nonnegative and $W'=2\xi(v-j)$ almost everywhere off zero. On each component of $\{W>0\}$ in the negative half-line there are two continuous roots $b_1<j<b_2$. On compact subintervals both roots are absolutely continuous by the implicit function theorem. Write $U_i=(b_i,D-\xi b_i)$. At a fixed $\xi$ they have the same normal flux $F(U_i)-\xi U_i$. The two corresponding values of $G_R$ satisfy
\begin{equation}\label{II:rayorder}
 G_R(U_1;\xi)-G_R(U_2;\xi)
 =\xi\left[\int_{b_2}^{b_1}p(a)\,da
  -(b_1-b_2)\frac{p(b_1)+p(b_2)}2\right]<0 .
\end{equation}
This is the mechanical jump coefficient computed in Appendix~\ref{II:app:euler}. The affine correction cancels by equality of the normal fluxes. Strict convexity gives the sign.

On a compact subinterval the two continuous values are separated by a positive gap. The quotient
\[
 \frac{G_R-G_R(U_1;\xi)}{G_R(U_2;\xi)-G_R(U_1;\xi)}
\]
is of bounded variation there and takes only the values zero and one almost everywhere. Such a function has only finitely many switches on that subinterval, since each switch costs one unit of variation. A switch from zero to one would give an upward jump of $G_R$. Thus on the entire component the large root can only be followed by the small root. On an interval of either branch, differentiating the root equation gives $(p'(v)+\xi^2)v'=0$. The coefficient is nonzero, so $v$ and then $u=D-\xi v$ are constant.

\stephead{The two exterior states.}
There must be a set of positive measure on the negative axis where $v>j$. Otherwise for $x$ in every compact subinterval of $(-\infty,0)$ we would have
\[
 0<v(x/t)\le j(x/t)=\left(\gamma t^2/x^2\right)^{1/(\gamma+1)}
\]
almost everywhere, contradicting the positive distributional initial volume on that side. Choose a large-root point interior to a branch interval. To its left in the same component only the large root occurs, and $W'=2\xi(v-j)<0$. Consequently the component cannot end at a finite point to the left where $W=0$. The constant state there extends to $-\infty$ and is $L$ by the initial trace. Applying this same argument to $(v(-\xi),-u(-\xi))$ gives a constant right tail equal to $R$.

\stephead{The first departure from the left state.}
Let $a$ be the right endpoint of the large-root interval from $-\infty$. Since $v_L>j(\xi)$ on that interval, $a\le-c_L<0$. If $W(a)=0$, then $a=-c_L$. Both inverse branches tend to $v_L$ as $\xi\to a$, since the root at $a$ is double and the roots stay in a compact positive interval near $a$. Hence the state on the right tends essentially to $L$. If $W(a)>0$, then the change at $a$ is to the smaller root and the right state is a compressive shock state issued from $L$ with speed $a$.

In both cases $G_R(a+)\le0$. Indeed on the shock curve $S_d$ with speed $s(d)$ in Appendix~\ref{II:app:euler}, the derivative of $q_R(S_d)-s(d)e_R(S_d)$ is
\[
 s'(d)\big(\eta(L\mid S_d)-\eta(L\mid R)\big).
\]
Thus $q_R(S_d)-s(d)e_R(S_d)$ attains its maximum of zero at the prescribed state $R$. The endpoint $d=0$ gives precisely the case $a=-c_L$. This calculation depends only on the shock curve and the mechanical entropy.

Finally $G_R$ is zero on the constant right tail and is nonincreasing on the entire real line, including across zero. For $b$ in that tail, \eqref{II:raylaw} gives
\[
 0\le \int_a^b e_R\,d\xi\le G_R(a+)-G_R(b-)\le0 .
\]
Strict convexity implies $U_*=R$ almost everywhere to the right of $a$. The jump relation fixes $a=\sigma$.
\end{proof}

\Needspace{5\baselineskip}
\begin{corollary}[A self-similar singular volume]\label{II:selfatom}
The preceding conclusion still holds for a nonnegative locally finite profile measure $dV=v(\xi)\,d\xi+dV_s$ with $v>0$ almost everywhere, if the physical volume at time $t$ is $t(\xi\mapsto t\xi)_\#dV$. Use this measure in mass conservation and its initial trace. Retain the velocity trace and the local integrability assumptions of Theorem~\ref{II:mechself}. Evaluate pressure, internal energy and the mechanical flux on the absolutely continuous state as in the theorem. Require the two equations and the mechanical inequality across $x=0$ as well.
\end{corollary}
\begin{proof}
Now $D=u\,d\xi+\xi\,dV$ has distributional derivative $dV$, so it is represented by a locally $BV$ function. Indeed a local primitive of $dV$ is of bounded variation and differs from $D$ by a constant distribution. Hence $\xi\,dV_s=0$ and $dV_s=m\delta_0$ for some $m\ge0$. Away from zero all steps up to the estimate on $G_R(a+)$ are unchanged. The relative mechanical entropy adds the affine term $p_R\,dV_s$ to the relative density. Its singular contribution to the normal flux vanishes since $\xi\,dV_s=0$. Thus \eqref{II:raylaw} becomes
\[
 G_R'\le-e_R\,d\xi-p_R m\delta_0 .
\]
The last integration in the proof includes zero. Since $p_R>0$, it forces $m=0$ and the same two constant states.
\end{proof}

\subsection{An integral criterion for uniqueness}

Consider now an arbitrary function-valued solution. Write $(\bar v_t,\bar u_t)(x)=(\vb,\ub)(x-\sigma t)$, and use the orientation of a $1$-shock with $\sigma=-k$ and $0<c_L<k<c_R$. For the other family apply the reflection in Appendix~\ref{II:app:euler}. Put
\[
 b=v-\bar v_t,\quad j=u-\bar u_t,\quad
 g=p(v)-p(\bar v_t),\qquad
 W(t,x)=-\int_0^t(t-r)g(r,x)\,dr .
\]
We shall first establish the continuity of $W$ and then evaluate it on $x=\sigma t$.

\Needspace{6\baselineskip}
\begin{theorem}[A necessary and sufficient scalar condition]\label{II:mechanicalcriterion}
Assume the distributional Euler equations with the single-shock initial data and the mechanical entropy inequality including its initial term. Suppose $v>0$ almost everywhere, with the densities and fluxes in these three formulations locally integrable up to time zero. Suppose also, for each $0<T'<T$, that
\begin{equation}\label{II:outtail}
 \lim_{N\to\infty}\frac1N\int_0^{T'}\!
 \left(\int_{-2N}^{-N}|q_L(U)|\dx+
       \int_N^{2N}|q_R(U)|\dx\right)\dt=0 .
\end{equation}
Then $W$ has a continuous representative and $M(t)=-W(t,\sigma t)$ satisfies
\begin{equation}\label{II:Mcone}
 M(t)=\frac1{2c_L}\int_0^t
 \int_{\sigma t-c_L(t-r)}^{\sigma t+c_L(t-r)}
       p(v(r,y)\mid v_L)\,dy\,dr\ge0 .
\end{equation}
The solution equals the prescribed shock if and only if $M(t)=0$ for almost every $t\in(0,T)$. Equivalently, it suffices that $M(t)\le0$ almost everywhere. In particular it suffices that
\begin{equation}\label{II:precompression}
 p(v(r,x))\le p_L\quad\text{for almost every }(r,x)
       \text{ with }0<r<T,\quad \sigma T<x<\sigma r .
\end{equation}
\end{theorem}

\begin{proof}
\stephead{The two constant-speed wave equations.}
Extend $b,j,g$ by zero to negative times. Since the initial terms of the solution and the step cancel, and the step satisfies Rankine--Hugoniot, on $(-\infty,T)\times\R$ we have
\[
 b_t=j_x,\qquad j_t=-g_x .
\]
Extend $W$ by zero as well. Distributional time integration gives
\[
 W_{tt}=-g,\qquad W_{tx}=j,\qquad W_{xx}=b .
\]
For instance $(W_{tx}-j)_t=0$ and this distribution vanishes in the past. Now $(W_{xx}-b)_t=0$ gives the last identity. For every $c>0$, set $f_c=g+c^2b$. The zero-past solution of $W_{tt}-c^2 W_{xx}=-f_c$ is
\begin{equation}\label{II:twocones}
 W(t,x)=-\frac1{2c}\int_0^t\!
    \int_{x-c(t-r)}^{x+c(t-r)} f_c(r,y)\,dy\,dr.
\end{equation}
Indeed, factor the wave operator into the two transport operators, integrate successively along their straight characteristics and change the order of integration. This argument applies to distributions by first convolving the zero extensions in space and time, starting before the enlarged support in time, and then passing to the local $L^1$ limit. The resulting integrals are continuous because on any compact set of vertices, the cones lie in a common compact cylinder and their indicators converge almost everywhere as a vertex varies. Hence all speeds give the same continuous representative.

At the vertex $(t,\sigma t)$ the backward cone of speed $c_L$ lies strictly on the left of the shock except at its vertex, since
$\sigma t+c_L(t-r)=\sigma r-(k-c_L)(t-r)$. Thus $f_{c_L}=p(v\mid v_L)$ there, proving \eqref{II:Mcone}. Also, for almost every fixed $x$, the time integral defining $W$ is continuous in $t$ and agrees with this representative at every time. As $\sigma\ne0$, substituting $x=\sigma t$ therefore gives
\[
 M(t)=\int_0^t(t-r)\big(p(v(r,\sigma t))-p_L\big)\,dr
 \quad\text{for almost every }t.
\]
This is a time integral on a fixed vertical line for each $t$. It does not evaluate a trace of $v$ on the moving shock. Fubini's theorem under the invertible change $(r,t)\mapsto(r,\sigma t)$ proves the implication from \eqref{II:precompression}.

\stephead{Recovering the entire left half.}
Suppose $M=0$ almost everywhere, hence everywhere by continuity. In each open left cone in \eqref{II:Mcone} we have $f_{c_L}=0$ almost everywhere. Every smaller backward cone based inside it is contained in the original cone. Thus \eqref{II:twocones} gives $W=0$ throughout the open cone. The identities for $W_{xx}$ and $W_{tx}$ then give $U=L$ there. The same holds almost everywhere in the union, using a countable subcover.

Fix $0<T_0<T_1<T$. This union covers the strip
\[
 0<t<T_0,\qquad 0<\sigma t-x<k(T_1-T_0).
\]
In fact the vertex time $s=t+(\sigma t-x)/k<T_1$ has $\sigma s=x$. To propagate equality to the left, use $\partial_t e_L+\partial_x q_L\le0$ with its initial term. Take a smooth factor equal to one to the left of this strip and decreasing to zero strictly inside it, as a function of $x-\sigma t$. Put the outer cutoff on $[-2N,-N]$ with derivative bounded by $C/N$. All terms from the inner cutoff vanish because $e_L=q_L=0$ on its transition. The initial integral vanishes since the factor is supported on the left at time zero. Use integer $N$ and take a time cutoff at a common Lebesgue time $\tau<T_0$ of the countably many localized energies. The localized energy at $\tau$ is bounded above by
\[
  \frac{C}{N}\int_0^{T_0}\!\int_{-2N}^{-N}|q_L(U)|\dx\dt .
\]
This bound tends to zero by \eqref{II:outtail}. Letting $N\to\infty$ and using nonnegativity proves $U=L$ almost everywhere on $x<\sigma t$, since $T_0<T$ was arbitrary.

\stephead{The second cone and the right state.}
With the left side identified, $f_{c_R}$ is zero there and equals $p(v\mid v_R)\ge0$ on the right. Use \eqref{II:twocones} with $c=c_R$ at exactly the same vertices. Again the integral is zero. By the nested cone argument $W$ is zero throughout the union of the open cones, now covering the right strip
\[
 0<t<T_0,\qquad 0<x-\sigma t<(c_R-k)(T_1-T_0).
\]
Indeed the right endpoint of the cone with vertex time $s$ at height $t$ is $\sigma t+(c_R-k)(s-t)$. Use $U=R$ in this strip and the relative inequality with $A=R$, this time cutting off at $[N,2N]$. The right tail in \eqref{II:outtail} tends to zero and the argument gives $U=R$ on $x>\sigma t$. The converse follows directly from $g=0$.
\end{proof}

\Needspace{5\baselineskip}
\begin{corollary}[A condition on the compressed side alone]\label{II:mechanicalrange}
Under the local assumptions of Theorem~\ref{II:mechanicalcriterion}, assume $v\ge v_*>0$ on each finite subslab beginning at time zero, where $v_*$ may depend on the subslab. No upper bound on $v$ or $|u|$ is required. Then \eqref{II:outtail} is automatic and
\begin{equation}\label{II:moment}
 M(t)=\int_{\sigma t}^\infty (x-\sigma t)(v_R-v(t,x))\,dx
 \quad\text{for almost every }t .
\end{equation}
In particular the condition $v(t,x)\ge v_R$ on $x>\sigma t$ alone, in addition to the stated lower bound, gives uniqueness. No comparison of $v$ with $v_L$ on the other side is needed.
\end{corollary}
\begin{proof}
For $A=L,R$, $|p(v)-p_A|^2\le C Q(v\mid v_A)$ on $v\ge v_*$ by the quadratic comparison near $v_A$, bounded pressure and linear growth of relative energy at infinity. Thus $|q_A|\le C e_A$. The cutoff proof of \eqref{II:cone} uses only local integrability and this inequality. It gives the exterior constant states for $|x|>Ct$ after increasing $C$ to exceed $|\sigma|$. In particular \eqref{II:outtail} holds. On $0<t<T'$ the primitive $W$ is zero for $x>CT'$ by its time integral. Integrating $W_{xx}=b$ twice from this right exterior gives $W(t,x)=\int_x^\infty(y-x)b(t,y)\,dy$ at almost every time, for all $x$ by spatial continuity. This proves \eqref{II:moment}. The indicated lower bound on the right gives $M\le0$, and \eqref{II:Mcone} gives the reverse inequality.
\end{proof}

\subsection{Local conditions on either side of the shock}\label{II:localmech}

The moment in \eqref{II:moment} involves an entire half-line. We show that the comparison with $v_R$ is needed only in a right neighborhood of the prescribed shock, and that the uniform lower bound on $v$ elsewhere can be dispensed with. On the left there is a different condition, obtained by using the shock speed itself in \eqref{II:twocones}.

\Needspace{6\baselineskip}
\begin{theorem}[One-sided conditions near the shock]\label{II:localtest}
Under the hypotheses of Theorem~\ref{II:mechanicalcriterion}, let $\sigma=-k$ and $a(t)=-kt$. Suppose that for each $s\in[0,T)$ there exist $\varepsilon>0$ and $d>0$, with $s+\varepsilon<T$, such that at least one of the following conditions holds almost everywhere for $s<r<s+\varepsilon$.
\begin{align*}
 &\text{\rm (i)}\quad v_R\le v(r,x)\le v_L
        &&\text{if } a(r)-d<x<a(r),\\
 &\text{\rm (ii)}\quad v(r,x)\ge v_R
        &&\text{if } a(r)<x<a(r)+d .
\end{align*}
The side may depend on $s$. Then $U$ is the prescribed shock. No uniform bound on the state outside these neighborhoods is assumed.
\end{theorem}

\begin{proof}
Suppose first that the solution agrees with the shock for $0<t<s$. This is an empty requirement at $s=0$. Since $b$ and $g$ vanish before $s$, both the vertical integral for $W$ and the cone formula \eqref{II:twocones} start at $s$. This observation avoids taking a trace of $U$ at the new initial time.

For \textup{(i)}, choose $c=k$ in \eqref{II:twocones} and put
\[
 K_s(t)=\{(r,x):s<r<t,\quad a(r)-2k(t-r)<x<a(r)\},
 \qquad H_k(v)=p(v)-p_L+k^2(v-v_L).
\]
The right edge of the cone is the prescribed shock. Hence
\begin{equation}\label{II:secant}
  2k M(t)=\iint_{K_s(t)}H_k(v)\,dx\,dr .
\end{equation}
By Rankine--Hugoniot, $H_k(v_L)=H_k(v_R)=0$. Strict convexity of $p$ gives $H_k\le0$ on $[v_R,v_L]$. For $t-s<\min\{\varepsilon,d/(2k)\}$ the integral is nonpositive. By \eqref{II:Mcone} we conclude that $M(t)=0$.

For \textup{(ii)}, let $0<t-s<\min\{\varepsilon,d/(k+2c_R)\}$ and set
\[
 y_i=a(s)+i c_R(t-s),\qquad \ell_i=y_i-a(t),\qquad
 \lambda=\ell_1/\ell_2\in(0,1),\qquad i=1,2 .
\]
The backward cones of speed $c_R$ with vertices $(t,y_i)$ lie on the right of the shock for $s<r<t$. Indeed their left edges are at least $a(s)+c_R(r-s)>a(r)$. Thus
\begin{equation}\label{II:rightA}
 A_i(t):=-W(t,y_i)
 =\frac{1}{2c_R}\int_s^t\!\!
     \int_{y_i-c_R(t-r)}^{y_i+c_R(t-r)}p(v(r,x)\mid v_R)\,dx\,dr\ge0 .
\end{equation}
On the other hand, for almost every $t$ we have
\[
 A_1(t)=\int_s^t(t-r)\big(p(v(r,y_1))-p_R\big)\,dr .
\]
Here $y_1$ is fixed during the integration in $r$. The change of variables $(r,t)\mapsto(r,y_1(t))$ has Jacobian $c_R>0$, so the argument following \eqref{II:twocones} applies. Since $0<y_1-a(r)<d$, condition \textup{(ii)} and $p'<0$ imply $A_1(t)\le0$.

To compare the value at $y_1$ with the one at $a(t)$, define
\[
 K(t,x)=
 \begin{cases}
 (1-\lambda)(x-a(t)),& a(t)\le x\le y_1,\\
 \lambda(y_2-x),& y_1\le x\le y_2,\\
 0,&\text{otherwise}.
 \end{cases}
\]
The slopes of $K$ jump by $1-\lambda$, $-1$ and $\lambda$ at $a(t),y_1,y_2$, respectively. For almost every $t$, $W(t,\cdot)\in W^{2,1}_{\rm loc}$ by $W_{xx}=b$ and Fubini's theorem. Integrating twice by parts on the two intervals gives
\begin{equation}\label{II:tent}
 \begin{aligned}
 \int_{a(t)}^{y_2}K(t,x)(v(t,x)-v_R)\,dx
 &= (1-\lambda)W(t,a(t))-W(t,y_1)+\lambda W(t,y_2)\\
 &= A_1(t)-(1-\lambda)M(t)-\lambda A_2(t).
 \end{aligned}
\end{equation}
The left side is nonnegative by \textup{(ii)}. Since $A_1=0$ and $A_2\ge0$, this yields $M\le0$. Again \eqref{II:Mcone} gives equality. Equivalently, on this interval of space $W(t,\cdot)$ is convex, and its intermediate value is zero while both end values are nonpositive.

To finish, take the supremum $s_*$ of the times up to which the solution agrees almost everywhere with the shock. Equality holds on $(0,s_*)$ by countable exhaustion. If $s_*<T$, apply the preceding argument with $s=s_*$. The function $M$ vanishes up to some time strictly larger than $s_*$. Theorem~\ref{II:mechanicalcriterion} applied on this longer interval gives a contradiction.
\end{proof}

\begin{remark}[An averaged version]\label{II:averagedtest}
Only a sign after integration is needed in the preceding proof. In particular, in place of \textup{(ii)} at a time $s$, it suffices that for some $s<t_0<T$,
\[
 \int_s^{t_0}\!\!\int_{a(t)}^{y_2(t)}K(t,x)(v(t,x)-v_R)\,dx\,dt
 \ \ge\ \int_s^{t_0}\!\!\int_s^t(t-r)
           \big(p(v(r,y_1(t)))-p_R\big)\,dr\,dt .
\]
Indeed, subtracting the right side from the left in \eqref{II:tent} after time integration gives
$-\int_s^{t_0}((1-\lambda)M+\lambda A_2)\,dt$. Both coefficients are positive and independent of $t$. All integrals are finite by local integrability and the change of variables used above. Likewise \textup{(i)} may be replaced by $\int_s^{t_0}\iint_{K_s(t)}H_k(v)\,dx\,dr\,dt\le0$.
\end{remark}

If a solution first departs from the prescribed shock at $s_*<T$, the two conditions of Theorem~\ref{II:localtest} must both fail there. In every such right neighborhood $v<v_R$ on a set of positive measure, and in every left neighborhood $v\notin[v_R,v_L]$ on a set of positive measure. More precisely, \eqref{II:secant} gives
\[
 \iint_{K_{s_*}(t)\cap\{v\notin[v_R,v_L]\}} H_k(v)
 =2kM(t)+\iint_{K_{s_*}(t)\cap\{v_R<v<v_L\}} |H_k(v)| ,
\]
where both integrals are with respect to $dx\,dr$. Thus a reverse inequality for $M$ requires control of excursions outside the end states. We have not deduced such control from the mechanical inequality alone.
\subsection{The moment for averaged solutions}\label{II:relaxed}

There is a specific obstruction to deriving the missing sign by averaging the conservation laws and the mechanical inequality. We record it to clarify which information about a function-valued solution is still needed. For a probability law on states write $\langle\cdot\rangle$ for expectation. In the averaged formulations each density and each flux is replaced by its expectation, in particular the pressure by $\langle p(v)\rangle$.

\Needspace{5\baselineskip}
\begin{proposition}\label{II:fan}
For the same single-shock data there is a self-similar family of probability laws supported in a common compact subset of $(0,\infty)\times\R$ which satisfies the two averaged equations and the averaged mechanical inequality, including their initial terms. It is constant and concentrated on the prescribed states outside a finite fan. Nevertheless the moment defined by replacing $p(v)$ by $\langle p(v)\rangle$ in the definition of $W$ satisfies $M(t)>0$ for every $t>0$.
\end{proposition}
\begin{proof}
We first give an elementary construction. Fix $V>0$, $U\in\R$ and $P>p(V)$. Given any $J\in\R$, one can prescribe
\[
 \langle v\rangle=V,\quad \langle u\rangle=U,\quad
 \langle p(v)\rangle=P,\quad \langle q_R\rangle=J
\]
with $\langle e_R\rangle$ arbitrarily close to $e_R(V,U)$. Indeed fix $0<\lambda<1$ and choose two volumes $z<V<w$ with probabilities $\lambda,1-\lambda$ such that
\[
 w=\frac{V-\lambda z}{1-\lambda},\qquad
 \lambda p(z)+(1-\lambda)p(w)=P .
\]
As $z$ increases from zero to $V$, the left side in the second equation decreases strictly from infinity to $p(V)$ by strict convexity. Choose the respective velocities $U+\beta$ and $U-\lambda\beta/(1-\lambda)$ with
\[
 \beta=\frac{J-(U-u_R)(P-p_R)}{\lambda(p(z)-p(w))}.
\]
As $\lambda\downarrow0$, $w\to V$, $\lambda p(z)\to P-p(V)>0$ and $z\to0$. Thus $\beta$ remains bounded and $\lambda Q(z)=\lambda z p(z)/(\gamma-1)\to0$. This proves the assertion.

Take three speeds $s_1=a<\sigma$, $s_2=b=\sigma+\epsilon$ and $s_3=c>c_R$, with $\epsilon>0$ small. Write $D=v_L-v_R$ and
\[
 d_i=D\prod_{j\ne i}\frac{\sigma-s_j}{s_i-s_j}.
\]
By interpolation of $1,r,r^2$ we have $\sum_i s_i^m d_i=D\sigma^m$ for $m=0,1,2$. Starting from $(v_L,u_L,p_L)$, add the increments $(-d_i,s_i d_i,s_i^2d_i)$ successively across $x=s_it$. These increments satisfy both averaged jump relations and end at $(v_R,u_R,p_R)$. Denote the two intermediate triples by $(V_i,U_i,P_i)$, $i=1,2$. Since $d_1>0$, $d_3<0$ and both tend to zero, we have
\[
 \begin{aligned}
 P_1-p(V_1)&=(a^2-c_L^2)d_1+O(d_1^2)>0,\\
 P_2-p(V_2)&=-(c^2-c_R^2)d_3+O(d_3^2)>0 .
 \end{aligned}
\]
Here $V_2=v_R+d_3$ and both volumes are positive for small $\epsilon$.

Let $E_i=e_R(V_i,U_i)$ and $G=q_R(L)-a e_R(L)$. Then
\[
 \Delta=G-(b-a)E_1-(c-b)E_2
   \longrightarrow q_R(L)-\sigma e_R(L)>0
\]
by strict mechanical dissipation of the prescribed shock. Fix $\epsilon$ so that $\Delta>0$ and prescribe $J_1=aE_1+G-\Delta/3$, $J_2=cE_2+\Delta/3$. With the densities $E_i$ and these fluxes, each of the three jump coefficients $[J]-s_i[E]$ equals $-\Delta/3$, using the exact exterior states. By the first part of the proof we may realize both triples and fluxes with $\langle e_R\rangle$ sufficiently close to $E_i$ to keep all three signs strict. Fix these finite laws. The relative inequality gives the mechanical inequality by the averaged equations. The intermediate intervals have length $O(t)$ and all states are fixed, so the initial terms are the required ones.

To calculate $M(t)$ fix $t>0$ and integrate on the vertical line $x=\sigma t$. For $0<r<(\sigma/a)t$ the line lies in the left exterior. For $(\sigma/a)t<r<t$ it lies between $ar$ and $br$, since $a<\sigma<b$. The reference pressure there is $p_L$ and the averaged pressure is $P_1=p_L+a^2d_1$. Thus
\[
 M(t)=a^2d_1\int_{(\sigma/a)t}^{t}(t-r)\,dr
     =\frac12 d_1(\sigma-a)^2 t^2>0 .
\]
The two intermediate laws have $\langle p(v)\rangle>p(\langle v\rangle)$. Their mean states therefore do not give a second weak solution with the prescribed pressure law. The proposition concerns only the averaged argument. 
\end{proof}

\noindent {\bf Acknowledgments:}
The research of
Yu Mei is supported by the National Natural Science Foundation of China Nos.
12571241.
The authors acknowledge the use of generative AI tools in developing and checking mathematical arguments and in drafting and revising the manuscript. The authors take full responsibility for the content of the manuscript.
\begingroup\small
\renewcommand{\footnotesize}{\small}
\bibliographystyle{abbrv}
\bibliography{ref}

@article{BC,
  author={P. Blochas and J. Cheng},
  title={Viscous destabilization for large shocks of conservation laws},
  journal={SIAM J. Math. Anal.}, volume={58}, year={2026}, pages={4691--4722}, doi={10.1137/25M1727023}
}

@article{BH,
  author={C. Burtea and B. Haspot},
  title={New effective pressure and existence of global strong solution for compressible {Navier--Stokes} equations with general viscosity coefficient in one dimension},
  journal={Nonlinearity}, volume={33}, year={2020}, pages={2077--2105}, doi={10.1088/1361-6544/ab7102}
}

@article{CP,
   author={Chen, Gui-Qiang and Perepelitsa, Mikhail},
   title={Vanishing viscosity limit of the {Navier--Stokes} equations to the {Euler} equations for compressible fluid flow},
   journal={Comm. Pure Appl. Math.}, volume={63}, year={2010}, pages={1469--1504}, doi={10.1002/cpa.20332}
}

@article{Da,
  author={C. M. Dafermos},
  title={The second law of thermodynamics and stability},
  journal={Arch. Ration. Mech. Anal.}, volume={70}, year={1979}, pages={167--179}
}

@article{Di,
  author={R. J. DiPerna},
  title={Uniqueness of solutions to hyperbolic conservation laws},
  journal={Indiana Univ. Math. J.}, volume={28}, year={1979}, pages={137--188}
}

@misc{FanSelection,
 author={{Anonymous}},
 title={Selecting the planar {Riemann} fan for isentropic {Euler}},
 year={2026},
 howpublished={Evidence Press, version 0.1.0-candidate},
 note={Preprint, \href{https://doi.org/10.5281/zenodo.25134624}{doi:10.5281/zenodo.25134624}}
}

@article {Gaijin,
    AUTHOR = {Matsumura, Akitaka and Mei, Ming},
     TITLE = {Nonlinear stability of viscous shock profile for a non-convex
              system of viscoelasticity},
   JOURNAL = {Osaka J. Math.},
  FJOURNAL = {Osaka Journal of Mathematics},
    VOLUME = {34},
      YEAR = {1997},
    NUMBER = {3},
     PAGES = {589--603},
      ISSN = {0030-6126},
   MRCLASS = {35L65 (35L67 35Q72 73D40 73F15)},
  MRNUMBER = {1613096},
MRREVIEWER = {J.\ A.\ Nohel},
       URL = {http://projecteuclid.org/euclid.ojm/1200787658},
}

@article {Goodman.1986,
    AUTHOR = {Goodman, Jonathan},
     TITLE = {Nonlinear asymptotic stability of viscous shock profiles for
              conservation laws},
   JOURNAL = {Arch. Rational Mech. Anal.},
  FJOURNAL = {Archive for Rational Mechanics and Analysis},
    VOLUME = {95},
      YEAR = {1986},
    NUMBER = {4},
     PAGES = {325--344},
      ISSN = {0003-9527},
   MRCLASS = {35L65 (76L05)},
  MRNUMBER = {853782},
MRREVIEWER = {V.\ A.\ Galkin},
       DOI = {10.1007/BF00276840},
       URL = {https://doi.org/10.1007/BF00276840},
}

@misc{HP,
   author={F. Huang and R. Pan and T. Wang and Y. Wang and X. Zhai},
   title={Vanishing viscosity limit for isentropic {Navier--Stokes} equations with density-dependent viscosity},
   year={2010}, note={\href{https://arxiv.org/abs/1009.3978}{arXiv:1009.3978}}
}

@article {HuangYuanCMP,
    AUTHOR = {Huang, Feimin and Yuan, Qian},
     TITLE = {Stability of large-amplitude viscous shock under periodic
              perturbation for {1-D} isentropic {N}avier-{S}tokes equations},
   JOURNAL = {Comm. Math. Phys.},
  FJOURNAL = {Communications in Mathematical Physics},
    VOLUME = {387},
      YEAR = {2021},
    NUMBER = {3},
     PAGES = {1655--1679},
      ISSN = {0010-3616,1432-0916},
   MRCLASS = {35Q30},
  MRNUMBER = {4324387},
       DOI = {10.1007/s00220-021-04203-x},
       URL = {https://doi.org/10.1007/s00220-021-04203-x},
}

@article {InitialModel,
    AUTHOR = {Kawashima, Shuichi and Matsumura, Akitaka},
     TITLE = {Stability of shock profiles in viscoelasticity with non-convex
              constitutive relations},
   JOURNAL = {Comm. Pure Appl. Math.},
  FJOURNAL = {Communications on Pure and Applied Mathematics},
    VOLUME = {47},
      YEAR = {1994},
    NUMBER = {12},
     PAGES = {1547--1569},
      ISSN = {0010-3640,1097-0312},
   MRCLASS = {35L67 (35B35 35Q35)},
  MRNUMBER = {1303220},
MRREVIEWER = {Michael\ Renardy},
       DOI = {10.1002/cpa.3160471202},
       URL = {https://doi.org/10.1002/cpa.3160471202},
}

@article{KVcriteria,
  author={M.-J. Kang and A. F. Vasseur},
  title={Criteria on contractions for entropic discontinuities of systems of conservation laws},
  journal={Arch. Ration. Mech. Anal.}, volume={222}, year={2016}, pages={343--391}
}

@article{KVglobal,
  author={M.-J. Kang and A. F. Vasseur},
  title={Global smooth solutions for {1D} barotropic {Navier--Stokes} equations with a large class of degenerate viscosities},
  journal={J. Nonlinear Sci.}, volume={30}, year={2020}, pages={1703--1721}, doi={10.1007/s00332-020-09622-z}
}

@article{KVtwo,
   author={M.-J. Kang and A. F. Vasseur},
   title={Well-posedness of the {Riemann} problem with two shocks for the isentropic {Euler} system in a class of vanishing physical viscosity limits},
   journal={J. Differential Equations},
   volume={338}, pages={128--226}, year={2022}
}

@article{Le,
  author={N. Leger},
  title={{$L^2$} stability estimates for shock solutions of scalar conservation laws using the relative entropy method},
  journal={Arch. Ration. Mech. Anal.}, volume={199}, year={2011}, pages={761--778}
}

@article{LV,
   author={N. Leger and A. F. Vasseur},
   title={Relative entropy and the stability of shocks and contact discontinuities for systems of conservation laws with non {BV} perturbations},
   journal={Arch. Ration. Mech. Anal.},
   volume={201}, number={1}, pages={271--302}, year={2011}
}

@article {MatsumuraCMP,
    AUTHOR = {Kawashima, Shuichi and Matsumura, Akitaka},
     TITLE = {Asymptotic stability of traveling wave solutions of systems
              for one-dimensional gas motion},
   JOURNAL = {Comm. Math. Phys.},
  FJOURNAL = {Communications in Mathematical Physics},
    VOLUME = {101},
      YEAR = {1985},
    NUMBER = {1},
     PAGES = {97--127},
      ISSN = {0010-3616,1432-0916},
   MRCLASS = {35B40 (35Q20)},
  MRNUMBER = {814544},
MRREVIEWER = {Sadakazu\ Aizawa},
       URL = {http://projecteuclid.org/euclid.cmp/1104114068},
}

@article{MeiYuan,
  author = {Mei, Yu and Yuan, Peng},
  title = {Stability of large-amplitude viscous shock under periodic perturbation for {1-D} viscoelasticity with non-convex constitutive relations},
  journal = {Mathematical Models and Methods in Applied Sciences},
  year = {2026},
  doi = {10.1142/S0218202526500417},
  note = {\href{https://doi.org/10.1142/S0218202526500417}{doi:10.1142/S0218202526500417}}
}

@misc{TalaminiTrace,
 author={Luca Talamini},
 title={Strong traces for solutions of {$2\times2$} nonlinear hyperbolic systems},
 year={2026},
 note={Preprint, \href{https://arxiv.org/abs/2606.23497v2}{arXiv:2606.23497v2}}
}

@article {vasseur2,
    AUTHOR = {Kang, Moon-Jin and Vasseur, Alexis F.},
     TITLE = {{$L^2$}-contraction for shock waves of scalar viscous
              conservation laws},
   JOURNAL = {Ann. Inst. H. Poincar\'e{} C Anal. Non Lin\'eaire},
  FJOURNAL = {Annales de l'Institut Henri Poincar\'e{} C. Analyse Non
              Lin\'eaire},
    VOLUME = {34},
      YEAR = {2017},
    NUMBER = {1},
     PAGES = {139--156},
      ISSN = {0294-1449,1873-1430},
   MRCLASS = {35L65 (35B35 35B40 35L67)},
  MRNUMBER = {3592682},
MRREVIEWER = {Marta\ Lewicka},
       DOI = {10.1016/j.anihpc.2015.10.004},
       URL = {https://doi.org/10.1016/j.anihpc.2015.10.004},
}

@article {vasseurinvent,
    AUTHOR = {Kang, Moon-Jin and Vasseur, Alexis F.},
     TITLE = {Uniqueness and stability of entropy shocks to the isentropic
              {E}uler system in a class of inviscid limits from a large
              family of {N}avier-{S}tokes systems},
   JOURNAL = {Invent. Math.},
  FJOURNAL = {Inventiones Mathematicae},
    VOLUME = {224},
      YEAR = {2021},
    NUMBER = {1},
     PAGES = {55--146},
      ISSN = {0020-9910,1432-1297},
   MRCLASS = {76N15 (35B35 35Q30)},
  MRNUMBER = {4228501},
MRREVIEWER = {Ivan\ Dra\v zi\'c},
       DOI = {10.1007/s00222-020-01004-2},
       URL = {https://doi.org/10.1007/s00222-020-01004-2},
}

@article {vasseurjmes,
    AUTHOR = {Kang, Moon-Jin and Vasseur, Alexis},
     TITLE = {Contraction property for large perturbations of shocks of the
              barotropic {N}avier-{S}tokes system},
   JOURNAL = {J. Eur. Math. Soc. (JEMS)},
  FJOURNAL = {Journal of the European Mathematical Society (JEMS)},
    VOLUME = {23},
      YEAR = {2021},
    NUMBER = {2},
     PAGES = {585--638},
      ISSN = {1435-9855,1435-9863},
   MRCLASS = {76N15 (35Q30)},
  MRNUMBER = {4195742},
MRREVIEWER = {Ming\ Mei},
       DOI = {10.4171/jems/1018},
       URL = {https://doi.org/10.4171/jems/1018},
}

@article {vasseurwang,
    AUTHOR = {Kang, Moon-Jin and Vasseur, Alexis F. and Wang, Yi},
     TITLE = {Time-asymptotic stability of composite waves of viscous shock
              and rarefaction for barotropic {N}avier-{S}tokes equations},
   JOURNAL = {Adv. Math.},
  FJOURNAL = {Advances in Mathematics},
    VOLUME = {419},
      YEAR = {2023},
     PAGES = {Paper No. 108963, 66},
      ISSN = {0001-8708,1090-2082},
   MRCLASS = {35Q30 (76N06 76P05)},
  MRNUMBER = {4560999},
MRREVIEWER = {Ond\v rej\ Kreml},
       DOI = {10.1016/j.aim.2023.108963},
       URL = {https://doi.org/10.1016/j.aim.2023.108963},
}

@article{MN1985,
  author = {Matsumura, Akitaka and Nishihara, Kenji},
  title = {On the stability of travelling wave solutions of a one-dimensional model system for compressible viscous gas},
  journal = {Japan J. Appl. Math.},
  volume = {2}, number = {1}, pages = {17--25}, year = {1985},
  doi = {10.1007/BF03167036}
}

@article{SX1993,
  author = {Szepessy, Anders and Xin, Zhouping},
  title = {Nonlinear stability of viscous shock waves},
  journal = {Arch. Ration. Mech. Anal.},
  volume = {122}, number = {1}, pages = {53--103}, year = {1993},
  doi = {10.1007/BF01816555}
}

@article{VY2016,
  author = {Vasseur, Alexis F. and Yao, Lei},
  title = {Nonlinear stability of viscous shock wave to one-dimensional compressible isentropic {Navier--Stokes} equations with density dependent viscous coefficient},
  journal = {Commun. Math. Sci.},
  volume = {14}, number = {8}, pages = {2215--2228}, year = {2016}
}

@article{HH2020,
  author = {He, Lin and Huang, Feimin},
  title = {Nonlinear stability of large amplitude viscous shock wave for general viscous gas},
  journal = {J. Differential Equations},
  volume = {269}, number = {2}, pages = {1226--1242}, year = {2020},
  doi = {10.1016/j.jde.2020.01.004}
}

@misc{CKV2024,
  author = {Chen, Geng and Kang, Moon-Jin and Vasseur, Alexis F.},
  title = {From {Navier--Stokes} to {$BV$} solutions of the barotropic {Euler} equations},
  year = {2024},
  note = {\href{https://arxiv.org/abs/2401.09305v3}{arXiv:2401.09305}, revised 2025}
}
\endgroup
\end{document}